\documentclass[11pt,a4paper]{article}
\usepackage[a4paper,margin=20mm]{geometry}
\usepackage[T1]{fontenc}
\usepackage[utf8]{inputenc}
\usepackage{mathpazo,microtype}
\usepackage{amsmath,amssymb,amsthm,mathtools,mathrsfs,booktabs,tabularx,array}
\usepackage{enumitem,xcolor}
\usepackage{float}
\usepackage{hyperref}
\allowdisplaybreaks[4]

\numberwithin{equation}{section}

\theoremstyle{plain}
\newtheorem{thm}{Theorem}[section]
\newtheorem{prop}[thm]{Proposition}
\newtheorem{lem}{Lemma}[section]
\newtheorem{cor}{Corollary}[section]

\newtheorem*{thmLZ}{Theorem 1.1 in \cite{LZ2005}}

\newcommand{\Lam}{\Lambda}
\newcommand{\lam}{\lambda}
\newcommand{\CC}{\mathbb C}
\newcommand{\R}{\mathbb R}
\newcommand{\N}{\mathbb N}

\renewcommand{\d}{\mathrm d}
\newcommand{\D}{\mathcal D}
\newcommand{\Sc}{\mathcal S}
\newcommand{\Hn}{\mathbb H ^n}
\newcommand{\ga}{\gamma}
\newcommand{\Ga}{\Gamma}
\newcommand{\pa}{\partial}
\newcommand{\om}{\omega}
\newcommand{\Om}{\Omega}
\newcommand{\si}{\sigma}

\newcommand{\var}{\varepsilon}
\newcommand{\al}{\alpha}
\newcommand{\be}{\begin{equation}}
\newcommand{\ee}{\end{equation}}
\renewcommand{\H}{\mathbb H}
\renewcommand{\S}{\mathbb S}

\title{\bfseries Compactness of solutions to the CR Yamabe problem}

\author{
Mohameden Ahmedou\thanks{Mathematisches Institut, Justus-Liebig-Universit\"at Gie\ss en,
Arndtstra\ss e 2, D-35392 Gie\ss en, Germany.
E-mail: \href{mailto:Mohameden.Ahmedou@math.uni-giessen.de}{Mohameden.Ahmedou@math.uni-giessen.de}.},\quad
Zhongwei Tang\thanks{School of Mathematical Sciences, Laboratory of Mathematics and Complex Systems, MOE, Beijing Normal University, Beijing 100875, China.
E-mail: \href{mailto:tangzw@bnu.edu.cn}{tangzw@bnu.edu.cn}.},\quad
Heming Wang\thanks{State Key Laboratory of Mathematical Sciences, Academy of Mathematics and Systems Science,
Chinese Academy of Sciences, Beijing 100190, China.
E-mail: \href{mailto:hmwang@amss.ac.cn}{hmwang@amss.ac.cn}.},
\quad
Bingwei Zhang\thanks{School of Mathematical Sciences, Laboratory of Mathematics and Complex Systems, MOE, Beijing Normal University, Beijing 100875, China.
E-mail: \href{mailto:bingweizhang@mail.bnu.edu.cn}{bingweizhang@mail.bnu.edu.cn}}
}

\date{}
\hypersetup{
	colorlinks,
	citecolor=blue,
	filecolor=blue,
	linkcolor=blue,
	urlcolor=black
}

\begin{document}
\maketitle
\begin{abstract}

We prove compactness for positive solutions of the CR Yamabe equation and its subcritical
approximations under pointwise conditions on the Chern tensor and its derivatives. The
second-derivative criterion yields that compactness holds for $4\le n\le34$, and we construct counterexamples
under the same condition to show noncompactness for all CR dimensions $n\ge35$. We
also compute the Leray--Schauder degree using these compactness results.

%We prove compactness for positive solutions of the CR Yamabe equation
%and its subcritical approximations under pointwise conditions on the
%Chern tensor and its derivatives. Under the second-derivative criterion,
%we prove compactness for $4\le n\le34$ and construct counterexamples
%for every CR dimension $n\ge35$. We also use compactness to compute
%the Leray--Schauder degree.

\end{abstract}
\medskip
\noindent\textbf{2020 Mathematics Subject Classification.} Primary 35H20. Secondary 35B44, 35B45, 35J61.

\noindent\textbf{Keywords.} CR Yamabe problem; Chern tensor; blow-up analysis; compactness; Heisenberg group.

{\small\tableofcontents}

\section{Introduction}

\subsection{Background and motivation}

Let $(M^m,g)$ be a compact, smooth, connected Riemannian manifold
(without boundary) of dimension $m\ge3$. Yamabe \cite{Y1960}, Trudinger
\cite{T1968}, Aubin \cite{A1976}, and Schoen \cite{S1984b} together
established the Yamabe conjecture. Every conformal class contains a metric
of constant scalar curvature. Different proofs in dimensions $m\le5$
and in the locally conformally flat case were given by Bahri and
Brezis \cite{BB1996} and Bahri \cite{B1993}, resp.
We refer the reader to \cite{LP1987} for an
account of these results.

The conformal class of $g$ is
$$
[g]=\{\tilde{g}=u^{\frac{4}{m-2}} g: u \in C^{\infty}(M), u>0\} .
$$
If $\tilde{g}=u^{\frac{4}{m-2}} g$, $u>0$,  the scalar curvature is computed as
$$
R_{\tilde{g}}=-\frac{4(m-1)}{m-2} u^{-\frac{m+2}{m-2}}\Big(\Delta_g u-\frac{m-2}{4(m-1)} R_g u\Big) ,
$$
where $R_g$ and $R_{\tilde{g}}$ denote the scalar curvatures of $g$ and $\tilde{g}$, respectively, and $\Delta_g$ is the Laplace-Beltrami operator associated with $g$. We call $L_g=\Delta_g-\frac{m-2}{4(m-1)} R_g$ the conformal Laplacian of $g$.
Thus a metric of constant scalar curvature in $[g]$ corresponds to a positive solution $u$ of the equation
\be\label{1}
L_g(u)+c(m) K u^{\frac{m+2}{m-2}}=0,\quad u>0 \text{ on }\, M 
\ee
for some constant $K$, where $c(m)=\frac{m-2}{4(m-1)}$.

Metrics $\tilde{g} \in[g]$ of constant scalar curvature are precisely the critical points of
$$
Q(\tilde{g})=\frac{\int_M R_{\tilde{g}} \, \d v_{\tilde{g}}}{(\int_M\, \d v_{\tilde{g}})^{\frac{m-2}{m}}},
$$
the normalized total scalar curvature restricted to $[g]$. Equivalently, $u$ is a critical point of
$$
Q(u^{\frac{4}{m-2}} g)=c(m)^{-1} \frac{\int_M(|\nabla_g u|^2+c(m) R_g u^2) \,\d v_g}{(\int_M u^{\frac{2 m}{m-2}} \,\d v_g)^{\frac{m-2}{m}}} .
$$
We define the Yamabe quotient of $M$ by
$$
Q(M, g)=\inf _{\tilde{g} \in[g]} Q(\tilde{g}) .
$$
A minimizing metric always attains this infimum. If the quotient is
negative, the maximum principle applied to \eqref{1} implies uniqueness
for a fixed negative scalar curvature. If the quotient is zero, solutions
are unique up to multiplication by a positive constant. For a positive
quotient, uniqueness may fail, so we ask whether the set of solutions
is compact. For $K>0$ in \eqref{1}, we use the normalization $K=m(m-1)$.

 Schoen proposed the Compactness Conjecture in his 1988 topics course at Stanford (see also \cite{S1991a,S1991b}):  

\emph{The set 
$$
\mathscr{M}_g=\{\tilde{g} \in[g]: R_{\tilde{g}}=m(m-1)\}
$$
of solutions to the Yamabe Problem, in the positive Yamabe quotient case, is compact (in any $C^k$-topology) unless the manifold is conformally equivalent to the standard sphere.}

By Harnack's inequality and standard elliptic estimates, compactness
is equivalent to a priori estimates for solutions of equation \eqref{1}.
On the standard sphere, compactness fails because the conformal group
of $\S^m$ is noncompact.

Schoen's approach to the conjecture relied on the Positive Mass Theorem
of General Relativity. Schoen and Yau \cite{SY1979} proved the theorem
in dimensions $m \leq 7$, and Witten \cite{W1981} treated spin manifolds
in any dimension. For subsequent work in high dimensions, see
\cite{SY2022}.

Schoen \cite{S1991b} proved the conjecture in the locally conformally flat case  and in the three-dimensional case (the argument can be found in \cite{SZ1996}). In dimensions 4 and 5, the conjecture was proved by  Druet  \cite{D2004}.

A sequence of solutions with unbounded maxima concentrates near
points called blow-up points. In suitable coordinates near a blow-up
point, the solution is well approximated, up to a constant depending
only on the dimension, by the bubble
$$
u_{\var }(x)=\Big(\frac{\var }{\var ^2+|x|^2}\Big)^{\frac{m-2}{2}},
$$
for some small $\var >0$. After a dilation, $u_{\var}$ describes the
conformal change from the Euclidean metric to the spherical metric.

Schoen formulated the \emph{Weyl Vanishing Conjecture} to describe
where blow-up can occur.

\emph{Suppose $\bar x$ is a blow-up point for a sequence of Yamabe metrics
$\tilde g_k=u_k^{4/(m-2)}g$. The Weyl
tensor $W_g$ of $g$ (see, for instance, the definition in \cite{A1998}) satisfies
\[
 \nabla^i W_g(\bar x)=0,\quad
 0\le i\le\lfloor(m-6)/2\rfloor,
\]
where $\lfloor\cdot\rfloor$ denotes the integer part.}

For the  contributions to both conjectures, see, for example,
\cite{LZ2005,LZ2007,M2005}. In any dimension $m$, Marques
\cite{M2005} and Li and Zhang \cite{LZ2005} proved compactness
under the assumption $|W_g|+|\nabla W_g|>0$ on $M$.
More recently, Gong and Li \cite{GL2025} constructed constant scalar curvature metrics with unbounded volumes in a fixed conformal class, and Gong, Li and Matos \cite{GLM2026} determined the sharp vanishing order of the Weyl tensor at blow-up points.

For spin manifolds of dimension $m\le24$, Khuri, Marques and Schoen
\cite{KMS2009} proved both conjectures. In \cite{KMS2009}, the spin
assumption enters only in the application of the positive mass theorem.
The threshold $m=24$ comes from the sign of a quadratic form.

Counterexamples on $\S^m$ show that the threshold is sharp.
Brendle \cite{B2008} treated $m\ge52$, and Brendle and Marques
\cite{BM2009} treated $25\le m\le51$. In any dimension, $\S^m$ is spin.
For earlier nonsmooth examples, see Ambrosetti and Malchiodi
\cite{AM1999} and Berti and Malchiodi \cite{BM2001}. Druet and Hebey
\cite{DH2005} also constructed examples of blow-up for Yamabe-type
equations. For a survey, see, e.g.,  \cite{BM2011,M2015}.

For any $p \in[1, \frac{m+2}{m-2}]$, we define
\be\label{subcritical-solutions}
\Phi_p=\{u>0, u \in C^{\infty}(M): L_g u+c(m)K u^p=0 \text { on } M\} .
\ee
For $p=(m+2)/(m-2)$, \eqref{subcritical-solutions} is the CR
Yamabe problem. We also consider smaller exponents to compute
the Leray--Schauder degree.

After a constant rescaling of $u$, the result of Li and Zhang \cite{LZ2005} reads as follows.
\begin{thmLZ}
Let $(M^m,g)$ be a compact, smooth, connected Riemannian manifold without boundary which is not locally conformally flat, and let $K=m(m-1)$ in \eqref{subcritical-solutions}. Assume either
\begin{itemize}
    \item[$1^\circ$] $3\leq m\leq 7$, or
    \item[$2^\circ$]     $m \geq 8$ and $|W_g|+|\nabla W_g|>0$ on $M$.
\end{itemize}
 Then, for any $1 < 1+\var  \leq p \leq \frac{m+2}{m-2}$ and for any non-negative integer $k$, we have \[
 \|u\|_{C^{k}(M)}\le C,  \quad \forall\, u\in\Phi_p,
\]  where  $C>0$ is a constant  depending only on $(M, g)$, $\var $ and $k$.
\end{thmLZ}

We now discuss the CR Yamabe problem \eqref{CRYamabe0}. Throughout the
paper, we assume that $(M^{2n+1},J,\theta)$ is a smooth, compact,
strictly pseudoconvex CR manifold without boundary, with CR dimension
$n\ge1$. The real dimension of $M$ is $2n+1$.

For the CR Yamabe problem, we seek a smooth
function $u>0$ such that $\widehat\theta=u^{2/n}\theta$ has constant
Webster scalar curvature $\bar K$. Under a conformal change,
\[
R_{\widehat\theta}
=u^{-\frac{n+2}{n}}
\Big(
-\frac{2(n+1)}{n}\Delta_\theta u+R_\theta u
\Big),
\]
where $\Delta_\theta$ is the sub-Laplacian and $R_\theta$
is the Webster scalar curvature.
Thus $R_{\widehat\theta}=\bar K$ is equivalent to
\be \label{CRYamabe0}
L_\theta u:=-4\Delta_\theta u+\frac{2n}{n+1}R_\theta u=\frac{2n}{n+1}\bar K u^{1+\frac2n}, \quad u>0\quad\text{ on }\,M.
\ee  
Jerison and Lee \cite{JL1987,JL1988,JL1989} studied \eqref{CRYamabe0}
by means of the CR Yamabe constant $Y (M,J)$, normalized here as in
Section \ref{subsec:normalization}. Gamara and Yacoub
\cite{G2001,GY2001} later settled the remaining cases.
For a general function $\bar K$, equation \eqref{CRYamabe0} is known
as the prescribed Webster scalar curvature problem. For further results,
see, e.g.,  \cite{COY2010,COY2013,DRY2022,FU2004,GAG2015,H2013,MU2002,NZ2015,RG2012,SG2011,Y2011,Y2013}.

In the positive CR Yamabe case, we normalize the constant Webster
scalar curvature to $2n(n+1)$. Thus equation
\eqref{CRYamabe0}  takes the form
\[
L_\theta u=4n^2u^{1+\frac2n},
\quad u>0\quad\text{ on }\,M.
\]
We study the following family of equations up to the critical exponent.
\be \label{maineq}
 L_\theta u=4n^2u^p,\quad  u>0\quad\text{ on }\, M,
\ee  
where $p\in[1+\var_0,p_*]$, $p_*:=1+2/n$, and $\var_0\in(0,2/n]$.

Two important  results from Riemannian compactness theory are particularly
relevant to \eqref{maineq}, namely the positive mass theorem and
the classification of metrics on $\R^m$ conformal to the Euclidean
metric with constant positive scalar curvature.

For spherical CR manifolds, Cheng, Chiu and Yang \cite{CCY2014}
proved a positive mass theorem for $2n+1\ge7$ and, under an additional
assumption, for $2n+1=5$. In real dimension three, Cheng, Malchiodi
and Yang \cite{CMY2017} introduced the pseudohermitian mass
($p$-mass) and proved a positive mass theorem under suitable hypotheses.
Cheng and Chiu \cite{CC2022} proved a positive mass theorem for
five-dimensional spin CR manifolds. When the real dimension is three, the $p$-mass can be negative (see in \cite{CMY2023}). When the dimension is higher, one expects a CR positive
mass theorem.

In the Riemannian problem the classification of Caffarelli, Gidas
and Spruck \cite{CGS1989} determines the profile at a large maximum.
In CR geometry, the corresponding limit space is the Heisenberg group
$\Hn=\CC^n\times\R$, of homogeneous dimension $Q=2n+2$.
We use the group law, dilations $\delta_\lam $ and sub-Laplacian
$\Delta_{\H}$ given in  Section \ref{subsec:normalization}.

In our coordinates, the Cayley transform from $\Hn$ onto the punctured
CR sphere takes the form
\[
	F: \Hn \to \S^{2n+1}\setminus\{(0,\ldots,0,-1)\}, \quad (z,t) \mapsto\Big(\frac{2 z}{1+|z|^2-\mathrm{i} t}, \frac{1-|z|^2+\mathrm{i} t}{1+|z|^2-\mathrm{i} t}\Big),
\]
where the omitted point is the south pole. Write $\zeta=(\zeta',\zeta_{n+1})\in\S^{2n+1}\subset\CC^{n+1}$.
For $\theta_{\mathrm S}=\mathrm i\sum_{j=1}^{n+1}(\zeta_j\,\d\bar\zeta_j-\bar\zeta_j\,\d\zeta_j)$,
we have $F^*\theta_{\mathrm S}=4U^{2/n}\Theta$ with
\be\label{eq:intro-bubble}
 U(z,t)= ((1+|z|^2)^2+t^2 )^{-n/2}.
\ee
Here $\Theta$ is the standard Heisenberg contact form, and $2^nU$
is the multiplier for the pullback. With the constant in \eqref{maineq}, the
normalized bubble is $U$, and the functions
\[
 U_{a,\lam}(\xi)=\lam^{-n}U (\delta_{1/\lam}(a^{-1}\circ\xi) ),
 \quad a\in\Hn,\quad\lam>0,
\]
solve
\be\label{CRYamabe}
 -\Delta_{\H}u=4n^2u^{p_*},\quad u>0\quad\text{ in }\,\Hn.
\ee
Jerison and Lee \cite{JL1988} classified all finite-energy solutions
of \eqref{CRYamabe}. Garofalo and Vassilev \cite{GV2001} classified
finite-energy solutions with cylindrical symmetry on groups of Iwasawa
type, including $\Hn$. Catino, Li, Monticelli and Roncoroni
\cite{CLMR2025} classified all positive solutions on $\H^1$ and, for
$n\ge2$, positive solutions satisfying a decay condition at infinity.
The decay condition alone does not imply finite energy. Recently, for $n\ge2$, Li, Liu and Ma \cite{LLM2026} and Li \cite{L2026}
independently proved that any positive solution of \eqref{CRYamabe}
has the form
\[
 u=U_{a,\lam}
\]
for some  $a\in\Hn$ and $\lam>0$.

Let us also introduce some known compactness results of the CR Yamabe problem \eqref{CRYamabe0}.

In real dimension three, Afeltra \cite{A2025} proved
compactness up to the critical exponent when the CR Yamabe constant
is positive and the mass is positive at every point. The mass
condition holds on embeddable manifolds in the positive Yamabe
class, apart from the standard CR sphere up to CR equivalence
\cite{A2025,CMY2017,T2020}. On the other hand, Afeltra and Pinamonti
\cite{AP2025} found a nonstandard CR structure on $\S^3$ for which
solutions blow up.

In real dimension five, Afeltra, Ho and Pinamonti
\cite{AHP2026} proved compactness under the corresponding
mass condition and positivity of the CR Yamabe constant. The related compactness results for the 
prescribed Webster curvature  problem on the standard sphere can be found, see, e.g., 
\cite{LTZ2026,QTW2026}.

In real dimension five, at an isolated simple blow-up point, the Chern tensor $\Sc$ must vanish (see \cite[Lemma 4.19]{AHP2026}). In CR geometry,
$\Sc$ plays the role of the Weyl tensor in the Riemannian problem.
 Even if $\Sc$ vanishes at a point, its derivatives
still describe how the curvature changes around that point. Therefore, it is natural for us to study the following two questions:
\begin{enumerate}[label=\textup{(Q\arabic*)},leftmargin=*,topsep=4pt,itemsep=3pt]
\item Which pointwise conditions on $\Sc$ and its horizontal
derivatives rule out blow-up in \eqref{maineq}?
\item If $\Sc$ and its first horizontal derivative can vanish together,
in which CR dimensions does a nonzero second horizontal derivative at
each such point still guarantee compactness?
\end{enumerate}

\subsection{Main Results}

We write $\nabla_{\H} \Sc$ and $\nabla_{\H} ^2\Sc$ for the first and ordered second
Tanaka--Webster derivatives in the directions of $H=\ker\theta$.
Both derivatives are measured with the Levi metric. In Section \ref{sec:2},
we define the horizontal H\"older spaces $\Ga ^{k,\al }(M)$ and recall
\eqref{eq:chern-definition} for $\Sc$.

Our first theorem answers \textup{(Q1)}.

\begin{thm}\label{thm:1}
Let $n\ge2$ and let $(M^{2n+1},J,\theta)$ be a compact strictly pseudo-convex CR manifold. Assume the following pointwise condition holds at every point of $M$:
\be \label{eq:curvature-condition}
\begin{aligned}
 &|\Sc|>0 &&\text{ if }\, n=2,\\
 &|\Sc|+|\nabla_{\H} \Sc|>0 &&\text{ if }\, n=3 \text{ or } n\ge5,\\
 &|\Sc|+|\nabla_{\H} \Sc|+|\nabla_{\H} ^2\Sc|>0 &&\text{ if }\, \, n=4
\end{aligned}
\ee
Fix $\var_0\in(0,2/n]$. There is a constant $C>0$ and, for any
integer $k\ge0$ and any $\al\in(0,1)$, a constant $C_{k,\al }>0$
such that
\[
 C^{-1}\le u\le C,\quad \|u\|_{\Ga ^{k,\al}(M)}\le C_{k,\al}
\]
for any $u\in \bigcup_{p\in[1+\var_0,p_*]}\mathcal M_p$,
where
\[
 \mathcal M_p
 =\{u\in C^\infty(M): u>0,\ L_\theta u=4n^2u^p\text{ on }M\}.
\]
In particular, $\bigcup_{p\in[1+\var_0,p_*]}\mathcal M_p$
is compact in the $\Ga ^{k,\al }(M)$-topology for any such
$k$ and $\al $.
\end{thm}

In CR dimension four, Theorem \ref{thm:1} already answers
\textup{(Q2)}.  We next extend the same criterion to all CR dimensions
up to $34$.
\begin{thm}\label{thm:second-order}
Let $4\le n\le34$ and let $(M^{2n+1},J,\theta)$ be a compact strictly pseudo-convex CR manifold. Assume that
\be \label{jls:second-jet}
 |\Sc|+|\nabla_{\H} \Sc|+|\nabla_{\H} ^2\Sc|>0 \quad \text{ on }\, M.
\ee 
For any fixed $\var_0\in(0,2/n]$, the conclusions of Theorem \ref{thm:1}
hold for $\bigcup_{p\in[1+\var_0,p_*]}\mathcal M_p$.
\end{thm}

The next theorem shows that the range $n\le34$ is sharp. For any 
$n\ge35$, we construct a CR structure on the sphere that satisfies
\eqref{jls:second-jet}, while the critical equation admits a
blowing-up sequence of smooth positive solutions.
\begin{thm}\label{thm:2}
For any integer $n\ge35$, there exist a smooth embedded strictly
pseudoconvex CR structure $J$ on $\S^{2n+1}$ and a smooth positive 
contact form $\theta$ with $Y (\S^{2n+1},J)>0$, such that
\[
 |\Sc|+|\nabla_{\H} \Sc|+|\nabla_{\H} ^2\Sc|>0
 \quad\text{  on }\,\S^{2n+1}.
\]
However, the critical equation $L_\theta u=4n^2u^{p_*}$
admits a sequence of smooth positive solutions $\{u_i\}_{i=1}^\infty$ satisfying
$\max_{\S^{2n+1}}u_i\to\infty$.
In particular, the positive solution set is noncompact.
\end{thm}

We now use compactness to compute the Leray--Schauder degree for the
whole family \eqref{maineq}. The number of positive solutions may
change with $p$, but the total degree remains unchanged on
$[1+\var_0,p_*]$.
\begin{cor}
\label{cor:1}
Assume $M$ is connected, $Y (M,J)>0$, and the hypotheses of
Theorem \ref{thm:1} or Theorem \ref{thm:second-order} hold.
Fix $\var_0\in(0,2/n]$ and $\al\in(0,1)$. Then there exists some constant $\bar C>0$ such that for all $p\in[1+\var_0,p_*]$ and for all $C > \bar C$,
\[
 \deg(u\mapsto u-4n^2L_\theta^{-1}(u^p),\Om_C,0)=-1,
\]
where  $\Om_C =\{u\in \Ga^{2,\al}(M):1/C<u<C,\ \|u\|_{\Ga^{2,\al}(M)}<C\}$.
\end{cor}

\subsection{Proof strategies and organization of this paper}

We first summarize the known compactness results and the critical
blow-up examples in Table \ref{tab:compactness-results}. We write $Y=Y(M,J)$.
\begin{table}[H]
\centering
\caption{Compactness and critical blow-up for \eqref{maineq}.
The curvature and mass conditions hold at every point.}
\label{tab:compactness-results}
\smallskip
\setlength{\tabcolsep}{3pt}
\renewcommand{\arraystretch}{1.18}
\begin{tabularx}{\linewidth}{@{}l l >{\raggedright\arraybackslash}X l@{}}
\toprule
CR dimension & Real dimension & Geometric condition & Result\\
\midrule
$1$ & $3$ & $Y >0$ and positive mass & Afeltra \cite{A2025}\\
$2$ & $5$ & $Y >0$ and positive $p$-mass &
  Afeltra, Ho and Pinamonti \cite{AHP2026}\\
\addlinespace
$2$ & $5$ & $\Sc\ne0$ & Theorem \ref{thm:1}\\
$3$ or $n\ge5$ & $7$ or $2n+1\ge11$ &
 $|\Sc|+|\nabla_{\H} \Sc|>0$ & Theorem \ref{thm:1}\\
$4\le n\le34$ & $9\le 2n+1\le69$ &
 $|\Sc|+|\nabla_{\H} \Sc|+|\nabla_{\H} ^2\Sc|>0$ &
 Theorem \ref{thm:second-order}\\
\addlinespace
$n\ge35$ & $2n+1\ge71$ & Examples satisfying \eqref{jls:second-jet}
 & Non-compactness (Theorem \ref{thm:2})\\
\bottomrule
\end{tabularx}
\end{table}

The proofs of Theorems \ref{thm:1}--\ref{thm:2} follow from the syudy of the behavior of a sequence of solutions near a possible
blow-up point. We first rescale the solution at a maximum and compare the
rescaled function with the standard bubble $U$. We then correct this
bubble and use the Pohozaev identity to measure the curvature terms. The
sign of the resulting quadratic form proves the dimension threshold. This
sign rules out blow-up for $n\le34$, while its change for $n\ge35$ leads
to the examples in Theorem \ref{thm:2}. Finally, the compactness result
is used to compute the Leray--Schauder degree in Corollary \ref{cor:1}.

The dimension threshold comes from a $2\times2$ calculation. Suppose
that the bubble centers $x_i$ approach a point $x$ with $\Sc(x)=0$.
The terms involving $\Sc(x_i)$ and $\nabla_{\H}^2\Sc(x_i)$ then occur at
the same order in the Pohozaev identity. The determinant of the
corresponding matrix is positive for $5\le n\le34$ and negative for
$n\ge35$. This sign gives compactness in the first range and permits
blow-up constructions in the second range.

We now describe the proofs in the following  several steps. 

\textbf{Step 1.} Rescale at a maximum.

For Theorems \ref{thm:1} and \ref{thm:second-order},
suppose that $u_i\in\mathcal M_{p_i}$, $p_i\in[1+\var_0,p_*]$, and
\[
 u_i(x_i)=\max_M u_i\to\infty,\quad x_i\to x,\quad
 \mu_i=u_i(x_i)^{-(p_i-1)/2}.
\]
After the rescaling in \eqref{jli:profile-equation},
Ma and Ou \cite{MO2023} show that $p_i\to p_*$. The classification
results in \cite{L2026,LLM2026} then give
$v_i\to U$ on compact subsets of $\Hn$.

We next determine the region where $v_i$ has the same decay as $U$.
Let $\rho_i$ be the first radius at which
$\rho^{2/(p_i-1)}v_i$ reaches $2$, as in Section~\ref{sec:3}.
Let $\ell_i$ be the first critical point of the weighted mean
\eqref{eq:profile-mean} in $(2,\rho_i)$. If no such point exists, set
$\ell_i=\rho_i$. Harnack's inequality and Green's formula imply
\[
 v_i\asymp(1+\rho)^{-2n}\quad\text{on }B_{\ell_i/4}
\]
by Lemma \ref{lem:sharp-decay}. Although
$\ell_i\to\infty$, we still have to exclude
$\mu_i\ell_i\to0$ in the original coordinates.

\textbf{Step 2.} Correct the bubble.

The Pohozaev identity \eqref{jld:flux-identity} connects the
boundary integral $\mathfrak P_i(r_i)$ with the change of the energy
under a change of scale. In Jerison--Lee coordinates, a term of relative
weight $j$ carries the factor $\mu_i^j$. Lemma \ref{jls:stationarity}
shows that every linear term of weight below $2n$ has zero integral on
$\Hn$. The difference $v_i-U$ must also be estimated, because it can
contribute at the same order as the quadratic terms.

By Proposition \ref{prop:kernel}, the derivatives of $U_{a,\lam}$ with
respect to $a$ and $\lam$ at $(0,1)$ span $\mathcal K$. For
$\mathfrak f_j$ in \eqref{jld:source-definition}, Lemma \ref{jld:linear-moments}
gives
\[
 \langle\mathfrak f_j,K\rangle=0
 \quad\text{for all }K\in\mathcal K,\quad 2\le j<2n.
\]
We therefore solve for the correction in $\mathcal K^\perp$ by using
Lemma \ref{jld:projected-inverse}. When $j=n$, we use the cutoff
$\chi_R$ from \eqref{eq:cut-value}. Proposition \ref{jls:actual-balance}
then shows that the scale derivative of the corrected energy gives the
leading curvature terms in the Pohozaev integral of $v_i$.

\textbf{Step 3.} Determine the sign of the curvature terms.

Lemma \ref{jli:chern-leading} and
Proposition \ref{jli:chern-dictionary} connect
$\lam_2,\lam_3,\lam_4$ in \eqref{jlu:model-parameters} with $\Sc$ and
its derivatives at $x_i$. For $n=2,3,4$, the main term in
\eqref{jls:actual-flux} is a positive multiple of
\[
 \mu_i^{2n}\|\lam_n(x_i)\|^2\ln R_i,
 \quad R_i=\frac{r_i}{\mu_i},
\]
as shown by Propositions \ref{jld:quartic-sign} and
\ref{prop:logs}.

For $n\ge5$, \eqref{eq:curv-size} becomes
\[
 g_i^2=\mu_i^4\|\lam_2(x_i)\|^2+\mu_i^6\|\lam_3(x_i)\|^2
       +\mu_i^8\|\lam_4(x_i)\|^2.
\]
Under \eqref{eq:curvature-condition}, the first two terms give
$g_i\ge c\mu_i^3$, so the last term is of smaller order. Under
\eqref{jls:second-jet}, we only have
$g_i\ge c\mu_i^4$, and all three terms may have the same size.

Propositions \ref{jld:quartic-sign},
\ref{jld:quintic-sign}, and \ref{jls:sextic-signs} show that
the diagonal terms in \eqref{jls:dilation-form} are positive.
Symmetry leaves only one possible mixed pair,
$H$ and $|z|^2H$, where $H$ is a real harmonic polynomial of bidegree
$(2,2)$. Since $r_4=-2r_2$ by \eqref{jlt:mixed-residual}, one error
estimate is enough for the matrix \eqref{jls:matrix-error}.
Proposition \ref{jls:mixed-positive} shows
\[
 \det\widehat{\mathsf Q}>0\quad(5\le n\le34),\quad 
 \det\widehat{\mathsf Q}<0\quad(n\ge35).
\]
For $5\le n\le34$, Corollary \ref{jls:full-positive} shows that the
full quadratic form is positive definite.

\textbf{Step 4.} Extend the decay estimate to a fixed ball.

We apply \eqref{jls:actual-rate} first on shrinking balls. Take
$r_i\to0$ and $R_i\to\infty$, and assume that
\eqref{eq:sharp-decay} holds on $B_{32R_i}$. Under the
assumptions of either compactness theorem, Step 3 proves
\[
 \liminf_{i\to\infty}R_i^{2n}\mathfrak P_i(r_i)\ge0.
\]
Assume, for a contradiction, that $\mu_i\ell_i\to0$. A second
rescaling by $\ell_i$ implies the limit
\[
 h=a\Ga+H,
\]
as in \eqref{eq:regular-part}, where $a>0$,
$\Ga=c_Q\rho^{-2n}$, and $H$ is harmonic near the origin. Lemma
\ref{lem:mass-flux} gives
\[
 0\le\lim_{\delta\downarrow0}P_0(\delta,h)=-naH(0),
 \quad\text {hence }\, H(0)\le0.
\]

If $\ell_i/\rho_i\to0$, then $H$ extends harmonically to all of $\Hn$.
The minimum principle gives $H\equiv0$. The weighted mean of $a\Ga$
has derivative $-nac_Q<0$ at radius one, but the rescaled mean in
\eqref{eq:profile-mean} has derivative zero there. This is impossible.

If $\ell_i\asymp\rho_i$, the mass estimate
\eqref{eq:annulus-mass} and Green's formula give $H(0)>0$,
which also contradicts $H(0)\le0$. Therefore,
\[
 \liminf_{i\to\infty}\mu_i\ell_i>0
\]
by Proposition \ref{prop:fixed-decay}.

\textbf{Step 5.} Rule out blow-up.

We now choose a fixed small radius $r$ as in
\eqref{eq:fixed-radius}. Applying \eqref{jls:actual-rate} with
$R_i=r/\mu_i$ gives
\[
 p_*-p_i+g_i^2\le C_r\mu_i^{2n}.
\]

For Theorem \ref{thm:1} with $n=2,3,4$, the logarithmic term from
Step 3 is essential at the highest weight. We obtain
\[
 \|\lam_j(x_i)\|\le C_r\mu_i^{n-j}\quad (2\le j<n),\quad 
 \|\lam_n(x_i)\|\le
 \frac{C_r}{\sqrt{1+\ln(r/\mu_i)}}.
\]
Hence $\Sc$ and its horizontal derivatives through order $n-2$ vanish
at $x$, contradicting \eqref{eq:curvature-condition}. For $n\ge5$,
the estimate $g_i\le C_r\mu_i^n$ contradicts the lower estimate
$g_i\ge c\mu_i^3$ from Step 3.

For Theorem \ref{thm:second-order}, the case $n=4$ is
already covered by Theorem \ref{thm:1}. For $5\le n\le34$,
\eqref{jls:curvature-rates} gives
\[
 |\Sc(x_i)|+|\nabla_{\H}\Sc(x_i)|
 +|\nabla_{\H}^2\Sc(x_i)|
 \le C_r\mu_i^{n-4}\to0,
\]
which contradicts \eqref{jls:second-jet} at $x$.
Harnack's inequality and subelliptic regularity complete both proofs.

\textbf{Step 6.} Find a scale for blow-up.

For Theorem \ref{thm:2}, let $n\ge35$ and combine the two polynomials
from Step 3 in the form $(|z|^2-\psi(\eta))H$. Symmetry under
$z\mapsto-z$ leaves only the scale $\lam$ and the displacement $\eta$
in the $t$ direction. With $y=\lam^2$, \eqref{eq:reduced-energy}
gives
\[
 \frac{\d}{\d y}\mathcal F(\sqrt y,0)
 =-y(a-3by+2cy^2),\quad 
 9b^2-8ac=-\det\widehat{\mathsf Q}>0.
\]
The sign change found in Step 3 is the key point. Since $a,b,c>0$ and
the discriminant is positive, the quadratic has two positive roots.
The smaller root gives a local minimum with respect to the scale.
Choosing $\psi$ even, with $\psi(0)=1$ and $\psi''(0)<0$, gives a
strict local minimum in both variables by Proposition \ref{sharp:minimum}.

\textbf{Step 7.} Construct the solutions on one fixed sphere.

We use the graph \eqref{sharp:embedded-graph} to repeat the construction
at infinitely many scales. On disjoint intervals of the $t$-axis, add
the terms
\[
 -\mu_i^2\psi\Big(\frac{t-t_i}{\tau_i}\Big)H
\]
to $|z|^2H$. After rescaling by $\mu_i$, both terms have size
$\mu_i^4$ in \eqref{sharp:rescaled-graph}. Since
$\mu_i^2\tau_i^{-k}\to0$ for any $k\in\N_0$ by
\eqref{sharp:fixed-profile}, the graph remains smooth at the accumulation
point of the intervals.

On a neighborhood $U_1$ of the origin, the term $|z|^2H$ gives
$\nabla_{\H}^2\Sc\ne0$. We then make a small perturbation outside $U_1$
so that $\Sc\ne0$ on $\S^{2n+1}\setminus U_1$. Lemma
\ref{sharp:fixed-geometry} shows that the resulting sphere satisfies
\eqref{jls:second-jet} and has positive CR Yamabe constant.

Lemma \ref{sharp:weighted-expansion} gives the projected equation
\eqref{sharp:projected-equation}. For small fixed $\var>0$ and large
$i$, \eqref{sharp:reduced-approximation} and
\eqref{sharp:boundary-gap} show 
\[
 \inf_{P\in\pa\mathcal P_r}I_1(W_{i,P}+w_{i,P})
 >
 I_1(W_{i,P_*}+w_{i,P_*}).
\]
The minimum is therefore attained at an interior point. Proposition
\ref{sharp:reduction} then yields a positive solution satisfying
\[
 \max_{\S^{2n+1}}u_i\ge c\mu_i^{-n}\to\infty.
\]
The CR structure and the contact form remain fixed.

For the proof of Corollary \ref{cor:1}, choose $q>1$ close to one.
The estimate \eqref{eq:degree-projection} keeps the solutions in the
homotopy \eqref{eq:degree-homotopy} uniformly bounded. The degree
calculation therefore reduces to the first eigenspace. For
$u=t\varphi_1$, the resulting map is
\[
 t\mapsto t-\frac{4n^2}{\lam_1(L_\theta)}t^q.
\]
The map has one positive zero, and its derivative there is $1-q<0$.
Thus the degree equals $-1$. Compactness results then extends the same formula
to $p_*$.

The present paper is organized as follows. 
In Section \ref{sec:2}, we introduce the normal coordinates and the linearized
equation. In Section \ref{sec:3}, we  study the  blow-up analysis and decay estimates.
Section \ref{sec:4} relates the reduced energy to curvature, and the proofs are completed in Section \ref{sec:5}.
Appendix \ref{app:A} contains the normal coordinate expansions.
Appendix \ref{app:B} contains the energy calculations, local estimates
and the construction on the sphere.

\medskip
\noindent\textbf{Notation.} We collect here some of the main nataion used throughout this paper.
\begin{itemize}[leftmargin=*,topsep=3pt,itemsep=2pt,parsep=0pt]
\item We write $\N =\{1,2,\ldots\}$, $\N _0=\N \cup\{0\}$,
$\mathbf 1_E$ for the indicator of $E$ and $v_+=\max\{v,0\}$.
\item $Q=2n+2$ is the homogeneous dimension,
$p_*=(Q+2)/(Q-2)$ and $\si=p_*-p$.
\item On $M$, $H=\ker\theta$ and $T$ is the Reeb field. We write $\Sc$ for the
Chern tensor in \eqref{eq:chern-definition}. In $\nabla_{\H} $,
$\nabla_{\H} ^2$ and $g_{\H} $, the subscript $H$ refers to the horizontal bundle.
In polynomial formulas, $H$ may denote a harmonic polynomial.
\item In a complex horizontal frame, the Greek indices
$\al,\beta,\ga,\ldots$ range from $1$ to $n$, and the barred indices
$\bar\al,\bar\beta,\bar\ga,\ldots$ range from $\bar1$ to $\bar n$.
We use $0$ for the Reeb direction.
In tensor contractions we sum over repeated frame or coordinate indices. Sequence indices are never summed unless a sum is written explicitly.
\item For $\xi=(z,t)\in\Hn=\CC^n\times\R$ and $r>0$, set
\[
 \delta_r\xi=(rz,r^2t),\quad \rho(\xi)=(|z|^4+t^2)^{1/4},\quad
 B_r(a)=\{\xi\in\Hn:\rho(a^{-1}\circ\xi)<r\},\quad B_r=B_r(0).
\]
For a Carnot--Carath\'eodory distance $d$, we write
$B_d(a,r)=\{\xi:d(a,\xi)<r\}$.
\item With $z^\al=z_\al=x_\al+\mathrm i y_\al$ for $\al=1,\ldots,n$,
the dilation field and the bubble \eqref{eq:intro-bubble} take the form
\[
 \D=\sum_{\al=1}^n(x_\al\pa_{x_\al}+y_\al\pa_{y_\al})+2t\pa_t,\quad
 U=D^{-n/2},\quad D=(1+s)^2+t^2,\quad s=|z|^2.
\]
\item We use $\d V_\theta$ on $M$, Lebesgue measure $\d\xi$ on $\Hn$
and Euclidean surface measure $\d S$ on $\pa B_r$, with $|\pa B_r|=\int_{\pa B_r}\d S$. On $\S^{2n-1}\subset\CC^n$, $\d\om$ denotes Euclidean surface measure. We write $\|v\|_q$ for the $L^q$ norm with respect to the indicated measure.
\item For the linearization $\mathcal L_U$ at $U$, we write $\mathcal K=\ker_{\mathcal E}\mathcal L_U$
and denote by $\Pi$ the orthogonal projection of the energy space $\mathcal E$ onto $\mathcal K$.
\item  The letters $c$ and $C$ denote positive constants that may change from line to line.
 We write $a=O(b)$ if $|a|\leq C|b|$, $a=o(b)$ if $a/b\to0$ and
 $a\sim b$ if $a/b\to1$ in the indicated limit.
For $f,g\ge0$, $f\asymp g$ means $C^{-1}g\le f\le Cg$ for some $C\ge1$.
\end{itemize}

\section{Preliminaries}\label{sec:2}

In this section, we collect some basic facts used in the rest of the paper. We first
linearize \eqref{CRYamabe} at the bubble \eqref{eq:intro-bubble}. Next, we
describe the relation between the Jerison--Lee expansion and the Chern tensor
and its derivatives. Finally, we compare the associated energies under changes of
contact form and coordinates.

\subsection{CR geometry and the Heisenberg group}\label{subsec:normalization}

We work on the manifold $(M^{2n+1},J,\theta)$ of Section 1. Decomposing the
complexified horizontal bundle $H\otimes\CC$, where $H=\ker\theta$,
into the eigenspaces of $J$, we obtain
\[
 H\otimes\CC=T^{1,0}M\oplus T^{0,1}M,\quad
 J|_{T^{1,0}M}=\mathrm{i},\quad
 J|_{T^{0,1}M}=-\mathrm{i}.
\]
The Reeb field $T=T_\theta$ satisfies
$\theta(T)=1$ and $\d\theta(T,\cdot)=0$.

We choose a local frame $(W_\al)_{\al=1}^n$ for $T^{1,0}M$ and set
$W_{\bar\al}=\overline{W_\al}$. Here
$(\theta,\theta^\al,\theta^{\bar\al})$ is the coframe dual to
$(T,W_\al,W_{\bar\al})$. The Levi form and the contact form then satisfy
\[
 h_{\al\bar\beta}
 =-\mathrm{i}\,\d\theta(W_\al,W_{\bar\beta}),
 \quad  
 \d\theta
 =\mathrm{i}h_{\al\bar\beta}
 \,\theta^\al\wedge\theta^{\bar\beta}.
\]
Indices are raised and lowered with the positive-definite Levi matrix.
For a Jerison--Lee special coframe \cite{JL1989},
\[
 h_{\al\bar\beta}=2\delta_{\al\bar\beta},
 \quad  
 h^{\al\bar\beta}=\frac12\delta^{\al\bar\beta}.
\]

Commas denote Tanaka--Webster covariant derivatives, with $0$ for the
Reeb direction. In $v_{,i_1\ldots i_k}$ we differentiate first in
direction $i_1$ and last in direction $i_k$. We use the normalization
\[
 \Delta_\theta v=v_{,\al}{}^\al+v_{,\bar\beta}{}^{\bar\beta},
 \quad
 \d V_\theta=(4^nn!)^{-1}\theta\wedge(\d\theta)^n.
\]
With this convention,
\[
 \int_M v\Delta_\theta v\,\d V_\theta\le0
 \quad\text{for any real }v\in C^\infty(M).
\]
$A_{\al\beta}$ denotes the pseudohermitian torsion and
$R_{\al\bar\beta\ga\bar\delta}$ denotes the Tanaka--Webster curvature.
Tracing the curvature tensor yields the Ricci tensor, whose trace is the Webster scalar curvature,
\[
 R_{\al\bar\beta}=h^{\ga\bar\delta}R_{\al\bar\beta\ga\bar\delta},
 \quad
 R_\theta=h^{\al\bar\beta}R_{\al\bar\beta}.
\]
For $n\ge2$, we write the trace-free part of the Tanaka--Webster
curvature, called the Chern tensor \cite{W1978}, as
\begin{align}
 \Sc_{\al\bar\beta\ga\bar\delta}
= &\,R_{\al\bar\beta\ga\bar\delta}
 -\frac{R_{\al\bar\beta}h_{\ga\bar\delta}
        +R_{\ga\bar\beta}h_{\al\bar\delta}
        +R_{\ga\bar\delta}h_{\al\bar\beta}
        +R_{\al\bar\delta}h_{\ga\bar\beta}}{n+2}\nonumber\\
 &\,+\frac{R_\theta}{(n+1)(n+2)}
 \Big(h_{\al\bar\beta}h_{\ga\bar\delta}
  +h_{\ga\bar\beta}h_{\al\bar\delta}\Big).
 \label{eq:chern-definition}
\end{align}
Whether $\Sc$ vanishes is independent of the contact form.
On an open set, $\Sc=0$ characterizes local CR equivalence with
the sphere (see, e.g., \cite{W1978}).

We use the Levi metric for horizontal tensors and a fixed smooth
Riemannian metric for $C^k(M)$ norms. In the energy calculations,
the squared norm of a coordinate matrix or an array of ordinary
derivatives is the sum of the squared moduli of its entries.

$\Ga^{k,\al}(M)$ denotes the space of functions whose derivatives in horizontal
directions through order $k$ are continuous and whose ordered derivatives of
order $k$ are $\al$-H\"older continuous with respect to the
Carnot--Carath\'eodory distance as in \cite{A2025}.
For $k\in\N _0$ and $1<q<\infty$, we write $S^{k,q}$ for the
Sobolev space defined by ordered horizontal weak derivatives through
order $k$ in $L^q$, and $W^{k,q}$ for the ordinary Sobolev space.

Second-order covariant derivatives in horizontal directions need not be
symmetric. For horizontal vector fields $X$ and $Y$, we set
\[
 (\nabla^2\Sc)(X,Y)
 =\nabla_X\nabla_Y\Sc-\nabla_{\nabla_XY}\Sc.
\]
By the Tanaka--Webster torsion identity on $H\times H$,
\[
 (\nabla^2\Sc)(X,Y)-(\nabla^2\Sc)(Y,X)
 =R(X,Y)\cdot\Sc-\d\theta(X,Y)\nabla_T\Sc,
\]
where $R(X,Y)$ acts on each covariant index of $\Sc$. We set $Y=JX$ and
choose $X$ so that $\d\theta(X,JX)=1$. Since the curvature term has
norm at most $C|\Sc|$, we obtain
\be \label{eq:Reeb-jet}
 |\nabla_T\Sc|
 \le C(|\nabla_{\H} ^2\Sc|+|\Sc|).
\ee  

On each connected component, still denoted by $M$, we define the normalized
CR Yamabe constant by
\[
 Y (M,J)=\frac14\inf_{0<\varphi\in C^\infty(M)}
 \frac{\int_M \varphi L_\theta\varphi\,\d V_\theta}
      {\|\varphi\|_{L^{p_*+1}(M,\d V_\theta)}^2}.
\]
By \cite{JL1987}, $Y(M,J)$ and the first eigenvalue $\lam_1$ of
$L_\theta$ have the same sign. A positive solution of
\eqref{maineq} therefore implies $Y(M,J)>0$. To see why, we choose
a first eigenfunction $\varphi_1>0$. Testing \eqref{maineq} against
$\varphi_1$ and using self-adjointness, we find
\be \label{eq:positive-Yamabe}
 \lam_1\int_M u\varphi_1\,\d V_\theta
 =4n^2\int_M u^p\varphi_1\,\d V_\theta>0.
\ee
Both integrals are positive, so $\lam_1>0$ and hence $Y(M,J)>0$.

We next fix the notation used on the Heisenberg group $\Hn$. In
$z^\al=z_\al$ and $z^{\bar\al}=\overline{z_\al}$, the superscripts label
coordinates and do not refer to raising indices with the Levi matrix. We
use the group law and inverse
\[
 (z,t)\circ(\widehat z,\widehat t)
 =(z+\widehat z,t+\widehat t
   +2\operatorname{Im}(z\cdot\overline{\widehat z})),
 \quad
 (z,t)^{-1}=(-z,-t).
\]
For the standard contact form and the associated left-invariant vector fields,
we have
 \begin{gather*}
 \Theta=\d t+\mathrm{i}\sum_{\al=1}^n
 (z^\al\d\bar z^\al-\bar z^\al\d z^\al),
 \quad
 T=Z_0=\pa_t,\\
 X_\al=\pa_{x_\al}+2y_\al T,\quad
 Y_\al=\pa_{y_\al}-2x_\al T,\quad
 1\le\al\le n.
 \end{gather*}
We set $D_\al=X_\al$ and $D_{n+\al}=Y_\al$ for
$\al=1,\ldots,n$. In this real frame we write
\[
 Zf=(D_af)_{a=1}^{2n},
 \quad
 Zf\cdot Zg=\sum_{a=1}^{2n}(D_af)(D_ag).
\]
In complex coordinates, we use the vector fields
\[
 Z_\al=\tfrac12(X_\al-\mathrm{i}Y_\al)
 =\pa_{z^\al}+\mathrm{i}\bar z^\al T,
 \quad
 Z_{\bar\al}=\overline{Z_\al}.
\]
Thus,
\be\label{eq:operator-conversion}
 \Delta_\Theta=\tfrac14\Delta_{\H},\quad
 \Delta_{\H}=\sum_{\al=1}^n(X_\al^2+Y_\al^2)
 =2\sum_{\al=1}^n
 \Big(Z_\al Z_{\bar\al}+Z_{\bar\al}Z_\al\Big).
\ee
Since $R_\Theta=0$, \eqref{CRYamabe0} and
\eqref{eq:operator-conversion} imply
\[
 L_\Theta=-\Delta_{\H},
 \quad
 \d V_\Theta=\d\xi.
\]
Here $\d\xi$ is Lebesgue measure on $\Hn$ and $\delta_0$ is the Dirac
mass at the origin. We normalize the fundamental solution by
\[
 \Ga=c_Q\rho^{-2n},\quad c_Q>0,\quad -\Delta_{\H}\Ga=\delta_0.
\]

$\nu$ denotes the outward Euclidean unit normal to the boundary. For a
smooth function $f$, we define
\[
 \pa_{\nu,0}f=\sum_{a=1}^{2n}(D_af)\langle D_a,\nu\rangle .
\]
By \eqref{eq:operator-conversion}, the conormal derivative associated with
$\Delta_\Theta$ is $\tfrac14\pa_{\nu,0}f$. Euclidean integrals use $\nabla$
for the coordinate gradient. We also set
\[
 \pa_\al=\pa_{z^\al},\quad
 \pa_{\bar\al}=\pa_{\bar z^\al},\quad
 \Delta_{\mathbb C^n}=\sum_{\al=1}^n\pa_\al\pa_{\bar\al}.
\]

Under the Heisenberg dilations, horizontal derivatives have weight one,
whereas $T$ has weight two. On a fixed annulus, we use horizontal derivatives
through order $2m$ to estimate ordinary derivatives through order $m$. Indeed,
\[
 \pa_{x_\al}=X_\al-2y_\al T,\quad
 \pa_{y_\al}=Y_\al+2x_\al T,\quad
 T=-\tfrac14[X_1,Y_1].
\]
Replacing $f$ by $f\circ\delta_r$ yields the same estimates on rescaled annuli.

For the bubble in \eqref{eq:intro-bubble}, we have
\[
 \Delta_{\H}U=4s(U_{ss}+U_{tt})+4nU_s=-4n^2U^{p_*}.
\]
Linearizing at $U$, we obtain
\[
 \mathcal L_U=-\Delta_{\H}-4n(n+2)U^{2/n}.
\]

The space $\mathcal E$ is the completion of
$C_c^\infty(\Hn)$ under the norm
\[
 v\mapsto
 \Big(\int_{\Hn}|Zv|^2\,\d\xi\Big)^{1/2}.
\]
We denote by $\mathcal E^*$ the dual space of $\mathcal E$ and write
\[
 \mathcal K=\ker_{\mathcal E}\mathcal L_U.
\]
For $v,w\in\mathcal E$, we have
\[
 \langle\mathcal L_U v,w\rangle
 =\mathcal B_n(v,w)
 =\int_{\Hn}
 \Big\{Zv\cdot Zw-4n(n+2)U^{2/n}vw\Big\}\,\d\xi.
\]
We use real pairings for real functions and the Hermitian $L^2$ inner product for complex functions.

To estimate the inverse, we note that for $j+k\ne1$ the spectral ratio in
\eqref{eq:cayley-spectrum} has absolute value at least $2/(n+4)$.
In the energy inner product,
$\mathcal K^\perp$ includes the negative direction $U$.
For $f\in\mathcal E^*$ vanishing on $\mathcal K$, we denote by
$w=\mathcal L_U^\dagger f$ the unique solution satisfying
\[
 \mathcal L_U w=f,\quad w\in\mathcal K^\perp,\quad 
 \|w\|_{\mathcal E}\le\frac{n+4}{2}\|f\|_{\mathcal E^*}.
\]

For $a,b\in\N _0$, we write
$\mathcal H_{a,b}=\mathcal H_{a,b}(\CC^n)$ for the space of harmonic
polynomials homogeneous of degree $a$ in $z$ and degree $b$ in $\bar z$.
When $a\ne b$, we define
\[
 \mathcal H_{a,b}^{\R}
 =\{P+\bar P:P\in\mathcal H_{a,b}\}
 =\mathcal H_{b,a}^{\R}.
\]
When $a=b$, $\mathcal H_{a,a}^{\R}$ denotes the real-valued subspace of
$\mathcal H_{a,a}$. For $j,k\in\N _0$, we write
$\mathcal H_{j,k}(\S^{2n+1})$ for the restrictions to $\S^{2n+1}$ of
the spaces $\mathcal H_{j,k}(\CC^{n+1})$.

Each bubble $U_{a,\lam}$ reaches its maximum $\lam^{-n}$ at $a$.
For the linearized equation at $U$, the value and the differential at the
origin determine the corresponding normalization.
We now describe the kernel and the normalization used below.
\begin{prop}\label{prop:kernel}
The kernel of $\mathcal L_U$ in $\mathcal E$ is the tangent space at $U$
to the family $\{U_{a,\lam}\}$. In particular,
\[
 \dim_{\R}\mathcal K=2n+2.
\]
Moreover, if $K\in\mathcal K$ satisfies
\[
 K(0)=0,\quad \d K(0)=0,
\]
where $\d K(0)$ also includes the derivative in the $t$-direction, then
$K=0$.
\end{prop}

\begin{proof}
Under $\varphi=U(\psi\circ F)$, formula \eqref{eq:cayley-spectrum}
relates $\mathcal K$ to the real-valued combinations of spherical
harmonics with $j+k=1$. To justify this correspondence in the energy
completion, we cut off a smooth function near the omitted pole in a
Carnot--Carath\'eodory ball of radius
$r$. Since the ball has volume $O(r^Q)$ and the horizontal gradient
of the cutoff is $O(r^{-1})$, the error in the energy norm is
$O(r^{(Q-2)/2})$. Density therefore extends the spectral identities to
$\mathcal E$, and
\[
 \dim_{\R}\mathcal K=2n+2.
\]

Differentiating \eqref{CRYamabe} with respect to $a$ and $\lam$ at
$(a,\lam)=(0,1)$, we find that the translation derivatives and
$nU+\D U$ belong to the kernel. All translation derivatives vanish
at the origin, whereas
\[
 (nU+\D U)(0)=n.
\]
Since $\d U(0)=0$, the differentials of the translation derivatives at the
origin are the rows of the negative Euclidean Hessian
\[
 -D^2U(0)=\operatorname{diag}(2nI_{2n},n).
\]
All $2n+2$ tangent vectors are therefore linearly independent and form a
basis of $\mathcal K$. Since $K(0)=0$, the dilation component vanishes.
Since $\d K(0)=0$, all translation components vanish as well. Thus $K=0$.
\end{proof}

\subsection{Jerison--Lee normal coordinates and the Chern tensor}

We next introduce the Jerison--Lee coordinates used to study the geometry
near a maximum point.

Here $\bar\theta$ denotes the original contact form in
\eqref{maineq}. For each $q\in M$, Proposition \ref{prop:moving-gauges}
and Lemma \ref{jli:uniform} yield a contact form and
a chart determined only by the background geometry,
\[
 \theta_q=f_q^{p_*-1}\bar\theta,\quad f_q>0,\quad
 \Psi_q:B_{2r_0}\to M,\quad \Psi_q(0)=q.
\]
We impose \eqref{jli:normal-condition} through a fixed weight $N\ge4$
and choose $f_q$ so that
\be\label{jli:one-jet}
 f_q(q)=1,\quad \d f_q(q)=0,
\ee
where the second condition also includes the Reeb derivative. With this
choice, the torsion and Ricci curvature of $\theta_q$ vanish at $q$.
We use the same chart for both contact forms, with a radius and derivative
estimates independent of $q$ and the initial frame.

Under $\delta_r$, the pairs $(z,\d z)$, $(\bar z,\d\bar z)$ and
$(t,\d t)$ have weights $1,1,2$, resp. The corresponding
coordinate vector fields have weights $-1,-1,-2$. For an ordered list
$I=(i_1,\ldots,i_k)$ with entries in
$\{0,1,\ldots,n,\bar1,\ldots,\bar n\}$, we define
\[
 v_{,I}=v_{,i_1\ldots i_k},\quad Z_I=Z_{i_k}\cdots Z_{i_1},\quad
 |I|_{\mathrm w}=k+\#\{\ell\in\{1,\ldots,k\}:i_\ell=0\},
\]
where $\#$ denotes the number of entries equal to $0$. For the empty
list, $Z_I$ is the identity and $|I|_{\mathrm w}=0$. We write $(m)$ for
the homogeneous term of weight $m$ and $\mathcal O_m$ for a remainder of
weight at least $m$, with the derivative estimates stated below.

In the chart $\Psi_q$, we define the rescaled special coframe by
\be\label{jli:scaled-coframe}
 \theta_{q,r}=r^{-2}(\Psi_q\circ\delta_r)^*\theta_q,\quad
 \theta^\al_{q,r}=r^{-1}(\Psi_q\circ\delta_r)^*\theta_q^\al.
\ee
For $\ell\ge1$, the term of order $r^\ell$ in
\eqref{jli:scaled-coframe} is $r^\ell\mathcal A_\ell(q)$, where
\be\label{jli:relative-coefficients}
 \mathcal A_\ell(q)=
  ((\Psi_q^*\theta_q)_{(\ell+2)},
  ((\Psi_q^*\theta_q^\al)_{(\ell+1)})_{\al=1}^n).
\ee
By \eqref{jli:leading-forms}, $\mathcal A_1=0$. We measure
$\mathcal A_\ell$ with a $U(n)$-invariant norm. The operator and volume
form transform under the same rescaling according to
\be\label{jli:operator-covariance}
 L_{q,r}v=r^2[L_{\theta_q}(v\circ(\Psi_q\circ\delta_r)^{-1})]
                         \circ\Psi_q\circ\delta_r,\quad 
 \d V_{q,r}=r^{-Q}(\Psi_q\circ\delta_r)^*\d V_{\theta_q}.
\ee
By Proposition \ref{prop:coframe-estimates}, the estimates
\eqref{jli:annular-frame}--\eqref{jli:annular-volume} also hold after
one application of $r\pa_r$ with the center, the initial frame and
the unscaled data fixed.

We next relate the first nonzero term in
\eqref{jli:relative-coefficients} to the polynomial spaces
\eqref{jli:model-spaces} in Appendix \ref{app:A}.
\begin{lem}\label{jld:module-identification}
For $n\ge2$, we assume that \eqref{jli:normal-condition} holds through
weight $N\ge4$. We fix \eqref{jli:one-jet} together with the initial
unitary frame. For $j=2,3,4$, the normalized terms $\mathcal A_j$ satisfying
$\mathcal A_\ell=0$ for $1\le\ell<j$ form a space that is isomorphic to
$\mathcal V_{j+2}$ through a real-linear $U(n)$-equivariant map, and the
corresponding norms are uniformly equivalent. Linearizing the
compatibility, integrability, structure, radial and normalization equations
at the flat coframe yields the same correspondence.

$\Pi_4$ denotes the orthogonal projection onto the space corresponding to
$j=4$, with respect to a fixed $U(n)$-invariant inner product. At every
normalized center, $\mathcal A_2$, $\mathcal A_3$ and
$\Pi_4\mathcal A_4$ belong to the leading spaces of weights $2,3,4$, resp. Moreover,
$(I-\Pi_4)\mathcal A_4$ is an equivariant quadratic function of
$\mathcal A_2$ and satisfies
\be\label{jld:quadratic-remainder}
 \|(I-\Pi_4)\mathcal A_4\|\le C\|\mathcal A_2\|^2.
\ee
\end{lem}

\begin{proof}
We first consider $j=2$. By Lemma \ref{jli:chern-leading},
$\mathcal A_2$ is determined by the quartic polynomial $\mathcal C$ in
\eqref{jli:chern-polynomial}. To realize a prescribed quartic,
we consider the graph
\[
 \operatorname{Im}w=|z|^2+\var f,\quad f\in\mathcal H_{2,2}^{\R}.
\]
Its Levi matrix is $2(\delta_{\beta\bar\al}+\var\pa_\beta\pa_{\bar\al}f)$.
More generally, for any real $f$ independent of $t$, the curvature
variation at $\var=0$ is
\be\label{eq:curvature-variation}
 \dot R_\beta{}^\al{}_{\rho\bar\si}
       =-\pa_\beta\pa_{\bar\al}\pa_\rho\pa_{\bar\si}f.
\ee
Here a dot denotes differentiation at $\var=0$. If $f$ is a harmonic
quartic, all Ricci traces vanish. We contract
\eqref{eq:curvature-variation} with
$z^\beta z^\rho\bar z^\al\bar z^\si$ and use homogeneity to obtain
$\mathcal C=-4f$. Thus we choose $f=-\mathcal C/4$.

We now take $j=3$ or $4$ and set $m=j+2$. At this order, all equations are
linear. A conformal change removes the term
$\dot\theta(Z_0)\Theta$. To remove the horizontal part of
$\dot\theta$, we choose a horizontal field $Y$ satisfying
\[
 \iota_Y\d\Theta=-\dot\theta|_{\ker\Theta},
\]
and pull back by its flow. Since $j\ge3$, both
\eqref{jli:one-jet} and the initial frame remain unchanged.

After fixing $\Theta$, the perturbed $(0,1)$ fields in the flat frame have
the form
$Z_{\bar\al}+\var\sum_{\beta=1}^n
\phi_{\bar\al\bar\beta}Z_\beta$ to first order. The linearized
compatibility and integrability conditions are
\be\label{eq:flat-integrability}
 \phi_{\bar\al\bar\beta}=\phi_{\bar\beta\bar\al},\quad
 Z_{\bar\ga}\phi_{\bar\al\bar\beta}
        =Z_{\bar\al}\phi_{\bar\ga\bar\beta}.
\ee
We treat $z,\bar z,w=t+\mathrm{i}|z|^2$ as independent polynomial variables.
For fixed $z,w$, $Z_{\bar\al}=\pa_{\bar z^\al}$. Integrating twice in
$\bar z$ and using \eqref{eq:flat-integrability}, we obtain
\[
 P=\sum_{\al,\beta=1}^n\int_0^1(1-r)\bar z^\al\bar z^\beta
           \phi_{\bar\al\bar\beta}(z,r\bar z,w)\,\d r,\quad
 Z_{\bar\al}Z_{\bar\beta}P=\phi_{\bar\al\bar\beta}.
\]
Here $P$ has weight $m$ and is unique up to addition of a polynomial in
$\mathcal K_m^{\mathrm{pol}}$, the space of weight-$m$ polynomials that
are affine in $\bar z$ for fixed $z,w$.

We now restrict to $w=t+\mathrm{i}|z|^2$. For a real function $h$ of weight
$m$, we consider the contact vector field
\[
 hZ_0+\tfrac{\mathrm{i}}2\sum_{\al=1}^n
  ((Z_{\bar\al}h)Z_\al-(Z_\al h)Z_{\bar\al} ).
\]
Under the flow of this field, $\Theta$ varies by $(Z_0h)\Theta$
and $\phi_{\bar\al\bar\beta}$ by
$-\tfrac{\mathrm{i}}2Z_{\bar\al}Z_{\bar\beta}h$. A conformal change removes
the variation of $\Theta$. With $h=2\operatorname{Im}P$, the remaining
variation has the form \eqref{jld:module-tangent} with
$f=2\operatorname{Re}P$. Consequently, two real potentials $f_1,f_2$
represent the same term exactly when
\[
 Z_{\bar\al}Z_{\bar\beta}(f_1-f_2+\mathrm{i}h)=0
 \quad\text{for some real }h\text{ and all }\al,\beta\in\{1,\ldots,n\},
\]
or, equivalently,
\[
 f_1-f_2\in\operatorname{Re}\mathcal K_m^{\mathrm{pol}}.
\]

Decomposing the polynomials into harmonic parts, we obtain
\[
 \mathcal K_m^{\mathrm{pol}}=\sum_{\substack{a,b\in\N _0\\ a+2b=m}}w^b\mathcal H_{a,0}
 +\sum_{\substack{a,b\in\N _0\\ a+1+2b=m}}w^b(\mathcal H_{a,1}\oplus s\mathcal H_{a-1,0}),
\]
where spaces with negative indices are omitted. In the complexification,
we choose $\mathcal H_{a,b}$ with $a\ge b$ and set
$d=(m-a-b)/2\in\N _0$. In the space of homogeneous polynomials
of degree $d$ in $(s,t)$, we take the quotient by the span of the
following terms whenever the indicated conditions hold. The second
row accounts for complex conjugation.
\[
 \begin{array}{l@{\quad}l}
 w^d\quad\text{ if }\,b\le1, & sw^{d-1}\quad\text{ if }\,b=0,\ d\ge1,\\
 \bar w^d\quad\text{ if }\,a\le1, & s\bar w^{d-1}\quad\text{ if }\,a=0,\ d\ge1.
 \end{array}
\]
For $b\ge2$, all polynomials remain. For $b\le1$, we substitute
$w=t+\mathrm{i}s$ and choose the representatives in
Table \ref{tab:polynomial-representatives}.
\begin{table}[H]
\centering
\normalfont
\caption{Polynomial representatives for $b\le1$.}
\label{tab:polynomial-representatives}
\smallskip
\renewcommand{\arraystretch}{1.2}
\begin{tabular}{@{}>{$}c<{$}>{$}c<{$}>{$}c<{$}@{}}
\toprule
m & (a,b) & \text{Representative}\\
\midrule
 5 &(2,1)&s\\
 6 &(3,1)&s\\
 6 &(2,0),\ (1,1)&s^2\\
\bottomrule
\end{tabular}
\end{table}
For example, when $(m,a,b)=(6,1,1)$, we take the quotient by the span of
$t^2-s^2$ and $2st$. When $(m,a,b)=(6,0,0)$, the real and imaginary parts
of $w^3$ and $sw^2$ span all cubic polynomials in $(s,t)$.
The real parts of the remaining polynomials span the spaces in
\eqref{jli:model-spaces}.

For each representative $f$, we differentiate the graph fields that
annihilate $t+\mathrm{i}(|z|^2+\var f)$. At $\var=0$, we obtain
\[
 \dot Z_{\bar\al}=-\mathrm{i}(Z_{\bar\al}f)Z_0,\quad
 Y=-\tfrac12\sum_{\beta=1}^n
 ((Z_{\bar\beta}f)Z_\beta+(Z_\beta f)Z_{\bar\beta} ).
\]
Since $[Z_\beta,Z_{\bar\al}]=-2\mathrm{i}\delta_{\beta\bar\al}Z_0$,
the vertical terms cancel and
\[
 \dot Z_{\bar\al}+[Y,Z_{\bar\al}]
 =\frac12\sum_{\beta=1}^n
 \Big((Z_{\bar\al}Z_{\bar\beta}f)Z_\beta
      +(Z_{\bar\al}Z_\beta f)Z_{\bar\beta}\Big).
\]
The $(1,0)$ part is precisely \eqref{jld:module-tangent}.
Applying the normalization
\eqref{jli:normal-condition} and the recursions \eqref{appA:radial}
and \eqref{appA:connection} in Appendix \ref{app:A}, we obtain a
real-linear map from $\mathcal V_m$ to the normalized coframes.

Conversely, we construct $P$ from \eqref{eq:flat-integrability} for a
normalized term. For a formal variation, we apply the uniqueness
argument of Lemma \ref{jli:uniform} modulo $\var^2$. After the change
of coordinates fixing the center and initial frame, the CR structures
agree to first order and the contact forms differ by $e^{2\var u_j}$,
where $u_j$ has weight $j$. Subtracting the two equations in
\eqref{jli:normal-condition} yields $L_j u_j=0$. For $j=3,4$, the
proof of Proposition \ref{prop:moving-gauges} shows that
$L_j$ is invertible. Thus $u_j=0$, and the recursions
\eqref{appA:radial} and \eqref{appA:connection} recover the original
normalized term from $2\operatorname{Re}P$.

For uniqueness, we suppose that the normalized term vanishes. Reversing
the changes, we see that the variation is infinitesimally equivalent
to the flat structure. Since $\Theta$ is fixed up to rescaling, the
corresponding vector field is contact. Hence
\[
 f\in\mathcal V_m\cap\operatorname{Re}\mathcal K_m^{\mathrm{pol}}=\{0\}.
\]
All maps commute with unitary changes of frame.
Uniform equivalence of norms follows from finite
dimensionality.

Finally, we consider the nonlinear terms at weight four. By
\eqref{jli:flatness-graded}, no products of lower terms occur at weights
two and three. At weight four, only the product $2+2$ can occur.
Here $\operatorname{ran}\Pi_4$ is the kernel of the linearized constraints.
On the orthogonal complement of this kernel, the linearized map has
a bounded inverse on its image. Applying this inverse to the quadratic
terms in $\mathcal A_2$
proves \eqref{jld:quadratic-remainder}.
\end{proof}

We next relate \eqref{jli:relative-coefficients} to the curvature at $q$.
When $\Sc(q)=0$, the commutation formula before
\eqref{eq:Reeb-jet} determines $\nabla_T\Sc(q)$ from
$\nabla_{\H} ^2\Sc(q)$.

\begin{prop}\label{jli:chern-dictionary}
We fix $n\ge3$ and assume \eqref{jli:normal-condition} through weight
$N\ge4$. In the normalized contact form $\theta_q$, the terms of weights
two and three satisfy
\be\label{jli:dictionary-two}
 \|\mathcal A_2\|\asymp|\Sc|,\quad
 \|\mathcal A_3\|\asymp|\nabla_{\H} \Sc|.
\ee
For the term of weight four, we have
\be\label{jli:dictionary-four}
 |\nabla_{\H} ^2\Sc|+|\nabla_T\Sc|
    \le C(\|\mathcal A_4\|+\|\mathcal A_2\|^2),\quad 
 \|\mathcal A_4\|
    \le C(|\nabla_{\H} ^2\Sc|+|\nabla_T\Sc|+\|\mathcal A_2\|^2),
\ee
where the constant $C$ is independent of the center $q$ and the initial frame.
\end{prop}

\begin{proof}
By Lemma \ref{jld:module-identification}, we first consider one leading term of
weight $j\in\{2,3,4\}$. We show that this term is zero whenever all
curvature derivatives of weight $j-2$ vanish. Since the lower derivatives
are already zero, the normalization and the fixed initial frame do not
change the leading derivative.

We first assume that $f$ is independent of $t$. In the component
$(1,\bar2,1,\bar2)$, all trace terms in \eqref{eq:chern-definition}
vanish. We lower the upper index in
\eqref{eq:curvature-variation} with $h=2I$ to obtain
\[
 \dot{\Sc}_{1\bar2 1\bar2}
 =-2\pa_{z_1}^2\pa_{\bar z_2}^2f.
\]
For a summand $|z|^{2r}\mathcal H_{a,b}^{\R}$ in
\eqref{jli:model-spaces}, we take
$f=|z|^{2r}\operatorname{Re}(z_1^a\bar z_2^b)$. In view of the inequality
\[
 \max(0,2-a)\le\min(r,b+r-2)
\]
we can choose an integer $k$ with
\[
 0\le k\le r,\quad a+k\ge2,\quad b+r-k\ge2.
\]
Therefore $\pa_{z_1}^2\pa_{\bar z_2}^2$ is nonzero on
\[
 |z_1|^{2k}|z_2|^{2(r-k)}z_1^a\bar z_2^b.
\]
Each nonzero term is a positive multiple of a monomial, so no
cancellation occurs. Since the resulting polynomial has
degree $j-2$ in $(z,\bar z)$, some horizontal derivative of order $j-2$
is nonzero at the origin.

The space $\mathcal H_{a,b}$ is an irreducible $U(n)$-module with highest
weight $(a,0,\ldots,0,-b)$, up to the choice of the dual action. Indeed,
$z_1^a\bar z_n^b$ is a highest weight vector. By the Weyl dimension
formula, the irreducible submodule generated by this vector has dimension
\[
 \binom{n+a-1}{a}\binom{n+b-1}{b}
 -\binom{n+a-2}{a-1}\binom{n+b-2}{b-1}
 =\dim_\CC\mathcal H_{a,b},
\]
where the last equality follows by decomposing polynomials into harmonic
parts. We take the second product to be zero if either lower index is
negative. If
$a\ne b$, the real space obtained from a pair of conjugate spaces is also
irreducible. For fixed $j$, the summands independent of $t$ are pairwise
inequivalent. By $U(n)$-equivariance, the curvature map is therefore
injective on the direct sum.

There is one additional summand at weight four, namely
$t\mathcal H_{2,2}^{\R}$. In the flat frame,
$[T,Z_\al]=[T,Z_{\bar\al}]=0$. We may therefore differentiate
\eqref{jld:module-tangent} and the linearized curvature formula
with respect to $t$. For $H\in\mathcal H_{2,2}^{\R}$,
\[
 \pa_\var |_{\var=0}\Sc_{\al\bar\beta\rho\bar\si,0}(0)
   =-2\pa_\al\pa_{\bar\beta}\pa_\rho\pa_{\bar\si}H.
\]
By polarization, we recover $H$ from the fourth derivatives above. Thus the
curvature map is injective on $t\mathcal H_{2,2}^{\R}$, while its Reeb
derivative vanishes on the summands independent of $t$.

For a general normalized coframe, the maps at weights two and three remain
linear by \eqref{jli:flatness-graded}. At weight four, the only
nonlinear terms are quadratic in $\mathcal A_2$. By
\eqref{jld:quadratic-remainder}, replacing $\mathcal A_4$ by
$\Pi_4\mathcal A_4$ in the linear part also introduces an error of
order $O(\|\mathcal A_2\|^2)$. Norm equivalence for the injective linear maps
now proves \eqref{jli:dictionary-two}--\eqref{jli:dictionary-four}.
\end{proof}

To use \eqref{eq:curvature-condition} and
\eqref{jls:second-jet}, we compare the normalized form
$\theta_q$ with the original form $\bar\theta$.
\begin{lem}\label{jli:conformal-jets}
We set $\theta=e^{2u}\bar\theta$ with $n\ge2$ and assume
$u(q)=0$ and $\d u(q)=0$. A bar indicates a quantity computed with
$\bar\theta$. At $q$,
\be\label{jli:conformal-first}
 T=\bar T,\quad \Sc=\bar{\Sc},\quad
 \nabla_{\H} \Sc=\bar\nabla_{\H} \bar{\Sc},
\ee
and
\be\label{jli:conformal-second}
 |\nabla_{\H} ^2\Sc-\bar\nabla_{\H} ^2\bar{\Sc}|
 +|\nabla_T\Sc-\bar\nabla_{\bar T}\bar{\Sc}|
 \le C_n|\bar\nabla_{\H} ^2u|\,|\bar{\Sc}|.
\ee
For $u=n^{-1}\ln f_q$ as in \eqref{jli:one-jet}, the right-hand side
is at most $C|\bar{\Sc}|$, uniformly in $q\in M$.
\end{lem}

\begin{proof}
In a $\bar\theta$-special frame near $q$, we compare the two connections
on $H$. By the transformation formula in \cite[Lemma 3.4]{JL1989},
$T(q)=\bar T(q)$,
$(\nabla_{\H} -\bar\nabla_{\H} )(q)=0$, and
\[
 |(\nabla-\bar\nabla)_{\bar T}|+
 |\bar\nabla_{\H} (\nabla_{\H} -\bar\nabla_{\H} )|
 \le C_n|\bar\nabla_{\H} ^2u|
 \quad\text{at }q.
\]
On $H$, the Chern tensor satisfies
$\Sc=e^{2u}\bar{\Sc}$ by \cite[Section 3]{W1978}. Since
$u(q)=0$ and $\d u(q)=0$, differentiating this identity proves
\eqref{jli:conformal-first}. For the remaining derivatives at $q$,
we have
\[
 \nabla_{\H} ^2\Sc-\bar\nabla_{\H} ^2\bar{\Sc}
=2(\bar\nabla_{\H} ^2u)\otimes\bar{\Sc}
     +\bar\nabla_{\H} (\nabla_{\H} -\bar\nabla_{\H} )\cdot\bar{\Sc},\quad 
 \nabla_T\Sc-\bar\nabla_{\bar T}\bar{\Sc}
   =(\nabla-\bar\nabla)_{\bar T}\cdot\bar{\Sc}.
\]
Here the dot denotes the action on tensor indices. Substituting the
connection estimate proves \eqref{jli:conformal-second}. For
$u=n^{-1}\ln f_q$, Proposition \ref{prop:moving-gauges}
estimates $|\bar\nabla_{\H} ^2u|$ uniformly.
\end{proof}

\subsection{Conformal changes and energy}\label{jli:transport}

We next derive \eqref{jli:boundary-energy}, which relates
the two energies by a boundary integral.

On a fixed domain $\Om\subset\R^{2n+1}$, we use coordinates
$\xi=(x_1,\ldots,x_n,y_1,\ldots,y_n,t)$. We write
\[
 \d V_\vartheta=m\,\d\xi,\quad
 L_\vartheta=-m^{-1}\sum_{i,j=1}^{2n+1}
 \pa_i(\mathsf A^{ij}\pa_j)
 +\frac{2n}{n+1}R_\vartheta,
\]
where $\pa_i=\pa/\pa\xi^i$ for $1\le i\le2n+1$. For a smooth weight
$k$, an exponent $p\in(1,p_*]$, and a nonnegative function $v$, we define
\be\label{eq:coordinate-energy}
 E_{\vartheta,p,k}(v;\Om)=\int_\Om
 \Big\{\tfrac12\sum_{i,j=1}^{2n+1}\mathsf A^{ij}(\pa_i v)(\pa_j v)
       +\frac{n}{n+1}mR_\vartheta v^2
       -\frac{4n^2}{p+1}mkv^{p+1}\Big\}\,\d\xi.
\ee

We set $\widehat\vartheta=f^{p_*-1}\vartheta$ with $f>0$ and suppose
$L_\vartheta w=4n^2kw^p$. By conformal covariance (see, e.g., \cite{JL1989}),
\be\label{jli:conformal-laws}
\begin{gathered}
 L_{\widehat\vartheta}\phi=f^{-p_*}L_\vartheta(f\phi),\quad
 \d V_{\widehat\vartheta}=f^{p_*+1}\d V_\vartheta,\\
 L_{\widehat\vartheta}(f^{-1}w)
 =4n^2 f^{-\si}k(f^{-1}w)^p,\quad
 f^{-\si}k(f^{-1}w)^p\,\d V_{\widehat\vartheta}
 =fkw^p\,\d V_\vartheta.
\end{gathered}
\ee
For a smooth bounded domain $\Om$ and a nonnegative smooth function
$v$ on $\overline\Om$, the corresponding energies satisfy
\be\label{jli:boundary-energy}
 E_{\widehat\vartheta,p,f^{-\si}k}(v;\Om)
 =E_{\vartheta,p,k}(fv;\Om)
 -\tfrac12\int_{\pa\Om}fv^2
 \sum_{i,j=1}^{2n+1}\mathsf A^{ij}(\pa_j f)\nu_i\,\d S.
\ee

To verify \eqref{jli:boundary-energy}, we first compare the
quadratic terms. By \eqref{jli:conformal-laws},
\[
 \widehat{\mathsf A}=f^2\mathsf A,\quad
 vL_{\widehat\vartheta}v\,\d V_{\widehat\vartheta}
 =fvL_\vartheta(fv)\,\d V_\vartheta.
\]
Integrating by parts in \eqref{eq:coordinate-energy}, we find
the following difference between the two boundary integrands.
\[
 \frac12\Big(v\widehat{\mathsf A}\nabla v
             -fv\mathsf A\nabla(fv)\Big)\cdot\nu
 =-\frac12 fv^2(\mathsf A\nabla f)\cdot\nu.
\]
Since $p_*+1-\si=p+1$, the nonlinear terms agree, proving
\eqref{jli:boundary-energy}. Under a coordinate change, we
use \eqref{jli:coordinate-density} to transform the domain and
the conormal density at the same time.

We next compare the quadratic part of the critical energy before and after
the correction of $U$. For a smooth family $E_\eta$ of critical energies
on $\Hn$ with
$E_0(v)=E_{\Theta,p_*,1}(v;\Hn)$, we define
\[
 \langle\mathfrak f,b\rangle
   =\pa_\eta E_\eta'(U)[b]\Big|_{\eta=0},\quad
 B=\tfrac12\pa_\eta^2E_\eta(U)\Big|_{\eta=0}.
\]
Both derivatives include the variation of the volume form in every
term of \eqref{eq:coordinate-energy}. For a function that may
change sign, we use $(v_+)^{p+1}$ in the nonlinear term.

We now compare the quadratic terms before and after a change of
coordinates or contact form.

\begin{lem}\label{jli:transport-quadratic}
For a smooth change of coordinates and contact form that equals the
identity when $\eta=0$, we assume that $U$ in the new variables has
the expansion $U+\eta a+O(\eta^2)$ in the original variables.
A tilde denotes quantities in the new variables. If the changes are
compactly supported, or if all integrals converge on $\Hn$ and the
boundary terms vanish, then
\be\label{jli:quadratic-laws}
 \widetilde{\mathfrak f}=\mathfrak f+\mathcal L_U a,\quad
 \widetilde B=B+\langle\mathfrak f,a\rangle
                         +\tfrac12\mathcal B_n(a,a).
\ee
If $a\in\mathcal E$ and $\mathfrak f\in\mathcal E^*$ vanishes on
$\mathcal K$, then the reduced quadratic term
\be\label{jli:transport-reduced}
 B-\tfrac12\langle\mathfrak f,\mathcal L_U^{\dagger}\mathfrak f\rangle
\ee
does not change under the transformation.
\end{lem}

\begin{proof}
We apply \eqref{jli:boundary-energy} to the expansion
$U+\eta a+O(\eta^2)$ in the original variables. Since
$E_0'(U)=0$ and $E_0''(U)=\mathcal B_n$, both identities in
\eqref{jli:quadratic-laws} follow from the chain rule.
Testing with compactly supported
functions proves the first identity locally, even when the integral
defining $B$ is not finite on $\Hn$.

We now assume the conditions in \eqref{jli:transport-reduced}. Both
$\mathfrak f$ and $\mathcal L_Ua$ vanish on $\mathcal K$. Therefore
$\widetilde{\mathfrak f}$ also vanishes on $\mathcal K$, and
\[
 \mathcal L_U^\dagger\widetilde{\mathfrak f}
 -\mathcal L_U^\dagger\mathfrak f-a\in\mathcal K.
\]
Pairing with $\widetilde{\mathfrak f}$ and using the symmetry of
$\mathcal B_n$, we obtain
\[
 \langle\widetilde{\mathfrak f},
             \mathcal L_U^\dagger\widetilde{\mathfrak f}\rangle
 -\langle\mathfrak f,\mathcal L_U^\dagger\mathfrak f\rangle
 =2\langle\mathfrak f,a\rangle+\mathcal B_n(a,a)
 =2(\widetilde B-B).
\]
Substituting this identity into \eqref{jli:transport-reduced} shows that
the reduced quadratic term is unchanged.
\end{proof}

\section{Blow-up analysis}\label{sec:3}
We rescale at a global maximum and use the spherical mean
\eqref{eq:profile-mean} to determine how far from the origin $v_i$
decays like $U$. If a second concentration point approaches the maximum,
we estimate its contribution to the Green integral from below.
\subsection{Rescaling at a maximum}

For fixed $n\ge2$, we consider solutions $u_i$ of \eqref{maineq} with
$p_i\in[1+\var_0,p_*]$, $i\in\N $. We assume that $x_i\in M$ satisfies
\[
 u_i(x_i)=\max_M u_i\to \infty.
\]
Using the charts from Proposition \ref{prop:moving-gauges}, we define
\[
 \beta_i=\frac{2}{p_i-1},\quad
 \si_i=p_*-p_i,\quad
 \mu_i=u_i(x_i)^{-1/\beta_i},\quad
 v_i=\frac{(u_i/f_{x_i})\circ\Psi_{x_i}\circ\delta_{\mu_i}}
 {u_i(x_i)}.
\]
Since $\mu_i^2u_i(x_i)^{p_i-1}=1$, combining
\eqref{jli:one-jet}, \eqref{jli:operator-covariance} and
\eqref{jli:conformal-laws} yields
\be\label{jli:profile-equation}
\begin{gathered}
 L_{x_i,\mu_i}v_i
   =4n^2k_{x_i,\mu_i,p_i}v_i^{p_i},
 \quad v_i(0)=1,\quad \d v_i(0)=0,\\
 k_{q,s,p}
   =(f_q\circ\Psi_q\circ\delta_s)^{-(p_*-p)},
 \quad \d V_{q,s}=m_{q,s}\,\d\xi .
\end{gathered}
\ee
Here $q\in M$, $s>0$, $p\in[1+\var_0,p_*]$, and
$\delta_s\xi\in\operatorname{dom}\Psi_q$. Since
$u_i\le u_i(x_i)$ and $f_{x_i}^{-1}$ is uniformly bounded, there exists
a constant $C>0$ such that
\[
 0<v_i\le C\quad\text{ on }\, B_{r_0/\mu_i},
\]
for some fixed $r_0>0$.

Appendix \ref{app:B} collects the uniform estimates used in the rescaled
charts. Standard estimates for the Green kernel, Harnack's inequality and
subelliptic regularity can be found in
\cite{S1984a}, \cite{B1969} and \cite{FS1974,RS1976}, resp.
\begin{prop}\label{jlc:analytic-package}
For any fixed compact set and order of differentiation, all estimates
below are uniform in $q\in M$ and sufficiently small $s>0$.
\begin{enumerate}[label=\textup{(\roman*)}]
\item As $s\to0$, the rescaled vector fields and volume densities converge
smoothly on compact sets to the corresponding flat ones. A Carnot--Carath\'eodory ball of
radius $t$ has volume comparable to $t^Q$ when $t$ is small.

\item $d_{q,s}$ denotes the distance induced by the rescaled fields in
the chart. On a fixed small ball $\Om$, we write $G_{q,s;\Om}$ for the
Dirichlet Green kernel of $L_{q,s}$ with respect to $\d V_{q,s}$.
For distinct $x,y\in\Om$,
\[
 0\le G_{q,s;\Om}(x,y)\le C d_{q,s}(x,y)^{-2n}.
\]
For $x,y$ in a compact subset of $\Om$ and $d_{q,s}(x,y)>0$
sufficiently small, \eqref{eq:green-diagonal} yields
$G_{q,s;\Om}(x,y)\ge c\,d_{q,s}(x,y)^{-2n}$.
For smooth boundary data $g\ge0$, the $L_{q,s}$-harmonic extension $h$
satisfies $0\le h\le2\max_{\pa\Om}g$.

\item We assume that $v>0$ solves $L_{q,s}v=4n^2k_{q,s,p}v^p$ in an open subset
$\Om$ of the rescaled chart. With
$\mathcal R_{q,s}$ as in \eqref{jli:scaled-operator}, we also assume
\[
 \|\mathcal R_{q,s}-4n^2k_{q,s,p}v^{p-1}\|_{L^\infty(\Om)}\le C.
\]
For any connected compact set $K\Subset\Om$, we then have
$\sup_K v\le C_K\inf_K v$ by \eqref{eq:annular-harnack}.
Under the hypotheses of Proposition \ref{prop:semilinear-package},
\eqref{eq:bootstrap-estimate} estimates the derivatives of $v$
on $K$ in terms of its supremum on a larger set.
\end{enumerate}
\end{prop}
\begin{proof}
For \textup{(i)}, we use \eqref{eq:step-two} and
\eqref{eq:contact-volume} in Proposition \ref{prop:step-two}.
For \textup{(ii)}, we apply parts \textup{(i)} and \textup{(iii)} of
Proposition \ref{prop:dirichlet-package}. To prove nonnegativity, we test
the homogeneous equation with the negative part of the harmonic extension
and use coercivity.
Part \textup{(iii)} follows from Propositions \ref{prop:potential-harnack}
and \ref{prop:semilinear-package}.
\end{proof}

We write $d_i=d_{x_i,\mu_i}$ for the distance in the rescaled
chart. After a fixed change of scale, Proposition \ref{jlc:analytic-package}
applies on $B_1$ whenever $s=\mu_i b\le r_0$. Thus
\eqref{jli:operator-covariance} yields
\be\label{eq:green-scaling}
 G_{x_i,\mu_i;B_b}(\delta_b x,\delta_b y)
 =b^{-2n}G_{x_i,\mu_i b;B_1}(x,y),\quad \forall\,
 x,y\in B_1,\, x\ne y.
\ee

Here $d_*$ denotes the constant in \eqref{eq:green-diagonal}
for $\overline B_{1/2}$. By Proposition \ref{prop:step-two},
we can choose $\eta\in(0,1/2)$ independently of $i$ and $b$ so that
\[
 \operatorname{diam}_{d_{x_i,s}} B_\eta
 <\min\{d_{x_i,s}(B_\eta,\pa B_{1/2}),d_*\},
 \quad s=\mu_i b.
\]
Any horizontal curve from $B_\eta$ to $\pa B_{1/2}$ is longer than
the diameter of $B_\eta$. We can therefore compute distances between
points of $B_\eta$ using only curves in $B_{1/2}$. Rescaling yields
\[
 d_i(\delta_b x,\delta_b y)=b\,d_{x_i,s}(x,y),
\quad \forall\, x,y\in B_\eta.
\]
Combining the lower estimate for the Green kernel with
\eqref{eq:green-scaling}, we obtain
\be\label{eq:green-lower}
 G_{x_i,\mu_i;B_b}(x,y)\ge c d_i(x,y)^{-2n},
 \quad \forall\, x,y\in B_{\eta b},\ x\ne y.
\ee

For the upper estimate, we use $d_i$ throughout $B_b$, since enlarging
the chart can only decrease distances. At unit scale, every horizontal
curve from $0$ to $\pa B_1$ has length at least $c$, and the diameter
of $\overline B_1$ is at most $C$. Rescaling by $b=\rho(x)$ yields
\[
 c\rho(x)\le d_i(0,x)\le C\rho(x),\quad 0<\mu_i\rho(x)\le r_0.
\]

By Proposition \ref{jlc:analytic-package}, we may pass to a subsequence
with $p_i\to p_\infty$ and $v_i\to v$ smoothly on compact subsets of
$\Hn$. By Harnack's inequality and \eqref{jli:profile-equation},
we have $v>0$ and
\[
 -\Delta_{\H}v=4n^2v^{p_\infty}\quad\text{ in }\,\Hn,\quad
 p_\infty=\lim_{i\to\infty}p_i,\quad
 v(0)=1,\quad \d v(0)=0.
\]
By \eqref{eq:operator-conversion}, the sub-Laplacian of Ma and Ou is
$\tfrac12\Delta_{\H}$. Hence \cite[Theorem 1.1]{MO2023} rules out
$p_\infty<p_*$. If
$p_\infty=p_*$, then
\[
 -\Delta_{\H}(2^nv)=n^2(2^nv)^{p_*}.
\]
By the classification results of Li--Liu--Ma \cite{LLM2026} and Li \cite{L2026},
$v=U_{a,\lam}$ for some $a$ and $\lam$. By \eqref{eq:intro-bubble},
$U_{a,\lam}$ has only one critical point, namely $a$, and its value there
is $\lam^{-n}$. Thus $a=0$ because $\d v(0)=0$, and $\lam=1$
because $v(0)=1$. Every convergent subsequence has the same limit, so
\be\label{eq:profile-convergence}
 p_i\to p_*,\quad v_i\to U
 \quad\text{ in }\,C^\infty_{loc}(\Hn).
\ee

To estimate the change in the nonlinear energy caused by
$k_{q,\mu,p}$, we fix $q\in M$, $\mu>0$ and
$p\in[1+\var_0,p_*]$. In \eqref{jli:profile-equation}, we
will use $(q,\mu,p)=(x_i,\mu_i,p_i)$.

\begin{lem}\label{jli:transport-weight}
We set $\si=p_*-p$. If $\xi\in\Hn$ satisfies $\mu\rho(\xi)\le r_0$, then
\be\label{jli:weight-estimate}
 |k_{q,\mu,p}-1|+|\mu\pa_\mu k_{q,\mu,p}|+|\D k_{q,\mu,p}|
 \le C\si\mu^2\rho^2.
\ee
If $0\le v\le C_0U$ on $B_R$ and $\mu R\le r_0$, then
\[
 \int_{B_R}m_{q,\mu}|k_{q,\mu,p}-1|v^{p+1}\,\d\xi
 \le C\si\mu^2,\quad 
 \Big|\mu\pa_\mu\int_{B_R}m_{q,\mu}
 \Big(\frac{k_{q,\mu,p}v^{p+1}}{p+1}
      -\frac{v^{p_*+1}}{p_*+1}\Big)\,\d\xi\Big|
 \le C\si\mu^2.
\]
Here the derivatives with respect to $\mu$ are taken with fixed $q$, $p$, $R$ and
$v$.
\end{lem}

\begin{proof}
By \eqref{jli:one-jet}, both $\ln(f_q\circ\Psi_q)$ and its differential
vanish at the origin. Taylor expansion, together with
$\mu\pa_\mu k_{q,\mu,p}=\D k_{q,\mu,p}$, yields
\eqref{jli:weight-estimate}. Similarly, by
\eqref{jli:leading-forms},
\[
 m_{q,\mu}\le C,\quad
 |\mu\pa_\mu m_{q,\mu}|\le C\mu^2\rho^2.
\]
For $0\le a\le C_0U$, we apply the mean value theorem to the exponent and obtain
\[
 \Big|\frac{a^{p+1}}{p+1}-\frac{a^{p_*+1}}{p_*+1}\Big|
 \le C\si U^{p+1}(1+|\ln U|).
\]
In the second integral, we write
$k_{q,\mu,p}=1+(k_{q,\mu,p}-1)$. By
\eqref{jli:weight-estimate} and $\mu\rho\le r_0$, each
left-hand side is at most
\[
 C\si\mu^2\int_{\Hn}\rho^2U^{p+1}(1+|\ln U|)\,\d\xi
 \le C'\si\mu^2.
\]
At infinity, the radial integrand behaves like
$\rho^{-1-2n(1-\si)}(1+\ln\rho)$, which is integrable since
$\si\le2/n-\var_0<1$.
\end{proof}

\subsection{Local decay estimates}

To study how $v_i$ decays as $\rho$ increases, we measure all radii
in the rescaled coordinates.

We define $\rho_i$ as the first radius
$t>0$ for which
\[
 t^{\beta_i}\max_{\rho=t}v_i=2.
\]
If no such $t$ exists in $(0,\eta r_0/(4\mu_i))$, we set
$\rho_i=\eta r_0/(4\mu_i)$. Since $\rho^nU\le1$, we have
$\rho_i\to\infty$ by \eqref{eq:profile-convergence}.

To choose the next radius, we use the weighted spherical mean
\be\label{eq:profile-mean}
 t\mapsto\frac{t^{\beta_i}}{|\pa B_1|}
 \int_{\pa B_1}v_i(\delta_t\om)\,\d S(\om).
\ee
We take $\ell_i$ to be the first critical point of \eqref{eq:profile-mean}
in $(2,\rho_i)$, or set $\ell_i=\rho_i$ if there is none.

For comparison, we take $\om=(z,\om_0)\in\pa B_1$. By
\eqref{eq:intro-bubble},
\[
 t^nU(\delta_t\om)=(t^{-2}+2|z|^2+t^2)^{-n/2}.
\]
For $t>1$, the derivative with respect to $t$ is strictly negative.
By \eqref{eq:profile-convergence}, $\ell_i\to\infty$ and the weighted
mean in \eqref{eq:profile-mean} decreases on $[2,\ell_i]$ for large $i$.

By the definition of $\rho_i$,
\[
 \rho^2v_i^{p_i-1}\le2^{p_i-1}
 \quad\text{ for }\, \,\rho\le\rho_i.
\]
After rescaling an annulus, we use \eqref{eq:annular-harnack} to compare
the maximum and minimum of $v_i$ on each sphere with radius at most
$\rho_i/2$. By the monotonicity of \eqref{eq:profile-mean}, we obtain
\be\label{eq:quasimonotone-scales}
 t^{\beta_i}\max_{\rho=t}v_i
 \le C s^{\beta_i}\min_{\rho=s}v_i
 \quad(2\le s\le t\le\ell_i/2).
\ee

We use \eqref{eq:quasimonotone-scales} twice, first to estimate the
boundary term in Green's formula and then to prove the sharp decay
estimate for $v_i$.
\begin{lem}\label{lem:sharp-decay}
Uniformly in $i$, we have
\[
 v_i\asymp(1+\rho)^{-2n}
 \quad\text{ on }\, B_{\ell_i/4}.
\]
For any fixed multi-indices
$\al,\beta\in\N _0^n$ and $j\in\N _0$,
\be\label{eq:sharp-decay}
 |\pa_z^\al\pa_{\bar z}^\beta\pa_t^jv_i|
 \le C_{\al,\beta,j}(1+\rho)^{-2n-|\al|-|\beta|-2j}
 \quad\text{ on }\, B_{\ell_i/8}.
\ee
\end{lem}
\begin{proof}
We set
\[
 b_i=\ell_i/4,\quad
 a_i=\max_{\pa B_{b_i}}v_i,\quad
 F_i=4n^2k_{x_i,\mu_i,p_i}v_i^{p_i}.
\]

For the lower estimate, we apply Green's formula on
$B_{r_0/\mu_i}$. If $2\le\rho(x)\le b_i$ and $y\in B_1$, then
\eqref{eq:green-lower} applies and
$d_i(x,y)\le C\rho(x)$. We drop the nonnegative boundary term and
restrict the integral to $B_1$. By
\eqref{eq:profile-convergence}, we obtain
\[
 v_i(x)\ge c\rho(x)^{-2n}\int_{B_1}F_i(y)\,\d V_{x_i,\mu_i}(y)
 \ge c'\rho(x)^{-2n}.
\]
On $B_2$, \eqref{eq:profile-convergence} yields $v_i\ge c>0$.

For the upper estimate, we choose $\ga\in(0,1)$ and $c>0$ such that
$(2n-\ga)p_i>Q+c$ for all sufficiently large $i$. We then fix a large $R$.
Using \eqref{eq:quasimonotone-scales} with $s=R$ and
\eqref{eq:profile-convergence}, we find, for large $i$,
\[
 F_i\le\var_R\rho^{-2}v_i\quad(R\le\rho\le b_i),
 \quad \var_R\to0\quad(R\to\infty).
\]
Indeed,
\[
 R^2\max_{\rho=R}v_i^{p_i-1}\to 
 R^2\max_{\rho=R}U^{2/n}\le R^{-2}.
\]

For $x\in B_{b_i}\setminus\{0\}$, we write $t=\rho(x)$. We first establish
\be\label{eq:green-integral}
 \int_{B_{b_i}}G_{x_i,\mu_i;B_{b_i}}(x,y)\rho(y)^{-Q+\ga}\,\d V_{x_i,\mu_i}(y)
 \le Ct^{-2n+\ga}.
\ee
To prove this estimate, we choose $c_1>0$ small and $C_1>1$ large. Since $d_i(0,y)\asymp\rho(y)$,
the triangle inequality implies
\[
 d_i(x,y)\ge c\max(t,\rho(y))
 \quad\text{ for }\, \,y\in B_{b_i}\setminus
      \{\xi\in\Hn:c_1t<\rho(\xi)<C_1t\}.
\]
On the two regions $\rho(y)\le c_1t$ and $\rho(y)\ge C_1t$,
we estimate the integral in \eqref{eq:green-integral} by
\[
 Ct^{-2n}\int_0^{c_1t}s^{\ga-1}\,\d s+
 C\int_{C_1t}^\infty s^{-2n+\ga-1}\,\d s
 \le C't^{-2n+\ga}.
\]
Rescaling by $1/t$ places $x$ on $\pa B_1$ at scale $\mu_i t$.
By \eqref{eq:contact-volume}, the volume of $B_{d_i}(x,u)$
is at most $Cu^Q$ for $0<u\le ct$, with $c>0$ uniform.
For $d_i(x,y)<ct$, summing the Green kernel estimate over dyadic
annuli centered at $x$ yields $C\sum_{k=0}^\infty(2^{-k}t)^2\le C't^2$.
For $d_i(x,y)\ge ct$, the kernel is at most $Ct^{2-Q}$ and the
part of $B_{b_i}$ with $c_1t<\rho(y)<C_1t$ has volume at most $Ct^Q$. Hence
\[
 \int_{B_{b_i}\cap\{y\in\Hn:\,c_1t<\rho(y)<C_1t\}}
 G_{x_i,\mu_i;B_{b_i}}(x,y)\,\d V_{x_i,\mu_i}(y)\le Ct^2.
\]
Since $\rho(y)^{-Q+\ga}\le Ct^{-Q+\ga}$ there, the two estimates combine
to prove \eqref{eq:green-integral}.

We define
\[
 N_i=\max_{\overline{B_{b_i}}}\rho^{2n-\ga}v_i.
\]
On $B_{b_i}\setminus B_R$,
\[
 F_i\le\var_RN_i\rho^{-Q+\ga}.
\]
If $C_1R\le t<b_i$, then $d_i(x,y)\ge ct$ on $B_R$, and hence
\[
 \int_{B_R}G_{x_i,\mu_i;B_{b_i}}(x,y)F_i(y)\,\d V_{x_i,\mu_i}(y)
 \le C_Rt^{-2n}.
\]
For $2\le t<C_1R$, we use $v_i\le C$. Green's formula,
\eqref{eq:dirichlet-estimate} and
\eqref{eq:green-integral} then lead to
\be\label{eq:signfree-coarse}
 v_i(x)\le 2a_i+C_Rt^{-2n}
              +C\var_RN_it^{-2n+\ga}
 \quad(2\le t\le b_i).
\ee

For $\rho(x)=\delta b_i$, we set $s=\delta b_i$ and $t=b_i$ in
\eqref{eq:quasimonotone-scales}. Then
\[
 a_i\le C\delta^{\beta_i}v_i(x).
\]
We choose $\delta\in(0,1)$ so that $2C\delta^n<1/2$. Since
$\beta_i\ge n$, the term $2a_i$ can be absorbed in
\eqref{eq:signfree-coarse} at $\rho(x)=\delta b_i$. Applying the
same estimate once more on $[2,b_i]$, we find
\[
 b_i^{2n-\ga}a_i\le C_{\delta,R}+C_\delta\var_RN_i,\quad
 N_i\le C'_{\delta,R}+C'_\delta\var_RN_i.
\]
By choosing $R$ so large that $C'_\delta\var_R<1/2$, we obtain $N_i\le C$.

Since $(2n-\ga)p_i>Q+c$, we have
$F_i\le C(1+\rho)^{-Q-c}$. Hence
\[
 \int_{B_{b_i}}F_i(y)\,\d V_{x_i,\mu_i}(y)\le C.
\]
Splitting the Green integral as in
\eqref{eq:green-integral}, we obtain
\[
 v_i(x)\le2a_i+\int_{B_{b_i}}G_{x_i,\mu_i;B_{b_i}}(x,y)F_i(y)\,\d V_{x_i,\mu_i}(y)
 \le2a_i+Ct^{-2n}\quad(2\le t<b_i).
\]
At $t=b_i$, the same estimate follows from the definition of $a_i$.
Taking $\rho(x)=\delta b_i$ once more and using
\eqref{eq:quasimonotone-scales}, we find
$a_i\le Cb_i^{-2n}$. Therefore,
\[
 v_i\le C(1+\rho)^{-2n}.
\]

We now estimate the derivatives. For large $i$ and $1\le t\le\ell_i/8$,
the decay estimate implies
\[
 \sup_{1/2<\rho<2} t^{\beta_i}(v_i\circ\delta_t)
 =O(t^{\beta_i-2n})=O(1).
\]
We apply \eqref{eq:bootstrap-estimate} near $\pa B_1$ to
$t^{\beta_i}(v_i\circ\delta_t)$ with $m\ge\max\{2,2(|\al|+|\beta|+j)\}$.
As in the proof of Proposition \ref{prop:semilinear-package}, we may
choose smaller neighborhoods for each $m$ without changing $r_0$.
Rescaling back yields \eqref{eq:sharp-decay} for $\rho\ge1$.
On $B_1$, we use \eqref{eq:profile-convergence}.
\end{proof}

\subsection{Decay on a fixed ball}

To extend \eqref{eq:sharp-decay} to a fixed ball, we need only
the sign of the Pohozaev integral
\[
 \mathfrak P_i(r)
 =\mathfrak P_{\mu_i,p_i}(r/\mu_i,v_i)
\]
on shrinking balls. Here $r$ is the radius in the original chart
centered at $x_i$ and $r/\mu_i$ is the rescaled radius.
Lemma \ref{jld:exact-flux} relates the integral to the scale derivative
of the energy. Under the hypotheses of Proposition \ref{jls:actual-balance},
the sign follows from \eqref{jls:actual-rate}.
\begin{prop}\label{prop:fixed-decay}
We assume that, for any subsequence and any sequence of radii satisfying
$r_i\to0$, $R_i=r_i/\mu_i\to\infty$, and
\eqref{eq:sharp-decay} on $B_{32R_i}$, we have
\be\label{eq:flux-sign}
 \liminf_{i\to\infty}R_i^{2n}\mathfrak P_i(r_i)\ge0.
\ee
Then
\[
 \liminf_{i\to\infty}\mu_i\ell_i>0.
\]
Consequently, there exists a fixed $r>0$ such that
\eqref{eq:sharp-decay} holds on $B_{r/\mu_i}$.
\end{prop}
\begin{proof}
For a contradiction, we assume that $\mu_i\ell_i\to0$ on a subsequence. We set
\[
 h_i=\ell_i^{2n}v_i\circ\delta_{\ell_i}.
\]
Equation \eqref{jli:profile-equation} becomes
\be\label{eq:second-scale}
 L_{x_i,\mu_i\ell_i}h_i
 =4n^2k_{x_i,\mu_i\ell_i,p_i}
   \ell_i^{2-2n(p_i-1)}h_i^{p_i},
 \quad 2-2n(p_i-1)\to-2.
\ee
By Lemma \ref{lem:sharp-decay}, we may pass to a further
subsequence with $h_i\to h$ smoothly on compact subsets of
$B_{1/8}\setminus\{0\}$ and $h\asymp\rho^{-2n}$.
Since $\ell_i\to\infty$ and $\mu_i\ell_i\to0$, the right-hand side of
\eqref{eq:second-scale} tends to zero on each such compact set. Hence
\[
 \Delta_{\H}h=0\quad\text{ in }\, B_{1/8}\setminus\{0\}.
\]
Lemma \ref{lem:flat-bocher} then yields
\be\label{eq:regular-part}
 h=a\Ga+H,\quad a>0,\quad
 \Delta_{\H}H=0\quad\text{ in }\, B_{1/8}.
\ee
Since $h\ge c\rho^{-2n}$ near the origin, $a$ must be positive.

We next use \eqref{eq:flux-sign} to show that $H(0)\le0$.
For fixed $\delta\in(0,1/256)$, we set $r_i=\delta\mu_i\ell_i$. Then
\[
 r_i\to0,\quad R_i=\delta\ell_i\to\infty,\quad 32R_i<\ell_i/8.
\]
Thus \eqref{eq:sharp-decay} holds on $B_{32R_i}$.
After dilation by $\ell_i$, the boundary integral in
Lemma \ref{jld:exact-flux} is taken over $\pa B_\delta$. By
\eqref{eq:step-two} and \eqref{jli:annular-bounds},
\[
 \ell_i^{2n}\mathfrak P_i(r_i)
 =P_0(\delta,h_i)+O_\delta((\mu_i\ell_i)^2+
                             \ell_i^{2-2n(p_i-1)}),
\]
where $P_0$ denotes the flat boundary integral from
Lemma \ref{lem:mass-flux}. In the nonlinear term, the
exponent of $\ell_i$ is
\[
 2n+Q-2n(p_i+1)=2-2n(p_i-1).
\]
Both error terms tend to zero by
\eqref{eq:second-scale} and $\mu_i\ell_i\to0$.
By \eqref{eq:flux-sign} and Lemma \ref{lem:mass-flux},
we obtain
\[
 0\le\liminf_{i\to\infty}R_i^{2n}\mathfrak P_i(r_i)
 =\delta^{2n}P_0(\delta,h),\quad
 0\le\lim_{\delta\downarrow0}P_0(\delta,h)=-naH(0).
\]
Since $a>0$, we have $H(0)\le0$.

Because $0<\ell_i\le\rho_i$, we may pass to a further subsequence and
consider two cases.

\textbf{Case 1.}  Different scales.

We first assume that $\ell_i/\rho_i\to0$. For any fixed $L>1$
and all large $i$, we have
\[
 \delta_{\ell_i}\{\xi\in\Hn:1/L\le\rho(\xi)\le L\}
 \subset \overline B_{L\ell_i}\subset B_{\rho_i}.
\]
On $1/L\le\rho\le L$, the definition of $\rho_i$ implies
\[
 \ell_i^{2-2n(p_i-1)}h_i^{p_i-1}
 =\ell_i^2(v_i\circ\delta_{\ell_i})^{p_i-1}\le C.
\]
Applying \eqref{eq:annular-harnack} on one annulus after another and then
using interior estimates for \eqref{eq:second-scale}, we obtain
smooth convergence on compact subsets of $\Hn\setminus\{0\}$. By
\eqref{eq:regular-part}, $H=h-a\Ga$ extends to a harmonic function
on $\Hn$.

By the minimum principle and $h\ge0$,
\[
 \min_{\overline B_L} H
 =\min_{\pa B_L}(h-a\Ga)\ge-ac_QL^{-2n}.
\]
Letting $L\to\infty$, we obtain $H\ge0$ on $\Hn$. Since $H(0)\le0$,
the strong minimum principle implies $H\equiv0$.

For large $i$, $\ell_i<\rho_i$, so $\ell_i$ is a critical point of the
function in \eqref{eq:profile-mean}. We rescale by $\ell_i$ and
pass to the limit using $\beta_i\to n$ and $h=a\Ga$. Thus
\[
 0=\frac{\d}{\d t}\Big[
 \frac{t^n}{|\pa B_1|}
 \int_{\pa B_1}h(\delta_t\om)\,\d S(\om)
 \Big]_{t=1}
 =-nac_Q<0,
\]
which is impossible.

\textbf{Case 2.}  Comparable scales.

We now assume that $\ell_i\asymp\rho_i$. Then $\mu_i\rho_i\to0$, so
by the definition of $\rho_i$, we must have
\[
 \rho_i^{\beta_i}\max_{\rho=\rho_i}v_i=2.
\]
We set
\[
 \Om_i=\{y\in\Hn:\rho_i/2<\rho(y)<2\rho_i\}.
\]
On this annulus, we first show that
\be\label{eq:annulus-mass}
 \int_{\Om_i}4n^2k_{x_i,\mu_i,p_i}(y)v_i(y)^{p_i}\,
 \d V_{x_i,\mu_i}(y)\ge c>0.
\ee

We choose $y_i\in\Om_i$ where
$d_i(y,\pa\Om_i)v_i(y)^{1/\beta_i}$ is maximal. Dilation shows that
$d_i(y,\pa\Om_i)\ge c\rho_i$ on $\{\rho=\rho_i\}$. At a maximum of
$v_i$ on $\pa B_{\rho_i}$, the definition of $\rho_i$ therefore implies
\[
 d_i(y_i,\pa\Om_i)v_i(y_i)^{1/\beta_i}\ge c'>0.
\]
We set $s_i=v_i(y_i)^{-1/\beta_i}$. Then
\[
 c's_i\le d_i(y_i,\pa\Om_i)\le C\rho_i.
\]
We choose $c_1\in(0,c'/8)$. On
$B_{d_i}(y_i,4c_1s_i)$, the distance to $\pa\Om_i$ is at least
$d_i(y_i,\pa\Om_i)/2$. By the choice of $y_i$,
\[
 v_i\le2^{\beta_i}v_i(y_i)
\]
on $B_{d_i}(y_i,4c_1s_i)$.

Dilation by $\rho_i^{-1}$ maps the center into the fixed annulus
$1/2<\rho<2$ and changes the radius to $4c_1s_i/\rho_i$.
Writing \eqref{jli:profile-equation} as a linear equation
for $v_i$ at this scale, we estimate the potential in absolute value
by $C(1+\rho_i^2v_i(y_i)^{p_i-1})$. Since
$s_i\le C\rho_i$ and
$s_i^2v_i(y_i)^{p_i-1}=1$,
\[
 \Big(\frac{c_1s_i}{\rho_i}\Big)^2
 (1+\rho_i^2v_i(y_i)^{p_i-1}) \le Cc_1^2 .
\]
After reducing $c_1$ if necessary, we apply
Proposition \ref{prop:potential-harnack} to obtain
\[
 v_i\ge cv_i(y_i)
 \quad\text{ on }\, B_{d_i}(y_i,c_1s_i)\subset\Om_i.
\]
Integrating over $B_{d_i}(y_i,c_1s_i)$ and using \eqref{eq:contact-volume},
we estimate the left-hand side of \eqref{eq:annulus-mass}
from below by
\[
 c s_i^Qv_i(y_i)^{p_i}
 =c v_i(y_i)^{p_i-Q(p_i-1)/2}
 =c v_i(y_i)^{-1+n\si_i}\ge c'>0,
\]
because $v_i(y_i)\le C$ and $\si_i\to0$.

We now estimate the contribution of \eqref{eq:annulus-mass} near the origin. For this purpose, we choose a
smooth cutoff $0\le\chi_i\le1$ that equals one on $\Om_i$ and is
supported in
\[
 \{y\in\Hn:\rho_i/3<\rho(y)<3\rho_i\}.
\]
We take $\phi_i$ to be the solution of
\[
 L_{x_i,\mu_i\ell_i}\phi_i
  =(\chi_i\circ\delta_{\ell_i})L_{x_i,\mu_i\ell_i}h_i
 \quad\text{ in }\, B_{r_0/(\mu_i\ell_i)},
\]
with zero Dirichlet data. By
\eqref{eq:second-scale} and the comparison principle,
\[
 0\le\phi_i\le h_i,\quad
 L_{x_i,\mu_i\ell_i}(h_i-\phi_i)\ge0
 \quad\text{ in }\, B_{r_0/(\mu_i\ell_i)}.
\]
If $\rho(x)<1/8$ and $y\in\Om_i$, then
$d_i(\delta_{\ell_i}x,y)\le C\rho_i$. Since $\mu_i\rho_i\to0$, both
points belong to $B_{\eta b}$, with $b=r_0/\mu_i$, for all large $i$.
After rescaling by \eqref{eq:green-scaling}, we restrict
the Green integral to $\Om_i$. Using
\eqref{eq:green-lower} and
\eqref{eq:annulus-mass}, we obtain
\be\label{eq:potential-lower}
 \phi_i(x)\ge c\ell_i^{2n}\rho_i^{-2n}\ge c_*>0
 \quad(\rho(x)<1/8).
\ee

Since $\ell_i\le\rho_i$, the cutoff $\chi_i\circ\delta_{\ell_i}$
vanishes on $B_{1/4}$. Hence $L_{x_i,\mu_i\ell_i}\phi_i=0$ on $B_{1/4}$.
At any fixed point of $B_{1/8}\setminus\{0\}$, comparison and convergence
of $h_i$ yield $\phi_i\le h_i\le C$. Applying \eqref{eq:annular-harnack}
on $\overline B_{1/8}$, we obtain
\[
 \sup_{B_{1/8}}\phi_i\le C.
\]

To compare $h_i-\phi_i$ with the singular part in
\eqref{eq:regular-part}, we fix $\lam\in(0,a)$ and $L>1$ and set
\[
 g=\lam(\Ga-c_QL^{-2n}).
\]
For any sufficiently small $\var >0$ and all large $i$,
\[
 h_i-\phi_i\ge g
 \quad\text{ on }\, \pa(B_L\setminus\overline B_\var ).
\]
On $\pa B_\var $, the comparison follows from
$h_i\to a\Ga+H$, $\sup_{B_{1/8}}\phi_i\le C$, and
$(a-\lam)\Ga\to\infty$ as $\var \downarrow0$. On $\pa B_L$,
$g=0$ and $h_i\ge\phi_i$.

To compare $h_i-\phi_i$ and $g$ on $B_L\setminus\overline B_\var$, we set
$b_L=1+L^2-|z|^2$. Since $b_L\ge1$ on $B_L$ and
$-\Delta_{\H}b_L=4n$, we have
$L_{x_i,\mu_i\ell_i}b_L\ge2n$ on $B_L$ for large $i$. Thus
\[
 g-\frac{b_L}{2n}
 \|L_{x_i,\mu_i\ell_i}g\|_{L^\infty(B_L\setminus B_\var )}
\]
is a subsolution on $B_L\setminus\overline B_\var $. Dividing by
$b_L$ and applying the comparison principle, we obtain a lower estimate
for $h_i-\phi_i$. Since $\Delta_{\H}g=0$ on the annulus,
\[
 \|L_{x_i,\mu_i\ell_i}g\|_{L^\infty(B_L\setminus B_\var )}
 \to 0.
\]
For $\var <\rho<1/8$, we pass to the limit and use
\eqref{eq:potential-lower} to obtain
\[
 h\ge c_*+\lam(\Ga-c_QL^{-2n}).
\]
Since $c_*$ is independent of $\var $, $L$ and $\lam$, we let
$\var \downarrow0$, then $L\to\infty$, and finally $\lam\uparrow a$ to obtain
\[
 H\ge c_*
 \quad\text{ on }\, B_{1/8}\setminus\{0\}.
\]
By continuity, $H(0)\ge c_*>0$, contradicting $H(0)\le0$.
\end{proof}

\section{Curvature estimates and reduced energy}\label{sec:4}

In this section, we study the quadratic energy of a corrected bubble and
its derivative with respect to the scale. From the sign of this derivative,
we obtain curvature estimates at a blow-up point. We later use the same
calculation to construct examples in high dimensions.

\subsection{Corrected bubbles and reduced energy}\label{jld:reduced-energy}

To find the correction, we solve the linearized equation on
$\mathcal K^\perp$. We choose an $\mathcal E$-orthonormal basis
$\{K_a\}_{a=1}^{2n+2}$ of $\mathcal K$, where
\[
 \langle v,w\rangle_{\mathcal E}
   =\int_{\Hn}Zv\cdot Zw\,\d\xi.
\]
Whenever $fv\in L^1(\Hn)$, we write
\[
 \langle f,v\rangle=\int_{\Hn}fv\,\d\xi.
\]
The same bracket denotes the dual pairing between $\mathcal E^*$ and
$\mathcal E$. We choose
$\chi\in C_c^\infty([0,\infty))$ such that
$0\le\chi\le1$, $\chi=1$ on $[0,1]$, and $\chi=0$ on $[2,\infty)$.
For $R>0$, we set
\[
 \chi_R(\xi)=\chi\Big(\frac{\rho(\xi)}{R}\Big).
\]

We shall also use Hardy's inequality. For $n\ge2$ and
$\varphi\in\mathcal E$,
\be\label{eq:hardy-horizontal}
 \int_{\Hn}\frac{|\varphi|^2}{\rho^2}\,\d\xi
 \le\int_{\Hn}\frac{|\varphi|^2}{|z|^2}\,\d\xi
 \le\frac1{(n-1)^2}\int_{\Hn}|Z\varphi|^2\,\d\xi.
\ee
To see this, we note that
$(x_1,\ldots,x_n,y_1,\ldots,y_n)/|z|^2$ has horizontal divergence
$(2n-2)/|z|^2$. For
$\varphi\in C_c^\infty(\Hn)$, integration by parts and the
Cauchy--Schwarz inequality yield \eqref{eq:hardy-horizontal}. By density,
the inequality extends to all $\varphi\in\mathcal E$.

When $j=n$, the cutoff radius $R$ enters only through the energy norm.
We next estimate the inverse after projecting off the kernel.
\begin{lem}
\label{jld:projected-inverse}
For $n\ge2$, $2\le j\le n$, $R\ge1$ and $b>0$, we assume that
$\mathfrak f$ is smooth and
\[
 |Z_I\mathfrak f|
 \le C_I b(1+\rho)^{j-Q-|I|_{\mathrm w}}
\]
for any ordered list $I$, including the empty list. For
$f\in\mathcal E^*$, we define $f^\perp=f\circ(I-\Pi)$, so that
\[
 f^\perp=f-\sum_{a=1}^{2n+2}
 \langle f,K_a\rangle(-\Delta_{\H}K_a).
\]
Then the equation
\[
 \mathcal L_U\Psi_R=-(\chi_R\mathfrak f)^\perp
\]
has a unique solution $\Psi_R\perp\mathcal K$ satisfying
\begin{align}
 \|\Psi_R\|_{\mathcal E}
 &\le Cb
\left\{\begin{aligned}
 &1&&\text{ if }\, \,j<n,\\
 &\sqrt{1+\ln R}&&\text{ if }\, \,j=n,
 \end{aligned}\right.
       \label{jld:inverse-energy}\\
 |Z_I\Psi_R|
 &\le C_Ib(1+\rho)^{j-2n-|I|_{\mathrm w}}.
       \label{jld:inverse-pointwise}
\end{align}
When $j=n$, we also have
\[
 \|\Psi_R\|_{L^2(\{\tau\le\rho\le2\tau\})}
 \le Cb\tau,
 \quad R,\tau\ge1.
\]
\end{lem}
\begin{proof}
By \eqref{eq:cayley-spectrum}, $\mathcal L_U$ is invertible on
$\mathcal K^\perp$, including the amplitude direction, where the
eigenvalue is negative. Applying \eqref{eq:hardy-horizontal}, we obtain
\[
 \|\chi_R\mathfrak f\|_{\mathcal E^*}^2
 \le C\int_{\Hn}\rho^2|\chi_R\mathfrak f|^2\,\d\xi
 \le Cb^2\Big(1+\int_1^{2R}\tau^{2(j-n)}\frac{\d\tau}{\tau}\Big).
\]
After projecting off the $\mathcal K$-component, we apply the inverse
of $\mathcal L_U$ to obtain \eqref{jld:inverse-energy}.

For the pointwise estimate, we choose a smooth positive function $a_j$ such
that
$a_j\asymp(1+\rho)^{j-Q}$. Since $0<j<2n$, its convolution with the
fundamental solution satisfies
\[
 P(\xi)=\int_{\Hn}a_j(\zeta)\Ga(\zeta^{-1}\circ\xi)\,\d\zeta
 \asymp(1+\rho(\xi))^{j-2n}.
\]
Moreover, $-\Delta_{\H}P=a_j$ and
$U^{2/n}=O(\rho^{-4})$. Hence
$\mathcal L_UP\ge a_j/2$ on $\Hn\setminus B_L$ for some fixed $L$.
Direct integration also shows that
\[
 |\langle\chi_R\mathfrak f,K_a\rangle|\le Cb,
 \quad a=1,\ldots,2n+2.
\]
Combining this estimate with
\[
 -\Delta_{\H}K_a
 =4n(n+2)U^{2/n}K_a
 =O(\rho^{-Q-2}),
\]
we see that
$|\mathcal L_U\Psi_R|\le Cba_j$.

For sufficiently large $L$, \eqref{eq:hardy-horizontal} yields
\[
 \mathcal B_n(v,v)\ge\frac12\|v\|_{\mathcal E}^2
\]
for any $v$ supported in $\Hn\setminus B_L$. We choose
$M=C(b+\|\Psi_R\|_{L^\infty(B_L)})$ so that
\[
 w=(\pm\Psi_R-MP)_+
\]
vanishes on $B_L$ and
\[
 \mathcal L_U(\pm\Psi_R-MP)\le0
 \quad\text{on }\Hn\setminus B_L.
\]
Testing with $\chi_\tau^2w$ gives
\[
 \tfrac12\|\chi_\tau w\|_{\mathcal E}^2
 \le \int_{\Hn}|Z\chi_\tau|^2w^2\,\d\xi
 \le C\int_{B_{2\tau}\setminus B_\tau}\rho^{-2}|\Psi_R|^2\,\d\xi
 \to 0
 \quad\text{ as }\, \tau\to\infty.
\]
Thus $w=0$ for both signs, and therefore
\[
 |\Psi_R|\le MP.
\]

For a contradiction, we assume that $\|\Psi_R\|_{L^\infty(B_L)}/b\to\infty$ for a sequence of
solutions.
We divide each solution by its supremum norm on the ball. By interior
estimates, a subsequence converges locally to a function $H$ satisfying
\[
 \mathcal L_UH=0,\quad
 \|H\|_{L^\infty(B_L)}=1,\quad
 |H|\le C(1+\rho)^{j-2n}.
\]
Testing the limiting equation with $\chi_\tau^2H$, we find
\[
 \|\chi_\tau H\|_{\mathcal E}^2
 \le C\int_{\Hn}U^{2/n}H^2\,\d\xi+C\tau^{2j-2n}\le C.
\]
Weak compactness shows that $H\in\mathcal E$, including the case $j=n$.
By dominated convergence, we can pass to the limit in the pairings with
$-\Delta_{\H}K_a$. Hence $H\perp\mathcal K$, which contradicts
Proposition \ref{prop:kernel}, since $H\ne0$ and
$\mathcal L_UH=0$.

Therefore $M\le Cb$. Interior estimates on rescaled annuli now yield
\eqref{jld:inverse-pointwise}.
\end{proof}

For a leading tangent $\lam_j$ of weight $2\le j\le n$, we denote by
$\Psi_{j,R}$ the solution from Lemma \ref{jld:projected-inverse} with
$\mathfrak f=\mathfrak f_j(\lam_j)$, where $\mathfrak f_j$ is defined in
\eqref{jld:source-definition}. We write $B_j(\lam_j)$ and $A_j(\lam_j)$
for the quadratic energies before and after correction on $\Hn$ when
$j<n$. Here $B_j(R;\lam_j)$ denotes the uncorrected integral over $B_R$
for $2\le j\le n$. We omit $\lam_j$ when the tangent is fixed.
In the variables of Lemma \ref{jls:stationarity}, we write $\lam_j$
as $(\dot\eta,\dot A)$ and take
\[
 \eta=\Theta+\var\dot\eta,\quad A=\var\dot A.
\]
The term of order $\var^2$ in the resulting structure is quadratic
in $\lam_j$ and has relative weight $2j$.

For $j=n$, we use $B_j(R)$ and the cutoff $\chi_R$ to define
\be\label{eq:cut-value}
 A_j(R)=B_j(R)+\tfrac12\int_{B_{2R}}\chi_R\mathfrak f_j\Psi_{j,R}\,\d\xi,\quad 
 \mathcal L_U\Psi_{j,R}=-(\chi_R\mathfrak f_j)^\perp,\quad
 \Psi_{j,R}\perp\mathcal K .
\ee
All terms will be computed in the same coordinates. Replacing the integral
over $B_R$ in $B_j(R)$ by the cutoff integral over $B_{2R}$ changes the
value by $O(\|\lam_j\|^2)$. To see this, we rescale the annulus $B_{2R}\setminus B_R$.

To compute the second variation, we vary the contact form and the
compatible complex structure smoothly. Only the initial structure
needs to be integrable. For a contact form $\eta$ with Reeb field $T$, we set
\[
 g=\tfrac12\d\eta(\cdot,J\cdot)+\eta^2,\quad
 \Phi|_{\ker\eta}=-J,\quad \Phi T=0.
\]
The scalar curvature of Tanno's connection is
\[
 W^*=R_g-\operatorname{Ric}_g(T,T)+4n,
\]
as in \cite[p.~65]{T1990}. Here $\mathcal L_T$ denotes the Lie derivative. Using
\[
 \operatorname{Ric}_g(T,T)
 =2n-\tfrac14\operatorname{tr}((\mathcal L_T\Phi)^2)
\]
from \cite[(2.4)]{BP1992}, we can write
\be \label{jls:compatible-extension}
 W^*=R_g+2n+\tfrac14\operatorname{tr}((\mathcal L_T\Phi)^2),\quad
 L_\eta=-2\Delta_{g,H}+\frac{n}{2(n+1)}W^*.
\ee
Here
\[
 \Delta_{g,H}v=\operatorname{div}_g((\nabla_gv)_{\H} ),
\]
where $(\nabla_gv)_{\H} $ is the projection of $\nabla_gv$ onto
$\ker\eta$. For an integrable structure,
$W^*=4R_\eta$ and $\Delta_{g,H}=2\Delta_\eta$.

If $\widehat\eta=f^{2/n}\eta$, Tanno's transformation law in 
\cite[(5.6)]{T1990} is
\[
 f^{2/n}\widehat W^*
 =W^*-\frac{4(n+1)}n f^{-1}\Delta_{g,H}f.
\]
Together with
$\d V_{\widehat\eta}=f^{p_*+1}\d V_\eta$, this relation leads to
\eqref{jli:conformal-laws} for the operator in
\eqref{jls:compatible-extension}.

We next compute the first variation of the critical energy at $U$.
\begin{lem}
\label{jls:stationarity}
In fixed Jerison--Lee coordinates, the critical energy density at $U$ is a
smooth function of the compatible variation and its derivatives. For
coframes satisfying \eqref{jli:leading-forms}, the expansion has no term
of relative weight one. After the flat term, the first possible weight is
two. At every fixed order, the same remainder estimates remain valid after
one application of $r\pa_r$, with the unscaled data held fixed.

For a homogeneous tangent $a_d$ of relative weight $d$, we denote the
first variation of the density by $\ell_{a_d}(U)$. If $d<2n$ and $R\ge1$,
then
\be \label{jls:linear-cancellation}
 \int_{\Hn}\ell_{a_d}(U)\,\d\xi=0,\quad
 \Big|\int_{B_R}\ell_{a_d}(U)\,\d\xi\Big|
 \le C\|a_d\|R^{d-2n}.
\ee
For $d=2n$, no logarithmic term occurs. Both the integral over $B_R$
and its derivative under $R\pa_R$ are $O(\|a_d\|)$.
If the mixed term has weight $j+k<2n$, the integral of the mixed
variation before correction depends only on the two tangents of
weights $j$ and $k$.
\end{lem}
\begin{proof}
For $\eta$ close to $\Theta$, we project $\ker\Theta$ onto $\ker\eta$
in the direction of $Z_0$, and use the linear Moser construction to
change the pulled-back Levi form into the flat form. On the resulting
symplectic space, we write
\[
 J=J_0e^{2A},\quad J_0X_\al=Y_\al,\quad
 A^*=A,\quad AJ_0=-J_0A.
\]
Taylor expansion in $(\eta-\Theta,A)$, together with
\eqref{jli:leading-forms} and \eqref{jli:flatness-graded}, yields the
stated weights and remainder estimates. For small variations,
$(\Theta+\chi_R(\eta-\Theta),\chi_R A)$ also defines a compatible
structure.

For a compactly supported variation, we use the Cayley transform. On the
sphere, $U$ becomes a constant solution. We first vary $J$ at fixed
contact form. The gradient vanishes at the constant solution.
Moreover, the volume form is fixed and
$\mathcal L_T\Phi=0$ at the initial structure, so only $R_g$ in
\eqref{jls:compatible-extension} can contribute to the first variation.
On $\ker\eta$,
\[
 J\dot J+\dot J J=0,\quad
 g^{-1}\dot g=-J\dot J.
\]
Since $\eta$ is fixed, $\dot g(T,\cdot)=0$. On $\ker\eta$,
$g^{-1}\dot g$ anticommutes with $\Phi$ and is trace-free.
The Ricci endomorphism of the standard sphere commutes with $\Phi$.
Consequently,
\[
 \frac{\d}{\d\var}\Big|_{\var=0}
 \int_{\S^{2n+1}}R_{g_\var}\,\d V_{g_\var}
 =-\int_{\S^{2n+1}}
 \langle\operatorname{Ric}_g,\dot g\rangle_g\,\d V_g=0,
\]
as in \cite[pp.~457--458]{BP1992}.

For a conformal variation, \eqref{jli:boundary-energy} reduces
the first variation to the constant-solution equation. If the contact
distribution varies, we choose a horizontal field $X$ such that
\[
 \iota_X\d\eta|_{\ker\eta}=-\dot\eta|_{\ker\eta}.
\]
After pullback by the flow of $X$, the horizontal part of $\dot\eta$
vanishes. By the same equation, the induced variation of the function
contributes nothing to the first variation. Hence the energy is stationary at $U$.

Applying this stationarity identity to $\chi_Ra_d$ in the variables
$(\eta-\Theta,A)$ and rescaling the annulus
$B_{2R}\setminus B_R$ to unit size, we obtain
\[
 \Big|\int_{B_R}\ell_{a_d}(U)\,\d\xi\Big|
 =\Big|\int_{B_{2R}\setminus B_R}
       \ell_{\chi_Ra_d}(U)\,\d\xi\Big|
 \le C\|a_d\|R^{d-2n}.
\]
If $d<2n$, the integral converges absolutely by summation over dyadic
annuli. Letting $R\to\infty$ proves \eqref{jls:linear-cancellation}.

For $d=2n$, we replace $U$ by $\rho^{-2n}$ in the quadratic part of the
density on $B_{2\tau}\setminus B_\tau$. Both the error and the nonlinear
integral are $O(\|a_d\|\tau^{-2})$. By homogeneity, the leading term
has the same integral, say $c$, on each dyadic annulus. Summing over
$\tau=2^k$ for $k=0,\ldots,N-1$, we find
\[
 \int_{B_{2^N}}\ell_{a_d}(U)\,\d\xi
 =Nc+O\Big(\|a_d\|\sum_{k=0}^{N-1}2^{-2k}\Big)+O(\|a_d\|)
 =Nc+O(\|a_d\|).
\]
The integral is bounded uniformly in $N$, so $c=0$ and no term in
$\ln R$ occurs. Rescaling the boundary integral yields the same
estimate for the derivative under $R\pa_R$.

Finally, two compatible extensions of the same tangents differ at mixed
order by a tangent of weight $j+k$. If $j+k<2n$, its first variation
vanishes by \eqref{jls:linear-cancellation}.
\end{proof}

For a homogeneous tangent $\lam_j$ of relative weight $j\ge2$, we write
$\dot L$ for the first variation of the operator at the flat structure
in the direction $\lam_j$. We consider only the linear term here,
since \eqref{jli:full-expansion} treats products of lower weights separately.
\be\label{jld:source-definition}
 \mathfrak f_j(\lam_j)=\dot L U,\quad
 |Z_I\mathfrak f_j|
 \le C_I\|\lam_j\|(1+\rho)^{j-Q-|I|_{\mathrm w}}.
\ee
In $\pa_\eta E_\eta'(U)[b]$ at $\eta=0$, the variation of the volume
density is multiplied by
$L_\Theta U-4n^2U^{p_*}=0$, so this term vanishes. On an annulus of radius
$\tau\ge1$, rescaling to the unit annulus contributes $\tau^j$ from
the variation, $\tau^{-2}$ from the operator and $O(\tau^{-2n})$ from
$U$. Applying $Z_I$ multiplies the estimate by $\tau^{-|I|_{\mathrm w}}$.

Differentiating the stationarity identity with respect to the bubble
parameters yields the orthogonality used in
Lemma \ref{jld:projected-inverse}.

\begin{lem}\label{jld:linear-moments}
We assume $2\le j<2n$. For any $K\in\mathcal K$,
\be\label{jld:kernel-orthogonality}
 \langle\mathfrak f_j(\lam_j),K\rangle
 =\int_{\Hn}\mathfrak f_j(\lam_j)K\,\d\xi=0.
\ee
We use the basis $\{K_a\}_{a=1}^{2n+2}$ from
Section \ref{jld:reduced-energy}. With the cutoff
$\chi_R$, the pairings satisfy
\be\label{jld:truncated-moments}
 |\langle\chi_R\mathfrak f_j,K_a\rangle|
 =\Big|\int_{B_{2R}}\chi_R\mathfrak f_jK_a\,\d\xi\Big|
 \le C\|\lam_j\|R^{j-2n},
 \quad a=1,\ldots,2n+2.
\ee
\end{lem}

\begin{proof}
We cut off the tangent at radius $L$ and apply
Lemma \ref{jls:stationarity}. By translation and dilation, the same
identity holds at each nearby bubble $U_{a,\lam}$. We differentiate
with respect to $a$ and $\lam$ at $(0,1)$. Proposition \ref{prop:kernel}
shows that these derivatives span $\mathcal K$.

For fixed $K\in\mathcal K$, we integrate by parts on $\Hn$ before splitting
the integral. On $B_L$, the resulting integrand is
$\mathfrak f_jK$. On the annulus $B_{2L}\setminus B_L$, the derivatives of
the cutoff satisfy the scaling in \eqref{jld:source-definition}. Since
\[
 |K|\le C\|K\|_{\mathcal E}(1+\rho)^{-2n},
\]
the annular contribution is
$O(\|\lam_j\|\|K\|_{\mathcal E}L^{j-2n})$. Letting $L\to\infty$ proves
\eqref{jld:kernel-orthogonality}.

Since $\chi_R=1$ on $B_R$, we can now use \eqref{jld:kernel-orthogonality}
to write
\[
 |\langle\chi_R\mathfrak f_j,K_a\rangle|
 =\Big|\int_{\Hn\setminus B_R}(1-\chi_R)
       \mathfrak f_jK_a\,\d\xi\Big|
 \le C\|\lam_j\|\int_R^\infty t^{j-2n}\frac{\d t}{t}.
\]
Since the integral is at most $CR^{j-2n}$, we obtain
\eqref{jld:truncated-moments}.
\end{proof}

For $n\ge5$, we set
$\boldsymbol\lam=(\lam_2,\lam_3,\lam_4)$. By
Lemma \ref{jld:module-identification}, each leading coframe term
$\lam_j$ corresponds to a polynomial in $\mathcal V_{j+2}$.
At fixed $\Theta$ we write $B_j$, $A_j$ and $\mathfrak f_j$ in terms
of the potential $f$ in \eqref{jld:module-tangent}.
In Jerison--Lee coordinates we use the corresponding coframe term.
For example, at weight two the polynomial is $\mathcal C=-4f$.
Equation \eqref{jli:quadratic-laws} relates the two formulas
for $\mathfrak f_j$. In either coordinate system,
\eqref{jld:source-definition} and Lemma \ref{jld:linear-moments} yield
\[
 \mathfrak f(\boldsymbol\lam)
 =\sum_{j=2}^4\mathfrak f_j(\lam_j),\quad
 \langle\mathfrak f(\boldsymbol\lam),K\rangle=0
 \quad(K\in\mathcal K).
\]

We denote by $\tfrac12C^{(0)}(\boldsymbol\lam,\boldsymbol\lam)$ the
quadratic energy before the correction. For
$v=(v_j)_{j=2}^4$ and $w=(w_j)_{j=2}^4$, the reduced-energy formula
\eqref{jli:transport-reduced} defines the corrected bilinear form
$C^{(1)}$. We define $\mathfrak Q_n$ by taking the negative dilation
derivative of the corrected quadratic energy. More precisely,
\be \label{jls:dilation-form}
 \begin{aligned}
 C^{(1)}(v,w)
   &=C^{(0)}(v,w)
       -\langle\mathfrak f(v),\mathcal L_U^{\dagger}\mathfrak f(w)\rangle,\\
 \mathfrak Q_n(v,w)
   &=-\tfrac12 \{C^{(1)}((jv_j)_{j=2}^4,w)
                       +C^{(1)}(v,(jw_j)_{j=2}^4) \}.
 \end{aligned}
\ee

We next compare the reduced energy for a fixed contact form
with the reduced energy in Jerison--Lee coordinates.

\begin{lem}
\label{jld:energy-invariance}
For a compatible, integrable leading tangent $\lam_j$ with
$2\le j\le n$, we fix the coordinate and conformal changes used in its
Jerison--Lee normalization before rescaling. If $j<n$, the reduced term in
\eqref{jli:transport-reduced} is unchanged by this normalization. If
$j=n$, the two quantities in \eqref{eq:cut-value}, computed with the same
cutoff, differ by
$O(\|\lam_n\|^2)$, uniformly for $R\ge1$.

After polarization, the same statements hold for mixed terms when both
weights are less than $n$ or both weights equal $n$.
\end{lem}

\begin{proof}
Here $a$ denotes the variation of $U$ in Lemma \ref{jli:transport-quadratic}.
We use the parts of relative weight $j$ of the infinitesimal coordinate
change and the logarithmic change of contact form. Both depend linearly
on $\lam_j$ by \eqref{jli:flatness-graded}. Using the flow of the vector
field and exponentiating the logarithmic change, we obtain second
variations of weight $2j$ quadratic in $\lam_j$.
For a homogeneous variation of weight $j$ as in
Lemma \ref{jls:stationarity}, rescaling to the unit annulus replaces
$\var$ by $R^j\var$. By the smooth dependence in
\eqref{jli:chart-dilation} and the estimate
$U\circ\delta_R=O_{C^m}(R^{-2n})$,
\[
 |Z_Ia|\le C_I\|\lam_j\|
 (1+\rho)^{j-2n-|I|_{\mathrm w}}.
\]
For the second variation, we replace $j$ by $2j$ and
$\|\lam_j\|$ by $\|\lam_j\|^2$.

We first assume that $j<n$. Then $a\in\mathcal E$, and the boundary terms
are $O(\|\lam_j\|^2R^{2j-2n})$. By
\eqref{jld:source-definition} and \eqref{eq:hardy-horizontal}, the
restriction of $\mathfrak f_j$ to $\Hn\setminus B_R$ has
$\mathcal E^*$-norm $O(\|\lam_j\|R^{j-n})$. By orthogonality in
\eqref{jld:kernel-orthogonality} and Lemma \ref{jli:transport-quadratic},
\eqref{jli:transport-reduced} is therefore unchanged. If
$j,k<n$ are distinct, the mixed boundary terms are
$O(R^{j+k-2n})$, so they also vanish as $R\to\infty$.

For $j=n$, we write $\Psi_R=\Psi_{n,R}$ and use a tilde for quantities
in the normalized coordinates. By
\eqref{jli:quadratic-laws},
\[
 e_R=\widetilde\Psi_R-\Psi_R+(I-\Pi)(\chi_Ra),\quad
 \mathcal L_Ue_R=([\mathcal L_U,\chi_R]a)^\perp .
\]
The commutator is supported in
$B_{2R}\setminus B_R$ and has $L^2$-norm at most
$CR^{-1}\|\lam_n\|$. Hardy's inequality and the invertibility of
$\mathcal L_U$ on $\mathcal K^\perp$ then imply
\[
 \|e_R\|_{\mathcal E}\le C\|\lam_n\|.
\]

We consider
\[
 J_R(b)=B_n(R)+\int_{B_{2R}}\chi_R\mathfrak f_n b\,\d\xi
                     +\tfrac12\mathcal B_n(b,b).
\]
By \eqref{eq:cut-value}, $J_R(\Psi_R)=A_n(R)$. Replacing
$\widetilde\Psi_R$ by $\Psi_R-\chi_Ra$ in $\widetilde J_R$ changes the
value by
\[
 \tfrac12\mathcal B_n(e_R,e_R)
 -\int_{B_{2R}}\chi_R\widetilde{\mathfrak f}_n
       \Pi(\chi_Ra)\,\d\xi
 =O(\|\lam_n\|^2).
\]
Here we use \eqref{jld:truncated-moments} and the fact 
\[
 \|\chi_Ra\|_{\mathcal E}
 \le C\|\lam_n\|\sqrt{1+\ln R}.
\]

We now compare $\widetilde J_R(\Psi_R-\chi_Ra)$ with $J_R(\Psi_R)$.
Both arguments agree on $\Hn\setminus B_{2R}$.
On $B_{2R}\setminus B_R$, rescaling and
\eqref{jld:inverse-pointwise} show that the difference is
$O(\|\lam_n\|^2)$. On $B_R$, we apply
\eqref{jli:boundary-estimate} with $b=\Psi_R$. If two families
have the same first variation, the difference at second order
contributes only a linear term of weight $2n$. By
Lemma \ref{jls:stationarity}, its integral is also $O(\|\lam_n\|^2)$.
Combining the estimates proves the claim for $j=n$. Polarization
yields the corresponding estimate for the mixed terms.
\end{proof}

With the contact form fixed, we now vary the metric on $\ker\Theta$.

We assume that $f$ is real-valued and independent of $t$. Then
\eqref{jld:module-tangent} becomes
\[
 \phi_{\bar\al\bar\beta}
 =\tfrac12\pa_{\bar\al}\pa_{\bar\beta}f,
 \quad \al,\beta=1,\ldots,n.
\]
In the real frame $(D_a)_{a=1}^{2n}$, we define
\be \label{jld:contact-metric}
 M=-2\begin{pmatrix}\operatorname{Re}\phi&\operatorname{Im}\phi\\
 \operatorname{Im}\phi&-\operatorname{Re}\phi\end{pmatrix},
 \quad g_{H,\var}=2e^{\var M}.
\ee
We write $M^2(v,w)=\langle Mv,Mw\rangle_{\R^{2n}}$ for real vectors
$v,w$. Since $M^*=M$, $MJ_0=-J_0M$ and $\operatorname{tr}M=0$,
\[
 (e^{\var M})^*=e^{\var M},\quad
 e^{\var M}J_0e^{\var M}=J_0,\quad
 \det(e^{\var M})=e^{\var\operatorname{tr}M}=1.
\]
Thus $g_{H,\var}$ is compatible with $\Theta$, and the volume form
is independent of $\var$.
Translation invariance in $t$ implies $\mathcal L_T\Phi=0$. The projection onto
$\CC^n$ is a Riemannian submersion with unit geodesic fibers. In a
horizontal orthonormal frame, the curvature term from the fibers is
\[
 -\tfrac14\sum_{a,b=1}^{2n}\d\Theta(e_a,e_b)^2=-2n.
\]
Thus \eqref{jls:compatible-extension} reduces to
$W^*=R_g+2n=\tfrac12R(e^{\var M})$. If
$R_2=[R(e^{\var M})]_{\var^2}$, the quadratic part of the energy density
before correction is
\be \label{jld:raw-density}
 \frac14 M^2(ZU,ZU)+\frac{n}{8(n+1)}R_2U^2.
\ee

We use $\pa_i$ for the real coordinate derivatives on $\R^{2n}$, with
$i,j,k,\ell=1,\ldots,2n$. To first order in $\var$, the Christoffel
symbols of $e^{\var M}$ are
\[
 \tfrac{\var}{2}
 (\pa_iM_{jk}+\pa_jM_{ik}-\pa_kM_{ij}).
\]
Contracting the curvature tensor and using
$\det(e^{\var M})=1$, we obtain
\be \label{jld:scalar-formula}
 R_2=-\frac12\sum_{i,j=1}^{2n}\pa_i\pa_j(M^2)_{ij}
     +\frac12\sum_{i,k,\ell=1}^{2n}
       (\pa_\ell M_{ik})(\pa_k M_{i\ell})
     -\frac14|\nabla M|^2.
\ee
Here
\[
 |\nabla M|^2
 =\sum_{i,k,\ell=1}^{2n}|\pa_\ell M_{ik}|^2.
\]
Lemma \ref{jlt:raw-variations} compares the variation of
$g_{H,\var}$ with the variation induced by the graph.

For the quartic term, we work in Jerison--Lee coordinates. Here
$\mathcal C=\mathcal C_q$ denotes the polynomial in
\eqref{jli:chern-polynomial}. Subscripts on $\mathcal C$ denote
ordinary complex derivatives, and a dot denotes the variation of relative
weight two with $\mathcal C$ fixed.
\begin{lem}\label{jld:quartic-source}
For $n\ge2$, the leading variation of the Jerison--Lee operator at the
bubble $U$ is
\be \label{jld:quartic-formula}
 \mathfrak f_2(\mathcal C)=\dot LU
                 =-\frac43\mathcal C U_{tt}.
\ee
At relative weight two, neither the volume density nor the scalar potential
has a variation. The right-hand side has trace-free angular type $(2,2)$,
is orthogonal to $U$ and $\mathcal K$, and belongs to $\mathcal E^*$ when
$n\ge3$.
\end{lem}

\begin{proof}
To find the dual frame, we invert the coframe in
\eqref{jli:chern-coframe} and \eqref{jli:chern-contact}.
To first order in $\var$, we obtain
\[
 \dot W_\al =
 \sum_{\beta=1}^n\Big(\frac1{24}\mathcal C_{\al \bar\beta}Z_\beta
 -\frac1{12}\mathcal C_{\al \beta}Z_{\bar\beta}\Big)
 -\frac{\mathrm{i}}{12}\mathcal C_\al \pa_t,\quad
 \al=1,\ldots,n.
\]
Since $\mathcal C$ is harmonic, the density variation is zero and
$\operatorname{div}\dot W_\al=0$. The scalar term is also zero because
$R_{\theta_q}(q)=0$. Euler's identities for $\mathcal C$ then imply
\[
 \dot W_\al U=\frac{\mathrm i}{12}\mathcal C_\al U_t,\quad
 \sum_{\al=1}^n(\dot W_\al Z_{\bar\al}+Z_{\bar\al}\dot W_\al)U
 =\frac13\mathcal C(U_{tt}+\mathrm i U_{st}).
\]
Taking the real part of the second identity and using
\eqref{eq:operator-conversion} proves
\eqref{jld:quartic-formula}.

Both $U$ and its parameter derivatives have angular degree at most
one. Since $\mathcal C$ has angular type $(2,2)$, orthogonality of the
angular spaces shows that $\mathfrak f_2$ is orthogonal to $U$ and
$\mathcal K$. Finally,
\[
 |\mathfrak f_2|
 \le C\|\mathcal C\|(1+\rho)^{2-Q}.
\]
Thus
$\mathfrak f_2\in L^{2Q/(Q+2)}(\Hn)\subset\mathcal E^*$ when
$Q>6$, which is equivalent to $n\ge3$.
\end{proof}

We next use the Jerison--Lee expansion of the Yamabe quotient to analyze
the sign of the quartic term.

\begin{prop}
\label{jld:quartic-sign}
For $n\ge2$, there exists a constant $d_n>0$ such that the quadratic energy
of the weight-two variation in Jerison--Lee coordinates satisfies
\be\label{eq:quartic-energy}
 B_2(R;\mathcal C)=
\left\{\begin{aligned}
    &-d_2|\Sc(q)|^2\ln R+O(\|\mathcal C\|^2)
      &&\text{ if }\, \,n=2,\\
    &-d_n|\Sc(q)|^2+O(R^{4-2n}\|\mathcal C\|^2)
      &&\text{ if }\, \,n>2.
 \end{aligned}\right.
\ee
The correction term in \eqref{jli:transport-reduced} when $n>2$, and in
\eqref{eq:cut-value} when $n=2$, is nonpositive.
\end{prop}

\begin{proof}
We consider the Yamabe quotient
\[
 \frac{\int_M vL_\theta v\,\d V_\theta}
      {\|v\|_{L^{p_*+1}(M,\d V_\theta)}^2}.
\]
With the normalization in Section \ref{subsec:normalization}, its
infimum over positive smooth functions is $4Y(M,J)$.
For a cutoff bubble of scale $\mu$, the leading change in this quotient is
a negative multiple of $|\Sc(q)|^2\mu^4$ when $n>2$, and of
$|\Sc(q)|^2\mu^4\ln(1/\mu)$ when $n=2$. We refer to
\cite[Theorem 4.1 and Proposition 4.2]{JL1989}.

For the flat bubble,
\[
 \int_{\Hn}|ZU|^2\,\d\xi
 =4n^2\int_{\Hn}U^{p_*+1}\,\d\xi.
\]
Lemma \ref{jld:quartic-source} and angular orthogonality show that both
integrals have no second-order term. All third-order terms are odd in $z$.
Thus, through order four, the change in energy equals
$\frac12\|U\|_{L^{p_*+1}(\Hn)}^2$ times the change in the quotient.
By Lemma \ref{jls:stationarity}, the first variation of weight four
vanishes for $n>2$ and contributes no logarithmic term for $n=2$.

On the annulus $B_{2\tau}\setminus B_\tau$, the quadratic integral is
\[
 O(\tau^{4-2n}\|\mathcal C\|^2).
\]
When $n=2$, replacing $U$ by $\rho^{-4}$ changes this integral by
$O(\tau^{-2}\|\mathcal C\|^2)$. Summing over dyadic annuli proves
\eqref{eq:quartic-energy}, with a leading term independent of the
outer cutoff.

By Lemma \ref{jld:quartic-source}, both $\mathfrak f_2$ and
$\chi_R\mathfrak f_2$ have angular type $(2,2)$. By the spectral formula
\eqref{eq:cayley-spectrum}, $\mathcal L_U^\dagger$ is positive
on this angular subspace. Therefore, the correction term is nonpositive.
\end{proof}

For the two terms of degree five, we integrate separately in the
radial and angular variables. We write $z=\sqrt{s}\,\om$ with
$\om\in\S^{2n-1}$. Then
\[
 \d\xi=\tfrac12s^{n-1}\d s\,\d t\,\d\om,
\]
where $\d\om$ is Euclidean surface measure. For
$k_1,\ldots,k_n\in\N _0$, the spherical integral is
\be\label{eq:sphere-integral}
 \frac1{|\S^{2n-1}|}\int_{\S^{2n-1}}
    \prod_{\al=1}^n|\om_\al|^{2k_\al}\,\d\om
 =\frac{(n-1)!\prod_{\al=1}^n k_\al!}
 {(n+\sum_{\al=1}^n k_\al-1)!}.
\ee

For the radial integrals, we set $t=(1+s)y$ and integrate first with respect
to $y$. For $h\in\N _0$, we assume $\al>-1$, $\nu>h+\tfrac12$ and
$2\nu>2h+\beta+\al+2$. Then
\be\label{jld:beta-integral}
\int_0^\infty \int_{\R}s^\al(1+s)^\beta t^{2h}D^{-\nu}\,\d t\,\d s
=\operatorname B(h+\tfrac12,\nu-h-\tfrac12)
 \operatorname B(\al+1,2\nu-2h-\beta-\al-2).
\ee
In particular, for $n>3$,
\be \label{jld:base-integral}
 I_n=\int_0^\infty \int_{\R}s^{n+1}D^{-n}\,\d t\,\d s
       =\frac{\pi n(n+1)}
       {4^{n-1}(n-1)(n-2)(n-3)}.
\ee

To evaluate \eqref{jld:raw-density}, we take the unscaled
potentials
\[
 C_5=2\operatorname{Re}(z_1^3\bar z_2^2),\quad
 H=2\operatorname{Re}(z_1^2\bar z_2),\quad
 f=C_5\ \text{or}\ f=sH.
\]
For both potentials, we evaluate \eqref{jld:scalar-formula} and
use \eqref{eq:sphere-integral} to compute the angular integrals
in Table \ref{tab:degree-five}.
\begin{table}[H]
\centering
\normalfont
\caption{Normalized angular integrals for the two degree-five potentials.}
\label{tab:degree-five}
\smallskip
\renewcommand{\arraystretch}{1.35}
\begin{tabular}{@{}>{$}c<{$}>{$}c<{$}>{$}c<{$}@{}}
\toprule
 f&\|f\|_{L^2(\S^{2n-1})}^{-2}
       \displaystyle\int_{\S^{2n-1}} |M(\om)\om|^2\,\d\om
  &\|f\|_{L^2(\S^{2n-1})}^{-2}
       \displaystyle\int_{\S^{2n-1}}R_2(\om)\,\d\om\\
\midrule
 C_5&7(n+4)&-12(n+2)(n+3)(n+4)\\
 sH&(9n+41)/2&-4(n+2)(n+3)(2n+9)\\
\bottomrule
\end{tabular}
\end{table}
Here $z\in\CC^n$ and $\om\in\S^{2n-1}$ are  vectors in
$\R^{2n}$. Since $M^2J_0=J_0M^2$,
\[
 M^2(ZU,ZU)=4|Mz|^2(U_s^2+U_t^2)
           =4n^2|Mz|^2D^{-n-1}.
\]
Using \eqref{jld:beta-integral} and
\eqref{jld:base-integral} for the radial integration, we find
\be \label{jld:quintic-raw}
 B_3(-C_5/12)
   =|\S^{2n-1}|I_n\frac{n+7}{48n(n+1)^2},\quad
 B_3(|z|^2H)
   =|\S^{2n-1}|I_n
     \frac{(n+3)(n^2+14n+41)}{4n(n+1)^2}.
\ee
After dividing by the squared angular norm, we use unitary invariance to extend
these formulas to the corresponding angular spaces. Appendix \ref{app:B}
treats the logarithmic terms for $n=3$.

To estimate the correction, we decompose the angular part according to the
bidegree $(p,q)\in\N _0^2$. If
$P\in\mathcal H_{p,q}$ and $p\ne q$, we set
\[
 Y=P+\bar P,\quad Y^\perp=\mathrm i(P-\bar P).
\]
When $p=q$, we take $Y\in\mathcal H_{p,p}^{\R}$ and omit all terms
involving $Y^\perp$ or $v$ in the formula below. Under the
rotation $z\mapsto e^{\mathrm i\theta}z$, the infinitesimal generator maps
$(Y,Y^\perp)$ to $(p-q)(Y^\perp,-Y)$. Thus, for radial profiles $u,v$ of
$(s,t)$, homogeneity and \eqref{eq:operator-conversion} lead to
\begin{align}
   \mathcal L_U(Yu+Y^\perp v)
 =&\,-4Y\{|z|^2(u_{ss}+u_{tt})+(n+p+q)u_s+(p-q)v_t\}\nonumber\\
 &\,-4Y^\perp\{|z|^2(v_{ss}+v_{tt})+(n+p+q)v_s-(p-q)u_t\}\nonumber\\
 &\,-4n(n+2)D^{-1}(Yu+Y^\perp v). \label{jld:radial-jacobi}
\end{align}

If $p\ne q$, rotational symmetry implies
\[
 \int_{\S^{2n-1}}Y(\om)^2\,\d\om
 =\int_{\S^{2n-1}}Y^\perp(\om)^2\,\d\om,\quad
 \int_{\S^{2n-1}}Y(\om)Y^\perp(\om)\,\d\om=0.
\]
Therefore, the radial measure for the pairing is
\[
 \tfrac12\|Y\|_{L^2(\S^{2n-1})}^2
 s^{n+p+q-1}\,\d s\,\d t
 \quad\text{ on }\, (0,\infty)\times\R.
\]
The decomposition into harmonic polynomials in Appendix \ref{app:B}
shows that, after we interchange $p$ and $q$ if necessary, the spherical
indices satisfy $j\ge p$ and $k\ge q$. By \eqref{eq:cayley-spectrum},
\be\label{jld:angular-coercivity}
 \mathcal B_n(w,w)\ge
 \Big(1-\frac{n(n+2)}{(n+2p)(n+2q)}\Big)\|w\|_{\mathcal E}^2
\ee
on this angular subspace. The form is therefore positive when $p+q\ge2$.

We assume that $\mathfrak f\in\mathcal E^*$ and $V\in\mathcal E$ have the same
angular type, with $p+q\ge2$. By self-adjointness, the inverse pairing
can be written as
\be \label{jld:angular-trial}
 \langle\mathfrak f,\mathcal L_U^{\dagger}\mathfrak f\rangle
 =2\langle\mathfrak f,V\rangle-\mathcal B_n(V,V)
 +\langle\mathfrak f-\mathcal L_U V,
     \mathcal L_U^{\dagger}(\mathfrak f-\mathcal L_U V)\rangle .
\ee
By \eqref{jld:angular-coercivity}, the last term is nonnegative.
We now use \eqref{jld:angular-trial} to estimate the correction for the
harmonic variations of relative weight three.
\begin{prop}
For $n\ge4$, we fix $0\ne P\in\mathcal H_{3,2}$ and set
$C_5=P+\bar P$. For the variation
$f=-C_5/12$ of relative weight three, the corrected energy satisfies
\be \label{jld:harmonic-estimate}
 \begin{gathered}
 A_3(-C_5/12)
 \le-\frac{n^3(n+2)(5n+2)}{24(5n+3)}\,J_{n,5}
          \|C_5\|_{L^2(\S^{2n-1})}^2<0,\\
 J_{n,5}=\frac{\pi(n+4)(n+3)}
 {4^{n+1}n(n-1)(n-2)(n-3)} .
 \end{gathered}
\ee
\end{prop}

\begin{proof}
For $f=-C_5/12$, we set $C_5^\perp=\mathrm i(P-\bar P)$.
By \eqref{eq:first-variations},
\[
 \mathfrak f=\frac43\{C_5(U_{ss}-U_{tt})-C_5^\perp U_{st}\}.
\]
In \eqref{jld:angular-trial}, we take
\[
 V=\{aC_5(1+s)+bC_5^\perp t\}D^{-n/2-1},\quad a,b\in\R.
\]
Since $n>3$, the decay of $\mathfrak f$ and $V$ at infinity implies
$\mathfrak f\in\mathcal E^*$ and $V\in\mathcal E$.

By \eqref{jld:beta-integral}, the two radial integrals satisfy
\[
 \int_0^\infty\int_{\R}
 \frac{s^{n+4}}{D^{n+3}}
 \begin{pmatrix}(1+s)t^2\\ (1+s)^3\end{pmatrix}
 \,\d t\,\d s
 =J_{n,5}\begin{pmatrix}1\\2n+3\end{pmatrix}.
\]
Applying \eqref{jld:radial-jacobi} to $V$ and substituting these
values, we obtain
\[
 \frac{\langle\mathfrak f,V\rangle-\tfrac12\mathcal B_n(V,V)}
 {(n+2)J_{n,5}\|C_5\|_{L^2(\S^{2n-1})}^2}
 =\frac{2n}{3}\{2(n+1)a-b\}-(8n+5)a^2+2ab-5b^2 .
\]
Maximizing this quadratic polynomial over both parameters, we find
\be \label{jld:harmonic-trial}
 a=\frac{n(10n+9)}{24(5n+3)},\quad
 b=-\frac{n(2n+1)}{8(5n+3)} .
\ee
At these values,
\be \label{jld:harmonic-gain}
 \tfrac12\{2\langle\mathfrak f,V\rangle-\mathcal B_n(V,V)\}
 =J_{n,5}\frac{n^2(n+2)(20n^2+44n+21)}{72(5n+3)}
          \|C_5\|_{L^2(\S^{2n-1})}^2.
\ee

For $P=z_1^3\bar z_2^2$, we find from
\eqref{eq:sphere-integral} that
\[
 \|C_5\|_{L^2(\S^{2n-1})}^2
 =\frac{24|\S^{2n-1}|}
 {n(n+1)(n+2)(n+3)(n+4)}.
\]
By \eqref{jld:quintic-raw} and unitary invariance,
\[
 B_3(-C_5/12)
 =J_{n,5}\frac{n^2(n+2)(n+7)}{72}
   \|C_5\|_{L^2(\S^{2n-1})}^2.
\]
Subtracting \eqref{jld:harmonic-gain} and using
\[
 (n+7)(5n+3)-(20n^2+44n+21)=-3n(5n+2)
\]
proves \eqref{jld:harmonic-estimate} through
\eqref{jld:angular-trial}. By Lemma \ref{jld:energy-invariance},
the same estimate holds in Jerison--Lee coordinates.
\end{proof}

For the trace term, we take $P=z_1^2\bar z_2$ and set
\[
 H=P+\bar P,\quad H^\perp=\mathrm i(P-\bar P).
\]
For $f=sH$, the first variation in \eqref{eq:first-variations} is
\be \label{jld:trace-variation}
 \mathfrak f=-16|z|^2H(U_{ss}-U_{tt})
 +16|z|^2H^\perp U_{st}
 -6(n+3)HU_s+2(n+3)H^\perp U_t.
\ee

We now estimate the corrected energy of this trace variation.

\begin{prop}
\label{jld:trace-negative}
For $n\ge4$, we set $P=z_1^2\bar z_2$. Then
\be\label{eq:trace-energy}
 A_3(|z|^2H)
 =B_3(|z|^2H)
 -\tfrac12\langle \mathfrak f,\mathcal L_U^{\dagger}\mathfrak f\rangle
 \le-\frac{(n+3)(4n-1)}
 {2(n+1)^2(3n+5)}|\S^{2n-1}|I_n<0.
\ee
For any $0\ne P\in\mathcal H_{2,1}$ and
$H=P+\bar P$, the corresponding estimate is obtained by multiplying the
right-hand side by
\[
 \frac{n(n+1)(n+2)\|H\|_{L^2(\S^{2n-1})}^2}
 {4|\S^{2n-1}|}.
\]
\end{prop}

\begin{proof}
For $\mathfrak f$ in \eqref{jld:trace-variation}, we use
\eqref{jld:angular-trial} with
\be \label{jld:trace-function}
 \begin{split}
 V=\frac{nD^{-n/2-1}}{2(3n+5)} [&
 H\{-(5n+8)|z|^4+3(n+3)t^2-(3n+2)|z|^2+2(n+3)\}\\
 &+H^\perp\{(4n+7)|z|^2t+(n+3)t\} ].
 \end{split}
\ee
By direct calculation from \eqref{jld:radial-jacobi},
\[
 \begin{aligned}
 \mathfrak f-\mathcal L_UV
 =-\frac{4nD^{-n/2-2}}{3n+5}\Big[
   &H\{(n-3)s-(n+3)\}\{(1+s)^2-(2n+3)t^2\}\\
   &+(n+3)H^\perp t\{3(1+s)^2-(2n+1)t^2\}\Big].
 \end{aligned}
\]
By \eqref{jld:beta-integral}, the residual is orthogonal to each of
the six terms in \eqref{jld:trace-function}. We also find
\be \label{jld:trace-gain}
 2\langle \mathfrak f,V\rangle-\mathcal B_n(V,V)
 =\frac{(n+3)(3n^3+55n^2+191n+205)}
             {2n(n+1)^2(3n+5)}|\S^{2n-1}|I_n.
\ee

Since the last term in \eqref{jld:angular-trial} is nonnegative,
\[
 A_3(|z|^2H)
 \le B_3(|z|^2H)-\langle\mathfrak f,V\rangle+\frac12\mathcal B_n(V,V).
\]
We substitute \eqref{jld:quintic-raw} and
\eqref{jld:trace-gain}. Since
\[
 (3n+5)(n^2+14n+41)
 -(3n^3+55n^2+191n+205)=-2n(4n-1),
\]
the resulting estimate is precisely \eqref{eq:trace-energy}.

$U(n)$ acts irreducibly on the real trace space, so the reduced
form is a multiple of
\[
 \int_{\S^{2n-1}}H(\om)^2\,\d\om.
\]
For $P=z_1^2\bar z_2$, \eqref{eq:sphere-integral} gives
\[
 \int_{\S^{2n-1}}H(\om)^2\,\d\om
 =\frac{4|\S^{2n-1}|}{n(n+1)(n+2)}.
\]
Substitution proves the stated estimate.
\end{proof}

Combining the estimates for the two components of $\mathcal V_5$,
we obtain the sign of the corrected energy at relative weight three.

\begin{prop}\label{jld:quintic-sign}
For $n\ge4$, we consider any leading term $\lam_3$ of relative weight three.
Then
\[
 A_3(\lam_3)\le-c\|\lam_3\|^2,\quad c>0.
\]
\end{prop}
\begin{proof}
By \eqref{jli:model-spaces}, we write
\[
 f=-\frac{C_5}{12}+|z|^2H,\quad
 C_5\in\mathcal H_{3,2}^{\R},\quad H\in\mathcal H_{2,1}^{\R}.
\]
The two angular spaces are inequivalent under $U(n)$, so the mixed
term vanishes. By \eqref{jld:harmonic-estimate} and \eqref{eq:trace-energy},
\[
 A_3(f)=A_3\Big(-\frac{C_5}{12}\Big)+A_3(|z|^2H)
 \le-c\Big(\|C_5\|_{L^2(\S^{2n-1})}^2+\|H\|_{L^2(\S^{2n-1})}^2\Big).
\]
By Lemmas \ref{jld:energy-invariance} and
\ref{jld:module-identification}, $A_3(\lam_3)=A_3(f)$ and
$\|\lam_3\|^2\asymp\|C_5\|_{L^2(\S^{2n-1})}^2+\|H\|_{L^2(\S^{2n-1})}^2$.
\end{proof}

We next study the interaction between the terms of weights two and four.
For $n\ge5$, we choose
$0\ne H\in\mathcal H_{2,2}^{\R}$. We define
\[
 A_{\H} =\int_{\S^{2n-1}}H(\om)^2\,\d\om,\quad
 T_n=\int_0^\infty\int_{\R}s^{n+4}U_s^2\,\d t\,\d s.
\]
By \eqref{jld:beta-integral}, $0<T_n<\infty$ for $n>4$.

For the calculation through Proposition \ref{jls:mixed-positive},
we divide the energy matrices by $A_{\H} T_n$ and use the same normalization
for the integral and dual pairings,
\[
 \langle u,v\rangle_{\H} =\frac{\langle u,v\rangle}{A_{\H} T_n}.
\]
Both the operator $\mathcal L_U^\dagger$ and the norm
$\|\cdot\|_{\mathcal E}$ remain unchanged. Here $M_2$ and $M_4$ are the matrices from
\eqref{jld:contact-metric} associated with $H$ and $|z|^2H$,
resp. For
\[
 f=\var_2H+\var_4|z|^2H,
\]
we set
\[
 M=\var_2M_2+\var_4M_4,\quad g_{\H} =2e^M.
\]
$R_2$ denotes the part of $R(e^M)$ that has total degree two in
$(\var_2,\var_4)$.

At fixed contact form, the first variations for the two terms are
\be \label{jls:mixed-sources}
 \mathfrak f_2=-8H(U_{ss}-U_{tt}),\quad
 \mathfrak f_4=-24|z|^2H(U_{ss}-U_{tt})-8(n+4)HU_s.
\ee

To compute the mixed entry, we regard $z$ as a vector in $\R^{2n}$ and write
\[
 \bar\pa H=(\pa_{\bar\al}H)_{\al=1}^n.
\]
On $\S^{2n-1}$,
\[
 M_2z=-\bar\pa H,\quad
 M_4z=-2(\bar\pa H+zH).
\]
Homogeneity and harmonicity imply
\[
 \int_{\S^{2n-1}}|\bar\pa H(\om)|^2\,\d\om=2(n+3)A_{\H} .
\]
Therefore,
\[
 \frac1{A_{\H} }\int_{\S^{2n-1}}
    (\langle M_i(\om)\om,M_j(\om)\om\rangle_{\R^{2n}}) _
     {i,j\in\{2,4\}}\,\d\om
   =\begin{pmatrix}2(n+3)&4(n+4)\\
                    4(n+4)&4(2n+11)\end{pmatrix}.
\]

We next consider the scalar term. Substituting
\eqref{jld:contact-metric} into \eqref{jld:scalar-formula}
yields
\[
 \frac12\sum_{i,k,\ell=1}^{2n}
   (\pa_\ell M_{ik})(\pa_k M_{i\ell})
 -\frac14|\nabla M|^2
 =\sum_{\al,\beta,\ga=1}^n
   (|f_{\al\beta\ga}|^2-|f_{\al\beta\bar\ga}|^2) ,
\]
where the Greek indices denote complex derivatives,
\[
 f_{\al\beta}=\pa_\al\pa_\beta f,\quad
 f_{\al\beta\ga}=\pa_\al\pa_\beta\pa_\ga f,\quad
 f_{\al\beta\bar\ga}=\pa_\al\pa_\beta\pa_{\bar\ga}f.
\]
For the Gaussian measure $e^{-s}\,\d z$ on $\CC^n$, the formal adjoint of
$\pa_\ga$ is $-\pa_{\bar\ga}+z^\ga$. Integration by parts therefore
transforms the last sum under the integral into
\[
 \sum_{\al,\beta=1}^n\overline{f_{\al\beta}}
      \sum_{\ga=1}^n(z^\ga\pa_\ga-\bar z^\ga\pa_{\bar\ga})f_{\al\beta}
 =-2\sum_{\al,\beta=1}^n|f_{\al\beta}|^2=-\operatorname{tr}(M^2).
\]
Here each term of $f$ has equal degrees in $z$ and $\bar z$, so
the difference of the two Euler operators acts on $f_{\al\beta}$
by multiplication by $-2$. The last equality follows from
\eqref{jld:contact-metric}. Integrating the double-divergence
term by parts twice, we conclude that
\[
 \int_{\CC^n}R_2e^{-s}\,\d z
 =-2\int_{\CC^n}|Mz|^2e^{-s}\,\d z.
\]

For $i,j\in\{2,4\}$, we set $d=(i+j)/2$. After polarization, the two
integrands have degrees $2d-2$ and $2d+2$. Polar coordinates then show
that the corresponding spherical integrals have ratio
$-2(n+d-1)(n+d)$. By \eqref{jld:raw-density} and
\eqref{jld:beta-integral}, the normalized Hessian has entries
\[
 \mathsf C^{(0)}_{ij}
 =\frac{(n+d-1)(n+d)}{4(n+1)A_{\H} T_n}
   \int_{\S^{2n-1}}
   \langle M_i(\om)\om,M_j(\om)\om\rangle_{\R^{2n}}\,\d\om
   \int_0^\infty\int_{\R}s^{n+d-2}D^{-n}\,\d t\,\d s .
\]
Using the angular integrals above, we find
\be \label{jls:mixed-raw}
 \mathsf C^{(0)}=
 \begin{pmatrix}
 \dfrac{4(n-3)(n-4)}{(2n+1)(n+4)}&
 \dfrac{8(n-4)}{2n+1}\\[2mm]
 \dfrac{8(n-4)}{2n+1}&\dfrac{8(2n+11)}{2n+1}
 \end{pmatrix}.
\ee

For each $j\in\{2,4\}$, we choose $V_j\in
H\operatorname{span}\{U_s,sU_s,U\}$ so that
\[
 \langle\mathcal L_UV_j,w\rangle_{\H} 
 =\langle\mathfrak f_j,w\rangle_{\H} 
 \quad\text{for all }w\in H\operatorname{span}\{U_s,sU_s,U\}.
\]
By \eqref{jld:angular-coercivity}, $V_j$ is uniquely determined. We set
$R_n=15n^2+25n-4$. A direct calculation using
\eqref{jld:radial-jacobi} and \eqref{jld:beta-integral} yields
\[
 \begin{aligned}
 V_2=\frac{H}{R_n}\{&(12n^2+13n-4)U_s+2n(n-4)|z|^2U_s
                         +\tfrac n2(4n^2-17n+4)U\},\\
 V_4=\frac{H}{R_n}\{&6n(n+4)U_s+(26n^2+66n-8)|z|^2U_s
                              +n(11n^2+42n-8)U\}.
 \end{aligned}
\]

We set
$r_j=\mathfrak f_j-\mathcal L_UV_j$ for $j\in\{2,4\}$. Substituting
the formulas for $V_2$ and $V_4$, we find
\be \label{jlt:mixed-residual}
 \begin{gathered}
 r_4=-2r_2,\quad
 V_4+2V_2=H\{2(1+|z|^2)U_s+nU\},\\
 r_2=\frac{24n^2}{R_n}H\{(n-4)|z|^2-(n+4)\}
           \{(1+|z|^2)^2-(2n+3)t^2\}D^{-n/2-2}.
 \end{gathered}
\ee
By the defining equation for $V_j$,
\[
 \langle r_i,V_j\rangle_{\H} =0,
 \quad i,j\in\{2,4\}.
\]

To approximate the matrix in \eqref{jls:dilation-form},
we replace $\mathcal L_U^\dagger\mathfrak f_j$ by $V_j$.
With weights $2,4$ in this order, the entries of
$\mathsf Q=(q_{ab})_{a,b=1}^2$ are
\[
 q_{ab}=-(a+b)(\mathsf C^{(0)}_{2a,2b}
       -\langle\mathfrak f_{2a},V_{2b}\rangle_{\H}) ,
 \quad a,b\in\{1,2\}.
\]
From \eqref{jls:mixed-raw} and \eqref{jld:beta-integral}, we obtain
\be \label{jls:mixed-matrix}
 \begin{aligned}
 q_{11}&=\frac{8n(n-4)(10n^3-15n^2-48n+8)}
 {(n+4)(2n+1)R_n},\\
 q_{12}=q_{21}&=\frac{24n(n-4)(5n^2+5n-1)}
 {(2n+1)R_n},\\
 q_{22}&=\frac{32n(5n^3+40n^2+13n-4)}
 {(2n+1)R_n}.
 \end{aligned}
\ee

To determine the sign of the reduced dilation form, we now estimate
the error in \eqref{jls:mixed-matrix}.

\begin{prop}
\label{jls:mixed-positive}
In Jerison--Lee coordinates, we consider the variations corresponding to
\[
 f=H_2+|z|^2H_4,\quad H_2,H_4\in\mathcal H_{2,2}^{\R}.
\]
The reduced dilation form on this space is positive definite for
$5\le n\le34$ and indefinite for $n\ge35$.
\end{prop}

\begin{proof}
For $(p,q)=(2,2)$, the angular coercivity estimate reads
\be \label{jls:mixed-coercivity}
 \langle\mathcal L_Uw,w\rangle_{\H} 
 \ge \frac{2(3n+8)}{(n+4)^2A_{\H} T_n}\|w\|_{\mathcal E}^2.
\ee

By the projection property of $V_j$ and \eqref{jlt:mixed-residual},
\[
 \Big(
 \langle\mathfrak f_i,\mathcal L_U^\dagger\mathfrak f_j-V_j\rangle_{\H} 
 \Big)_{i,j\in\{2,4\}}
 =\Big(
 \langle r_i,\mathcal L_U^\dagger r_j\rangle_{\H} 
 \Big)_{i,j\in\{2,4\}}
 =e\begin{pmatrix}1&-2\\-2&4\end{pmatrix},\quad 
 e=\langle r_2,\mathcal L_U^\dagger r_2\rangle_{\H} \ge0 .
\]
After substitution into \eqref{jls:dilation-form}, the exact
matrix takes the form
\be \label{jls:matrix-error}
 \widehat{\mathsf Q}
   =\mathsf Q+e\begin{pmatrix}2&-6\\-6&16\end{pmatrix}.
\ee
Since the matrix multiplying $e$ is indefinite, we need an upper
estimate for $e$.

For $w=Hv(s,t)$, we integrate by parts in \eqref{jld:radial-jacobi}
and apply the one-dimensional Hardy inequality to obtain
\[
 \|w\|_{\mathcal E}^2
 =2A_{\H} \int_0^\infty \int_{\R}s^{n+4}(v_s^2+v_t^2)\,\d t\,\d s
 \ge (n+3)^2A_{\H} T_n\langle w,w/s\rangle_{\H} .
\]
We apply this estimate with $w=\mathcal L_U^\dagger r_2$. Then by the
Cauchy--Schwarz inequality,
\[
 e^2\le\langle r_2,sr_2\rangle_{\H} 
       \langle w,w/s\rangle_{\H} .
\]
Combining this inequality with \eqref{jls:mixed-coercivity} and
\eqref{jlt:mixed-residual}, we obtain
\be \label{jls:error-estimate}
 0\le e\le
 \frac{(n+4)^2\langle r_2,|z|^2r_2\rangle_{\H} }
 {2(3n+8)(n+3)^2}
 =\frac{144n^2(n-4)(n+4)^2(2n+3)(n^2+5n-4)}
 {(n+1)(n+3)^3(2n+1)(3n+8)R_n^2}.
\ee

For the last equality, we set $t=(1+s)y$ and use
\eqref{jld:beta-integral}. The dependence on $s$ is explicit,
\[
 \int_{\R}\frac{\big[(1+s)^2-(2n+3)t^2\big]^2}{D^{n+4}}\,\d t
 =(1+s)^{-2n-3}
 \int_{\R}\frac{[1-(2n+3)y^2]^2}{(1+y^2)^{n+4}}\,\d y.
\]
For the remaining integrals in $s$, we have
\[
 \frac{\int_0^\infty[(n-4)s-(n+4)]^2s^{n+4}(1+s)^{-2n-3}\,\d s}
 {\int_0^\infty s^{n+4}(1+s)^{-2n-3}\,\d s}
 =\frac{2(n^2+5n-4)}{n-3}.
\]
Dividing by $T_n$ proves \eqref{jls:error-estimate}.

For $n\ge5$, the elementary estimates
\[
 n+4\le\frac{9n}{5},\quad
 (2n+3)(n^2+5n-4)\le5n^3,\quad
 15n^2\le R_n\le20n^2
\]
and \eqref{jls:mixed-matrix}--\eqref{jls:error-estimate} imply
\[
 e\le\frac{216}{125n^2}<\frac18,\quad
 q_{11},q_{12}>0,\quad
 q_{22}\ge\frac{40n}{11}.
\]
Computing the determinant in \eqref{jls:matrix-error}, we find
\begin{gather*}
     \det\widehat{\mathsf Q}
  =\det\mathsf Q+e(16q_{11}+12q_{12}+2q_{22}-4e)
  \ge\det\mathsf Q,\\
 \det\mathsf Q
    =\frac{64n^2(n-4)}{(n+4)(2n+1)^2R_n^2} [25n^5(34-n)+n^3(625n-1170)
       +n(1175n-256)+16 ].
\end{gather*}
When $5\le n\le34$, the first term in brackets is nonnegative and the
remaining three terms are positive. Thus
$\det\widehat{\mathsf Q}>0$. Since
$q_{11}+2e>0$, the matrix $\widehat{\mathsf Q}$ is positive definite.

For $n\ge35$, the sum in brackets is at most
\[
 (625-25n)n^4\le-250n^4.
\]
Moreover, since
\[
 \frac{n-4}{n+4}>\frac34,\quad
 2n+1<\frac{21n}{10},\quad
 R_n<16n^2,
\]
the fraction preceding the brackets exceeds
$1/(25n^4)$. Hence $\det\mathsf Q<-10$. From
\eqref{jls:mixed-matrix},
\[
 q_{11}<3n,\quad n<q_{12}<4n,\quad q_{22}<7n.
\]
Therefore
\[
 \det\widehat{\mathsf Q}
 <-10+110ne
 \le-10+\frac{23760}{125n}<0 .
\]
Since $q_{11}+2e>0$, we conclude that
$\widehat{\mathsf Q}$ is indefinite.

Finally, unitary invariance and irreducibility of the complexification
of $\mathcal H_{2,2}^{\R}$ show that every invariant pairing on this
space is proportional to the angular inner product. Thus the preceding
matrix calculation applies to each angular direction, up to a positive
normalization. Since $i+j\le8<2n$ for $i,j\in\{2,4\}$,
Lemma \ref{jld:energy-invariance} applies to every matrix
entry. By Lemma \ref{jld:module-identification}, the sign of the form
is unchanged in Jerison--Lee coordinates, where $\mathcal C=-4H_2$
at weight two.
\end{proof}

Under $z\mapsto-z$, terms of weight three change sign,
while terms of weights two and four remain unchanged. By unitary invariance,
pairings between different angular types also vanish. Among the
spaces in \eqref{jli:model-spaces}, the same real
$U(n)$-representation occurs only in
\be \label{jls:even-copies}
 \mathcal H_{2,2}^{\R},\quad
 |z|^2\mathcal H_{2,2}^{\R},\quad
 t\mathcal H_{2,2}^{\R}.
\ee

To examine the terms involving $tH$, we take
$H=2\operatorname{Re}(z_1^2\bar z_2^2)$. We consider the reflection
\[
 (z,t)\mapsto(\bar z,-t).
\]
Under this reflection, $\Theta$ and $J_0$ change sign, but the
compatible metric, the energy, the volume measure and $U$ remain unchanged.
Both $H$ and $|z|^2H$ are invariant, whereas $tH$ changes sign.
Therefore, the two mixed pairings involving $tH$ vanish
before correction.

Both terms in \eqref{jls:mixed-sources} are even in $t$, whereas
the term in \eqref{jlt:reeb-variation} is odd. When $p=q$, the
operator in \eqref{jld:radial-jacobi}, its inverse on the corresponding
angular space, and the radial cutoffs are all unchanged by the reflection
$t\mapsto-t$. Hence the corrected pairings involving
$t\mathcal H_{2,2}^{\R}$ also vanish. Irreducibility extends this
conclusion to all three spaces in \eqref{jls:even-copies}. For finite
integrals, both pairings also vanish in Jerison--Lee coordinates by
Lemma \ref{jld:energy-invariance}. For $n=4$, the mixed term
between $|z|^2H$ and $tH$ is $O(1)$, so no term in $\ln R$ occurs.

For $n\ge35$, the reduced form is indefinite by
Proposition \ref{jls:mixed-positive}. We use the negative direction
to find a local minimum of the reduced energy. By symmetry under $z\mapsto-z$, only the scale
$\lam $ and the center parameter $\eta$ remain free. We set
\[
 H=z_1^2\bar z_2^2+\bar z_1^2z_2^2,
\]
and choose an even, nonnegative function
$\psi\in C_c^\infty((-1,1))$ such that
$\psi(0)=1$ and $\psi''(0)<0$. After dilation, the two terms in
$(|z|^2-\psi(\eta))H$ become
$-\lam ^2\psi(\eta)H$ and $\lam ^4|z|^2H$. Using the number $e$
from \eqref{jls:matrix-error} and
\eqref{jls:dilation-form}, we write the reduced quadratic energy,
normalized by $A_{\H} T_n$, in the form
\be\label{eq:reduced-energy}
 \mathcal F(\lam ,\eta)
 =-\tfrac12(a\psi(\eta)^2\lam ^4
       -2b\psi(\eta)\lam ^6+c\lam ^8),
 \quad
 a=q_{11}/2+e,\quad
 b=q_{12}/3-2e,\quad
 c=q_{22}/4+4e.
\ee

At this point, $\mathcal F$ increases quadratically in both parameters.
We estimate this increase on a small rectangle.

\begin{prop}\label{sharp:minimum}
For $n\ge35$, $\mathcal F$ has a negative, nondegenerate local minimum
at
\[
 P_*=(\sqrt{y_-},0),\quad
 y_-=\frac{3b-\sqrt{9b^2-8ac}}{4c}.
\]
For any sufficiently small
$0<r<\min\{1,\sqrt{y_-}/2\}$,
\be\label{sharp:boundary-gap}
 \inf_{\pa\mathcal P_r}\mathcal F
 \ge \mathcal F(P_*)+c_0r^2,
 \quad
 \mathcal P_r=[\sqrt{y_-}-r,\sqrt{y_-}+r]\times[-r,r],
 \quad c_0>0.
\ee
\end{prop}
\begin{proof}
Proposition \ref{jls:mixed-positive} and
\eqref{eq:reduced-energy} imply
$a,b,c>0$ and
\[
 9b^2-8ac=-\det\widehat{\mathsf Q}>0.
\]
Moreover, \eqref{jls:mixed-matrix} yields
\[
 ac-b^2=\frac{96n^3(n-4)(n-1)(5n-2)}
 {(n+4)(2n+1)^2R_n}
 +e\Big(2q_{11}+\frac43q_{12}+\frac14q_{22}\Big)>0.
\]
Therefore
\[
 0<\sqrt{9b^2-8ac}=3b-4cy_-<b.
\]

We set $y=\lam ^2$ and take $\eta=0$. Differentiating
\eqref{eq:reduced-energy}, we obtain
\[
 \frac{\d}{\d y}\mathcal F(\sqrt y,0)
 =-y(a-3by+2cy^2).
\]
Here $y_-$ is the smaller positive root and $y_-<b/c$. Since $\psi$ is even,
\[
 \pa_\eta\mathcal F(P_*)=\pa_\lam\pa_\eta\mathcal F(P_*)=0.
\]
Using $a-3by_-+2cy_-^2=0$, we find
\[
 \mathcal F(P_*)=-\tfrac12y_-^3(b-cy_-)<0,\quad 
 D^2\mathcal F(P_*)=\operatorname{diag}
  \Big(4y_-^2(3b-4cy_-),
  -2y_-^3(b-cy_-)\psi''(0)\Big)>0 .
\]
Here $3b-4cy_->0$, $b-cy_->0$, and $\psi''(0)<0$, so both diagonal
entries are positive. Thus $P_*$ is a nondegenerate local minimum.
Taylor's formula, applied on a sufficiently small rectangle centered at
$P_*$, then yields \eqref{sharp:boundary-gap}.
\end{proof}

\subsection{The Pohozaev identity and the linearized equation}

We now relate the Pohozaev integral of a rescaled solution to the
quadratic form in \eqref{jls:dilation-form}. At each center
$q$, we denote the leading terms by
\be\label{jlu:model-parameters}
 \lam _2(q)=\mathcal A_2(q),\quad
 \lam _3(q)=\mathcal A_3(q),\quad
 \lam _4(q)=\Pi_4\mathcal A_4(q).
\ee
For fixed $q$ and $j\in\{2,3,4\}$, we abbreviate
$\lam _j=\lam _j(q)$ and
$\mathfrak f_j=\mathfrak f_j(\lam _j(q))$ in the Jerison--Lee
coordinates used in \eqref{jld:source-definition}. By
\eqref{jld:quadratic-remainder}, the remaining part
$(I-\Pi_4)\mathcal A_4(q)$ depends quadratically on
$\lam _2(q)$.

For $n\ge5$, the weights $2$, $3$ and $4$ in
\eqref{jlu:model-parameters} are all smaller than $n$, so the corresponding
integrals on $\Hn$ are finite. Combining the preceding sign estimates,
we obtain the following corollary.
\begin{cor}\label{jls:full-positive}
We assume $5\le n\le34$. For any triple
$\boldsymbol\lam =(\lam _2,\lam _3,\lam _4)$ of leading
terms of weights $2,3,4$ as in Lemma \ref{jld:module-identification},
\[
 \mathfrak Q_n(\boldsymbol\lam ,\boldsymbol\lam )
 \ge c\sum_{j=2}^4\|\lam _j\|^2,
\]
where $c>0$ is independent of the center and the initial unitary frame.
\end{cor}

\begin{proof}
For any $j\in\{2,3,4\}$, the diagonal contribution in
\eqref{jls:dilation-form} equals $-2jA_j$.
Propositions \ref{jld:quartic-sign},
\ref{jld:quintic-sign} and \ref{jls:sextic-signs} show that
\[
 -2jA_j\ge c_j\|\lam _j\|^2
\]
for some $c_j>0$.

By the symmetries described after \eqref{jls:even-copies}, only the
two summands in
\[
 \mathcal H_{2,2}^{\R}\oplus |z|^2\mathcal H_{2,2}^{\R}
\]
can have a nonzero mixed term. Proposition \ref{jls:mixed-positive}
proves positive definiteness on this direct sum.
Finally, by the norm comparison in
Lemma \ref{jld:module-identification}, all constants are independent of
the center and the initial unitary frame.
\end{proof}

For fixed $i\in\N $, we write
$(q,v,p,\mu,\si)=(x_i,v_i,p_i,\mu_i,\si_i)$. We choose $r_*>0$ so that
$32r_*<\min\{\eta r_0,r_1\}$, with $\eta$ from
\eqref{eq:green-lower} and $r_1$ from
Proposition \ref{prop:coframe-estimates} for the derivative orders
used below. For $r\in[\mu,r_*]$, we set
$R=r/\mu$ and assume that \eqref{eq:sharp-decay} holds on
$B_{32R}$. Restricting the Green representation to $B_1$, as in
Lemma \ref{lem:sharp-decay}, yields the following
estimates. For any ordered list $I$ from Section \ref{sec:2},
\be\label{jld:sharp-input}
 c(1+\rho)^{-2n}\le v,\quad
 |Z_Iv|\le C_I(1+\rho)^{-2n-|I|_{\mathrm w}}
 \quad\text{ on }\, B_{32R}.
\ee
Hence $v\asymp U$ on $B_{32R}$. By
\eqref{jli:profile-equation}, we also have
$v(0)=1$ and $\d v(0)=0$.

At scale $s$, we suppress the fixed center $q=x_i$ in the notation
$L_{q,s}$, $m_{q,s}$, $\mathsf A_{q,s}$,
$\mathcal R_{q,s}$ and $\d V_{q,s}$. Equations
\eqref{jli:profile-equation} and
\eqref{jli:scaled-operator} then take the form
\be\label{jld:actual-equation}
 L_\mu v=4n^2 k_{q,\mu,p} v^p,\quad
 L_\mu=-m_\mu^{-1}\sum_{a,b=1}^{2n+1}
 \pa_a(\mathsf A_\mu^{ab}\pa_b)+\mathcal R_\mu,
 \quad \d V_\mu=m_\mu\,\d\xi .
\ee
Here $\pa_a=\pa/\pa\xi^a$ for $a=1,\ldots,2n+1$, and
$\mathsf A_\mu$ already contains the density $m_\mu$, as in
Section \ref{jli:transport}. For $\Om\subset B_{32R}$, we write the
energy from \eqref{eq:coordinate-energy} in the form
\[
 E_{\mu,p,\Om}(v)=\int_\Om\ell_{\mu,p}(v)\,\d\xi,\quad 
 \ell_{\mu,p}(v)=\tfrac12\sum_{a,b=1}^{2n+1}
 \mathsf A_\mu^{ab}\pa_a v\,\pa_b v
  +\tfrac12m_\mu\mathcal R_\mu v^2
  -\frac{4n^2}{p+1}m_\mu k_{q,\mu,p}v^{p+1}.
\]

Applying the dilation $x\mapsto\delta_\tau x$ to $v$ in $B_R$,
we obtain the following boundary identity.
\begin{lem}\label{jld:exact-flux}
$\nu=(\nu_a)_{a=1}^{2n+1}$ denotes the outward Euclidean unit normal
to $\pa B_R$. For a solution $v$ of \eqref{jld:actual-equation}, we define
\[
 \mathfrak P_{\mu,p}(R,v)
 =\int_{\pa B_R} \Big\{(nv+\D v)
 \sum_{a,b=1}^{2n+1}\mathsf A_\mu^{ab}\pa_b v\,\nu_a
 -\ell_{\mu,p}(v)\D\cdot\nu\Big\}\,\d S .
\]
Then
\be\label{jld:flux-identity}
 \mathfrak P_{\mu,p}(R,v)
 =-\mu\pa_\mu E_{\mu,p,B_R}(v)
  +4n^2\Big(\frac Q{p+1}-n\Big)
      \int_{B_R}m_\mu k_{q,\mu,p} v^{p+1}\,\d\xi .
\ee
When differentiating with respect to $\mu$, we hold $v$, $p$, $R$, $q$
and the unscaled geometric data fixed. Under \eqref{jld:sharp-input},
the boundary terms from the quadratic and nonlinear parts are,
respectively, $O(R^{-2n})$ and
$O(R^{-2n-2+2n\si})$.

Next, we take $R_i=r_i/\mu_i\to\infty$ with $r_i\in[\mu_i,r_*]$.
We assume that \eqref{jld:sharp-input} holds uniformly for $v_i$,
$\mu_i,\si_i\to0$, and
$v_i\to U$ locally uniformly. Then
\[
 |\mathfrak P_{\mu_i,p_i}(R_i,v_i)|\le CR_i^{-2n},
\]
and
\be\label{eq:flux-exponent}
 4n^2\Big(\frac Q{p_i+1}-n\Big)
 \int_{B_{R_i}}m_{x_i,\mu_i} k_{x_i,\mu_i,p_i}v_i^{p_i+1}\,\d\xi
 =\frac{4n^4\si_i}{Q}\int_{\Hn}U^{p_*+1}\,\d\xi+o(\si_i).
\ee
Finally, at the critical exponent $p_*$ we have $k_{x_i,\mu_i,p_*}=1$.
With $v_i$ and $R_i$ fixed, the scale derivatives satisfy
\[
 \mu_i\pa_{\mu_i}E_{\mu_i,p_i,B_{R_i}}(v_i)
 =\mu_i\pa_{\mu_i}E_{\mu_i,p_*,B_{R_i}}(v_i)+O(\si_i\mu_i^2).
\]
\end{lem}

\begin{proof}
For $\lam $ close to $1$, conformal covariance and a change of
variables yield
\[
 E_{\mu,p,B_R}(\lam ^n v\circ\delta_\lam  )
=E_{\mu/\lam  ,p,B_{\lam  R}}(v)
-\frac{4n^2}{p+1}
 (\lam ^{n(p+1)-Q}-1)
 \int_{B_{\lam  R}}m_{\mu/\lam }
 k_{q,\mu/\lam ,p}v^{p+1}\,\d\xi .
\]
At $\lam=1$, the variation of $\lam^n v\circ\delta_\lam$ is $nv+\D v$.
Integration by parts and \eqref{jld:actual-equation} show
\[
\frac{\d}{\d\lam}E_{\mu,p,B_R}(\lam^n v\circ\delta_\lam)\Big|_{\lam=1}
 =\int_{\pa B_R}(nv+\D v)
 \sum_{a,b=1}^{2n+1}\mathsf A_\mu^{ab}\pa_b v\,\nu_a\,\d S.
\]
On the right, both the scale and the domain vary, so
\[
\frac{\d}{\d\lam}E_{\mu/\lam,p,B_{\lam R}}(v)\Big|_{\lam=1}
 =-\mu\pa_\mu E_{\mu,p,B_R}(v)
 +\int_{\pa B_R}\ell_{\mu,p}(v)\D\cdot\nu\,\d S.
\]
Since $\lam^{n(p+1)-Q}-1$ vanishes at $\lam=1$, its derivative
$n(p+1)-Q$ multiplies the nonlinear integral. Taking the difference
of the two boundary integrals proves \eqref{jld:flux-identity}.

We next rescale by $R$. From \eqref{jld:sharp-input},
\[
 \|R^{2n}v\circ\delta_R\|_{C^1(\{1/2<\rho<2\})}\le C.
\]
Equation \eqref{jli:operator-covariance} then shows that the quadratic
boundary term has size
$R^{Q-2-4n}=R^{-2n}$, while the nonlinear boundary term has size
$R^{Q-2n(p+1)}=R^{-2n-2+2n\si}$. For large $i$,
$2n\si_i\le1$, so both terms are $O(R_i^{-2n})$. In addition,
\[
 \frac Q{p_i+1}-n=\frac{n^2\si_i}{Q-n\si_i},\quad
 \mathbf 1_{B_{R_i}}m_{x_i,\mu_i}k_{x_i,\mu_i,p_i}v_i^{p_i+1}
 \le C(1+\rho)^{-2Q+1}.
\]
Since $v_i\to U$, $m_{x_i,\mu_i}\to1$ and $k_{x_i,\mu_i,p_i}\to1$
locally uniformly, \eqref{eq:flux-exponent} follows by dominated
convergence. Lemma \ref{jli:transport-weight} estimates the error
in the scale derivative when we replace $p_i$ by $p_*$.
\end{proof}

\emph{Cutoff error.}
We compare $v$ with the flat bubble $U$. To estimate the error from cutting off $v$, we set
\[
 h=v-U,\quad
 w=\chi_{2R}v-U,\quad
 \zeta_R=[-\Delta_{\H},\chi_{2R}]v
    +4n^2k_{q,\mu,p}(\chi_{2R}-\chi_{2R}^p)v^p ,
\]
where $[A,B]=AB-BA$. We extend
$\chi_{2R}v$, $\zeta_R$,
$\chi_{2R}(L_\mu+\Delta_{\H})v$ and
$k_{q,\mu,p}(\chi_{2R}v)^p$ by zero on $\Hn\setminus B_{4R}$.
Equation \eqref{jld:actual-equation} then becomes
\be\label{jld:cutoff-equation}
 \mathcal L_Uw=\zeta_R-\chi_{2R}(L_\mu+\Delta_{\H})v
+4n^2\{k_{q,\mu,p}(\chi_{2R}v)^p-U^{p_*}
-p_*U^{p_*-1}w\}.
\ee

We take $z_R\perp\mathcal K$ to be the solution of
$\mathcal L_Uz_R=\zeta_R^\perp$. For sufficiently large $i$,
$\si\in[0,1/(2n)]$. By \eqref{jld:sharp-input},
\[
 |\zeta_R|\le CR^{-Q}\quad\text{ on }\, \{2R\le\rho\le4R\},
 \quad \zeta_R=0\quad\text{on }\Hn\setminus\{2R\le\rho\le4R\}.
\]
Therefore, \eqref{eq:hardy-horizontal} and the inverse estimate on
$\mathcal K^\perp$ imply
\[
 \|\zeta_R\|_{L^2(\Hn)}\le CR^{-n-1},\quad
 \|z_R\|_{\mathcal E}
 \le C\|\zeta_R\|_{\mathcal E^*}\le CR^{-n}.
\]

For a homogeneous tangent $\lam _j$ of weight $2\le j\le n$,
the equality below follows from \eqref{eq:cut-value} and the
self-adjointness of $\mathcal L_U$. For the inequality we use
\eqref{jld:inverse-pointwise}.
\be\label{jld:boundary-small}
 \mu^j\Big|\int_{B_{2R}}\chi_R\mathfrak f_j z_R\,\d\xi\Big|
 =\mu^j\Big|\int_{B_{4R}\setminus B_{2R}}
       \zeta_R\Psi_{j,R}\,\d\xi\Big|\le C\mu^jR^{-n-1}\|\lam _j\|R^{j-n+1}
 =Cr^j\|\lam _j\|R^{-2n}.
\ee

We next compare the two nonlinear powers. For $0\le W\le CU$, we integrate
$W^s\ln W$ with respect to $s$ over $[p,p_*]$, taking
$W^s\ln W=0$ when $W=0$. We obtain
\be\label{jlm:subcritical-majorant}
 |W^p-W^{p_*}|
 \le C\si(1+\rho)^{-Q-2+2n\si}
 (1+\ln(2+\rho)),\quad 0\le W\le CU.
\ee
The weight on the right has uniformly bounded norms in
$L^{2Q/(Q+2)}(\Hn,\d\xi)$ and
$L^2(\Hn,\rho^2\,\d\xi)$. Since $p_*\in(1,2]$,
\[
 |(U+w)^{p_*}-U^{p_*}-p_*U^{p_*-1}w|\le C|w|^{p_*}.
\]
We apply \eqref{jlm:subcritical-majorant} with $W=\chi_{2R}v=U+w$.
Combining both estimates with \eqref{jli:weight-estimate}
and the Sobolev inequality, we obtain
\be\label{jld:nonlinear-errors}
 4n^2\|k_{q,\mu,p}(\chi_{2R}v)^p-U^{p_*}
 -p_*U^{p_*-1}w\|_{\mathcal E^*}
 \le C(\si+\|w\|_{\mathcal E}^{p_*}) .
\ee

We now compare $v$ with $U$ on $B_{32R}$. Subtracting the equation
for $U$ from \eqref{jld:actual-equation} and using the mean value formula
for $v^{p_*}-U^{p_*}$, we find
\begin{equation}\label{jld:uncut-error}
 L_\mu h
 -4n^2p_*h\int_0^1\Big((1-s)U+sv\Big)^{p_*-1}\,\d s
 =F_\mu,\quad 
 F_\mu=-(L_\mu+\Delta_{\H})U
 +4n^2(k_{q,\mu,p}v^p-v^{p_*}).
\end{equation}

For the local estimates, we set
\[
 A=\{\xi\in\Hn:1<\rho(\xi)<2\},\quad
 A'=\{\xi\in\Hn:1/2<\rho(\xi)<4\}.
\]
We use the dyadic scales $\tau=2^k$, with $k\in\N _0$ in the
range under consideration. If $1\le\tau\le4R$, then
\[
 \delta_\tau A'\subset\{\tau/4<\rho<8\tau\}\subset B_{32R}.
\]

We fix an integer $k_0\ge2n+8$. For $s\in[0,1]$, we write
$W=(1-s)U+sv$. By \eqref{jld:sharp-input},
\[
 W\circ\delta_\tau\asymp\tau^{-2n},\quad
 \|W\circ\delta_\tau\|_{C^{k_0}(A')}\le C\tau^{-2n},\quad
 \|\tau^2(W\circ\delta_\tau)^{p_*-1}\|_{C^{k_0}(A')}\le C\tau^{-2}.
\]
After rescaling, we apply \eqref{eq:local-bootstrap} to
\eqref{jld:uncut-error} with $k=2$ and Lebesgue exponent $2$.
Four horizontal derivatives suffice to estimate two ordinary derivatives, so
\be\label{jls:actual-interior}
 \|h\circ\delta_\tau\|_{W^{2,2}(A)}
 \le C(
 \|h\circ\delta_\tau\|_{L^2(A')}
 +\|\tau^2F_\mu\circ\delta_\tau\|_{C^{k_0}(A')}
).
\ee
Near the origin, we use $B_2$ and $B_4$ instead of $A$ and $A'$,
without rescaling. With $k=k_0$ and Lebesgue exponent $2$ in
\eqref{eq:local-bootstrap}, local $C^1$ compactness in all
coordinates follows whenever the two quantities on the right-hand side
of \eqref{jls:actual-interior} are bounded. We may divide $h$ and
$F_\mu$ by the same positive constant.

By \eqref{jli:one-jet}, both $\ln(f_q\circ\Psi_q)$ and its differential
vanish at the origin. Consequently,
\[
 \|(k_{q,\mu,p}-1)\circ\delta_\tau\|_{C^{k_0}(A')}
 \le C\si(\mu\tau)^2 .
\]
For $s\in[p,p_*]$, \eqref{jld:sharp-input} implies
\[
 \|(v^s\ln v)\circ\delta_\tau\|_{C^{k_0}(A')}
 \le C\tau^{-2ns}(1+\ln\tau).
\]
Integrating this estimate with respect to $s$, as in
\eqref{jlm:subcritical-majorant}, yields
\be\label{jld:exponent-estimate}
 \|\tau^2(k_{q,\mu,p}v^p-v^{p_*})\circ\delta_\tau\|_{C^{k_0}(A')}
 \le C\si\tau^{-2n-2+2n\si}(1+\ln\tau).
\ee
We square the estimate, multiply by $\tau^{2n}$, and sum over the
dyadic scales. The total contribution is $O(\si^2)$.

We next consider a geometric term of weight $j$, normalized so that its
unscaled norm is one. By \eqref{jli:full-expansion}, its rescaled
$C^{k_0}(A')$ norm is at most $C\mu^j\tau^{j-Q}$. After multiplication
by $\tau^2$ as in \eqref{jls:actual-interior}, the contribution of
each annulus to the weighted sum is at most
\[
 C\tau^{2n}(\tau^2\mu^j\tau^{j-Q}) ^2
 =C\mu^{2j}\tau^{2(j-n)},\quad Q=2n+2.
\]
By Hardy's inequality
\eqref{eq:hardy-horizontal},
\[
 \|G\|_{\mathcal E^*}\le C\|\rho G\|_{L^2(\Hn)}.
\]
Thus we use the same dyadic sum to estimate the square of the dual norm after
the cutoff. Including the inner ball and taking the square root, we
obtain
\be\label{jld:threshold}
 \mu^j\Big(1+\int_1^{4R}\tau^{2(j-n)}
 \frac{\d\tau}{\tau}\Big)^{1/2}
 \le C\left\{\begin{aligned}
      &\mu^j &&\text{ if }\, j<n,\\
      &\mu^n\sqrt{1+\ln R} &&\text{ if }\, j=n,\\
      &\mu^n r^{j-n} &&\text{ if }\, j>n.
 \end{aligned}\right.
\ee

To estimate $w$ and $h$, we assume that $a=a_i>0$ tends to zero and that
\be\label{jld:forcing-sum}
 \si+R^{-n}
 +\|\chi_{2R}(L_\mu+\Delta_{\H})U\|_{\mathcal E^*}
 +\|F_\mu\|_{C^{k_0}(B_4)}\le Ca,\quad 
 \sum_{\substack{k\in\N _0\\\tau=2^k\le4R}}
 \tau^{2n}\|\tau^2F_\mu\circ\delta_\tau\|_{C^{k_0}(A')}^2
 \le Ca^2 .
\ee
We will show that
\be\label{jld:energy-estimate}
 \|w\|_{\mathcal E}+\|\Pi w\|_{\mathcal E}\le Ca,\quad 
 \|h\|_{W^{2,2}(B_2)}^2
 +\sum_{\substack{k\in\N _0\\\tau=2^k\le4R}}
 \tau^{2n}\|h\circ\delta_\tau\|_{W^{2,2}(A)}^2
 \le Ca^2 .
\ee

For $\tau\le R/2$, we have
$\delta_\tau A'\subset B_{2R}$, so $h=w$ on $\delta_\tau A'$. After a
change of variables, using $Q=2n+2$ and
\eqref{eq:hardy-horizontal}, we obtain
\[
 \sum_{\substack{k\in\N _0\\\tau=2^k\le R/2}}
 \tau^{2n}\|h\circ\delta_\tau\|_{L^2(A')}^2
 =\sum_{\substack{k\in\N _0\\\tau=2^k\le R/2}}
 \tau^{-2}\int_{\delta_\tau A'}|w|^2\,\d\xi
 \le C\int_{\Hn}\frac{|w|^2}{\rho^2}\,\d\xi
 \le C\|w\|_{\mathcal E}^2.
\]
Each point belongs to at most four enlarged annuli. For the remaining
scales $R/2<\tau\le4R$, \eqref{jld:sharp-input} shows that the sum of
the weighted $L^2$ terms is $O(R^{-2n})$. Therefore,
\eqref{jls:actual-interior} and \eqref{jld:forcing-sum} imply
that the second quantity on the left-hand side of
\eqref{jld:energy-estimate} is at most
\[
 C(\|w\|_{\mathcal E}^2+a^2) .
\]

For $b=0,1$, the annular estimates in
\eqref{jli:annular-bounds} yield
\[
 \|\tau^2[(\mu\pa_\mu)^b(L_\mu+\Delta_{\H})h]\circ\delta_\tau\|_{L^2(A)}
 \le C(\mu\tau)^2\|h\circ\delta_\tau\|_{W^{2,2}(A)},
\]
where $\mu\pa_\mu$ acts only on the operator. On $A$, we use the
$W^{2,2}$ norm to estimate the mixed derivatives and the second derivative
in the Reeb direction. Multiplying by $\tau^n$ and summing the squares
over $\tau=2^k\le4R$, $k\in\N _0$, we have $\mu\tau\le4r$.
Therefore, \eqref{eq:hardy-horizontal} and the preceding estimates
imply
\[
 \|\chi_{2R}(L_\mu+\Delta_{\H})h\|_{\mathcal E^*}
 \le Cr^2(\|w\|_{\mathcal E}+a) .
\]

Projecting \eqref{jld:cutoff-equation} onto $\mathcal K^\perp$, and
using \eqref{jld:nonlinear-errors} together with
\eqref{jld:forcing-sum}, we obtain
\[
 \|(I-\Pi)w\|_{\mathcal E}
 \le Ca+Cr^2\|w\|_{\mathcal E}
       +C\|w\|_{\mathcal E}^{p_*}.
\]
By \eqref{eq:profile-convergence}, $w\to0$ in $C^1$ on every fixed
ball. For $1\le L\le R$, we also have by \eqref{jld:sharp-input}
\[
 \int_{\Hn\setminus B_L}|Zw|^2\,\d\xi\le CL^{-2n},
\]
including the terms containing $Z\chi_{2R}$. Hence
$\|w\|_{\mathcal E}\to0$. Choosing $r_*$ sufficiently small and then taking
$i$ sufficiently large, we obtain
\[
 \|(I-\Pi)w\|_{\mathcal E}
 \le Ca+\tfrac12\|\Pi w\|_{\mathcal E}.
\]

For a contradiction, we assume that some subsequence satisfies
\[
 \frac{\|\Pi w\|_{\mathcal E}}{a}\to \infty.
\]
By the preceding estimate, $w/\|\Pi w\|_{\mathcal E}$ is bounded in
$\mathcal E$. Hence a further subsequence converges weakly to some
$H\in\mathcal E$.
Since $\Pi$ has finite rank,
\[
 \|\Pi H\|_{\mathcal E}=1.
\]
On every fixed ball $B_L$, the cutoff is equal to one for large $i$,
so $w=h$ there. Moreover,
\[
 \frac{F_\mu}{\|\Pi w\|_{\mathcal E}}\to 0
 \quad\text{ in }\, C^{k_0}(B_L)
\]
by \eqref{jld:forcing-sum}. We divide
\eqref{jld:uncut-error} by $\|\Pi w\|_{\mathcal E}$.
By \eqref{eq:local-bootstrap} with $k=k_0$, we can pass
to the limit in $C^1$ on compact sets. Since $h(0)=0$ and $\d h(0)=0$,
we obtain
\[
 \mathcal L_UH=0,\quad H(0)=0,\quad \d H(0)=0.
\]
Proposition \ref{prop:kernel} then implies $H=0$, contradicting
$\|\Pi H\|_{\mathcal E}=1$. Therefore
\[
 \|\Pi w\|_{\mathcal E}\le Ca.
\]
Together with the estimate for $(I-\Pi)w$, the last inequality proves
\eqref{jld:energy-estimate}. Substituting into the estimate for
$(L_\mu+\Delta_{\H})h$, we obtain
\be\label{jld:geometric-estimate}
 \|\chi_{2R}(L_\mu+\Delta_{\H})h\|_{\mathcal E^*}\le Cr^2a .
\ee

We next estimate the scale derivative of the energy contribution
from $h$. On $\delta_\tau A$, the quadratic part is at most
\[
 C(\mu\tau)^2\tau^{2n}
 \|h\circ\delta_\tau\|_{W^{2,2}(A)}^2.
\]
For the nonlinear term at the critical exponent, Taylor's formula and
$v\asymp U$ yield
\[
 |v^{p_*+1}-U^{p_*+1}-(p_*+1)U^{p_*}h|
 \le C U^{p_*-1}h^2,\quad
 U^{p_*-1}\le C(1+\rho)^{-4}.
\]
By \eqref{jli:annular-bounds},
$|\mu\pa_\mu m_\mu|\le C(\mu\tau)^2$ on $\delta_\tau A$.
We sum over the annuli and include the inner ball.
By \eqref{eq:hardy-horizontal} and \eqref{jld:energy-estimate},
the total error on $B_R$ is $O(r^2a^2)$.

\subsection{Curvature estimates at a maximum}

We now expand $-\mu\pa_\mu E_{\mu,p,B_R}(v)$ in
\eqref{jld:flux-identity}. During this differentiation, $v$ and
$R$ remain fixed, so neither the cutoff nor the bubble correction is
differentiated. Lemma \ref{jld:exact-flux} shows that replacing
$(p,k_{q,\mu,p})$ by
$(p_*,k_{q,\mu,p_*})=(p_*,1)$ changes the derivative by
$O(\si\mu^2)$.

We apply \eqref{jli:full-expansion} in Proposition
\ref{jli:complete-expansion} with $D=2n$. In the coordinates of
Lemma \ref{jls:stationarity}, we fix a product of homogeneous terms
$a_{j_1},\ldots,a_{j_l}$ with $l\ge1$ and $j_\nu\ge2$ for
$\nu=1,\ldots,l$. We set
\[
 d=\sum_{\nu=1}^l j_\nu,
\]
and write $[\cdot]_d$ for the contribution of this product alone,
including $\mu^d$. For $1\le\tau\le4R$, rescaling the annulus
$B_{2\tau}\setminus B_\tau$ to unit size and using
\eqref{jld:sharp-input} yields
\be\label{jls:annular-packet}
 \sup_{B_{2\tau}\setminus B_\tau}
   |[(L_\mu+\Delta_{\H})v]_d|
 \le C\mu^d\tau^{d-Q}
       \prod_{\nu=1}^l\|a_{j_\nu}\|,\quad 
 \Big|\int_{B_{2\tau}\setminus B_\tau}
 [\ell_{\mu,p_*}(v)]_d\,\d\xi\Big|
 \le C\mu^d\tau^{d-2n}
       \prod_{\nu=1}^l\|a_{j_\nu}\|.
\ee
After we compose with $\delta_\tau$, the first estimate also holds in
$C^{k_0}(A')$. Indeed, the operator scales as $\tau^{-2}$, the rescaled
profile and its derivatives through this order, including the Reeb
derivatives, are $O(\tau^{-2n})$, and the volume form scales as
$\tau^Q$. By
\eqref{jli:complete-remainders}, both estimates remain valid after one
application of $\mu\pa_\mu$. For the remainder term, we take $d=2n+1$ and
replace the product of norms by a uniform constant.

We now apply \eqref{jls:annular-packet} to the curvature terms at
$x_i$.

\begin{prop}\label{jls:actual-balance}
For the profiles $v_i$ in
\eqref{jli:profile-equation}, we assume that
\eqref{eq:sharp-decay} holds on $B_{32R_i}$, where
$R_i=r_i/\mu_i\to\infty$ and $0<r_i\le r_*$. For
$2\le j\le4$, we write $\lam _j=\lam _j(x_i)$ as in
\eqref{jlu:model-parameters}. We define $g_i\ge0$ by
\be\label{eq:curv-size}
 m=\min\{n,4\},\quad
 g_i^2=\sum_{j=2}^{m}\mu_i^{2j}\|\lam _j\|^2
 \left\{\begin{aligned}
  &1 &&\text{ if }\, j<n,\\
  &1+\ln R_i &&\text{ if }\, j=n.
 \end{aligned}\right.
\ee
For $n\ge5$, we also assume that
$g_i\ge c_0\mu_i^4$ for some $c_0>0$ independent of $i$. Then
\be\label{jls:actual-flux}
 \begin{aligned}
 &\,\mathfrak P_i(r_i)
 -\frac{4n^4\si_i}{Q}\int_{\Hn}U^{p_*+1}\,\d\xi\\
 =&\,
 \left\{\begin{aligned}
 &-\sum_{j=2}^{n-1}2j\mu_i^{2j}A_j(\lam _j)
   -2n\mu_i^{2n}A_n(R_i;\lam _n)
 &&\text{ if }\, n\le4,\\
 &\mathfrak Q_n((\mu_i^j\lam _j)_{j=2}^4,
                    (\mu_i^j\lam _j)_{j=2}^4) 
 &&\text{ if }\, n\ge5
 \end{aligned}\right. +(o(1)+O(r_i^2))
      (\si_i+g_i^2+R_i^{-2n}) .
 \end{aligned}
\ee
For $n\le4$, only $A_n(R_i;\lam _n)$ uses the cutoff in
\eqref{eq:cut-value}. For $j<n$, $A_j(\lam _j)$ is the corrected
energy on $\Hn$. The sum is empty when $n=2$.

If $n\le34$, or if $n\ge35$ and
\[
 \|\lam _2(x_i)\|+\|\lam _3(x_i)\|\ge c_0>0,
\]
then, for sufficiently small $r_*$,
\be\label{jls:actual-rate}
 \si_i+g_i^2\le CR_i^{-2n} \quad \text{ for }\,  r_i\in(0,r_*]; \quad 
 \liminf_{i\to\infty}R_i^{2n}\mathfrak P_i(r_i)\ge0 \quad \text{ if }\, r_i\to0.
\ee
For $5\le n\le34$, the original contact form $\bar\theta$ satisfies
\be\label{jls:curvature-rates}
 \mu_i^2|\Sc(x_i)|+\mu_i^3|\nabla_{\H} \Sc(x_i)|
 +\mu_i^4(|\nabla_{\H} ^2\Sc(x_i)|+|\nabla_T\Sc(x_i)|) 
 \le C(\mu_i/r_i)^n .
\ee
\end{prop}
\begin{proof}
For fixed $i$, we write
\[
 q=x_i,\quad
 (v,p,\si,\mu,g,r,R)=(v_i,p_i,\si_i,\mu_i,g_i,r_i,R_i),
 \quad R=\frac r\mu,
\]
and set $\lam_j=\lam_j(x_i)$ for $2\le j\le m$.

\textbf{Step 1.} Estimates for the geometric terms.

Up to weight $m$, the linear terms in
\eqref{jlu:model-parameters} are $\lam_j$. Among products of lower
terms, only the product of two weight-two terms has total weight at
most four. By \eqref{jli:flatness-graded} and
\eqref{jld:quadratic-remainder}, its contribution on
$\delta_\tau A$ is
$O((\mu\tau)^4\|\lam_2\|^2)$. Applying
\eqref{jld:threshold} on the dyadic scales $1\le\tau\le4R$, and adding
the contribution from the inner ball, we obtain
\be\label{eq:dyadic-estimates}
 \begin{aligned}
 \Big(\sum_{\substack{k\in\N _0\\\tau=2^k\le 4R}}\tau^{-2n}
   \Big(\sum_{j=2}^m(\mu\tau)^j\|\lam_j\|\Big)^2\Big)^{1/2}
 &\le Cg,\\
 \Big(\sum_{\substack{k\in\N _0\\\tau=2^k\le 4R}}\tau^{-2n}
   ((\mu\tau)^{m+1}+(\mu\tau)^4\|\lam_2\|^2) ^2\Big)^{1/2}
 &\le o(1)g+Cr^2R^{-n}.
 \end{aligned}
\ee

To verify the second estimate in \eqref{eq:dyadic-estimates},
we apply \eqref{jld:threshold} first with $j=m+1$. For $m=n$,
the contribution is $O(r^{n+1}R^{-n})$. For $m<n$, we have $m=4$.
Since $R\le r_*/\mu$ and $g\ge c_0\mu^4$, the contribution is at most
$C\mu^5\sqrt{1+\ln R}=o(1)g$.

For the quadratic term, we apply \eqref{jld:threshold} with $j=4$.
For $n<4$, the contribution is $O(r^4R^{-n})$. When $n\ge4$, we use $\|\lam_2\|\le C$ and
\eqref{eq:curv-size} to obtain
\[
 \mu^4\|\lam_2\|^2\sqrt{1+\ln R}
 \le C\mu^2\sqrt{1+\ln R}\,g=o(1)g.
\]
By \eqref{jls:annular-packet}, a term of size $b$ on the unit annulus
contributes at most $Cb\tau^{-n}$ to the dual norm and to the square
root of the sum in \eqref{jld:forcing-sum}. Therefore,
\eqref{jld:exponent-estimate} and
\eqref{eq:dyadic-estimates} show that
\eqref{jld:forcing-sum} holds with
\[
 a=g+\si+R^{-n}.
\]
We can now apply \eqref{jld:energy-estimate}.

\textbf{Step 2:} the first correction.

Projecting \eqref{jld:cutoff-equation} onto $\mathcal K^\perp$ and using the
corrections $\Psi_{j,R}$ from Lemma \ref{jld:projected-inverse}, we
obtain
\be\label{jld:direct-remainder}
 \Big\|w-\Pi w-z_R-\sum_{j=2}^m\mu^j\Psi_{j,R}\Big\|_{\mathcal E}
 \le (o(1)+Cr^2)\sqrt{\si+g^2+R^{-2n}} .
\ee
Indeed, \eqref{eq:hardy-horizontal} and
\eqref{jld:source-definition} imply
\[
 \sum_{j=2}^m\mu^j
 \|(\chi_{2R}-\chi_R)\mathfrak f_j\|_{\mathcal E^*}
 \le C R^{-n}\sum_{j=2}^m r^j\|\lam_j\|
 \le Cr^2R^{-n}.
\]
For the remaining geometric terms, we use the second
estimate in \eqref{eq:dyadic-estimates}. By
\eqref{jld:geometric-estimate} and
\eqref{jld:nonlinear-errors}, the term involving $h$ is $O(r^2a)$,
while the nonlinear error is
\[
 O(\si+a^{p_*})
 =o(\sqrt{\si+g^2+R^{-2n}}) .
\]
Applying $\mathcal L_U^\dagger$ proves \eqref{jld:direct-remainder}.

\textbf{Step 3.} Expansion of the scale derivative.

We first evaluate $-\mu\pa_\mu E_{\mu,p_*,B_R}$ at $U$. For $d\le2n$,
Lemma \ref{jls:stationarity} estimates each linear term of weight $d$ by
\[
 C\mu^dR^{d-2n}=Cr^dR^{-2n}.
\]
For $d>2n$, the same estimate follows by summing
\eqref{jls:annular-packet} over the annuli, including the remainder
of weight $2n+1$. For quadratic terms, we use
Cauchy--Schwarz with weight $\tau^{-2n}$ in
\eqref{eq:dyadic-estimates}. A product involving any term from
the second estimate contributes at most
\[
 (o(1)+Cr^2)(g^2+R^{-2n}).
\]
For products of degree at least three, we use
$(\mu\tau)^2\le16r^2$ for each term beyond the first two.

We now write $v=U+h$. For the terms linear in $h$, we apply
Cauchy--Schwarz together with \eqref{eq:dyadic-estimates} and
\[
 \sum_{\substack{k\in\N _0\\\tau=2^k\le4R}}
 (\tau^n\|h\circ\delta_\tau\|_{W^{2,2}(A)}) ^2
 \le Ca^2,
\]
which follows from \eqref{jld:energy-estimate}. After integration
by parts, the leading terms take the form
\[
 -\sum_{j=2}^m j\mu^j
 \int_{B_{2R}}\chi_R\mathfrak f_jw\,\d\xi
 +O\Big(R^{-2n}\sum_{j=2}^m r^j\|\lam_j\|\Big).
\]
Here $h=w$ on $B_{2R}$. We use \eqref{jld:sharp-input} to estimate the
boundary term on $\pa B_R$ and the cutoff error on
$B_{2R}\setminus B_R$. By the estimate following
\eqref{jld:geometric-estimate}, all terms of order at
least two in $h$ are $O(r^2a^2)$.

We insert \eqref{jld:direct-remainder} into the leading integrals. By
\eqref{eq:hardy-horizontal} and \eqref{jld:threshold},
\[
 \sum_{j=2}^m\mu^j\|\chi_R\mathfrak f_j\|_{\mathcal E^*}\le Cg.
\]
For the terms containing $\Pi w$ and $z_R$, equations
\eqref{jld:truncated-moments}, \eqref{jld:energy-estimate} and
\eqref{jld:boundary-small} yield
\[
 \sum_{j=2}^m\mu^j
 \Big|\int_{B_{2R}}(\Pi w+z_R)\chi_R\mathfrak f_j\,\d\xi\Big|
 \le C(1+a)R^{-2n}\sum_{j=2}^m r^j\|\lam_j\|
 \le Cr^2R^{-2n}.
\]

For $j\in\{2,\ldots,m\}$, the diagonal terms of weight $j$ are therefore
\[
 -2j\mu^{2j}B_j(R)
 -j\mu^{2j}\int_{B_{2R}}\chi_R\mathfrak f_j\Psi_{j,R}\,\d\xi.
\]
When $j=n$, the sum reduces by \eqref{eq:cut-value} to
$-2n\mu^{2n}A_n(R;\lam_n)$. When $j<n$, both integrals can be
extended to $\Hn$ with an error of
$O(r^{2j}\|\lam_j\|^2R^{-2n})$. Indeed, by \eqref{eq:hardy-horizontal}
and \eqref{jld:source-definition},
$\|(1-\chi_R)\mathfrak f_j\|_{\mathcal E^*}\le C\|\lam_j\|R^{j-n}$.
For fixed $\lam_j$, we have $\Psi_{j,R}\to-\mathcal L_U^\dagger\mathfrak f_j$ in $\mathcal E$
and, by interior estimates, smoothly on compact sets. Thus
\eqref{jld:inverse-pointwise} also holds for the full inverse.

For $2\le j,k\le m$ with $j,k<n$, both $\mathfrak f_j$ and
$\mathfrak f_k$ vanish on $\mathcal K$ by \eqref{jld:kernel-orthogonality}.
By self-adjointness and Lemma \ref{jld:projected-inverse},
\[
 \langle\chi_R\mathfrak f_j,\Psi_{k,R}\rangle
 +\langle\mathfrak f_j,\mathcal L_U^\dagger\mathfrak f_k\rangle=\langle(1-\chi_R)\mathfrak f_j,\mathcal L_U^\dagger\mathfrak f_k\rangle
 -\langle(1-\chi_R)\mathfrak f_k,\Psi_{j,R}\rangle .
\]
Both integrals on the right are over $\Hn\setminus\overline{B_R}$.
After multiplication by $\mu^{j+k}$, the absolute value of each
integral is at most
\[
 C\mu^{j+k}\|\lam_j\|\|\lam_k\|
 \int_R^\infty t^{j+k-2n}\frac{\d t}{t}
 \le Cr^{j+k}\|\lam_j\|\|\lam_k\|R^{-2n}
\]
by \eqref{jld:source-definition} and \eqref{jld:inverse-pointwise}.

Both mixed terms, corresponding to $(2,3)$ and $(3,4)$, vanish by
reflection in $z$. For $(2,4)$, the sum of $\tau^{6-2n}$ over the
dyadic scales converges when $n\ge4$. For $n=4$, we apply
\eqref{jld:inverse-pointwise} to $\Psi_{2,R}$ and $\Psi_{4,R}$.
By \eqref{eq:curv-size}, the mixed term is at most a constant times
\[
 \mu^6\|\lam_2\|\|\lam_4\|
 \le\frac{g^2}{2\sqrt{1+\ln R}}
 =o(1)g^2.
\]
For $n\ge5$, taking $(j,k)=(2,4)$ in the
estimate on $\Hn\setminus\overline{B_R}$ shows that omitting the
cutoff changes the result by $O(r^6R^{-2n})$.
Together, the two ordered pairings contribute
the multiplier $-(2+4)$ in \eqref{jls:dilation-form}.
Substituting the resulting expansion into
\eqref{jld:flux-identity}, and using \eqref{eq:flux-exponent},
proves \eqref{jls:actual-flux}.

\textbf{Step 4.} Sign and decay.

For $n\le4$, Propositions \ref{jld:quartic-sign},
\ref{jld:quintic-sign} and \ref{prop:logs} show that the
geometric contribution is at least $cg^2$ for large $R$. For
$5\le n\le34$, the same conclusion follows from
Corollary \ref{jls:full-positive}. When $n\ge35$, the additional
assumption on $\lam_2$ and $\lam_3$ implies
$g\ge c\mu^3$, and hence
\[
 \mu^4\|\lam_4\|=o(1)g.
\]
The positive contributions from weights two and three then dominate the
remaining terms.

We choose $r_*$ sufficiently small and then take $i$ sufficiently large.
Equation \eqref{jls:actual-flux} and Lemma \ref{jld:exact-flux} imply
\[
 c(\si_i+g_i^2)
 \le \mathfrak P_i(r_i)+(o(1)+Cr_i^2)R_i^{-2n}
 \le C'R_i^{-2n}.
\]
The first estimate in \eqref{jls:actual-rate} holds in particular for
fixed $r_i=r\in(0,r_*]$. If $r_i\to0$, multiplying by $R_i^{2n}$ and
taking the lower limit proves the second estimate.

Finally, we assume $5\le n\le34$. When we return to the original contact form
$\bar\theta$, \eqref{jli:dictionary-two},
\eqref{jli:dictionary-four},
\eqref{jld:quadratic-remainder} and
Lemma \ref{jli:conformal-jets} show that the left-hand side of
\eqref{jls:curvature-rates} is at most
\[
 Cg_i+C\mu_i^4(\|\lam_2(x_i)\|
                   +\|\lam_2(x_i)\|^2) 
 \le C'g_i.
\]
By \eqref{jls:actual-rate},
$g_i\le CR_i^{-n}=C(\mu_i/r_i)^n$, which proves
\eqref{jls:curvature-rates}.
\end{proof}
\section{Proofs of the main results}\label{sec:5}

We use \eqref{jls:actual-rate} in two different settings. On shrinking
balls, the sign condition \eqref{eq:flux-sign} leads to
\eqref{eq:fixed-radius}. At a fixed radius, the estimate for
$g_i$ shows that the relevant curvature derivatives tend to zero.

\subsection{Compactness and degree}

\begin{proof}[Proof of Theorem \ref{thm:1}]
We work on one connected component at a time. For any positive solution
$u$, \eqref{eq:positive-Yamabe} implies
\[
 0<\lam_1(L_\theta)\le4n^2(\max_M u)^{p-1}.
\]
Thus $\max_M u\ge c>0$, uniformly for
$p\in[1+\var_0,p_*]$. We need only prove the uniform upper estimate
$\max_M u\le C$. Once we have this estimate, Harnack's inequality
(Proposition \ref{prop:potential-harnack}) on a finite
chain of balls implies $\min_M u\ge c'>0$. Repeated application of
\eqref{eq:local-bootstrap} then yields uniform $C^k(M)$ estimates
for any $k\in\N _0$.

For a contradiction, we assume that
$u_i(x_i)=\max_Mu_i\to\infty$ and $x_i\to x$. We rescale around $x_i$ as
in \eqref{jli:profile-equation}, and take $q=x_i$ in
\eqref{jlu:model-parameters}.

For $n\ge5$, we combine \eqref{eq:curvature-condition} with
\eqref{jli:dictionary-two}, \eqref{jli:conformal-first} and
\eqref{eq:curv-size} to obtain
\[
 \|\lam_2(x_i)\|+\|\lam_3(x_i)\|\ge c>0,
 \quad g_i\ge c'\mu_i^3.
\]
When $n\le4$, Proposition \ref{jls:actual-balance} applies without any
lower estimate for $g_i$. In both cases,
\eqref{jls:actual-rate} establishes the sign condition
\eqref{eq:flux-sign} on shrinking balls whenever
\eqref{eq:sharp-decay} holds on $B_{32R_i}$.

By Proposition \ref{prop:fixed-decay}, we can now choose
$r$ such that
\be\label{eq:fixed-radius}
 0<r<r_*,\quad
 256r<\liminf_{i\to\infty}\mu_i\ell_i,\quad
 B_{32r/\mu_i}\subset B_{\ell_i/8}
 \quad\text{for all large }i .
\ee
Setting $R_i=r/\mu_i$ in \eqref{eq:curv-size} and
\eqref{jls:actual-rate}, we obtain
\[
 \|\lam_j(x_i)\|\le C_r\mu_i^{n-j}
 \quad(2\le j\le m,\ j<n),
\quad
 \|\lam_n(x_i)\|
 \le\frac{C_r}{\sqrt{1+\ln(r/\mu_i)}}\quad(n\le4).
\]
For $n\ge5$, the estimates with $j=2,3$ contradict
$\|\lam_2(x_i)\|+\|\lam_3(x_i)\|\ge c$. When $n=2$,
Lemma \ref{jli:chern-leading} yields $\Sc(x)=0$. When
$n=3,4$, Proposition \ref{jli:chern-dictionary},
\eqref{jld:quadratic-remainder} and
Lemma \ref{jli:conformal-jets} yield
\[
 \Sc(x)=\nabla_{\H} \Sc(x)=0\quad(n=3,4),
 \quad
 \nabla_{\H} ^2\Sc(x)=0\quad(n=4).
\]
Each conclusion contradicts \eqref{eq:curvature-condition}. Therefore
the maxima of all positive solutions are uniformly bounded.

To finish the compactness argument, we take any sequence of solutions and
pass to a subsequence such that
$p_i\to p\in[1+\var_0,p_*]$. By the uniform $C^k(M)$ estimates, a
further subsequence converges smoothly to a positive solution in
$\mathcal M_p$. Smooth horizontal frames and the comparison between
the Riemannian and Carnot--Carath\'eodory distances yield
\[
 \|u\|_{\Ga^{k,\al}(M)}
 \le C_{k,\al}\|u\|_{C^{k+1}(M)}.
\]
Hence the subsequence also converges in $\Ga^{k,\al}(M)$.
\end{proof}

\begin{proof}[Proof of Theorem \ref{thm:second-order}]
For $n=4$, we apply Theorem \ref{thm:1}.

For $5\le n\le34$, we argue by contradiction and assume that
$u_i(x_i)=\max_Mu_i\to\infty$ and $x_i\to x$. We first show that
\[
 \|\lam_2(x_i)\|+\|\lam_3(x_i)\|+\|\lam_4(x_i)\|\ge c>0,
 \quad g_i\ge c'\mu_i^4.
\]
If the first inequality fails, we can pass to a subsequence with
$\lam_j(x_i)\to0$ for $j=2,3,4$. Then
\eqref{jld:quadratic-remainder},
\eqref{jli:dictionary-two}--\eqref{jli:dictionary-four} and
Lemma \ref{jli:conformal-jets} imply
\[
 \Sc(x)=\nabla_{\H} \Sc(x)=\nabla_{\H} ^2\Sc(x)=0,
\]
which contradicts \eqref{jls:second-jet}. For $\mu_i\le1$,
\eqref{eq:curv-size} and the Cauchy--Schwarz inequality give
\[
 g_i^2=\sum_{j=2}^4\mu_i^{2j}\|\lam_j(x_i)\|^2
 \ge\frac{\mu_i^8}{3}\Big(\sum_{j=2}^4\|\lam_j(x_i)\|\Big)^2
 \ge\frac{c^2}{3}\mu_i^8.
\]

We may apply \eqref{jls:actual-rate} and
Proposition \ref{prop:fixed-decay}, and choose $r$ as in
\eqref{eq:fixed-radius}. At this fixed radius,
\eqref{jls:curvature-rates} yields
\[
 |\Sc(x_i)|+|\nabla_{\H} \Sc(x_i)|+|\nabla_{\H} ^2\Sc(x_i)|
 \le C_r\mu_i^{\,n-4}\to 0.
\]
Passing to the limit contradicts
\eqref{jls:second-jet} at $x$. Hence the maxima are uniformly
bounded, and the compactness conclusion follows from the proof of
Theorem \ref{thm:1}.
\end{proof}

%To compute the degree, we first take an exponent $q$ close to one.
%At $p=q$, we use an $L^1$ estimate and interpolation to deform
%\eqref{maineq} to an equation on the first eigenspace.

\begin{proof}[Proof of Corollary \ref{cor:1}]
We fix $b>Q$ and choose
$q\in(1,1+\min\{\var_0,1/b\})$. All Lebesgue norms below are taken
with respect to $\d V_\theta$. We choose $\varphi_1>0$ as the first
eigenfunction of $L_\theta$, normalized by
\[
 \int_M\varphi_1^2\,\d V_\theta=1.
\]

\textbf{Step 1.} Uniform upper estimates.

For $s\in[0,1]$, we consider
\be\label{eq:degree-homotopy}
 L_\theta u=4n^2((1-s)u^q+s m^q\varphi_1) ,
 \quad
 m=\int_Mu\varphi_1\,\d V_\theta .
\ee
If $u>0$ solves \eqref{eq:degree-homotopy}, testing the equation
against $\varphi_1$ and using Jensen's inequality yields
\be\label{eq:degree-projection}
 c m^q\le (1-s)\int_Mu^q\varphi_1\,\d V_\theta+s m^q
 =\frac{\lam_1(L_\theta)}{4n^2}m
 \le C\|u\|_\infty^{q-1}m .
\ee
Since $\varphi_1$ has a positive minimum, we deduce from
\eqref{eq:degree-projection} that $\|u\|_1\le C$ and
$\|u\|_\infty\ge c>0$.

We apply \eqref{eq:local-bootstrap} with $k=0$ and
integrability exponent $b$ in finitely many
small contact charts. In these charts, two horizontal derivatives
suffice to estimate one ordinary derivative. Since $b>Q$, we apply Sobolev
embedding, \eqref{eq:degree-homotopy} and interpolation in succession
to obtain
\[
 \|u\|_\infty
 \le C\|u\|_{W^{1,b}(M)}
 \le C(\|L_\theta u\|_b+\|u\|_b) \le C(1+\|u\|_{qb}^q) 
 \le C(1+\|u\|_1^{1/b}\|u\|_\infty^{q-1/b}) .
\]
Since $q-1/b<1$, we can absorb the last term. Consequently,
\[
 \|u\|_\infty+\|u\|_{W^{1,b}(M)}\le C,
\]
uniformly for $s\in[0,1]$.

\textbf{Step 2.} A uniform positive lower estimate.

For a contradiction, we assume that $u_i$ solves \eqref{eq:degree-homotopy} with $s=s_i$ and
$\min_Mu_i\to0$. After passing to a subsequence, we may assume
$s_i\to s$ and $u_i\to u$ uniformly. By
\eqref{eq:degree-projection}, $u\ge0$ and $u\not\equiv0$. From
\eqref{eq:degree-homotopy} we obtain uniform convergence on $M$,
\[
 L_\theta u_i\to 4n^2((1-s)u^q+s m^q\varphi_1) ,\quad
 m=\int_M u\varphi_1\,\d V_\theta>0.
\]
Hence the limit is nonnegative on $M$ and strictly positive on some open ball.

We choose a nonzero $g\in C_c^\infty(M)$ supported in that ball, with
$0\le g\le L_\theta u_i$ for all large $i$. Since
$\lam_1(L_\theta)>0$, positivity of $L_\theta^{-1}$ and the strong
minimum principle imply
\[
 u_i\ge L_\theta^{-1}g>0\quad\text{ on }\, M,
\]
which contradicts $\min_Mu_i\to0$. By subelliptic regularity, we now have
uniform estimates of all orders.

\textbf{Step 3.} computation of the degree.

On $\overline{\Om_C}$, the right-hand sides of
\eqref{eq:degree-homotopy} and \eqref{maineq} for $p\in[q,p_*]$
are bounded in $S^{2,b}$ since $u\ge1/C$. By
\eqref{eq:local-bootstrap} and the invertibility of $L_\theta$,
we have
\[
 S^{2,b}(M)\xrightarrow{\,L_\theta^{-1}\,}S^{4,b}(M)
 \overset{\mathrm{compact}}{\hookrightarrow}\Ga^{2,\al}(M),
 \quad b>Q,\quad \al\in(0,1).
\]
Indeed, a bounded set in $S^{4,b}(M)$ has uniformly bounded third
horizontal derivatives. Hence the second horizontal derivatives are
uniformly Lipschitz in the Carnot--Carath\'eodory distance.
Both homotopies are therefore compact. At a fixed point, $u\ge1/C$,
so iteration of \eqref{eq:local-bootstrap} yields
$u\in C^\infty(M)$. For large $C$, the estimates above therefore
exclude fixed points on $\pa\Om_C$ for \eqref{eq:degree-homotopy}.

At $s=1$, the fixed point map for \eqref{eq:degree-homotopy} takes
values in $\R\varphi_1$, since
\[
 4n^2L_\theta^{-1}(m^q\varphi_1)
 =\frac{4n^2m^q}{\lam_1(L_\theta)}\varphi_1.
\]
For $u=t\varphi_1$, we have $m=t\int_M\varphi_1^2\,\d V_\theta=t$.
Hence we need only compute the degree of
\[
 t\mapsto t-\frac{4n^2}{\lam_1(L_\theta)}t^q .
\]
For $t>0$, the map vanishes only at
\[
 t=\Big(\frac{\lam_1(L_\theta)}{4n^2}\Big)^{1/(q-1)}.
\]
For large $C$, we have $t\varphi_1\in\Om_C$ at this zero.
Since the derivative equals $1-q<0$, the degree at $s=1$ is $-1$.

Applying Theorem \ref{thm:1} or Theorem \ref{thm:second-order}
with $q$ in place of $1+\var_0$,
we may enlarge $C$ so that no boundary zero occurs for any
$p\in[q,p_*]$. Homotopy invariance of the Leray--Schauder degree
completes the proof.
\end{proof}

\subsection{Noncompactness}

\begin{proof}[Proof of Theorem \ref{thm:2}]
We fix $n\ge35$ and choose $\mathcal P_r$ as in
\eqref{sharp:boundary-gap}. In this proof and in the construction in
Appendix \ref{app:B}, $\mu_i=e^{-i^2/2}$ is the prescribed scale
in \eqref{sharp:fixed-profile}. For $P=(\lam,\eta)$, the approximation
\eqref{sharp:reduced-approximation} reads
\[
 \frac{I_1(W_{i,P}+w_{i,P})-E_0(U)}
 {\var^2\mu_i^8A_{\H} T_n}
 =\mathcal F(P)+O(\var)+o_i(1)
 \quad\text{ uniformly for }\,P\in\mathcal P_r.
\]
We choose $\var>0$ so small that the absolute value of the $O(\var)$ term
is less than $c_0r^2/6$. Lemma \ref{sharp:fixed-geometry} constructs a
fixed embedded sphere satisfying \eqref{jls:second-jet} and
having positive Yamabe constant. For large $i$, the absolute value of
the $o_i(1)$ term is also less than $c_0r^2/6$. Hence
\eqref{sharp:boundary-gap} implies
\[
 \inf_{P\in\pa\mathcal P_r}I_1(W_{i,P}+w_{i,P})
 -I_1(W_{i,P_*}+w_{i,P_*})
 \ge\frac13c_0r^2\var^2\mu_i^8A_{\H} T_n .
\]
Thus the reduced energy attains its minimum in the interior of
$\mathcal P_r$. By Proposition \ref{sharp:reduction}, we obtain a smooth
positive solution $u_i$.

By \eqref{sharp:local-mass},
\[
 \max_{\S^{2n+1}}u_i\ge c\mu_i^{-n}\to \infty.
\]
Both the CR structure and the contact form remain fixed as $i$ varies,
which proves Theorem \ref{thm:2}.
\end{proof}

\appendix

\section{Jerison--Lee coordinates and expansions}\label{app:A}

To construct the normal coordinates used in
Section \ref{sec:2}, we fix a contact form $\theta$, a point $q$, and an
initial frame as in Subsection \ref{subsec:normalization}. Repeated Greek
indices are summed from $1$ to $n$, and we use
\[
 T=T_\theta,\quad
 \nabla W_\al=\om_\al{}^\beta\otimes W_\beta,\quad
 \nabla T=0,\quad
 R_{\rho\bar\si}=R_\al{}^\al{}_{\rho\bar\si}.
\]
For $W\in\ker\theta|_q$ and $c\in\R$, we denote by $\ga_{W,c}$ the solution of
\be\label{jli:ode}
 \nabla_{\dot\ga}\dot\ga=2cT,\quad
 \ga(0)=q,\quad
 \dot\ga(0)=W.
\ee
In the coframe $(\theta^\al,\theta)|_q$, we write $(z,t)\in\Hn$ for the
coordinates of $W+cT(q)$. By
\cite[Theorem 2.1 and Proposition 2.3]{JL1989}, the map
\[
 \Psi_q(W+cT(q))=\ga_{W,c}(1)
\]
defines a local chart. On each curve $\ga=\ga_{W,c}$, we obtain the special
frame by solving $\nabla_{\dot\ga}W_\al=0$ for $\al=1,\ldots,n$
with the prescribed initial frame at $q$.
Omitting the pullback by $\Psi_q$, we have
\[
 \theta(\D)=2t,\quad
 \theta^\al(\D)=z^\al,\quad
 \om_\beta{}^\al(\D)=0.
\]

We set $x^0=t$, $x^\al=z_\al$ and $x^{\bar\al}=\bar z_\al$. For
$m\in\N _0$, the weighted Taylor formula
\cite[Lemma 3.10]{JL1989} reads
\be\label{appA:taylor}
 v_{(m)}(x)=
 \sum_{k=\lceil\frac{m}{2}\rceil}^{m}
 \sum_{\substack{I=(i_1,\ldots,i_k)\\ |I|_{\mathrm w}=m}}
 \frac{x^{i_1}\cdots x^{i_k}}{k!}Z_Iv(0).
\ee
As in Section \ref{sec:2}, each entry $i_\ell$, $1\le\ell\le k$, belongs
to
$\{0,1,\ldots,n,\bar1,\ldots,\bar n\}$. When $m=0$, the empty list
contributes the term $v(0)$. If $v\in\mathcal O_m$ and
$|I|_{\mathrm w}=m$, then
\[
 Z_Iv(0)=v_{,I}(q)
\]
by \cite[Lemma 3.2]{JL1989}.

To expand the coframe and the connection forms, we use Cartan's identity
\[
 m\eta_{(m)}
 =(\iota_{\D}\d\eta+\d\iota_{\D}\eta) _{(m)}
\]
in the structure equations. At the first few weights, the recursions in
\cite[Proposition 2.5]{JL1989} yield
\be\label{jli:leading-forms}
 \theta=\Theta+\mathcal O_4,\quad
 \theta^\al=\d z^\al+\mathcal O_3,\quad
 \om_\beta{}^\al=\mathcal O_2.
\ee
For the higher weights, the coframe satisfies the recursions
\be\label{appA:radial}
 \theta_{(m)}
   =\frac{2\mathrm i}{m}
      (z^\al\theta^{\bar\al}-\bar z^\al\theta^\al)_{(m)}
    \quad \text{ if }\, m\ge4;\quad 
 \theta^\al_{(m)}
   =\frac1m\Big(z^\beta\om_\beta{}^\al
       +tA_{\bar\al\bar\beta}\theta^{\bar\beta}
       -\tfrac12\bar z^\beta A_{\bar\al\bar\beta}\theta
        \Big)_{(m)}\quad \text{ if }\,m\ge3.      
\ee
For $m\ge2$, the connection forms satisfy
\begin{align}
 m(\om_\beta{}^\al)_{(m)}
 =&\,\Big[ R_\beta{}^\al{}_{\rho\bar\si}
       (z^\rho\theta^{\bar\si}-\bar z^\si\theta^\rho)
 +\tfrac12 A_{\beta\ga,\bar\al}(z^\ga\theta-2t\theta^\ga)\nonumber\\
 &\, -\tfrac12 A_{\bar\al\bar\ga,\beta}
                      (\bar z^\ga\theta-2t\theta^{\bar\ga})
 +\mathrm{i}A_{\bar\al\bar\ga}
       (\bar z^\beta\theta^{\bar\ga}-\bar z^\ga\theta^{\bar\beta})\nonumber\\
 &\,-\mathrm{i}A_{\beta\ga}(z^\ga\theta^\al-z^\al\theta^\ga)
                                    \Big]_{(m)} .\label{appA:connection}
\end{align}
In \eqref{appA:radial} and \eqref{appA:connection}, we first multiply the functions and forms
and then take the part of weight $m$.

At the center $q$, we choose a conformal contact form
$\theta=e^{2u}\bar\theta$. Here $\mathbf Q$ denotes the real symmetric
tensor introduced by Jerison and Lee
\cite[Section 3]{JL1989}, with $\Delta_b=-\Delta_\theta$. In
$\mathbf Q_{(jk,L)}$, parentheses denote full symmetrization over
all indices in the list $(j,k,L)$. We use the index ranges in
\eqref{appA:taylor}. By
\cite[Theorem 3.1]{JL1989}, for any $N\ge2$ we may prescribe
$u(q)$ and $\d u(q)$, and then choose the higher derivatives of $u$ so
that
\be\label{jli:normal-condition}
 \mathbf Q_{(jk,L)}(q)=0
 \quad\text{whenever }|jkL|_{\mathrm w}\le N.
\ee

We next choose the contact form smoothly in $q$ and record the resulting
uniform estimates for the charts and coframes.
\begin{prop}\label{prop:moving-gauges}
For a smooth, compact and strictly pseudoconvex CR manifold $(M^{2n+1},J,\bar\theta)$
with $n,N\ge2$, we choose frame neighborhoods
$U_1,\ldots,U_k$ and open sets
$V_j\Subset U_j$, $1\le j\le k$, such that
$M=\bigcup_{j=1}^kV_j$. On each $U_j$, we fix a smooth real
function $a_j$ and a smooth real one-form $\beta_j$. Then, for any
$q\in V_j$, there exists a smooth function $u_{j,q}$ depending smoothly on
$q$ such that
\[
 u_{j,q}(q)=a_j(q),\quad
 \d u_{j,q}(q)=\beta_j(q).
\]
The contact form
$\theta_{j,q}=e^{2u_{j,q}}\bar\theta$ satisfies
\eqref{jli:normal-condition} and
\[
 \operatorname{Ric}_{\theta_{j,q}}(q)
 =A_{\theta_{j,q}}(q)=0.
\]
There is an $r_0>0$, independent of $j$, $q$ and the initial unitary
frame, such that every chart $\Psi_{j,q}$ is defined on $B_{2r_0}$.
For any fixed order, the maps $\Psi_{j,q}$ and $\Psi_{j,q}^{-1}$, the special coframes
and the functions $e^{\pm2u_{j,q}}$ satisfy uniform derivative estimates
in the space variables, the center $q$ and the initial frame.
If $a_j=\beta_j=0$, then
$f_q=e^{nu_{j,q}}$ satisfies \eqref{jli:one-jet}.
\end{prop}

\begin{proof}
We use the induction from
\cite[Theorem 3.1 and Lemmas 3.9, 3.11]{JL1989}. By
\eqref{eq:operator-conversion}, the operator acting on polynomials of
weight $\ell$ is
\[
 L_\ell=-|z|^2\Delta_{\H}+4(n+2)tZ_0
        -2(n+2)\ell(\ell-1).
\]
For $\ell\ge3$, this operator is invertible. At weight two,
$\ker L_2=\R t$, while $L_2$ is invertible on polynomials independent
of $t$. Thus $\beta_j(q)(T_{\bar\theta})$ determines
the multiple of $t$. At the same weight,
\eqref{jli:normal-condition} imposes
\[
 \operatorname{Ric}_{\theta_{j,q}}(q)
 =A_{\theta_{j,q}}(q)=0.
\]

Every step of the induction depends smoothly on $q$ and involves only
finitely many derivatives of the given data. We multiply the resulting
Taylor polynomial by a cutoff that depends smoothly on $q$, equals
one near $q$, and is supported in $U_j$.

The solutions of \eqref{jli:ode} and the parallel frames depend
smoothly on all parameters. In the initial frame,
$\d\Psi_{j,q}(0)$ is the identity. Applying the inverse function theorem
on the compact parameter set $\overline V_j\times U(n)$, we obtain a radius
independent of $j$ and $q$, together with uniform derivative estimates of
any fixed order.
\end{proof}

At a fixed center $q$, we consider two contact forms satisfying
\eqref{jli:normal-condition}.

\begin{lem}\label{jli:uniform}
We use $(f_q,\Psi_q)$ from
Proposition \ref{prop:moving-gauges} with $a_j=\beta_j=0$.
For $i=1,2$, we assume that
\[
 \theta_i=F_i^{p_*-1}\bar\theta
\]
satisfies \eqref{jli:normal-condition} and that
$F_i(q)=1$ and $\d F_i(q)=0$. We construct both charts $\Psi_i$ using the
same initial frame. Then, in either chart,
\[
 \ln(F_2/F_1)\in\mathcal O_{N+1}.
\]
Both special coframes have the same expansion through relative weight $N$.

For the transition map
$\Upsilon=\Psi_1^{-1}\circ\Psi_2$, one has
\be\label{jli:unique-transition}
 \Upsilon^z-z=\mathcal O_{N+2},\quad
 \Upsilon^t-t=\mathcal O_{N+3}.
\ee
For any sufficiently large fixed $k$, uniform $C^k$ estimates for
$F_i$ and $F_i^{-1}$ near $q$ imply uniform estimates for the remainders.
\end{lem}

\begin{proof}
Since $F_i(q)=1$ and $\d F_i(q)=0$, the terms of weights zero and one
in $\ln(F_2/F_1)$ vanish. We suppose that all terms of weight below
$\ell\in\{2,\ldots,N\}$ vanish. At weight $\ell$, the difference
between the two equations in \eqref{jli:normal-condition} reduces to
\[
 L_\ell((\ln(F_2/F_1))_{(\ell)}) =0.
\]
As in the proof of Proposition \ref{prop:moving-gauges},
$\ker L_2=\R t$ and $L_\ell$ is invertible for $\ell\ge3$.
Since $\d F_i(q)=0$, no term in $t$ occurs at weight two.
Induction now yields $\ln(F_2/F_1)\in\mathcal O_{N+1}$.

To compare the two charts, we pull back the CR structure and
the two contact forms by $\delta_r$ in the first chart. Here
$\mathsf E_\eta$ denotes the map at time one defined by \eqref{jli:ode} for a
contact form $\eta$. Multiplication of $\eta$ by a positive constant
does not change the connection and divides the Reeb field by the same
constant. Under $\delta_r$, the initial data $(W,c)$ in
\eqref{jli:ode} become $(rW,r^2c)$ in the original frame. Thus
\be\label{jli:chart-dilation}
 \mathsf E_{r^{-2}\delta_r^*\eta}
     =\delta_r^{-1}\circ\mathsf E_\eta\circ\delta_r.
\ee
In the first chart, \eqref{appA:taylor} implies
\[
 \ln(F_2/F_1)\circ\Psi_1\circ\delta_r
 =O_{C^s}(r^{N+1})\quad\text{for any fixed }s\in\N _0.
\]
By \eqref{jli:leading-forms}, both rescaled contact forms are uniformly
nondegenerate. Since the connection, the solutions of \eqref{jli:ode}
and the parallel frames depend smoothly on the data,
\eqref{jli:chart-dilation} implies
\[
 \|\delta_r^{-1}\circ\Upsilon\circ\delta_r-\mathrm{id}\|_{C^s(B_1)}
     \le C_s r^{N+1}.
\]
We obtain the same estimate for the difference of the rescaled special
coframes. Thus the coframe expansions agree up to relative weight $N$.
Returning to the original coordinates multiplies the horizontal
difference by $r$ and the vertical difference by $r^2$, which proves
\eqref{jli:unique-transition}.
\end{proof}

We use the frame dual to \eqref{jli:scaled-coframe} to write
$L_{q,r}$ in real coordinates. In this frame, we define
\[
 \mathcal X_{\al,q,r}=W_{\al,q,r}+W_{\bar\al,q,r},\quad
 \mathcal X_{n+\al,q,r}
   =\mathrm i(W_{\al,q,r}-W_{\bar\al,q,r}),\quad
 1\le\al\le n.
\]
We write $\d V_{q,r}=m_{q,r}\d\xi$ and set
\[
 \mathcal R_{q,r}
 =\frac{2n}{n+1}r^2R_{\theta_q}\circ\Psi_q\circ\delta_r.
\]
Taking adjoints in $L^2(m_{q,r}\,\d\xi)$, we rewrite the covariance relation
\eqref{jli:operator-covariance} as
\be\label{jli:scaled-operator}
 L_{q,r}=\sum_{a=1}^{2n}
 \mathcal X_{a,q,r}^*\mathcal X_{a,q,r}+\mathcal R_{q,r},
 \quad
 \mathcal X^*=-\mathcal X
 -\operatorname{div}_{m_{q,r}\,\d\xi}\mathcal X .
\ee
In the real coordinates
\[
 (\xi^1,\ldots,\xi^{2n+1})
 =(x_1,\ldots,x_n,y_1,\ldots,y_n,t),
\]
the matrix in the energy formula
\eqref{eq:coordinate-energy} has entries
\[
 \mathsf A^{ij}_{q,r}
 =m_{q,r}\sum_{a=1}^{2n}
   (\mathcal X_{a,q,r}\xi^i)(\mathcal X_{a,q,r}\xi^j),
 \quad 1\le i,j\le2n+1.
\]

To compare \eqref{jli:scaled-operator} with the flat operator
$-\Delta_{\H}$, we write
\be\label{jli:annular-frame}
 \mathcal X_{a,q,r}
 =\sum_{b=1}^{2n}(\delta_{ab}+a_{ab,q,r})D_b
   +b_{a,q,r}Z_0,\quad 1\le a\le2n.
\ee
For
$a_{q,r}=(a_{ab,q,r})_{a,b=1}^{2n}$ and
$b_{q,r}=(b_{a,q,r})_{a=1}^{2n}$, the estimates we need are
\begin{align}
 \sum_{e=0}^1
 (|Z_I(r\pa_r)^ea_{q,r}|
      +|Z_I(r\pa_r)^e(m_{q,r}-1)|) 
 &\le C_Ir^2(1+\rho)^{2-|I|_{\mathrm w}},\nonumber\\
 \sum_{e=0}^1|Z_I(r\pa_r)^eb_{q,r}|
 &\le C_Ir^2(1+\rho)^{3-|I|_{\mathrm w}},
 \label{jli:annular-bounds}\\
 \sum_{e=0}^1|Z_I(r\pa_r)^e\mathcal R_{q,r}|
 &\le C_Ir^3(1+\rho)^{1-|I|_{\mathrm w}},\nonumber
\end{align}
together with
\be\label{jli:annular-volume}
 \tfrac12\le m_{q,r}\le2,\quad
 \d V_{q,r}=m_{q,r}\,\d V_\Theta .
\ee

We first expand the coframe and the operator on a fixed ball.
A scale derivative means $r\pa_r$, with the center, the initial frame
and the unscaled geometric data fixed.
\begin{prop}\label{jli:complete-expansion}
We fix integers $D\ge2$ and $m\ge0$. For the contact form $\theta_q$ from
Lemma \ref{jli:uniform}, we write $W_{\al,q}$ for the unscaled special frame
and $m_q$ for the density relative to $\d\xi$. Then, uniformly on
$B_1$ and for $1\le\al\le n$,
\be \label{jli:full-expansion}
\begin{aligned}
 \theta_{q,r}
    &=\Theta+\sum_{\ell=2}^D r^\ell(\Psi_q^*\theta_q)_{(\ell+2)}
          +O_{C^m(B_1)}(r^{D+1}),\\
 \theta^\al_{q,r}
    &=\d z^\al+\sum_{\ell=2}^D r^\ell
      (\Psi_q^*\theta_q^\al)_{(\ell+1)}
          +O_{C^m(B_1)}(r^{D+1}),\\
 W_{\al,q,r}
    &=Z_\al+\sum_{\ell=2}^D r^\ell
      (\Psi_q^*W_{\al,q})_{(\ell-1)}
          +O_{C^m(B_1)}(r^{D+1}),\\
 T_{q,r}
    &=Z_0+\sum_{\ell=2}^D r^\ell
      (\Psi_q^*T_{\theta_q})_{(\ell-2)}
          +O_{C^m(B_1)}(r^{D+1}),\\
 m_{q,r}
    &=1+\sum_{\ell=2}^D r^\ell(m_q)_{(\ell)}
          +O_{C^m(B_1)}(r^{D+1}),\\
 \mathcal R_{q,r}
    &=\frac{2n}{n+1}\sum_{\ell=3}^D r^\ell
      (R_{\theta_q}\circ\Psi_q)_{(\ell-2)}
          +O_{C^m(B_1)}(r^{D+1}),\\
 L_{q,r}
    &=-\Delta_{\H}
      +\sum_{\ell=2}^D r^\ell\mathcal D_\ell(q)
          +O_{C^m(B_1)}(r^{D+1}).
\end{aligned}
\ee
An empty sum is understood to be zero. At each weight, every term is a
polynomial in the coordinates and depends smoothly on finitely many
derivatives of the geometric data. For the operator remainder,
\be\label{jli:complete-remainders}
 \Big\|(r\pa_r)^b\Big(L_{q,r}+\Delta_{\H}
       -\sum_{\ell=2}^D r^\ell\mathcal D_\ell(q)\Big)\Big\|_{C^m(B_1)}
       \le Cr^{D+1},\quad b=0,1,
\ee
where we take the norm of each entry of the operator in coordinates.
All other remainders in \eqref{jli:full-expansion} satisfy the
same estimate. On every fixed ball $B_R$, the estimates remain valid
after any fixed number of scale or center derivatives, with constants
depending only on $R$ and the chosen differentiation orders.
\end{prop}

\begin{proof}
We apply the weighted Taylor formula \eqref{appA:taylor} to the forms in
\eqref{jli:leading-forms}, and then rescale according to
\eqref{jli:scaled-coframe}. If $M(r)$ denotes the matrix of the
rescaled coframe relative to
$(\Theta,\d z,\d\bar z)$, then
\[
 M(r)=I+O_{C^{m+1}}(r^2),\quad
 m_{q,r}=\det M(r),\quad
 M(r)^{-1}
 =\sum_{h=0}^D(I-M(r))^h+O_{C^{m+1}}(r^{2D+2}).
\]
Because the Levi matrix is $2I$, the rescaled volume density equals
$\det M(r)$. We read off the expansions of the dual fields $W_{\al,q,r}$
and $T_{q,r}$ from $M(r)^{-1}$. Since
$R_{\theta_q}(q)=0$, the rescaled potential starts at order $r^3$.

In \eqref{jli:scaled-operator}, we collect all products of total weight
$\ell$ to obtain $\mathcal D_\ell(q)$. We include derivatives of the frame
and the volume density as well as terms involving the Reeb direction.
By Taylor's formula with integral
remainder, each error is $r^{D+1}$ times a smooth function of $r$
and the center. We obtain \eqref{jli:complete-remainders} by applying
$r\pa_r$ or differentiating with respect to the center.
\end{proof}

Rescaling a fixed annulus extends the estimates to larger regions as
the scale tends to zero.

\begin{prop}\label{prop:coframe-estimates}
For $N\ge2$, we assume that a family of special coframes on $B_{2r_0}$
satisfies \eqref{jli:leading-forms}, has Levi matrix $2I$, and obeys
$R_{\theta_i}(0)=0$. We also assume uniform $C^{2N+6}$ estimates for the coframes
and the scalar curvatures. After rescaling the coframes by
\eqref{jli:scaled-coframe}, we set
\[
 \mathcal R_{i,\mu}
 =\frac{2n}{n+1}\mu^2R_{\theta_i}\circ\delta_\mu.
\]
Then there exist $r_1\in(0,r_0)$ and $\mu_0>0$ such that
\eqref{jli:annular-frame}--\eqref{jli:annular-volume} hold whenever
\[
 (q,r)=(i,\mu),\quad
 0<\mu\le\mu_0,\quad
 \rho\le r_1/\mu,\quad
 |I|_{\mathrm w}\le N.
\]
For this general family, the estimates in
\eqref{jli:annular-bounds} are asserted only for $e=0$. For the fixed
family from Lemma \ref{jli:uniform}, the same estimates also hold for
$e=1$, uniformly in the center and the initial unitary frame.
\end{prop}

\begin{proof}
We use $(q,r)=(i,\mu)$ for the general family. For sufficiently small
$\lam>0$, \eqref{jli:leading-forms} and the vanishing of the scalar
curvature at the chart origin imply
\[
 \|a_{q,\lam}\|_{C^N(B_2)}
 +\|b_{q,\lam}\|_{C^N(B_2)}
 +\|m_{q,\lam}-1\|_{C^N(B_2)}
 \le C\lam^2,\quad
 \|\mathcal R_{q,\lam}\|_{C^N(B_2)}\le C\lam^3.
\]
Taking $\lam=r$ proves
\eqref{jli:annular-bounds} on $B_1$ for $e=0$.

We next consider an annulus
$s\le\rho\le2s$, with $1\le s\le r_1/r$, and set $\lam=rs$. After
rescaling this annulus to $1\le\rho\le2$, we have
\[
 a_{q,r}\circ\delta_s=a_{q,\lam},\quad 
 m_{q,r}\circ\delta_s=m_{q,\lam},\quad 
 b_{q,r}\circ\delta_s=s\,b_{q,\lam},\quad 
 \mathcal R_{q,r}\circ\delta_s=s^{-2}\mathcal R_{q,\lam}.
\]
For any ordered list $I$,
\[
 (Z_Iv)\circ\delta_s
 =s^{-|I|_{\mathrm w}}Z_I(v\circ\delta_s).
\]
The estimates on $B_2$ therefore give, on $s\le\rho\le2s$,
\[
 \begin{aligned}
 |Z_Ia_{q,r}|+|Z_I(m_{q,r}-1)|+s^{-1}|Z_Ib_{q,r}|
 &\le C_I s^{-|I|_{\mathrm w}}\lam^2
 =C_I r^2s^{2-|I|_{\mathrm w}},\\
 |Z_I\mathcal R_{q,r}|
 &\le C_I s^{-2-|I|_{\mathrm w}}\lam^3
 =C_I r^3s^{1-|I|_{\mathrm w}}.
 \end{aligned}
\]
Since $s\asymp 1+\rho$ on the annulus, \eqref{jli:annular-bounds}
follows. For sufficiently small
$r_1$ and $\mu_0$, \eqref{jli:annular-volume} also holds.

For the family in Lemma \ref{jli:uniform}, we apply
\eqref{jli:complete-remainders} from Proposition \ref{jli:complete-expansion}
on $B_2$. At fixed $s$, $\lam=rs$ implies $r\pa_r=\lam\pa_\lam$.
Repeating the rescaling argument proves \eqref{jli:annular-bounds}
for $e=1$.
\end{proof}

To determine which products can occur at weight $j$,
we consider the finite-dimensional graded space
$V=\bigoplus_{\ell=2}^\infty V_\ell$.
For $j\ge2$, we suppose that a smooth map $H_j$ satisfies
\[
 H_j((r^\ell v_\ell)_{\ell\ge2}) =r^jH_j(v).
\]
Expanding at the origin and collecting terms of weight $j$, we obtain
\be\label{jli:flatness-graded}
 H_j(v)=\sum_{k=1}^{\lfloor j/2\rfloor}\frac1{k!}
 \sum_{\substack{\ell_1+\cdots+\ell_k=j\\
                  \ell_i\ge2,\ 1\le i\le k}}
 D^kH_j(0)[v_{\ell_1},\ldots,v_{\ell_k}].
\ee
For the normalized coframe terms in \eqref{jli:full-expansion}, we
obtain the same formula from \eqref{appA:radial},
\eqref{appA:connection} and
\eqref{jli:chart-dilation}. At every step, $L_\ell$ acts
on polynomials of weight $\ell$. Weights add under matrix multiplication
and in the expansion of the inverse matrix at the identity.

We next compare the energies from Subsection \ref{jli:transport} in
two coordinate systems. Under the change of variables
$\xi=\Upsilon(y)$, the volume density and the matrix in
\eqref{eq:coordinate-energy} become
\be\label{jli:coordinate-density}
 \widetilde m(y)=m(\Upsilon(y))|\det D\Upsilon(y)|,\quad
 \widetilde{\mathsf A}(y)=|\det D\Upsilon(y)|
       (D\Upsilon(y))^{-1}\mathsf A(\Upsilon(y))
       (D\Upsilon(y))^{-\mathsf T}.
\ee
We compose the scalar potential and the weight $k$ with $\Upsilon$.
The same change of variables applies to the domain and to the
conormal boundary integral in
\eqref{jli:boundary-energy}.

On $B_R$, we assume that the first and second variations of the geometry,
the coordinates and the contact form have relative weights $d$ and
$2d$. On the unit annulus, we assume uniform estimates for all derivatives
used below, including one derivative with respect to the scale. We write $a$
for the variation from Lemma \ref{jli:transport-quadratic} and $b$
for the correction in the original coordinates. Transforming
$U+\eta(b-a)$ back to the original variables yields the expansion
\[
 U+\eta b+\eta^2c+O(\eta^3).
\]
For $\rho\ge1$, we assume
\[
 |Z_Ia|+|Z_Ib|\le C_I\rho^{d-2n-|I|_{\mathrm w}},\quad
 |Z_Ic|\le C_I\rho^{2d-2n-|I|_{\mathrm w}} .
\]
We write $[\cdot]_{\eta^2}$ for the term multiplying $\eta^2$ and set
\[
 \mathcal Q_R(b)=[E_\eta(U;B_R)]_{\eta^2}
 +\int_{B_R}\mathfrak f b\,\d\xi
 +\tfrac12\int_{B_R}
 \Big(|Zb|^2-4n(n+2)U^{2/n}b^2\Big)\,\d\xi .
\]
Here $\mathfrak f$ is the first variation of the equation at $U$ in
$B_R$. With $a,b,c$ fixed when differentiating in $R$, we have
\be\label{jli:boundary-estimate}
 \sum_{k=0}^1 \Big|(R\pa_R)^k
   \Big\{\widetilde{\mathcal Q}_R(b-a)-\mathcal Q_R(b)\Big\} \Big|
 \le CR^{2d-2n},\quad R\ge1.
\ee

To prove \eqref{jli:boundary-estimate}, we first work on the fixed
ball $B_R$ and integrate by parts. Using
$L_\Theta U=4n^2U^{p_*}$ in the term involving $c$, we obtain
\[
  [E_\eta(U+\eta b+\eta^2c;B_R)]_{\eta^2}-\mathcal Q_R(b)
 =\int_{\pa B_R}\Big(c\pa_{\nu,0}U
       +b\sum_{i,j=1}^{2n+1}\dot{\mathsf A}^{ij}
       (\pa_jU)\nu_i\Big)\,\d S,
\]
where $\nu=(\nu_i)_{i=1}^{2n+1}$ is the outward Euclidean unit normal
and the dot means $\pa_\eta|_{\eta=0}$. In the new coordinates, the
same identity applies with $c=0$ and $b$ replaced by $b-a$. Thus,
\eqref{jli:boundary-energy} and
\eqref{jli:coordinate-density} reduce the proof to estimates
for the boundary terms and for the change of the domain.

We rescale a neighborhood of $\pa B_R$ to the unit annulus. On this
annulus,
\[
 U\circ\delta_R=O_{C^k}(R^{-2n}),
\]
while the terms of orders $1$ and $2$ in the coordinate change are
$O_{C^k}(R^d)$ and $O_{C^k}(R^{2d})$, resp. Consequently, the
quadratic and nonlinear parts of the energy at order $\eta^2$ have sizes
\[
 O(R^{2d+Q-2-4n})=O(R^{2d-2n}),\quad
 O(R^{2d+Q-2n(p_*+1)})=O(R^{2d-2n-2}).
\]
For the first conormal integral, the divergence theorem and dilation give
\[
 \int_{\pa B_R}c\pa_{\nu,0}U\,\d S
 =R^{Q-2}\int_{\pa B_1}(c\circ\delta_R)
     \pa_{\nu,0}(U\circ\delta_R)\,\d S
 =O(R^{Q-2+2d-4n}).
\]
In the second integral, $b\circ\delta_R=O(R^{d-2n})$ and the first
variation of the rescaled matrix is $O(R^d)$, giving the same estimate.
Differentiating the domain twice contributes $O(R^{2d})$ through
two first variations or one second variation.
The estimates persist under $R\pa_R$ for fixed profiles and also with
the cutoff $\chi(\rho/R)$ in both energies, since
$R\pa_R\chi(\rho/R)=-(\rho/R)\chi'(\rho/R)$.
Since $Q-2=2n$, we obtain \eqref{jli:boundary-estimate}.
For $d<n$, the error tends to zero.
For $d=n$, the error is $O(1)$, so both expansions have the same
term in $\ln R$.

We now compute the first nonzero terms in the normalized coframe.
By \cite[Proposition 3.12]{JL1989}, for $N\ge4$, we have at $q$,
\[
 A=\operatorname{Ric}=0,\quad
 R_{\theta_q}=(R_{\theta_q})_{,\al}
 =(R_{\theta_q})_{,0}
 =\Delta_{\theta_q}R_{\theta_q}=0.
\]
Hence $\mathcal R_{q,r}=O_{C^m}(r^4)$, also after one scale derivative.
However, $(R_{\theta_q}\circ\Psi_q)_{(2)}$ need not vanish. At relative
weight two, the Chern tensor is the relevant term. Since $h=2I$,
\[
 \Sc_{\beta\bar\al\rho\bar\si}
 =2\Sc_\beta{}^\al{}_{\rho\bar\si}.
\]

\begin{lem}\label{jli:chern-leading}
For $n\ge2$, we assume
$A(q)=\operatorname{Ric}(q)=0$. We define
\be \label{jli:chern-polynomial}
 \mathcal C_q(z)
 =\sum_{\al,\beta,\rho,\si=1}^{n}
 \Sc_\beta{}^\al{}_{\rho\bar\si}(q)
 z^\beta z^\rho z^{\bar\al}z^{\bar\si}.
\ee
Then $\mathcal C_q$ is a real harmonic polynomial of bidegree
$(2,2)$. In the special coframe, the leading terms are
\begin{align}
 (\om_\beta{}^\al)_{(2)}
 &=\tfrac12\Sc_\beta{}^\al{}_{\rho\bar\si}(q)
      (z^\rho\d z^{\bar\si}-z^{\bar\si}\d z^\rho) ,
       \notag\\
 (\theta_q^\al)_{(3)}
 &=\tfrac16\Sc_\beta{}^\al{}_{\rho\bar\si}(q)z^\beta
      (z^\rho\d z^{\bar\si}-z^{\bar\si}\d z^\rho) ,
       \label{jli:chern-coframe}\\
 (\theta_q)_{(4)}
 &=\tfrac{\mathrm i}{12}
  (\pa\mathcal C_q-\bar\pa\mathcal C_q) .
       \label{jli:chern-contact}
\end{align}
Here $\pa$ and $\bar\pa$ denote the ordinary differentials with
respect to $z$ and $\bar z$. In particular,
\[
 \|\mathcal A_2(q)\|\asymp|\Sc(q)|,
\]
with constants uniform in the center and the initial unitary frame.
\end{lem}

\begin{proof}
By the curvature symmetries,
$\overline{\mathcal C_q}=\mathcal C_q$. Since every trace of the Chern
tensor vanishes, we also have
\[
 \Delta_{\CC^n}\mathcal C_q=0.
\]
We set $m=2$ in \eqref{appA:connection}. Using $A(q)=0$ and
\eqref{eq:chern-definition}, we obtain the formula for
$(\om_\beta{}^\al)_{(2)}$. Substituting this formula into
\eqref{appA:radial} with $m=3$ yields
\eqref{jli:chern-coframe}. Contracting with $\bar z^\al$ gives
\[
 \sum_{\al=1}^{n}\bar z^\al(\theta_q^\al)_{(3)}
 =\tfrac1{12}(\bar\pa\mathcal C_q-\pa\mathcal C_q) .
\]
A further use of \eqref{appA:radial}, now with $m=4$, proves
\eqref{jli:chern-contact}.

Conversely, we differentiate \eqref{jli:chern-coframe} twice. Then
\[
 \pa_\beta\pa_\rho
 \Big((\theta_q^\al)_{(3)}(\pa_{\bar\si})\Big)
 =\tfrac13\Sc_\beta{}^\al{}_{\rho\bar\si}(q).
\]
Thus $\mathcal A_2(q)$ and $\Sc(q)$ determine each other by linear maps.
By equivalence of norms in finite dimensions, we obtain the first
estimate in \eqref{jli:dictionary-two}.
\end{proof}

Using the real harmonic spaces from
Subsection \ref{subsec:normalization}, we write the polynomial spaces in
Lemma \ref{jld:module-identification} as
\be \label{jli:model-spaces}
\begin{gathered}
 \mathcal V_4=\mathcal H_{2,2}^{\R},\quad
 \mathcal V_5=\mathcal H_{3,2}^{\R}
                   \oplus |z|^2\mathcal H_{2,1}^{\R},\\
 \mathcal V_6=\mathcal H_{4,2}^{\R}
 \oplus |z|^2\mathcal H_{3,1}^{\R}
 \oplus |z|^4\mathcal H_{2,0}^{\R}
 \oplus\mathcal H_{3,3}^{\R}
 \oplus |z|^2\mathcal H_{2,2}^{\R}
 \oplus |z|^4\mathcal H_{1,1}^{\R}
 \oplus t\mathcal H_{2,2}^{\R}.
\end{gathered}
\ee
In $\mathcal V_6$, the quartic polynomial multiplying $t$ is independent
of the quartic polynomial in $\mathcal V_4$.

To compute the energy, we vary the CR structure with the contact
form fixed. In the notation of Lemma \ref{jld:module-identification},
the infinitesimal variation is
\be\label{jld:module-tangent}
 \phi_{\bar\al\bar\beta}
 =\tfrac12 Z_{\bar\al}Z_{\bar\beta}f.
\ee
For relative weights two, three and four, respectively, we choose
\[
 f=-\mathcal C/4,\quad
 f=-C_5/12+|z|^2H_1,\quad
 f\in\mathcal V_6,
\]
where
$\mathcal C\in\mathcal H_{2,2}^{\R}$,
$C_5\in\mathcal H_{3,2}^{\R}$ and
$H_1\in\mathcal H_{2,1}^{\R}$. At a general center,
we use \eqref{jld:quadratic-remainder} to estimate the error in
replacing $\mathcal A_4$ with $\Pi_4\mathcal A_4$. For the linearized
equation, we use \eqref{eq:first-variations} and
\eqref{jlt:reeb-variation}. We compute the corresponding change in
energy using \eqref{jli:quadratic-laws}.

\section{Energy calculations and analytic estimates}\label{app:B}
% Keep the numbered subsections in the text only.
\addtocontents{toc}{\protect\setcounter{tocdepth}{1}}
\hypersetup{bookmarksdepth=section}

\subsection{Spherical harmonics and the reduced energy}

We begin with the spectral formulas needed for
Proposition \ref{prop:kernel}. Here $F$ denotes the Cayley map from Section 1.
With $\d S$ denoting Euclidean surface measure on $\S^{2n+1}$, we have
\[
 \d V_{\theta_{\mathrm S}}=2\,\d S,\quad
 F^*\d S=2^{2n+1}U^{p_*+1}\,\d\xi .
\]
On $\S^{2n+1}$, we introduce the complex tangential fields and the two
spherical operators
\[
 \begin{gathered}
 Z_j^{\mathrm S}
 =\pa_{\zeta_j}
 -\bar\zeta_j\sum_{k=1}^{n+1}\zeta_k\pa_{\zeta_k},
 \quad 1\le j\le n+1,\\
 \mathcal D_{\mathrm S}
 =-\tfrac12\sum_{j=1}^{n+1}
 (Z_j^{\mathrm S}\overline{Z_j^{\mathrm S}}
 +\overline{Z_j^{\mathrm S}}Z_j^{\mathrm S}) +n^2/4,\quad
 B_{\mathrm S}=\mathcal D_{\mathrm S}-n(n+2)/4 .
 \end{gathered}
\]
We set $\varphi=U(\psi\circ F)$. Sphere inner products are taken in
$L^2(\S^{2n+1},\d S)$, while $\|Z\varphi\|_2$ is computed in
$L^2(\Hn,\d\xi)$. Conformal covariance
\cite[Appendix A, (A.1)--(A.3)]{FL2012}, together with the Euler
identities on
$\mathcal H_{j,k}(\S^{2n+1})$, yields
\be \label{eq:cayley-spectrum}
\begin{gathered}
 \mathcal L_U\varphi
 =16U^{p_*}(B_{\mathrm S}\psi)\circ F,\quad
 B_{\mathrm S}|_{\mathcal H_{j,k}(\S^{2n+1})}
 =jk+\tfrac n2(j+k-1),\\
 \mathcal D_{\mathrm S}|_{\mathcal H_{j,k}(\S^{2n+1})}
 =(j+n/2)(k+n/2),\quad
 \frac{jk+\tfrac n2(j+k-1)}
 {(j+n/2)(k+n/2)}
 =1-\frac{n(n+2)}
 {4(j+n/2)(k+n/2)},\\
 \|Z\varphi\|_2^2
 =2^{3-2n}\langle\psi,\mathcal D_{\mathrm S}\psi\rangle,\quad
 \mathcal B_n(\varphi,\varphi)
 =2^{3-2n}\langle\psi,B_{\mathrm S}\psi\rangle.
\end{gathered}
\ee
Finally, we decompose the homogeneous polynomials in $\zeta'$ into
harmonic parts. If $\mathcal H_{a,b}$ appears in
$\mathcal H_{j,k}(\S^{2n+1})|_{U(n)}$, then necessarily
$j\ge a$ and $k\ge b$. For the conjugate term, we interchange $a$ and
$b$.

We next calculate the energy for
$g_{H,\var}=2e^{\var M}$, where $M$ is defined in
\eqref{jld:contact-metric} and
$\phi_{\bar\al\bar\beta}=Z_{\bar\al}Z_{\bar\beta}f/2$. For the terms independent of the Reeb coordinate, we take
\[
 f=s^rH,\quad H=P+\bar P\ne0,\quad
 P\in\mathcal H_{p,q},\quad p,q,r\in\N _0,\quad p\ge q,
 \quad m=p+q+2r .
\]
As in Subsection \ref{jld:reduced-energy}, we set
\[
 A_{\H} =\int_{\S^{2n-1}}H(\om)^2\,\d\om.
\]
When $p>q$, we also set $H^\perp=\mathrm i(P-\bar P)$. For $p=q$, no
$H^\perp$ term is needed. By Lemma \ref{jld:module-identification},
the space of terms of relative weight four is the direct sum of the six spaces in
Table \ref{jlt:angular-table} and $t\mathcal H_{2,2}^{\R}$.

We first compute the variations and angular integrals for the six spaces
independent of $t$.

\begin{lem}\label{jlt:raw-variations}
For $m=4,5,6$, the first variation at fixed $\Theta$ has relative
weight $m-2$. With $f=s^rH$ as above, we have
\be \label{eq:first-variations}
 \begin{aligned}
 \mathfrak f_{m-2}(f)=\dot L U={}&-2((p+r)(p+r-1)+(q+r)(q+r-1)) 
                 |z|^{2r}H(U_{ss}-U_{tt})\\
 &+4(p-q)(p+q+2r-1)|z|^{2r}H^\perp U_{st}\\
 &-2r(n+p+q+r-1)(m-2)|z|^{2r-2}HU_s\\
 &+2r(n+p+q+r-1)(p-q)|z|^{2r-2}H^\perp U_t\\
 &-\frac{nr(r-1)(n+p+q+r-1)(n+p+q+r-2)}{n+1}
                                  |z|^{2r-4}HU .
 \end{aligned}
\ee
We omit terms that vanish for the chosen indices.

For the six triples in Table \ref{jlt:angular-table}, we take $R_2$
as in \eqref{jld:scalar-formula} and view
$z$ as the real vector
$x=(\operatorname{Re}z,\operatorname{Im}z)$. We write
$z=\sqrt{s}\,\om$ with $\om\in\S^{2n-1}$. For fixed $s$, we obtain
\be\label{eq:angular-integrals}
 \int_{\S^{2n-1}}R_2\,\d\om=A_{\H} \ga_R|z|^6,\quad
 \int_{\S^{2n-1}}M^2(x,x)\,\d\om=A_{\H} \ga_K|z|^{10}.
\ee
\begin{table}[H]
\centering
\normalfont
\caption{Values of $\ga_R$ and $\ga_K$ in \eqref{eq:angular-integrals} for $m=6$.}
\label{jlt:angular-table}
\smallskip
\renewcommand{\arraystretch}{1.2}
\begin{tabular}{@{}>{$}c<{$}>{$}c<{$}>{$}c<{$}@{}}
\toprule
 (p,q,r)&\ga_R&\ga_K\\
\midrule
 (4,2,0)&-28(n+3)(n+4)(n+5)&19(n+5)\\
 (3,3,0)&-24(n+3)(n+4)(n+5)&12(n+5)\\
 (3,1,1)&-2(n+3)(n+4)(11n+58)&14n+75\\
 (2,2,1)&-8(n+3)(n+4)(2n+11)&4(2n+11)\\
 (1,1,2)&-8(n+3)(n+4)(n+9)&4(n+9)\\
 (2,0,2)&-8(n+3)(n+4)(2n+13)&9n+65\\
\bottomrule
\end{tabular}
\end{table}

For $n\ge5$, we define
\be \label{jlt:sextic-integral}
 J_{n,6}=\int_0^\infty \int_\R
 s^{n+2}D^{-n}\,\d t\,\d s
 =\frac{\pi n(n+1)(n+2)}
 {4^{n-1}(n-1)(n-2)(n-3)(n-4)}.
\ee
For any triple in Table \ref{jlt:angular-table}, the quadratic term
$B_4(f)$ before correction satisfies
\be \label{jlt:rigid-raw}
 \frac{B_4(f)}{A_{\H} J_{n,6}}
 =\frac{(n+4)(n+3)}8\ga_K
  +\frac{n}{16(n+1)}\ga_R.
\ee
\end{lem}

\begin{proof}
\textbf{Step 1.} The first variation.

At $\var=0$, the derivative of $2g_{H,\var}^{-1}$ is $-M$. Hence the
first variation of the principal part applied to $U$ is
\[
 \sum_{i,j=1}^{2n}D_i(M_{ij}D_jU)
 =-8\operatorname{Re}\sum_{\al,\beta=1}^{n}Z_\beta
       (\phi_{\bar\al\bar\beta}\bar z^\al
        (U_s+\mathrm iU_t)) .
\]
We use the Euler identities for $s^rP$ and $s^r\bar P$, together with
\[
 \Delta_{\mathbb C^n}f
 =r(n+p+q+r-1)s^{r-1}H.
\]
Since $f$ is independent of $t$, we deduce from
\eqref{jls:compatible-extension} that
\[
 W^*=\tfrac12R(e^{\var M}),\quad
 \pa_\var R(e^{\var M})\big|_{\var=0}
 =-4\Delta_{\mathbb C^n}^2f.
\]
Adding this curvature variation to the principal-part variation yields
\eqref{eq:first-variations}.

We first pull the graph back by the flow of the horizontal field $Y$
computed for the graph in the proof of
Lemma \ref{jld:module-identification} and rescale the contact form
to agree with $\Theta$ to first order. After this change, the graph
and the compatible family in \eqref{jld:contact-metric} have the
same first variation \eqref{jld:module-tangent}. The
difference at second order has relative weight $2(m-2)$.
By Lemma \ref{jls:stationarity}, the quadratic energies agree for
$m-2<n$, and the terms in $\ln R$ agree for $m-2=n$.
By Lemma \ref{jld:energy-invariance}, both conclusions
also hold after correction.

\textbf{Step 2.} Angular averages.

To calculate $\ga_K$ and $\ga_R$ in
Table \ref{jlt:angular-table}, we write
\[
 \langle h\rangle
 =A_{\H} ^{-1}\int_{\S^{2n-1}}h(\om)\,\d\om.
\]
In complex coordinates, the matrix in \eqref{jld:contact-metric}
acts by $Mv=-2\phi\bar v$, where
$2\phi=(\pa_{\bar\al}\pa_{\bar\beta}f)_{\al,\beta=1}^n$. Therefore,
\[
 \ga_K=\langle |2\phi\bar z|^2\rangle,\quad
 \ga_R=-2(n+3)(n+4)\ga_K
 +2(n+3)\langle |2\phi|^2\rangle
 +\langle |2\bar\pa\phi|^2-|2\pa\phi|^2\rangle .
\]

For the first term in \eqref{jld:scalar-formula}, we integrate twice
by parts on $\R^{2n}$ with Gaussian weight
$e^{-|x|^2}\,\d x$. We use
\[
 \pa_i\pa_j e^{-|x|^2}
 =(4x_ix_j-2\delta_{ij})e^{-|x|^2},
 \quad
 \operatorname{tr}M^2=2|2\phi|^2.
\]
Using \eqref{jld:contact-metric}, we reduce the remaining
contractions to
$|2\bar\pa\phi|^2-|2\pa\phi|^2$.

For $a,b,r,k\in\N_0$, we set
\[
 I_{a,b}(r,k)=
 \frac{\displaystyle\int_{\S^{2n-1}}
  \big\langle\pa^a\bar\pa^b(s^rP),\pa^a\bar\pa^b(s^kP)\big\rangle\,\d\om}
 {\displaystyle\int_{\S^{2n-1}}|P(\om)|^2\,\d\om}.
\]
Here the Hermitian inner product sums over all ordered index lists in
$\{1,\ldots,n\}^{a+b}$. We differentiate before restricting to the
sphere. Since $s=1$ there, $I_{0,0}(r,k)=1$.
Integration by parts with the Gaussian weight yields
\[
 I_{a+1,b}(r,k)
 =(n+p+q+r+k-a-b-1) (p+k-a)I_{a,b}(r,k)-k(n+p+q+k-1)I_{a,b}(r,k-1).
\]
For $I_{a,b+1}(r,k)$, we replace $p+k-a$ by $q+k-b$. When $k=0$, we omit
the last term.

Euler's identity shows that the contribution of $P$ to $\ga_K$ is
$(q+r-1)^2I_{0,1}(r,r)$. To compute the squared norms of $2\phi$,
$2\bar\pa\phi$ and $2\pa\phi$, we evaluate
$I_{0,2}$, $I_{0,3}$ and $I_{1,2}$, respectively, at $(r,r)$.
For $p>q$, rotation invariance reduces the calculation to averaging the
values for $(p,q)$ and $(q,p)$. For $p=q$, we take $P=H/2$. Substitution yields the entries of
Table \ref{jlt:angular-table}.

\textbf{Step 3.} Radial integration.

Since $M^2J_0=J_0M^2$, we have
\[
 M^2(J_0x,J_0x)=M^2(x,x),\quad
 M^2(x,J_0x)=0.
\]
Evaluating the radial integral in terms of beta functions, we obtain
\[
 \int_0^\infty \int_{\R}s^{n+4}D^{-n-1}\,\d t\,\d s
 =\frac{(n+3)(n+4)}{4n^2}J_{n,6}.
\]
We obtain \eqref{jlt:sextic-integral} in the same way. Finally,
integrating \eqref{jld:raw-density} with
$U_s^2+U_t^2=n^2D^{-n-1}$ and
$\d z=\tfrac12s^{n-1}\d s\,\d\om$ yields
\eqref{jlt:rigid-raw}.
\end{proof}

For $n\ge5$, applying \eqref{jld:beta-integral} to the quantity
$T_n$ introduced in Subsection \ref{jld:reduced-energy} yields
\be \label{jls:radial-normalization}
 T_n=\frac{(n+3)(n+4)(2n+1)}{8(n+1)}J_{n,6}>0.
\ee

We next consider the potential $f=tH$, with
$H=2\operatorname{Re}(z_1^2\bar z_2^2)$. In the frame
\[
 (e_1,\ldots,e_{2n+1})=(D_1,\ldots,D_{2n},T),
\]
the metric takes the form
\[
 g=g_\var=\operatorname{diag}(2e^{\var M},1).
\]
We write $[e_a,e_b]=c_{ab}^ke_k$ and
$\nabla^g_{e_a}e_b=\Ga^k_{ab}e_k$. Here and in
\eqref{jld:scalar-curvature}, repeated indices range from $1$ to $2n+1$.
Because the volume form is fixed and each $e_a$ has zero divergence,
\be \label{jld:scalar-curvature}
 R_g=g^{bc}(e_a\Ga^a_{bc}
    -\Ga^m_{ac}\Ga^a_{bm}-c_{ab}^m\Ga^a_{mc}) .
\ee

To isolate the terms involving the Reeb direction, we write $h=g_{\H} $ and
$K_{ab}=\Ga^{2n+1}_{ab}$ for $1\le a,b\le2n$. Koszul's formula yields
\[
 K_{ab}=\tfrac12(c_{ab}^{2n+1}-\pa_t h_{ab}),\quad
 \Ga^d_{a,2n+1}=\Ga^d_{2n+1,a}
 =-\sum_{b=1}^{2n}h^{db}K_{ab},
 \quad 1\le d\le2n.
\]
Since $\det h=2^{2n}$ and
$|\d\Theta|_h^2=8n$ when ordered pairs are summed, the terms with a
vertical index in \eqref{jld:scalar-curvature} equal
\[
 -2n-\tfrac14\operatorname{tr}((h^{-1}\pa_t h)^2) .
\]
By \eqref{jls:compatible-extension}, the vertical terms cancel through
second order. We set $M_t=\pa_tM$ and write $[\cdot]_{\var^2}$ for the
term multiplying $\var^2$. Summing over the horizontal indices
$i,j,k,\ell$ from $1$ to $2n$, we obtain
\[
 [W^*]_{\var^2}
 =[R_g]_{\var^2}+\tfrac14\operatorname{tr}(M_t^2)
 =-\tfrac14D_iD_j(M^2)_{ij}
 +\tfrac18(2(D_\ell M_{ik})(D_kM_{i\ell})-|ZM|^2) .
\]
To obtain the last identity, we expand
$h=2I+2\var M+\var^2M^2+O(\var^3)$ as in
\eqref{jld:scalar-formula}, without commuting the fields $D_i$.

For $f=tH$, the matrix $\phi$ is given by
\[
 2\phi_{\bar\al\bar\beta}
 =t\pa_{\bar\al}\pa_{\bar\beta}H
 -\mathrm i(z^\al\pa_{\bar\beta}H
                 +z^\beta\pa_{\bar\al}H) ,
 \quad 1\le\al,\beta\le n.
\]
We set
\[
 x=|z_1|^2,\quad y=|z_2|^2,\quad
 \zeta=(\operatorname{Re}z,\operatorname{Im}z),
\]
and write $z_\al=|z_\al|e^{\mathrm i\theta_\al}$. After differentiating,
we average over $[0,2\pi)^n$ with normalized measure
$(2\pi)^{-n}\d\theta_1\cdots\d\theta_n$. Denoting this angular average
by an overline, we obtain
\be \label{jlt:reeb-contractions}
 \begin{aligned}
 \overline{\zeta^{\mathsf T}M^2\zeta}
 &=\overline{(J_0\zeta)^{\mathsf T}M^2J_0\zeta}
   =4xy(x+y)(|z|^4+t^2)+24x^2y^2|z|^2,\\
 \overline{\zeta^{\mathsf T}M^2J_0\zeta}&=0,\\
 \overline{[R_g]_{\var^2}
 +\tfrac14\operatorname{tr}(M_t^2)}
 &=-8(x+y)t^2-8|z|^2(x^2+y^2+4xy)\\
 &\quad-4(n^2+9n+22)xy(x+y).
 \end{aligned}
\ee

For fixed $s$ and $t$, we set $z=\sqrt{s}\,\om$ with
$\om\in\S^{2n-1}$. Applying \eqref{eq:sphere-integral} to
\eqref{jlt:reeb-contractions}, we find
\[
 \frac1{A_{\H} }\int_{\S^{2n-1}}
 \begin{pmatrix}
  \zeta^{\mathsf T}M^2\zeta\\
  {[W^*]_{\var^2}}
 \end{pmatrix}\d\om
 =
 \begin{pmatrix}
 2(n+3)s^3(s^2+t^2)+12s^5\\
 -2(n+3)((n+1)(n+2)st^2
 +(n^2+13n+30)s^3) 
 \end{pmatrix}.
\]
For $n\ge5$, we integrate
\[
 \tfrac14M^2(ZU,ZU)
 +\frac{n}{4(n+1)}[W^*]_{\var^2}U^2
\]
over $\Hn$ with respect to $\d\xi$. Combining the angular formulas above
with \eqref{jld:beta-integral}, we obtain
\be \label{jlt:reeb-raw}
 \frac{B_4(tH)}{A_{\H} J_{n,6}}
 =\frac{(n+3)(n^2+23n+36)}{4(n+1)}.
\ee
By $U(n)$-invariance and irreducibility, \eqref{jlt:reeb-raw}
holds for all $0\ne H\in\mathcal H_{2,2}^{\R}$.

For any such $H$, the first variation of the equation at $U$ is
\be \label{jlt:reeb-variation}
 \mathfrak f_4(tH)
 =H\big\{-8(n+2)U_t
                  -8t(U_{ss}-U_{tt})-32|z|^2U_{st}\big\}.
\ee
To verify the formula, we first use Euler's identity in the $\bar z$ variables
\[
 \sum_{\al=1}^{n}\phi_{\bar\al\bar\beta}\bar z^\al
   =\tfrac12(t-\mathrm i s)\pa_{\bar\beta}H
     -\mathrm i z^\beta H,\quad 1\le\beta\le n.
\]
We multiply by $U_s+\mathrm iU_t$ and apply
$-8\operatorname{Re}\sum_{\beta=1}^nZ_\beta$. Since $H$ is harmonic of
bidegree $(2,2)$,
\[
 \operatorname{Re}\sum_{\al,\beta=1}^{n}
 Z_\al Z_\beta\phi_{\bar\al\bar\beta}=0.
\]
Thus the first variation of $W^*$ vanishes, so
\eqref{jlt:reeb-variation} follows from the principal part alone.

We now combine \eqref{jlt:rigid-raw} and
\eqref{jlt:reeb-raw} to determine the sign of the reduced energy
on the seven relative-weight-four spaces.

\begin{prop}\label{jls:sextic-signs}
For $n\ge5$, we assume that $f$ belongs to one of the seven spaces in
Table \ref{tab:reduced-constants}. We write $f=s^rH$ in the first six
rows and $f=tH$ in the last, where $H\ne0$. Both at fixed $\Theta$ and
in Jerison--Lee coordinates, we have
\be\label{eq:sextic-energy}
 A_4(f)\le-C_f(n)A_{\H} T_n<0.
\ee
\begin{table}[H]
\centering
\normalfont
\caption{Constants in \eqref{eq:sextic-energy} and the number $d$
of functions used in the proof for each fixed $H$.}
\label{tab:reduced-constants}
\smallskip
\renewcommand{\arraystretch}{1.25}
\begin{tabular}{@{}>{$}c<{$}>{$}c<{$}>{$}c<{$}@{}}
\toprule
\text{Space containing }f & d & C_f(n)\\
\midrule
\mathcal H_{4,2}^{\R }
 & 3 & \dfrac{24n(n+5)(3n+1)}{(2n+1)(15n+8)}\\\addlinespace[3pt]
\mathcal H_{3,3}^{\R }
 & 2 & \dfrac{12n(n+5)(3n+1)}{(2n+1)(5n+3)}\\\addlinespace[3pt]
|z|^2\mathcal H_{3,1}^{\R }
 & 6 & \dfrac{3n(5n-2)}{(2n+1)(5n+7)}\\\addlinespace[3pt]
|z|^2\mathcal H_{2,2}^{\R }
 & 4 & \dfrac{4n(5n^3+40n^2+13n-4)}
 {(2n+1)(15n^2+25n-4)}\\\addlinespace[3pt]
|z|^4\mathcal H_{1,1}^{\R }
 & 6 & \dfrac{16n(n-1)}
 {(2n+1)(n+4)(3n+5)}\\\addlinespace[3pt]
|z|^4\mathcal H_{2,0}^{\R }
 & 10 & \dfrac{8n^2(n-1)^2}
 {(2n+1)(n+4)(3n^3+5n^2-n-4)}\\\addlinespace[3pt]
t\mathcal H_{2,2}^{\R }
 & 2 & \dfrac{6n^2(5n-2)}
 {(2n+1)(n+4)(5n-1)}\\
\bottomrule
\end{tabular}
\end{table}
Moreover, with respect to the reduced form, the terms in
$t\mathcal H_{2,2}^{\R}$ are orthogonal to the terms in
$\mathcal H_{2,2}^{\R}$ and $|z|^2\mathcal H_{2,2}^{\R}$.
\end{prop}

\begin{proof}
By \eqref{jld:angular-coercivity}, $\mathcal B_n$ is positive definite
on the subspace of $\mathcal E$ corresponding to each row of Table \ref{tab:reduced-constants}.
Since $n>4$ and
$\mathfrak f_4(f)=O(\rho^{2-2n})$ at infinity, we have
$\mathfrak f_4(f)\in\mathcal E^*$.

We choose $V$ in \eqref{jld:angular-trial} separately for each row.
For $m=6$ in \eqref{eq:first-variations}, we take linear combinations of
\[
 Hs^at^{2b}D^{-n/2-1}\quad(a+2b\le r+1),\quad
 H^\perp s^at^{2b+1}D^{-n/2-1}\quad(a+2b+1\le r+1),
\]
where $a,b\in\N _0$. When $p=q$, we omit the second family.
For $f=tH$ in \eqref{jlt:reeb-variation}, we use
$HtD^{-n/2-1}$ and $HstD^{-n/2-1}$.

For fixed $H$, we denote the functions in each case by $e_1,\ldots,e_d$,
where $d$ is listed in Table \ref{tab:reduced-constants}.
For $1\le j\le d$, we have
\[
 \int_{\Hn\setminus B_R}|Ze_j|^2\,\d\xi=O(R^{8-2n}).
\]
To choose $V$ in the span of $e_1,\ldots,e_d$, we set
\[
 \mathbf M_{ij}
 =\frac{\mathcal B_n(e_i,e_j)}{A_{\H} J_{n,6}},\quad
 \mathbf q_i
 =\frac{\int_{\Hn}e_i\,\mathfrak f_4(f)\,\d\xi}{A_{\H} J_{n,6}},
 \quad 1\le i,j\le d.
\]
By \eqref{jld:angular-coercivity}, $\mathbf M$ is positive definite.
For $V$ in the span of $e_1,\ldots,e_d$, completing the square in
\eqref{jld:angular-trial} yields
\[
 \frac{2\langle\mathfrak f_4(f),V\rangle-\mathcal B_n(V,V)}
      {A_{\H}J_{n,6}}
 \le\mathbf q^{\mathsf T}\mathbf M^{-1}\mathbf q,
 \quad\text{with equality for }
 V=\sum_{j=1}^d(\mathbf M^{-1}\mathbf q)_j e_j.
\]

To calculate the entries of $\mathbf M$ and $\mathbf q$, we use
\eqref{jld:radial-jacobi} with radial measure
$\tfrac12s^{n+p+q-1}\,\d s\,\d t$ on
$(0,\infty)\times\R$. For the Reeb terms, we take $p=q=2$.
We write each term with denominator $D^{n+3}$ and apply
\eqref{jld:beta-integral}. For $a\in\mathbb Z$ and
$b\in\N _0$ with all beta arguments positive, we find
\be\label{eq:matrix-integral}
 \frac1{J_{n,6}}\int_0^\infty \int_{\R}
 \frac{s^{n+2+a}t^{2b}}{D^{n+3}}\,\d t\,\d s
 =\frac{\operatorname B(b+\tfrac12,n+\tfrac52-b)
          \operatorname B(n+3+a,n+2-2b-a)}{J_{n,6}}.
\ee
For example, when $f=tH$, we obtain from
\eqref{eq:matrix-integral}
\[
 \mathbf M^{-1}\mathbf q
 =-\frac{n}{5n-1}(2n-1,2(4n-1))^{\mathsf T}.
\]
Using \eqref{jlt:rigid-raw} for the six spaces independent of $t$ and
\eqref{jlt:reeb-raw} for the Reeb term, we find
\[
 \frac{B_4(f)}{A_{\H} J_{n,6}}
 -\frac12\mathbf q^{\mathsf T}\mathbf M^{-1}\mathbf q
 =-\frac{(n+3)(n+4)(2n+1)}{8(n+1)}C_f(n).
\]
Every value $C_f(n)$ in Table \ref{tab:reduced-constants} is positive for $n\ge5$.
Combining \eqref{jls:radial-normalization} with
Lemma \ref{jld:energy-invariance} proves
\eqref{eq:sextic-energy} both for the fixed contact form and
in Jerison--Lee coordinates. Reflection symmetry, as described after
\eqref{jls:even-copies}, implies both orthogonality statements.
\end{proof}

At weight $j=n$, we use the same functions with the cutoff $\chi_R$
to estimate the term in $\ln R$.

\begin{prop}\label{prop:logs}
For $n=3,4$ and $R\ge1$, the energy defined in \eqref{eq:cut-value} satisfies
\[
 A_n(R;\lam_n)\le(-c\ln R+C)\|\lam_n\|^2,\quad c>0 .
\]
\end{prop}

\begin{proof}
\textbf{Step 1.} We determine the term in $\ln R$.

For $j=3,4$, we fix $H\ne0$ in each angular space and integrate over
$\S^{2n-1}$. We divide by $A_{\H}=\int_{\S^{2n-1}}H(\om)^2\,\d\om$,
also when $f=-H/12$.
In the resulting radial integrals, we replace $n$ by a real parameter $N>j$
and divide by $I_N$ for $j=3$ or by $J_{N,6}$ for $j=4$.

By \eqref{jld:beta-integral}, the arguments of the beta functions
differ from those in the normalizing integral by integers.
Using the recurrence for the gamma function, we can therefore write
each ratio as a rational function of $N$. Since the identities hold
for all integers $n>j$, they also hold for real $N$ close to $j$ from above.

We write
\[
 s+\mathrm i t=\rho^2e^{\mathrm i\vartheta},\quad
 \rho>0,\quad \vartheta\in[-\pi/2,\pi/2].
\]
Since $D=\rho^4+2\rho^2\cos\vartheta+1$, integration in $\vartheta$
leads to the following comparison for $\rho\ge1$,
 \begin{align*}
 \int_1^\infty \rho^{-1-2(N-j)}
      (b(N)+O(\rho^{-2})) \,\d\rho
 &=\frac{b(N)}{2(N-j)}+O(1) &&\text{ if }\, N>j,\\
 \int_1^R \rho^{-1}(b(j)+O(\rho^{-2})) \,\d\rho
 &=b(j)\ln R+O(1) &&\text{ if }\,N=j.
 \end{align*}
By uniform integrability in $\vartheta$, the error stays bounded
as $N\downarrow j$. Integration over $B_1$ also contributes $O(1)$.
Rescaling $B_{2R}\setminus B_R$ shows that all terms involving
$\chi_R$ or its derivatives on this annulus are $O(1)$.

\textbf{Step 2.} We pass to the limit in the linear systems.

For $j=3$, we can set $N=3$ directly in \eqref{jld:harmonic-trial}
and \eqref{jld:trace-function}.
For $j=4$, we divide the pairings by $A_{\H}$ alone.
We order the functions $e_1,\ldots,e_d$ by decreasing degree of
the numerator in $(s,t)$, beginning with degree $r+1$ for $f=s^rH$
and with $st$ for $f=tH$. Only the equations for the highest degree
are multiplied by $2(N-4)$.

At $N=4$, the upper-right entries vanish because lowering the degree
by one improves the decay by two powers of $\rho$. The upper-left
submatrix is the Gram matrix of the horizontal gradients of the
leading homogeneous functions in
\[
 L^2(\{\xi\in\H^4:1<\rho(\xi)<e\},A_{\H} ^{-1}\d\xi) .
\]
We consider a linear combination $v$ of the leading functions with $Zv=0$.
On the annulus,
\[
 Tv=-\frac14[X_1,Y_1]v=0,\quad
 \pa_{x_\al}v=X_\al v-2y_\al Tv=0,\quad
 \pa_{y_\al}v=Y_\al v+2x_\al Tv=0,\quad 1\le\al\le4.
\]
Thus $v$ is constant. Since $\D v=-4v$ by homogeneity, $v=0$.
Linear independence now implies that the Gram matrix is positive definite.

All remaining rows converge without rescaling. By
\eqref{jld:angular-coercivity}, the lower-right submatrix is also
positive definite. Hence the limiting system is invertible at $N=4$,
and the maximizing vectors have finite limits.

\textbf{Step 3.} The logarithmic estimate.

We use $V$ from Step 2. Since $\chi_R$ is radial,
$\chi_RV$ has the same angular type as $V$, so $\chi_RV\in\mathcal K^\perp$.
We apply \eqref{jld:angular-trial} to $\chi_R\mathfrak f_j$ and $\chi_RV$,
using the limits
\[
 \lim_{N\downarrow3}2(N-3)(I_N,J_{N,5})
   =(3\pi/4,7\pi/128),\quad
 \lim_{N\downarrow4}2(N-4)T_N=63\pi/8 .
\]
Therefore, \eqref{jld:harmonic-estimate},
Proposition \ref{jld:trace-negative} and
\eqref{eq:sextic-energy} yield
\[
 \frac{A_j(R;f)}{A_{\H} }\le O(1)-
\Bigg\{\begin{aligned}
 & (595\pi/2048)\ln R
 &&\text{ if }\, j=3,\ f=-H/12,\ H\in\mathcal H_{3,2}^{\R},\\
 & (1485\pi/896)\ln R
 &&\text{ if }\, j=3,\ f=sH,\ H\in\mathcal H_{2,1}^{\R},\\
 & (63\pi/8)C_f(4)\ln R
 &&\text{ if }\, j=4.
 \end{aligned}\Big.
\]
Unitary invariance extends these estimates from the chosen
representatives to the full angular spaces. By the reflection symmetry
described after \eqref{jls:even-copies}, the two equivalent
relative-weight-four spaces are orthogonal in the logarithmic term.
By Lemmas \ref{jld:energy-invariance} and
\ref{jld:module-identification}, the same estimate holds in
Jerison--Lee coordinates.
\end{proof}

\subsection{Local estimates near a blow-up point}

For the argument in Section \ref{sec:3}, we first determine the
singular part of the limiting harmonic function and then compute its
Pohozaev integral. In the flat chart, harmonicity refers to $\Delta_{\H}$.

\begin{lem}
\label{lem:flat-bocher}
We assume that $h$ is smooth and harmonic on $B_{r_0}\setminus\{0\}$ and that
\[
 0\le h\le C\Ga.
\]
Then
\[
 h=a\Ga+H
\]
for some $a\ge0$ and some smooth function $H$ that is harmonic on
$B_{r_0}$. In the distributional sense on $B_{r_0}$,
\[
 -\Delta_{\H}h=a\delta_0.
\]
\end{lem}

\begin{proof}
Since $\Ga=c_Q\rho^{-2n}$ and balls of radius $r$ have volume
$O(r^Q)$ with $Q=2n+2$, the assumption $h\le C\Ga$ implies
\[
 \int_{B_r}h\,\d\xi=O(r^2).
\]
Thus $h\in L^1_{\mathrm{loc}}(B_{r_0})$. By harmonicity on
$B_{r_0}\setminus\{0\}$, the distribution $-\Delta_{\H}h$ is supported at
$\{0\}$.

We take $\varphi\in C_c^\infty(B_{r_0})$ with $\varphi(0)=0$. For
$r\in(0,r_0/2)$, we choose a cutoff $\chi_r$ that equals one on $B_r$,
vanishes on $\Hn\setminus B_{2r}$, and satisfies
\[
 |Z\chi_r|\le Cr^{-1},\quad
 |\Delta_{\H}\chi_r|\le Cr^{-2}.
\]
Since $|\varphi|\le Cr$ on $B_{2r}$, integration by parts gives
\[
 |\langle-\Delta_{\H}h,\varphi\rangle|
  =\Big|\int_{B_{2r}}h\Delta_{\H}(\chi_r\varphi)\,\d\xi\Big|
  \le Cr^{-1}\int_{B_{2r}}h\,\d\xi
  =O(r).
\]
Letting $r\downarrow0$ shows that $-\Delta_{\H}h$ annihilates every
test function vanishing at the origin. Hence
\[
 -\Delta_{\H}h=a\delta_0
\]
for some constant $a$. Since $-\Delta_{\H}\Ga=\delta_0$,
hypoelliptic regularity shows that $H=h-a\Ga$ extends smoothly and
harmonically across the origin. Finally, $h\ge0$ and
$\Ga\to+\infty$ as $\rho\to0$, so $a\ge0$.
\end{proof}

Of the terms involving the smooth part, only $H(0)$ contributes
to the limit of the Pohozaev integral.

\begin{lem}
\label{lem:mass-flux}
For $h$ smooth near $\pa B_r$, we define
\[
 P_0(r,h)=\int_{\pa B_r}
 \Big[(nh+\D h)\pa_{\nu,0}h
       -\frac12|Zh|^2\langle\D,\nu\rangle\Big]
 \,\d S.
\]
If $h=a\Ga+H$ near the origin, where $a\ge0$ and $H$ is smooth and
harmonic across the origin, then
\[
 \lim_{r\downarrow0}P_0(r,h)=-naH(0).
\]
In particular, the limit is negative when $a>0$ and $H(0)>0$.
\end{lem}

\begin{proof}
On $\pa B_r$, we have
\[
 \pa_{\nu,0}\Ga=\Ga'(r)\frac{|Z\rho|^2}{|\nabla\rho|},
 \quad
 \langle\mathcal D,\nu\rangle=\frac{r}{|\nabla\rho|},
\]
where $\nabla$ denotes the Euclidean gradient. Since
$\mathcal D\Ga=-2n\Ga$, the terms containing only $a\Ga$ cancel
pointwise.

We write
\[
 H=H(0)+(H-H(0)).
\]
From the constant part of $H$ we obtain
\[
 naH(0)\int_{\pa B_r}\pa_{\nu,0}\Ga\,\d S
 =-naH(0),
\]
because $-\Delta_{\H}\Ga=\delta_0$. All terms containing
$H-H(0)$ are $O(r)$ after integration. Indeed,
\[
 H-H(0)=O(\rho),\quad \mathcal DH=O(\rho),\quad ZH=O(1).
\]
Finally, the coarea formula shows that
$\d S/|\nabla\rho|$ scales like $r^{Q-1}$ on $\pa B_r$.
Therefore,
\[
 P_0(r,h)=-naH(0)+O(r),
\]
which proves the result.
\end{proof}

In the rescaled charts from Proposition \ref{prop:moving-gauges},
we next establish uniform volume and distance estimates for Carnot--Carath\'eodory balls.

\begin{prop}\label{prop:step-two}
We fix $n\ge2$, an integer $k\ge3$, and $R>0$. The center $q$ varies in the
compact parameter sets in Proposition \ref{prop:moving-gauges}.
We choose $s_0>0$ sufficiently small. For $s\in(0,s_0]$, we assume that
$\Psi_q\circ\delta_s$ is defined on $B_{4R}$. With the coframe
\eqref{jli:scaled-coframe}, the fields $\mathcal X_{a,q,s}$ in
\eqref{jli:scaled-operator} and the density $m_{q,s}$ satisfy
\be \label{eq:step-two}
 \sum_{a=1}^{2n}\|\mathcal X_{a,q,s}-D_a\|_{C^k(B_{2R})}
 +\|m_{q,s}-1\|_{C^k(B_{2R})}\le Cs^2,
\ee
where the norms are taken for the coordinate components. In particular,
$m_{q,s}^{-1}$ has a uniform $C^k$ estimate. Moreover,
\be \label{eq:contact-determinant}
 c\le\left|\det\Big(\mathcal X_{1,q,s},\ldots,\mathcal X_{2n,q,s},
 [\mathcal X_{1,q,s},\mathcal X_{n+1,q,s}]\Big)\right|\le C
 \quad\text{ on }\, B_{2R}.
\ee
Rescaling at the same center first by $r$ and then by $\lam$ yields the
same fields, coframes, and normalized density as a single rescaling by
$s=r\lam$. Whenever both charts are defined and $r\lam\le s_0$, the
right-hand side of \eqref{eq:step-two} can be replaced by
$Cr^2\lam^2$.

We write $d_{q,s}$ for the Carnot--Carath\'eodory distance in $B_{2R}$. For any compact set
$E\Subset B_R$, there exist uniform constants $r_E,c_E,C_E>0$ such that
\be \label{eq:contact-volume}
 c_Er^Q\le\int_{B_{d_{q,s}}(\xi,r)}m_{q,s}(\eta)\,\d\eta\le C_Er^Q,
 \quad \xi\in E,\quad r\in(0,r_E),
\ee
where $Q=2n+2$. In particular, the corresponding balls satisfy a uniform
doubling estimate, and the distances $d_{q,s}$ induce the Euclidean topology
uniformly in $q$ and $s$. If $E$ is connected, then
$\operatorname{diam}_{d_{q,s}}E\le C_E$.
\end{prop}

\begin{proof}
We apply Propositions \ref{prop:coframe-estimates} and
\ref{prop:moving-gauges} with at least $2k+2$ weighted
derivatives. Using the vanishing of the first correction terms,
\[
 \theta_{(3)}=0,\quad (\theta^\al)_{(2)}=0,
\]
we obtain \eqref{eq:step-two}. Since
$\delta_r\circ\delta_\lam=\delta_{r\lam}$, the same argument applies
after applying both dilations. We combine
\eqref{eq:step-two} with $[D_1,D_{n+1}]=-4T$ to prove
\eqref{eq:contact-determinant}.

For the upper estimate in \eqref{eq:contact-volume}, we consider a horizontal curve $\ga$
of length at most $r$ from $\xi_0=(x_0,t_0)$ to
$(x,t)$, with $x\in\mathbb R^{2n}$. We write $\d t=h_{q,s}\cdot\d x$
on the horizontal distribution. The uniform $C^1$ estimates give
\[
 |x-x_0|\le\int_\ga|\d x|\le Cr,\quad
 \sup_\ga|h_{q,s}-h_{q,s}(\xi_0)|\le Cr.
\]
Hence
\[
 |t-t_0-h_{q,s}(\xi_0)\cdot(x-x_0)|
 =\Big|\int_\ga(h_{q,s}-h_{q,s}(\xi_0)) \cdot\d x\Big|
 \le Cr^2.
\]
Since $m_{q,s}\le C$, the ball has volume at most $Cr^{2n+2}$.

For the lower estimate, we first follow the horizontal flows for times
$u\in\mathbb R^{2n}$. We then use a four-segment commutator loop in
$\mathcal X_{1,q,s}$ and $\mathcal X_{n+1,q,s}$, with side length
$\sqrt{|v|}$ and orientation chosen according to the sign of $v$.
If the four segments start at $\xi$ and end at $\eta$, then
\[
 \eta-\xi
 =v[\mathcal X_{1,q,s},\mathcal X_{n+1,q,s}](\xi)+O(|v|^{3/2}).
\]
The derivative of the error with respect to $v$ is $O(|v|^{1/2})$.
By \eqref{eq:contact-determinant} and the uniform inverse
function theorem, the map from $(u,v)$ to the final point is injective on
\[
 |u|\le cr,\quad |v|\le cr^2
\]
and its Jacobian is at least $c'>0$. For small $c$, the total length
of the flow segments is at most $C(|u|+\sqrt{|v|})<r$.
Integrating over the parameter box
therefore proves the lower estimate in \eqref{eq:contact-volume}.

For nearby $\xi,\eta\in E$, the uniform Lipschitz estimate for the
inverse map gives $|u|+|v|\le C|\xi-\eta|$ for the curve joining
$\xi$ to $\eta$. Since the horizontal fields are uniformly bounded,
\[
 C^{-1}|\xi-\eta|\le d_{q,s}(\xi,\eta)
 \le C(|u|+\sqrt{|v|})\le C|\xi-\eta|^{1/2}.
\]
We choose finitely many sufficiently small Euclidean balls centered in
$E$ whose union contains $E$. If $E$ is connected, a chain of
intersecting balls and the triangle inequality yield
$\operatorname{diam}_{d_{q,s}}E\le C_E$.
\end{proof}

With a small change of contact coordinates, we reduce the local Poincaré
and Sobolev estimates to the corresponding inequalities on $\Hn$.

\begin{prop}\label{prop:contact-reduction}
For fixed bounded Heisenberg chart domains $U_0\Subset U_1\Subset U_2$,
we assume that the smooth contact forms $\theta_i$ and horizontal frames
$(X_{a,i})_{a=1}^{2n}$ satisfy
\[
 \|\theta_i-\Theta\|_{C^{m+1}(U_2)}
 +\sum_{a=1}^{2n}\|X_{a,i}-D_a\|_{C^m(U_2)}\le\var
\]
for a sufficiently large fixed integer $m$. We write
$\d\nu_i=m_i\,\d\xi$, where $m_i$ and $m_i^{-1}$ are uniformly bounded.
For $\var$ sufficiently small, depending only on $U_0,U_1,U_2,n,m$,
there exist embeddings
$\Phi_i:U_1\to U_2$ with $U_0\Subset\Phi_i(U_1)$ and real functions
$f_i$ such that
\be \label{eq:uniform-darboux}
 \Phi_i^*\theta_i=e^{f_i}\Theta,\quad
 \|\Phi_i-\mathrm{id}\|_{C^m(U_1)}
 +\|f_i\|_{C^{m-1}(U_1)}\le C\var.
\ee
On $U_1$,
\begin{gather*}
 \Phi_i^*X_{a,i}
   =\sum_{b=1}^{2n}A_{ab,i}D_b
 \quad (a=1,\ldots,2n),\quad
 \|A_i-I\|_{C^{m-1}(U_1)}\le C\var,\\
 \Phi_i^*\d\nu_i=w_i\,\d\xi,\quad c\le w_i\le C.
\end{gather*}
In particular, $A_i^{-1}$ is uniformly bounded. By
\eqref{eq:step-two}, the rescaled charts from
Proposition \ref{prop:step-two} satisfy these assumptions.

We write $X_i=(X_{a,i})_{a=1}^{2n}$ and
$|X_i u|^2=\sum_{a=1}^{2n}|X_{a,i}u|^2$. Here $d_i$ denotes the Carnot--Carath\'eodory
distance generated by $X_i$ in $U_2$, and $B_{d_i}(x,r)$ is the
corresponding ball. For any $K\Subset U_0$, there exist uniform constants
$r_*>0$, $\Lam\ge1$, and $C>0$ such that, for $x\in K$ and
$r\in(0,r_*)$,
\be \label{eq:weak-poincare}
 \int_{B_{d_i}(x,r)}|u-u_{B_{d_i}(x,r)}|^2\,\d \nu_i
 \le Cr^2\int_{B_{d_i}(x,\Lam r)}|X_i u|^2\,\d \nu_i,
\ee
whenever $u$ is smooth near
$B_{d_i}(x,\Lam r)\Subset U_0$. Here
\[
 u_B=\frac{1}{\nu_i(B)}\int_Bu\,\d\nu_i,
 \quad B=B_{d_i}(x,r).
\]
With $Q=2n+2$ and $p_*+1=2Q/(Q-2)$, one also has
\be \label{eq:dirichlet-sobolev}
 \Big(\int_{U_0}|u|^{p_*+1}\,\d\nu_i\Big)^{2/(p_*+1)}
 \le C\int_{U_0}|X_i u|^2\,\d \nu_i,
 \quad u\in C_c^\infty(U_0).
\ee
\end{prop}

\begin{proof}
For $t\in[0,1]$, we define
\[
 \theta_{i,t}=(1-t)\Theta+t\theta_i.
\]
For small $\var$, the Levi form remains nondegenerate. Hence the
horizontal Moser equation
\[
 (\iota_{Y_{i,t}}\d\theta_{i,t}) 
 \big|_{\ker\theta_{i,t}}
 =-(\theta_i-\Theta)\big|_{\ker\theta_{i,t}}
\]
has a unique horizontal solution satisfying
$\|Y_{i,t}\|_{C^m(U_2)}\le C\var$. Here $\Phi_{i,t}$ denotes the flow of
$Y_{i,t}$ starting from the identity. For initial points in $U_1$, the
flow remains in $U_2$. By Cartan's formula,
\[
 \pa_t\Phi_{i,t}^*\theta_{i,t}
 =\Phi_{i,t}^*
   \Big((\theta_i-\Theta)(T_{i,t})\theta_{i,t}\Big),
\]
where $T_{i,t}$ is the Reeb field of $\theta_{i,t}$. Since
$\Phi_i=\Phi_{i,1}$ is $C^1$-close to the identity,
$U_0\Subset\Phi_i(U_1)$. Integrating in $t$ proves
\eqref{eq:uniform-darboux}. Applying the chain rule yields the estimates
for the pulled-back frame and density.

We write $d_0$ for the distance induced by $D_1,\ldots,D_{2n}$ and set
$B=B_{d_0}(x_0,r)$. For $x,y\in B$, we write $y=x\circ w$. Since
$d_0(0,w)=d_0(x,y)<2r$, we choose a horizontal curve $\ga$ from $0$ to
$w$, parametrized by arc length on $[0,\ell]$ with $\ell\le3r$.
By Cauchy--Schwarz,
\[
 |u(x\circ w)-u(x)|^2
 \le\ell\int_0^\ell|Zu(x\circ\ga(s))|^2\,\d s.
\]
Since $x\circ\ga(s)\in B_{d_0}(x_0,4r)$, right invariance of Haar
measure gives
\[
 \int_{B\cap(B\circ w^{-1})}|u(x\circ w)-u(x)|^2\,\d x
 \le 9r^2\int_{B_{d_0}(x_0,4r)}|Zu(x)|^2\,\d x .
\]
Integrating in $w$ over $B_{d_0}(0,2r)$ and dividing by $2|B|$ yields
the flat weak Poincaré inequality.

We write $B_s^0=B_{d_0}(\Phi_i^{-1}(x),s)$. For small $r$,
the estimates for $A_i$ and $A_i^{-1}$ give
\[
 B_{cr}^0\subset\Phi_i^{-1}(B_{d_i}(x,r))\subset B_{Cr}^0,\quad
 \Phi_i(B_{4Cr}^0)\subset B_{d_i}(x,\Lam r)\Subset U_0.
\]
We set $v=u\circ\Phi_i$ and let $\bar v$ be its Haar average on $B_{Cr}^0$.
The minimizing property of the mean, $w_i\le C$, and the flat inequality
give
\[
 \int_{B_{d_i}(x,r)}|u-u_{B_{d_i}(x,r)}|^2\,\d\nu_i
 \le C\int_{B_{Cr}^0}|v-\bar v|^2\,\d\xi
 \le Cr^2\int_{B_{4Cr}^0}|Zv|^2\,\d\xi.
\]
Now $(X_i u)\circ\Phi_i=A_i Zv$ and $w_i\ge c$ yield
\eqref{eq:weak-poincare}.

Finally, we apply the sharp Heisenberg Sobolev inequality in
\cite{JL1988} to $u\circ\Phi_i$, extended by zero on $\Hn\setminus U_1$.
Using the estimates for $A_i$, $A_i^{-1}$, and $w_i$, we obtain
\eqref{eq:dirichlet-sobolev}.
\end{proof}

For the Green representation in Section \ref{sec:3}, we need an upper
estimate throughout the domain and a lower estimate of the same order close to the
diagonal.

\begin{prop}\label{prop:dirichlet-package}
Under the hypotheses of Proposition \ref{prop:contact-reduction},
we also assume that $0\in U_0$ and that the smooth densities $m_i$ have uniform
$C^1$ estimates. For smooth functions $V_i$ with $|V_i|\le V_0$, we set
\[
 L_i^0=\sum_{a=1}^{2n}X_{a,i}^*X_{a,i},\quad
 L_i=L_i^0+V_i,
\]
with Friedrichs Dirichlet realizations on
$\Om=B_{r_0}\Subset U_0$. We choose $r_0$ and $\var$ sufficiently small
so that
\[
 \Phi_i^{-1}(\overline\Om)\subset B_{d_0}(0,R_0),\quad
 B_{d_0}(0,5R_0)\Subset U_1.
\]
Adjoints are taken in $L^2(\Om,\d\nu_i)$, and all kernels are
integrated against $\d\nu_i$. All constants below are uniform in the
centers and scales from Proposition \ref{prop:step-two}.

\begin{enumerate}[label=(\roman*)]
\item There exist constants $A,c_0>0$ such that
\be \label{eq:dirichlet-barrier}
 \Phi=1-A|z|^2,\quad
 \tfrac12\le\Phi\le1,\quad
 L_i\Phi\ge c_0.
\ee
Consequently, $\inf\operatorname{spec}(L_i)\ge c_0$. If $h$ solves
$L_i h=0$ in the energy space and has the same trace as
$g\in C^\infty(\overline\Om)$, then
\be \label{eq:dirichlet-estimate}
 \|h\|_{L^\infty(\Om)}
 \le2\|g\|_{L^\infty(\pa\Om)}.
\ee
Zero trace means membership in the closure of
$C_c^\infty(\Om)$ with respect to the energy norm.

\item The Dirichlet heat kernel $\mathsf p_i^0$ of $L_i^0$ satisfies
\[
 0\le \mathsf p_i^0(t,x,y)
 \le Ct^{-Q/2}e^{-c d_i(x,y)^2/t},
 \quad t>0,\quad x,y\in\Om.
\]
For any compact set $K\Subset\Om$, there exist constants $c,d_*>0$,
independent of $i$, such that for any $x,y\in K$ with $0<d_i(x,y)\le d_*$,
we have
\[
 \mathsf p_i^0(t,x,y)
 \ge \frac{c}{t^{n+1}}
 \ge \frac{c}{2^{n+1}d_i(x,y)^{2n+2}},
 \quad  \forall\, t\in[d_i(x,y)^2,2d_i(x,y)^2].
\]

\item The Dirichlet Green kernel $G_i$ of $L_i$ satisfies
\[
 0\le G_i(x,y)\le C d_i(x,y)^{2-Q},
 \quad \forall\, x,y\in\Om,\, x\ne y,
\]
and
\be \label{eq:green-diagonal}
 G_i(x,y)\ge c d_i(x,y)^{2-Q},
 \quad \forall\,x,y\in K,\, 0<d_i(x,y)\le d_*.
\ee
For $u\in C^\infty(\overline\Om)$, we denote by $h_i$ the solution of
$L_i h_i=0$ with the same trace as $u$. Then
\[
 u(x)=h_i(x)+\int_\Om G_i(x,y)(L_i u)(y)\,\d\nu_i(y),
 \quad
 \|h_i\|_{L^\infty(\Om)}
 \le2\|u\|_{L^\infty(\pa\Om)}.
\]
For smooth data, the identity holds at every $x\in\Om$.
\end{enumerate}
\end{prop}

\begin{proof}
Since $X_{a,i}$ is $C^1$-close to $D_a$, the uniform estimates for
$m_i^{\pm1}$ imply
\[
 L_i|z|^2=-4n+O(\var+r_0+V_0r_0^2)\le-2n.
\]
We choose $A=(V_0+1)/(2n)$ and reduce $r_0$ so that
$A|z|^2\le1/2$. Then \eqref{eq:dirichlet-barrier} holds with
$c_0=1$.

For a function $v$ with zero trace on $\pa\Om$, we apply Hölder's
inequality and \eqref{eq:dirichlet-sobolev} to obtain
\[
 \|v\|_2^2\le Cr_0^2\|X_iv\|_2^2,
 \quad
 \langle L_iv,v\rangle
 \ge((Cr_0^2)^{-1}-V_0) \|v\|_2^2
 \ge\|v\|_2^2
\]
when $r_0$ is small. For $\delta>0$, we test the equations for
\[
 \pm h-2\Phi(\|g\|_{L^\infty(\pa\Om)}+\delta) 
\]
with the corresponding positive parts. Both have zero trace and
vanish by coercivity. Letting $\delta\downarrow0$
proves \eqref{eq:dirichlet-estimate}.

For the heat-kernel estimates, we extend the frame and the
density from the contact chart to $\Hn$ by
\[
 Y_{a,i}=\sum_{b=1}^{2n}
 (I+\chi(A_i-I)) _{ab}D_b,
 \quad a=1,\ldots,2n,
 \quad
 \d\nu_i^{\mathrm E}
 =(1+\chi(w_i-1))\,\d\xi,
\]
where $\chi\in C_c^\infty(U_1)$ takes values in $[0,1]$ and equals one
near $\Phi_i^{-1}(\overline\Om)$. We may assume
$\|A_i-I\|_{L^\infty(U_1)}<1/3$. Here $L_i^{\mathrm E}$ denotes the operator
associated with the form
\[
 \int_{\Hn}|Y_i f|^2\,\d\nu_i^{\mathrm E},
 \quad Y_i=(Y_{a,i})_{a=1}^{2n}.
\]
We write $d_i^{\mathrm E}$ for the intrinsic distance, which is the
Carnot--Carath\'eodory distance induced by $Y_i$. By comparison with $d_0$,
the intrinsic distance is complete and induces
the Euclidean topology. Since $\d\nu_i^{\mathrm E}$ is uniformly
comparable with Haar measure, a ball of radius $r$ has volume comparable
to $r^Q$.

By \cite[Corollary 9.8 and Section 11.3]{HK2000}, the Poincaré inequality
holds on a flat ball. The inclusions
\[
 B_{d_i^{\mathrm E}}(\xi,r)
 \subset B_{d_0}(\xi,4r/3)
 \subset B_{d_i^{\mathrm E}}(\xi,2r)
\]
therefore yield a uniform weak Poincaré inequality with dilation $2$.
By \cite[Section 3.3]{GS2011}, the inequality also holds without
dilation. Since the closed form is regular and strongly local, we may
apply \cite[Theorems 2.31--2.32]{GS2011}. Thus the heat kernel on $\Hn$
is continuous and satisfies two-sided Gaussian estimates. We also refer to
\cite[Theorem 4.2]{S1992}.

For $x,y\in\Om$, we write $\xi=\Phi_i^{-1}(x)$ and $\eta=\Phi_i^{-1}(y)$.
We join $\xi$ to $\eta$ by a flat horizontal curve $\ga$ of length
$\ell_0(\ga)\le2d_0(\xi,\eta)\le4R_0$. Since $\xi\in B_{d_0}(0,R_0)$,
$\ga$ stays in $B_{d_0}(0,5R_0)$. Comparing lengths under $\Phi_i$, we obtain
\[
 d_i(x,y)\le C\ell_0(\ga)\le C d_0(\xi,\eta)
 \le C d_i^{\mathrm E}(\xi,\eta).
\]
In particular, $\operatorname{diam}_{d_i}\Om\le CR_0$. Domain
monotonicity and the Gaussian estimate on $\Hn$ imply the upper
estimate in part \textup{(ii)}.

For the lower estimate, we fix $K\Subset\Om$ and choose $r_1>0$
independent of $i$ such that
\[
 d_i^{\mathrm E}(\Phi_i^{-1}(K),\pa(\Phi_i^{-1}(\Om)))\ge r_1.
\]
For $x,y\in K$ sufficiently close, we choose a horizontal curve $\ga$
from $x$ to $y$ of length $\ell_i(\ga)\le2d_i(x,y)$. Since $\ga$ stays
in $\Om$, its length equals the length of $\Phi_i^{-1}\circ\ga$
in the extended frame. Hence
\[
 d_i^{\mathrm E}(\xi,\eta)\le\ell_i(\ga)\le2d_i(x,y).
\]
We apply \cite[Proposition 4.7]{GH2014} on $\Hn$ with the two balls
\[
 \overline{B_{d_i^{\mathrm E}}(\eta,r_1/4)}
 \subset B_{d_i^{\mathrm E}}(\eta,r_1/2).
\]
As initial data, we choose a smooth nonnegative function supported in
$B_{d_i^{\mathrm E}}(\eta,r_1/8)$ with mass one relative to $\d\nu_i^{\mathrm E}$.
By the Gaussian upper estimate, the heat flow at time $s$ on
$\Hn\setminus\overline{B_{d_i^{\mathrm E}}(\eta,r_1/4)}$ is at most
\[
 Cs^{-Q/2}e^{-cr_1^2/s}.
\]
For $t\le cr_1^2$, the supremum over $s\in(0,t]$ is at most
\[
 Ct^{-Q/2}e^{-c'r_1^2/t}.
\]
Since the heat kernels are smooth in the interior, we can pass to the
limit as the initial measures converge weakly to $\delta_\eta$.
By domain monotonicity,
\[
 \mathsf p_i^0(t,x,y)
 \ge ct^{-Q/2}e^{-C d_i(x,y)^2/t}
      -Ct^{-Q/2}e^{-c'r_1^2/t}.
\]
We choose $d_*>0$ small enough that the second term is at most half
the first whenever
\[
 0<d_i(x,y)\le d_*,\quad t\in[d_i(x,y)^2,2d_i(x,y)^2].
\]
The lower estimate in part \textup{(ii)} follows.

We write $\mathsf p_i$ for the heat kernel of $L_i$. Comparing the semigroups,
we obtain
\[
 e^{-V_0t}\mathsf p_i^0\le\mathsf p_i\le e^{V_0t}\mathsf p_i^0.
\]
We fix $t_0>0$. For $t\ge t_0$, the semigroup law and the spectral gap from
part \textup{(i)} imply
\[
 \mathsf p_i(t,x,y)\le e^{-c_0(t-t_0)}
 \sqrt{\mathsf p_i(t_0,x,x)\mathsf p_i(t_0,y,y)}
 \le C_{t_0}e^{-c_0(t-t_0)}.
\]
By part \textup{(ii)}, the integral over $(0,t_0)$ is at most
$Cd_i(x,y)^{2-Q}$. Exponential decay for $t\ge t_0$ and the uniform
diameter estimate for $\Om$ yield the same estimate on $[t_0,\infty)$.
Integrating the lower estimate in part \textup{(ii)} over
$[d_i(x,y)^2,2d_i(x,y)^2]$ with weight $e^{-V_0t}$ proves
\eqref{eq:green-diagonal}.

By spectral calculus, the kernel of $L_i^{-1}$ is
\[
 G_i(x,y)=\int_0^\infty\mathsf p_i(t,x,y)\,\d t,
 \quad x,y\in\Om,\quad x\ne y.
\]
Since $L_i^{-1}(L_i u)$ has zero trace, $h_i=u-L_i^{-1}(L_i u)$
has the same trace as $u$ and satisfies $L_i h_i=0$.
We can thus apply \eqref{eq:dirichlet-estimate}. For small $\delta>0$,
the heat kernel estimate in part \textup{(ii)} and the semigroup
comparison imply
\[
 \int_0^\delta\int_\Om
 \mathsf p_i(t,x,y)(L_i u)(y)\,\d\nu_i(y)\,\d t
 =O(\delta)
\]
uniformly for $x\in\Om$. Hence the Green integral is continuous in the
interior. Hypoellipticity then proves the pointwise representation in
part \textup{(iii)}.
\end{proof}

To obtain a uniform Harnack estimate, we first construct a positive
solution that absorbs the potential.

\begin{prop}\label{prop:potential-harnack}
We use the charts from Proposition \ref{prop:contact-reduction}.
For any open $\Om\Subset U_0$, we extend the frame and density as in
the proof of Proposition \ref{prop:dirichlet-package}, with $\chi=1$
near $\Phi_i^{-1}(\overline\Om)$. We fix
$K\Subset U\Subset\Om$ and a smooth potential $V_i$ on $U$. There
are constants $r_{\H} ,\delta,C_{\H} >0$, depending only on the geometry and on
the distances from $K$ to $\pa U$ and from $\overline U$ to $\pa\Om$,
such that the following holds. For $x\in K$ and
$r\in(0,r_{\H} ]$, we assume
$B_{d_i}(x,4r)\Subset U$ and
\[
 r^2\|V_i\|_{L^\infty(B_{d_i}(x,4r))}\le\delta.
\]
Every smooth nonnegative solution of
$(L_i^0+V_i)v=0$ on $B_{d_i}(x,4r)$ satisfies
\[
 \sup_{B_{d_i}(x,2r)}v
 \le C_{\H} \inf_{B_{d_i}(x,2r)}v.
\]
Here $C_{\H} $ is independent of derivatives of $V_i$.

If $K$ is connected, $v\ge0$ solves the equation on $U$, and
$\sup_i\|V_i\|_{L^\infty(U)}<\infty$, then
\be\label{eq:annular-harnack}
 \sup_K v\le C_K\inf_K v.
\ee
After further dilations, both estimates hold with the same constants
under the same hypotheses.
\end{prop}

\begin{proof}
We pull back $v$ and $V_i$ by $\Phi_i$. By the choice of $\chi$ in
Proposition \ref{prop:dirichlet-package}, the extended and pulled-back
frames agree near $\Phi_i^{-1}(\overline\Om)$. For small $r$, every
horizontal curve of length at most $4r$ starting at $\Phi_i^{-1}(x)$
stays in that neighborhood. Hence
\[
 D=\Phi_i^{-1}(B_{d_i}(x,4r))
 =B_{d_i^{\mathrm E}}(\Phi_i^{-1}(x),4r).
\]
We write $G_i^D$ for the Dirichlet inverse of $L_i^{\mathrm E}$ on $D$. The
Dirichlet heat kernel has total mass at most
\[
 \min\{1,Cr^Qt^{-Q/2}\}
\]
with respect to $\d\nu_i^{\mathrm E}$. Integrating in time yields
\[
 \|G_i^D\|_{\infty\to\infty}
 \le\int_0^\infty\min\{1,Cr^Qt^{-Q/2}\}\,\d t
 \le Cr^2.
\]

For sufficiently small $\delta$, we have
\[
 \|G_i^DV_i\|_{\infty\to\infty}
 \le Cr^2\|V_i\|_{L^\infty(D)}
 \le C\delta\le\tfrac14.
\]
We define
\[
 h_i=(I+G_i^DV_i)^{-1}1.
\]
From the Neumann series we obtain
\be \label{eq:harnack-estimate}
 \tfrac12\le h_i\le\tfrac32,\quad
 (L_i^{\mathrm E}+V_i)h_i=0\quad\text{ in }\, D.
\ee
Indeed, $h_i-1=-G_i^D(V_ih_i)$, and smoothness follows from hypoellipticity.

We choose $\chi\in C_c^\infty(D)$ with $0\le\chi\le1$ and
$\chi=1$ on $B_{d_i^{\mathrm E}}(\Phi_i^{-1}(x),3r)$. By
\eqref{eq:harnack-estimate}, the measure
\[
 [1+\chi(h_i-1)]^2\,\d\nu_i^{\mathrm E}
\]
is uniformly comparable with $\d\nu_i^{\mathrm E}$. Hence the
corresponding doubling and Poincaré estimates remain uniform.

We test the equations for $v$ and $h_i$ with $h_i\phi$ and $v\phi$,
resp. Subtracting the two identities gives
\[
 \int_D h_i^2Y_i(v/h_i)\cdot Y_i\phi\,\d\nu_i^{\mathrm E}=0,
 \quad \phi\in C_c^\infty(D).
\]
On $B_{d_i^{\mathrm E}}(\Phi_i^{-1}(x),3r)$, the measure is
$h_i^2\d\nu_i^{\mathrm E}$. Thus $v/h_i$ is a stationary solution for the
corresponding weighted form. We apply the parabolic Harnack inequality
\cite[Theorem 2.31 and (2.9)]{GS2011} to $v/h_i+\epsilon$ with interior
radius $2r$. Letting $\epsilon\downarrow0$ and using
\eqref{eq:harnack-estimate}, we obtain the estimate for $v$.

When $K$ is connected, we choose $r\in(0,r_{\H} ]$ so that
\[
 r^2\sup_i\|V_i\|_{L^\infty(U)}\le\delta
\]
and $B_{d_i}(x,4r)\Subset U$ for every $x\in K$. By uniform comparison
of the Carnot--Carath\'eodory and Euclidean distances, we can choose
$x_1,\ldots,x_N\in K$ and $a>0$ such that
\[
 K\subset\bigcup_{j=1}^N B_{\mathrm{Eucl}}(x_j,a),\quad
 B_{\mathrm{Eucl}}(x_j,a)
 \subset B_{d_i}(x_j,2r)
 \quad\text{for all }i,\ j=1,\ldots,N.
\]
Since $K$ is connected, a chain of intersecting balls joins any two
centers. Applying the local Harnack estimate to each ball
in turn proves \eqref{eq:annular-harnack}.
\end{proof}

Finally, we normalize at a fixed point and use
\eqref{eq:annular-harnack} to estimate derivatives of the
nonlinear term even when $v_i$ becomes small.

\begin{prop}\label{prop:semilinear-package}
In the charts from Proposition \ref{prop:contact-reduction}, we
fix $K\Subset U\Subset U_0$. We assume that $U$ is connected and that the
Harnack estimate in Proposition \ref{prop:potential-harnack}
holds on $U$. On this domain, we consider smooth positive solutions of
\[
 (L_i^0+V_i)v_i=4n^2 k_i v_i^{p_i},\quad
0<v_i\le M_0,\quad p_i\in(1,p_*],\quad v_i\in C^\infty(U).
\]
For fixed $m\ge2$, we assume that the forms, frames, dual coframes, densities,
and reciprocal densities satisfy uniform $C^{m+3}$ estimates near
$\overline U$, and that
\[
 \|V_i\|_{C^m(U)}+\|k_i\|_{C^m(U)}\le C_m.
\]
In contact coordinates, we assume that the principal matrix is sufficiently
close to $I$ in $L^\infty$. We assign weight one to each horizontal field
$X_{a,i}$, $a=1,\ldots,2n$, and weight two to the Reeb field $T_i$.
Then, for any ordered product $W_i$ of total weight at most $m$,
\be \label{eq:bootstrap-estimate}
 \sup_K|W_i v_i|\le C\sup_Uv_i.
\ee
Both $C$ and the smallness threshold depend only on
$m$, $K$, $U$, $M_0$, $C_m$, and the geometric estimates above.
\end{prop}

\begin{proof}
In the coordinates from \eqref{eq:uniform-darboux}, the operator
$L_i^0$ becomes
\[
 P_i=-\sum_{a,b=1}^{2n}a_{ab,i}D_aD_b
     +\sum_{a=1}^{2n}b_{a,i}D_a,
 \quad
 \|a_i-I\|_{L^\infty(\Phi_i^{-1}(U))}\le C\var.
\]
In the derivation of \eqref{eq:local-bootstrap}, we write
$V_i$ for $V_i\circ\Phi_i$ and use Lebesgue measure $\d\xi$ for the
horizontal Sobolev norms of Section \ref{sec:2}.

For $k\in\N _0$, $q\in(1,\infty)$ and $u\in C_c^\infty(\Hn)$,
the estimate in \cite[Theorem 1.5]{BBB2021} reads
\[
 \|u\|_{S^{k+2,q}(\Hn)}
 \le C(\|\Delta_{\H}u\|_{S^{k,q}(\Hn)}
          +\|u\|_{L^q(\Hn)}) .
\]
For $0\le k\le m$, the product rule and the uniform $C^k$ estimates
for $a_i$, $b_i$, and $V_i$ yield, for $u\in C_c^\infty(\Phi_i^{-1}(U))$,
\[
 \|(P_i+V_i+\Delta_{\H})u\|_{S^{k,q}(\Hn)}
 \le C\|a_i-I\|_{L^\infty(\Phi_i^{-1}(U))}
       \|u\|_{S^{k+2,q}(\Hn)}
     +C_k\|u\|_{S^{k+1,q}(\Hn)}.
\]
For sufficiently small $\var$, we can absorb the first term into the
left-hand side. Interpolation handles the term with $k+1$ derivatives.

For higher orders we can instead fix the principal matrix at a point.
For any constant positive definite matrix $a_0$, the same theorem
applies to the fields $a_0^{1/2}(D_1,\ldots,D_{2n})^{\mathsf T}$.
The preceding argument now uses $\|a_i-a_0\|_{L^\infty}$ on a small
neighborhood. Since the matrices range over a compact subset of the
positive definite matrices and $\|a_i\|_{C^1}$ is uniformly bounded,
finitely many choices of $a_0$ suffice, with a uniform neighborhood
radius for any fixed $k,q$.

To localize the estimate, we choose open sets
$K'\Subset U'\Subset\Phi_i^{-1}(U)$. We take cutoffs $\chi_j$, $j\in\N _0$,
supported in a fixed compact subset of $U'$ and satisfying
\[
 \chi_j=1\ \text{near }K',\quad
 \chi_{j+1}=1\ \text{near }\operatorname{supp}\chi_j,\quad
 \|\chi_j\|_{C^\ell}\le C_\ell2^{j\ell}.
\]
After extending $\chi_j u$ by zero to $\Hn$, we apply the preceding estimate.
Since $[P_i,\chi_j]$ has order one, interpolation yields
\[
 \|\chi_ju\|_{S^{k+2,q}(\Hn)}
 \le\delta\|\chi_{j+1}u\|_{S^{k+2,q}(\Hn)}
 +C_\delta2^{Nj}
 \Big(\|(P_i+V_i)u\|_{S^{k,q}(U')}
       +\|u\|_{L^q(U')}\Big),
\]
where $N\ge k+2$ is independent of $j$ and $\delta$. We choose
$\delta<2^{-N-1}$. Summing the resulting geometric series, we conclude that
\be \label{eq:local-bootstrap}
 \|u\|_{S^{k+2,q}(K')}
 \le C(\|(P_i+V_i)u\|_{S^{k,q}(U')}
           +\|u\|_{L^q(U')}).
\ee

On compact sets, we can estimate ordinary derivatives of order $\ell$ using
horizontal derivatives through order $2\ell$, because
$T=-[D_1,D_{n+1}]/4$. With $k=q=2$,
\eqref{eq:local-bootstrap} yields an estimate for the local $W^{2,2}$ norm.
For $q=2$ and $2n+8\le k\le m$, local $C^1$ compactness follows
from the same estimate and the ordinary Sobolev embedding.

We now return to the original coordinates and choose $q>Q$.
Since $0<v_i\le M_0$, the potential
\[
 V_i-4n^2k_i v_i^{p_i-1}
\]
is uniformly bounded. We apply \eqref{eq:annular-harnack} on a
connected compact neighborhood of $K$ in $U$. For a fixed point $x_0$ in this
neighborhood, we set
\[
 \widehat v_i=\frac{v_i}{v_i(x_0)}.
\]
Then
\[
 C^{-1}\le\widehat v_i\le C,\quad
 (L_i^0+V_i)\widehat v_i
 =4n^2k_i v_i(x_0)^{p_i-1}\widehat v_i^{p_i}.
\]
Since $\widehat v_i$ stays away from zero, we can use the uniform estimate
\[
 \sup_{t\in[C^{-1},C]}\Big|\frac{\d^j}{\d t^j}t^{p_i}\Big|\le C'_m,
 \quad j=0,\ldots,m.
\]
We choose neighborhoods small enough for \eqref{eq:local-bootstrap}
to hold for $k=0,\ldots,m-1$. Since the right-hand side is
bounded, we start with $k=0$. For $q>Q$, the horizontal Sobolev embedding estimates derivatives
through order $k$ in $L^\infty$ by the $S^{k+1,q}$ norm. By the chain
rule, the right-hand side is then uniformly bounded in $S^{k,q}$.
Repeating \eqref{eq:local-bootstrap} on smaller neighborhoods
yields a uniform $S^{m+1,q}$ estimate and hence the desired estimates
for horizontal derivatives through order $m$.

Finally, we write $T_i$ in the frame formed by the horizontal fields
and one horizontal commutator. Its components in this frame satisfy
uniform derivative estimates. Multiplying the estimates for $\widehat v_i$
by $v_i(x_0)$ now proves \eqref{eq:bootstrap-estimate}.
\end{proof}

\subsection{Construction on the sphere}

For fixed $n\ge35$, we set
$H=2\operatorname{Re}(z_1^2\bar z_2^2)$, and choose $\psi$ as in
Proposition \ref{sharp:minimum}. To use the minimum in
\eqref{sharp:boundary-gap} at infinitely many scales on
one fixed sphere, we choose $i_0\in\N $ sufficiently large. For
$i\ge i_0$ and $t\in\mathbb R$, we define
\be\label{sharp:fixed-profile}
 t_i=i^{-1},\quad
 \tau_i=(100i^2)^{-1},\quad
 \mu_i=e^{-i^2/2},\quad
 \al(t)=-\sum_{i=i_0}^{\infty}
 \mu_i^2\psi\Big(\frac{t-t_i}{\tau_i}\Big).
\ee
We use one CR structure for all scales $\mu_i$ in
\eqref{sharp:fixed-profile}.

\begin{lem}\label{sharp:fixed-geometry}
For any sufficiently small $\var>0$, the sphere $\S^{2n+1}$ admits
a smooth, strictly pseudoconvex deformation invariant under
\[
 \iota(\zeta',\zeta_{n+1})=(-\zeta',\zeta_{n+1}).
\]
Near the origin of a Cayley chart, the deformed hypersurface is given by
\be\label{sharp:embedded-graph}
 \operatorname{Im}w=|z|^2+\var(|z|^2+\al(\operatorname{Re}w)) H.
\ee
$J_0$ denotes the standard CR structure on
$\ker\theta_{\mathrm S}$. We choose an $\iota$-invariant contact form
$\theta_0$ conformal to $\theta_{\mathrm S}$ and equal to $\Theta$ near
the origin. With this choice, we can pull back the deformed CR structure to an
$\iota$-invariant structure $J$ on $\ker\theta_0$ satisfying
\[
 |\Sc|+|\nabla_{\H} \Sc|+|\nabla_{\H} ^2\Sc|>0
 \quad\text{ on }\,  \S^{2n+1},\quad
 \|J-J_0\|_{C^k}\le C_k\var
\]
for any fixed $k\in\N _0$. Moreover,
$Y(\S^{2n+1},J)>0$, and $J$ and $\theta_0$ do not depend on $i$.
\end{lem}

\begin{proof}
The intervals
\[
 (t_i-\tau_i,t_i+\tau_i),\quad i\ge i_0,
\]
are pairwise disjoint. Hence, on the $i$th interval,
\[
 |\al^{(k)}(t)|\le C_k\mu_i^2\tau_i^{-k},
 \quad
 \mu_i^2\tau_i^{-k}t_i^{-N}\to 0
 \quad\text{ as }\, i\to\infty
\]
for all $k,N\in\N _0$. Therefore $\al$ is smooth and vanishes to
infinite order at $t=0$.

In the Cayley chart, $\iota(z,t)=(-z,t)$. We multiply the perturbation in
\eqref{sharp:embedded-graph} by an $\iota$-invariant cutoff that equals
one near the origin. For small $\var$, strict pseudoconvexity follows
from $C^2$-continuity.

At the origin, the leading term of $\Sc_{1\bar2 1\bar2}$ has weighted
degree two. We lower the upper index in
\eqref{eq:curvature-variation} with
$h_{\al\bar\beta}=2\delta_{\al\bar\beta}$ and use
\eqref{eq:chern-definition} to obtain
\[
 -2\pa_{z_1}^2\pa_{\bar z_2}^2(\var|z|^2H)
 =-8\var(|z|^2+2|z_1|^2+2|z_2|^2) .
\]
At this order, all trace terms contain
$\delta_{1\bar2}=0$, while nonlinear terms have higher weight.
Since the graph perturbation starts at weight six, all components of
$\Sc$ vanish through weight one. To compute the corresponding component
of $\nabla_{\H}^2\Sc$, we differentiate the quadratic term twice in
the $x_1$-direction. Thus
\[
 \Sc(0)=\nabla_{\H}\Sc(0)=0,\quad
 \pa_{x_1}^2\Sc_{1\bar2 1\bar2}(0)=-48\var.
\]

In smooth frames, $\var^{-1}\nabla_{\H} ^2\Sc$ extends smoothly to
$\var=0$, because $\Sc$ vanishes identically on the standard sphere.
Consequently,
\[
 |\nabla_{\H} ^2\Sc|\ge c\var
\]
in a fixed neighborhood of the origin.

We choose $\iota$-invariant neighborhoods
$U_0\Subset U_1$ of the origin such that
\[
 |\nabla_{\H} ^2\Sc|\ge c\var
 \quad\text{ on }\, \overline U_1.
\]
In graph coordinates $(z,\operatorname{Re}w)$ near the origin, we regard
the embeddings as maps from the original sphere. We now modify the
embedding on $\S^{2n+1}\setminus\overline U_0$ so that $\Sc$ does not vanish on
$\S^{2n+1}\setminus U_1$.

At an arbitrary point of $\S^{2n+1}\setminus U_1$, we choose adapted coordinates
on the standard sphere. We consider a normal graph variation whose derivatives
through order three vanish at the chosen point and whose horizontal
weight-four term is $q\in\mathcal H_{2,2}^{\R}$. In a normalized frame,
the corresponding variation of the Chern tensor is
\[
 q\mapsto 
 \Big(-2\pa_\al\pa_\ga\pa_{\bar\beta}\pa_{\bar\delta}q
 \Big)_{\al,\beta,\ga,\delta=1}^{n}.
\]
All trace terms vanish because $q$ is harmonic. Hence the map is
surjective onto the real Chern tensor space. We multiply a basis of such
quartics by local cutoffs. For $\zeta\in\S^{2n+1}\setminus
\{(0,w):w\in\CC,\ |w|=1\}$,
we choose disjoint neighborhoods of $\zeta$ and $\iota(\zeta)$ and reflect
the variation from one neighborhood to the other. At a fixed point
$(0,\zeta_{n+1})$, the action of $\iota$ is $-I$ on
$\mathbb C^n\times\{0\}$ and fixes the normal direction. Hence the
fourth horizontal derivative is unchanged when we average the
variation with its reflection.

By compactness, finitely many $\iota$-invariant variations suffice.
We write $\mathbf b$ for the corresponding parameters. For all sufficiently small
$(\var,\mathbf b)$, the differential of $\Sc$ with respect to $\mathbf b$
is surjective on a neighborhood of $\S^{2n+1}\setminus U_1$.
For fixed $\var$, the zero set of $\Sc$ in the product of this
neighborhood and the parameter domain has codimension
\[
 \dim_{\mathbb R}\mathcal H_{2,2}^{\mathbb R}
 =\binom{n+1}{2}^{2}-n^2>2n+1.
\]
Sard's theorem shows that the projection of this zero set onto the
parameter space has measure zero. We choose $\mathbf b$ with
$|\mathbf b|<c'\var$, avoiding this exceptional set. On $\overline U_1$,
the change in $\nabla_{\H} ^2\Sc$ is $O(|\mathbf b|)$, so
\[
 |\nabla_{\H} ^2\Sc|\ge \frac{c\var}{2}
 \quad\text{ on }\, \overline U_1
\]
once we choose $c'>0$ sufficiently small.

For the family $(s\var,s\mathbf b)$, $s\in[0,1]$, we choose smooth
$\iota$-invariant contact forms $\theta_s$ satisfying
$\theta_s(\pa_t)=1$ near the origin. We start with
\[
 \theta_0=f^{2/n}\theta_{\mathrm S},
\]
where $f>0$ is $\iota$-invariant and
$2^nU(f\circ F)=1$ near the origin. $\Phi_s$ denotes the flow starting
from the identity and generated by the unique horizontal field $X_s$
satisfying
\[
 \d\theta_s(X_s,\cdot)=-\pa_s\theta_s
 \quad\text{ on }\, \ker\theta_s.
\]
A positive conformal rescaling of $\theta_s$ does not change $X_s$.
Uniqueness implies that $\Phi_s$ commutes with $\iota$.

On the fixed axis near the origin, invariance and horizontality imply
$X_s(0,t)\in\mathbb R\pa_t\cap\ker\theta_s=\{0\}$, since
$\theta_s(\pa_t)=1$. Thus $\Phi_s(0,t)=(0,t)$ in the smaller chart.

Using Cartan's formula, we have 
\[
 \Phi_s^*\theta_s=b_s\theta_0,\quad b_s>0.
\]
Here $J_s$ denotes the pulled-back complex structure. By smooth dependence
on the parameters,
\be\label{sharp:path-estimates}
 \|J_s-J_0\|_{C^m}\le C_m\var,\quad
 \|\pa_s^kJ_s\|_{C^m}\le C_m\var^k
 \quad(1\le k\le3),
\ee
for any $m\in\N _0$, uniformly for
$s\in[0,1]$ and $|\mathbf b|\le c'\var$. Both norms are taken on
$\S^{2n+1}$. A conformal change multiplies $\Sc$ by a positive function.
At a zero of $\Sc$, the same transformation rule holds for
$\nabla_{\H} \Sc$. If both $\Sc$ and $\nabla_{\H} \Sc$ vanish,
$\nabla_{\H} ^2\Sc$ transforms in the same way. Therefore $(J_1,\theta_0)$ satisfies
\eqref{jls:second-jet}.

To check positivity of the Yamabe constant, we write $L_{J_s,\theta_0}$
for the operator in \eqref{CRYamabe0} with CR structure $J_s$ and
fixed contact form $\theta_0$. For $v,w\in C^\infty(\S^{2n+1})$ and
$s\in[0,1]$, we set
\[
 \mathcal B_{J_s}(v,w)
 =\int_{\S^{2n+1}}vL_{J_s,\theta_0}w\,\d V_{\theta_0},
 \quad
 \|v\|_{\mathcal E}^2=\mathcal B_{J_0}(v,v).
\]
By \eqref{sharp:path-estimates}, the horizontal metric changes by
$O(\var)$ in $L^\infty$, while the scalar potential changes by
$O(\var)$ in $L^{Q/2}(\S^{2n+1},\d V_{\theta_0})$. Hölder's inequality
and the Sobolev inequality on the standard sphere therefore give
\be\label{sharp:form-estimate}
 |(\mathcal B_{J_s}-\mathcal B_{J_0})(v,v)|
 \le C\var\|v\|_{\mathcal E}^2 .
\ee
Taking $J=J_1$ yields
\[
 Y(\S^{2n+1},J)
 \ge(1-C\var)Y(\S^{2n+1},J_0)>0
\]
when $\var$ is sufficiently small.
\end{proof}

We now use the Cayley transform to study bubbles on the sphere. For the fixed contact
form $\theta_0$, we define
\[
 I_s(v)=\tfrac12\mathcal B_{J_s}(v,v)
 -\frac{4n^2}{p_*+1}
  \int_{\S^{2n+1}}(v_+)^{p_*+1}\,\d V_{\theta_0}.
\]
By \eqref{jli:conformal-laws}, the map
\[
 v\mapsto  2^nU\,[(fv)\circ F]
\]
is an isometry from the completion of
$C^\infty(\S^{2n+1})$ in the $\|\cdot\|_{\mathcal E}$ norm onto
$\mathcal E$, and from
$L^{p_*+1}(\S^{2n+1},\d V_{\theta_0})$ onto
$L^{p_*+1}(\Hn,\d\xi)$. Since $Q>2$, functions that vanish near the pole
are dense, so the map extends to the energy completions.
Under this isometry we use $\mathcal E$ for either energy space and
$\mathcal E^*$ for its dual. On the sphere the energy inner product
is $\mathcal B_{J_0}$. The map commutes with $\iota$ and reduces to
pullback by $F$ in the smaller chart.

For $P=(\lam,\eta)\in\mathcal P_r$ as in
\eqref{sharp:boundary-gap}, we define $W_{i,P}$ by
\be\label{sharp:spherical-bubble}
 a_{i,P}=(0,t_i+\tau_i\eta),\quad
 2^nU\,[(fW_{i,P})\circ F]=U_{a_{i,P},\mu_i\lam}.
\ee
We compose the isometry with
\[
 v\mapsto  \mu_i^n v(a_{i,P}\circ\delta_{\mu_i}\,\cdot)
\]
and denote the resulting map by $\mathcal T_{i,P}$. By
\eqref{sharp:spherical-bubble}, we have
\[
 \mathcal T_{i,P}W_{i,P}=U_{0,\lam},\quad
 \lam^n(U_{0,\lam}\circ\delta_\lam)=U.
\]
Each $W_{i,P}$ is even in $z$ and satisfies
\[
 I_0(W_{i,P})=E_0(U),
\]
where $E_0$ is the flat energy introduced in Section \ref{jli:transport}.

We next record the leading expansion of the energy and its derivative at
$W_{i,P}$.

\begin{lem}\label{sharp:weighted-expansion}
At $U_{0,\lam}$, we vary the CR structure with the contact form fixed
and take the tangent
\be\label{sharp:leading-tangent}
 \phi_{\bar\al\bar\beta}
 =\tfrac12 Z_{\bar\al}Z_{\bar\beta}
       ((|z|^2-\psi(\eta))H) ,
 \quad 1\le\al,\beta\le n.
\ee
For the compatible family in \eqref{jld:contact-metric}, we define
$B(P)$ by integrating the quadratic term of the energy density at
$U_{0,\lam}$ over $\Hn$ before correction. $\mathfrak f_P$ denotes the
first variation of the equation. We do not divide by $A_{\H} T_n$ here.
For fixed $\var$, uniformly for $P\in\mathcal P_r$,
\be\label{sharp:bubble-expansion}
 I_1(W_{i,P})
 =E_0(U)+\var^2\mu_i^8B(P)
   +o_i(\var^2\mu_i^8) ,\quad 
 I_1'(W_{i,P})\circ\mathcal T_{i,P}^{-1}
 =\var\mu_i^4\mathfrak f_P
   +o_{\mathcal E^*}(\var\mu_i^4) 
\ee
as $i\to\infty$. In addition,
$\mathfrak f_P$ pairs to zero with every function in the kernel of the
linearized operator at $U_{0,\lam}$.
\end{lem}

\begin{proof}
By \eqref{sharp:spherical-bubble},
$W_{i,P}^{2/n}\theta_0$ is the pullback of
$\theta_{\mathrm S}/4$ by the CR automorphism determined by the
translation and dilation. Applying Lemma \ref{jls:stationarity} on
the whole sphere, we conclude that
\[
 I_0'(W_{i,P})=0,\quad
 \left.\pa_s I_s(W_{i,P})\right|_{s=0}=0.
\]

To estimate the higher-order Taylor terms near the center
$a_{i,P}$, we set
\[
 r_i=\frac{\sqrt{\tau_i}}{10}.
\]
For large $i$, every interval in \eqref{sharp:fixed-profile} other than
the $i$th one is at distance at least $40\tau_i$ from $t_i$. On
$B_{4r_i}(a_{i,P})$,
\[
 |t-t_i-\tau_i\eta|\le16r_i^2.
\]
Since $|\eta|\le r<1$, only the $i$th summand in
\eqref{sharp:fixed-profile} can be nonzero on this ball.

At scale $\ell\in[\mu_i,r_i]$, we use the chart
$\xi\mapsto F(a_{i,P}\circ\delta_\ell\xi)$ and write $J_s$ for the
pulled-back CR structure. In these coordinates, the perturbation in
\eqref{sharp:embedded-graph} becomes
\be\label{sharp:rescaled-graph}
 s\var\ell^4
 \Big[|z|^2-(\mu_i/\ell)^2
 \psi\Big(\eta+\frac{\ell^2t}{\tau_i}\Big)\Big]H.
\ee
Since $\mu_i/\ell\le1$ and $\ell^2/\tau_i\le1/100$, the term in
brackets satisfies uniform $C^m(B_4)$ estimates. Since the Levi matrix in
the flow equation is uniformly invertible, each trajectory starting in
$B_2$ stays within $O(\var\ell^4)$ of its initial point and hence remains
in $B_4$. In rescaled coordinates, the flow depends on $s$ through
$s\var\ell^4$, so
\[
 \|\pa_s^kJ_s\|_{C^m(B_2)}
 \le C_m(\var\ell^4)^k,
 \quad k=1,2,3,\quad m\in\N _0.
\]
Since the rescaled operator depends on $J_s$ and its derivatives through
order two, the same estimates hold for its entries in coordinates.

At the smallest scale $\ell=\mu_i$, we differentiate
\eqref{sharp:rescaled-graph} with respect to $s$ and divide by $\var\mu_i^4$.
For any fixed $R$, we then have
\[
 \Big[|z|^2-\psi\Big(\eta+\frac{\mu_i^2t}{\tau_i}\Big)\Big]H
 =\big[|z|^2-\psi(\eta)\big]H
   +O_{C^m(B_R)}\Big(\frac{\mu_i^2}{\tau_i}\Big).
\]
By \eqref{jld:module-tangent}, the limiting tangent is therefore
the one in \eqref{sharp:leading-tangent}. Since $\d V_{\theta_0}$ does
not depend on $s$, no volume term appears in the derivative of $I_s$.

By \eqref{sharp:spherical-bubble} and \eqref{eq:intro-bubble},
\[
 \big\|\ell^n(W_{i,P}\circ F)(a_{i,P}\circ\delta_\ell\,\cdot)\big\|_{C^1(B_2\setminus B_1)}
 \le C(\mu_i/\ell)^n.
\]
We can therefore estimate the contributions
of $B_{2\ell}(a_{i,P})\setminus B_\ell(a_{i,P})$ to
$\pa_s^k I_s(W_{i,P})$ and $\pa_s^k I_s'(W_{i,P})$, respectively, by
\[
 C(\var\ell^4)^k(\mu_i/\ell)^{2n},
 \quad k=2,3,
\]
and
\[
 C(\var\ell^4)^k(\mu_i/\ell)^n,
 \quad k=1,2.
\]
To prove the second estimate in the dual norm, we test
against a function of unit energy norm and use the $L^2$ estimate for its
horizontal gradient together with the $L^{p_*+1}$ Sobolev inequality.
For $\ell=\mu_i$, both estimates also hold on $B_{\mu_i}(a_{i,P})$.

We fix a dyadic radius $R\ge1$ and sum over the scales
$\ell=2^j\mu_i$, with
$R\le2^j\le r_i/\mu_i$. After dividing the energy estimate for $k=2$
by $\var^2\mu_i^8$ and the first-variation estimate for $k=1$ by
$\var\mu_i^4$, we obtain
\[
 C\sum_{\substack{j\in\N _0\\
 R\le2^j\le\frac{r_i}{\mu_i}}}
 2^{j(8-2n)}
 \le CR^{8-2n},
 \quad
 C\sum_{\substack{j\in\N _0\\
 R\le2^j\le\frac{r_i}{\mu_i}}}
 2^{j(4-n)}
 \le CR^{4-n}.
\]
For each Taylor remainder, one more derivative multiplies the
corresponding estimate by at most $C\var r_i^4=o(1)$.

For $\zeta\in F(\Hn\setminus B_{r_i}(a_{i,P}))$,
\eqref{sharp:spherical-bubble} takes the form
\[
 W_{i,P}(\zeta)=
 \frac{(\mu_i\lam)^n}
 {f(\zeta)
  \Big|2+((\mu_i\lam)^2-1+\mathrm i(t_i+\tau_i\eta)) 
  (1+\zeta_{n+1})\Big|^n}.
\]
Thus $W_{i,P}$ extends smoothly across the pole, and its $C^1$ norm
on $\S^{2n+1}\setminus F(B_{r_i}(a_{i,P}))$ is at most
$C\mu_i^nr_i^{-M}$ for some fixed $M$. By \eqref{sharp:path-estimates},
after we increase $M$ if necessary,
the two normalized errors are
\[
 O(\mu_i^{2n-8}r_i^{-M}),
 \quad
 O(\mu_i^{n-4}r_i^{-M}),
\]
resp. Both quantities tend to zero by
\eqref{sharp:fixed-profile}.

On every fixed ball at scale $\mu_i$, the rescaled first and second
variations converge because the flow depends smoothly on the graph.
In rescaled coordinates, the graph pulled back by $\Phi_s$ and
the compatible family in \eqref{jld:contact-metric} have
the same first variation.
Hence the terms quadratic in \eqref{sharp:leading-tangent} cancel
when we subtract the energy expansions. Since the two terms in
\eqref{sharp:leading-tangent} have weights $2$ and $4$, only
weights $4$, $6$ and $8$ occur at second order. After dilation to unit scale, we write $a_d$ for the part of
weight $d$ in the difference of the second derivatives of the two
structures. By \eqref{jls:linear-cancellation}, the absolute difference
of the quadratic energies on $B_R$ is
\[
 \frac12\Big|\sum_{d\in\{4,6,8\}}\int_{B_R}\ell_{a_d}(U)\,\d\xi\Big|
 \le C\sum_{d\in\{4,6,8\}}R^{d-2n}\le C'R^{8-2n},
 \quad R\ge1,\quad P\in\mathcal P_r.
\]
Letting $i\to\infty$ and then $R\to\infty$ proves
\eqref{sharp:bubble-expansion}.

By \eqref{jls:mixed-sources} and \eqref{jls:mixed-raw}, the variations
at unit scale take the form
\be\label{sharp:unit-variations}
 \begin{aligned}
 d=(d_1,d_2)^{\mathsf T}
   &=(-\lam^2\psi(\eta),\lam^4)^{\mathsf T},\quad
 B(P)=\tfrac12 A_{\H} T_n\,d^{\mathsf T}\mathsf C^{(0)}d,\\
 \mathfrak f_P[\lam^{-n}v\circ\delta_{1/\lam}]
   &=\int_{\Hn}(d_1\mathfrak f_2+d_2\mathfrak f_4)v\,\d\xi,
 \quad v\in\mathcal E.
 \end{aligned}
\ee
By \eqref{jls:mixed-sources}, $\mathfrak f_P$ has angular type $(2,2)$.
Hence the spectral decomposition \eqref{eq:cayley-spectrum} implies
that $\mathfrak f_P$ pairs to zero with every function in the kernel
at $U_{0,\lam}$.
\end{proof}

We first solve the equation orthogonally to the two even kernel directions.
To find a critical point in the full energy space, we then minimize
the resulting energy over $(\lam,\eta)$.

\begin{prop}\label{sharp:reduction}
With $J=J_1$ from Lemma \ref{sharp:fixed-geometry} and
$W_{i,P}$ from \eqref{sharp:spherical-bubble}, we fix $\var>0$ sufficiently small.
For all large $i$ and each $P\in\mathcal P_r$, the projected equation
\eqref{sharp:projected-equation} has a unique small solution $w_{i,P}$.
Moreover, $P\mapsto w_{i,P}$ is $C^1$ and
$\|w_{i,P}\|_{\mathcal E}\le C\var\mu_i^4$. Uniformly on $\mathcal P_r$,
\be\label{sharp:reduced-approximation}
 I_1(W_{i,P}+w_{i,P})
 =E_0(U)+\var^2\mu_i^8 A_{\H} T_n\mathcal F(P)
 +O(\var^3\mu_i^8)+o_i(\var^2\mu_i^8).
\ee
Here the constant in $O(\var^3\mu_i^8)$ is independent of small $\var$
and of the parameters $\mathbf b$ in Lemma \ref{sharp:fixed-geometry}.
In the last term, $i\to\infty$ with $\var$ fixed.
Consequently, on the fixed sphere $I_1$ has a sequence of smooth positive
critical points $u_i$ with $\max_{\S^{2n+1}}u_i\ge c\mu_i^{-n}\to\infty$.
\end{prop}

\begin{proof}
By the group law,
\[
 U_{(z_0,t_0),\ell}\circ\iota=U_{(-z_0,t_0),\ell}.
\]
When $z_0=0$, the horizontal translation derivatives are therefore odd
under $\iota$.

We fix $i$ and $P\in\mathcal P_r$. On the even subspace, Proposition
\ref{prop:kernel} shows that the kernel of
$I_0''(W_{i,P})$ is generated by the dilation derivative and the
translation derivative in the $t$-direction. We write $K=K(i,P)$ for
this two-dimensional space. Within the even subspace, we denote by $P_{K^\perp}$
the orthogonal projection onto $K^\perp$.
In the projected equation, we represent $I_1'$ by its gradient in
the energy inner product. We seek
\be\label{sharp:projected-equation}
 w\in K^\perp,\quad
 P_{K^\perp}I_1'(W_{i,P}+w)=0.
\ee

Here $A_0$ and $A_\var$ denote the Hessians of $I_0$ and $I_1$ at $W_{i,P}$,
restricted to $K^\perp$ and followed by the projection onto $K^\perp$.
Since translation and dilation are unitary, \eqref{eq:cayley-spectrum}
implies $\|A_0^{-1}\|\le C$ on $K^\perp$, including the negative
amplitude direction. Polarizing \eqref{sharp:form-estimate} and
applying the Neumann series, we obtain
\be\label{sharp:inverse-estimate}
 \|A_\var-A_0\|\le C\var,\quad
 \|A_\var^{-1}\|\le C,\quad
 \|A_\var^{-1}-A_0^{-1}\|\le C\var.
\ee

We set
\[
 G=P_{K^\perp}I_1'(W_{i,P}).
\]
By Lemma \ref{sharp:weighted-expansion},
$\|G\|_{\mathcal E}\le C\var\mu_i^4$. Combining the Hölder continuity of
$s\mapsto(s_+)^{p_*-1}$ with the Sobolev inequality, we obtain
\[
 \|I_1''(v)-I_1''(\widetilde v)\|
 \le C\|v-\widetilde v\|_{\mathcal E}^{p_*-1}.
\]
Hence, on the ball $\|w\|_{\mathcal E}\le\delta$, the nonlinear remainder
in \eqref{sharp:projected-equation} has Lipschitz constant at most
$C\delta^{p_*-1}$. We first choose $\delta$ small and then take $i$ large. By
\eqref{sharp:inverse-estimate} and the estimate for $G$, the map
\[
 w\mapsto w-A_\var^{-1}P_{K^\perp}I_1'(W_{i,P}+w)
\]
is a contraction of this ball into itself. Thus
\eqref{sharp:projected-equation} has a unique solution $w=w_{i,P}$
in the ball, and
\be\label{sharp:correction}
 \|w\|_{\mathcal E}\le C\var\mu_i^4,\quad
 w=-A_\var^{-1}G
   +O_{\mathcal E}((\var\mu_i^4)^{p_*}) .
\ee

The linearization in $w$ remains invertible, since its difference from
$A_\var$ is $O(\|w\|_{\mathcal E}^{p_*-1})$. For fixed $i$, the kernel
vectors depend smoothly on $P$. Near any $P_0$, the orthogonal projection
from $K(i,P_0)^\perp$ to $K(i,P)^\perp$ is an isomorphism by continuity
in operator norm. By the implicit function theorem and uniqueness,
$P\mapsto w_{i,P}$ is $C^1$.

We next expand the energy. With \eqref{sharp:correction}, Taylor's
formula reads
\[
 I_1(W_{i,P}+w)-I_1(W_{i,P})
 =-\tfrac12\langle G,A_\var^{-1}G\rangle_{\mathcal E}
  +O((\var\mu_i^4)^{p_*+1}) .
\]
To replace $A_\var^{-1}$ by $A_0^{-1}$, we use
\eqref{sharp:inverse-estimate} and the estimate for $G$ to obtain
\[
 \big|\langle G,(A_\var^{-1}-A_0^{-1})G\rangle_{\mathcal E}\big|
 \le C\var\|G\|_{\mathcal E}^2\le C\var^3\mu_i^8.
\]

At unit scale, $\mathfrak f_P$ is even and pairs to zero with the full
kernel by \eqref{sharp:unit-variations}. Since $\mathcal L_U$ commutes
with $\iota$, the solution orthogonal to the full kernel is even.
Consequently, the inverse pairing on the even subspace agrees with the
pairing on the full space. For the vector $d$ in
\eqref{sharp:unit-variations}, we use \eqref{jls:dilation-form}
and \eqref{jls:matrix-error} to compute
\[
 B(P)-\tfrac12
 \langle d_1\mathfrak f_2+d_2\mathfrak f_4,\,
 \mathcal L_U^\dagger(d_1\mathfrak f_2+d_2\mathfrak f_4)\rangle
 =-\tfrac12A_{\H} T_n
  (ad_1^2+2bd_1d_2+cd_2^2) 
 =A_{\H} T_n\mathcal F(P),
\]
where $a,b,c$ are defined in \eqref{eq:reduced-energy}. Combining
this identity with \eqref{sharp:bubble-expansion} proves
\eqref{sharp:reduced-approximation}.

For small $\var$ and then large $i$, the error in
\eqref{sharp:reduced-approximation} is smaller than
\[
 \tfrac13\var^2\mu_i^8A_{\H} T_n c_0r^2.
\]
By \eqref{sharp:boundary-gap} and the preceding error estimate, the reduced
energy reaches its minimum at an interior point $P_i$ of $\mathcal P_r$.

To verify the two kernel equations at $P_i$, we choose an orthonormal
basis $K_1(i,P),K_2(i,P)$ of $K(i,P)$ so that the two functions
\[
 \lam^n((\mathcal T_{i,P}K_j(i,P))\circ\delta_\lam) ,
 \quad j=1,2,
\]
form a fixed orthonormal basis of the even kernel at $U$. For
$j=1,2$ and either parameter derivative
\[
 D\in\{\lam\pa_\lam,\,
       (\mu_i\lam)^2\tau_i^{-1}\pa_\eta\},
\]
we differentiate the orthogonality relation
$\langle K_j(i,P),w_{i,P}\rangle_{\mathcal E}=0$ to obtain
\[
 \langle K_j(i,P),D(W_{i,P}+w_{i,P})\rangle_{\mathcal E}
 =\langle K_j(i,P),DW_{i,P}\rangle_{\mathcal E}
 -\langle DK_j(i,P),w_{i,P}\rangle_{\mathcal E}.
\]
At unit scale, the two derivatives of $W_{i,P}$ are
$-(n+\D)U$ and $-\pa_tU$. Applying the same operators to the
fixed kernel vectors, we find $\|DK_j(i,P)\|_{\mathcal E}\le C$.
By \eqref{sharp:correction},
\[
 |\langle DK_j(i,P),w_{i,P}\rangle_{\mathcal E}|
 \le C\|w_{i,P}\|_{\mathcal E}\le C\var\mu_i^4.
\]
Thus the matrix of pairings of $K_j(i,P)$ with $D(W_{i,P}+w_{i,P})$
converges to a fixed invertible matrix.

We set $u_i=W_{i,P_i}+w_{i,P_i}$. By \eqref{sharp:projected-equation},
we can write the even part of the gradient at $u_i$ as
$\sum_{j=1}^2 c_jK_j(i,P_i)$. At the interior minimum $P_i$,
the chain rule yields
\[
 0=\left.D I_1(W_{i,P}+w_{i,P})\right|_{P=P_i}
 =\sum_{j=1}^2 c_j
 \big\langle K_j(i,P_i),\left.D(W_{i,P}+w_{i,P})\right|_{P=P_i}
 \big\rangle_{\mathcal E}.
\]
For large $i$, the two equations form an invertible system, so
$c_1=c_2=0$.

For an odd variation $\phi$, invariance under $\iota$ implies
\[
 I_1'(u_i)[\phi]
 =I_1'(u_i)[\phi\circ\iota]
 =-I_1'(u_i)[\phi].
\]
Thus $I_1'(u_i)$ vanishes on the odd subspace as well, and therefore
$I_1'(u_i)=0$ on the full energy space.

We test the equation with $v=\min\{u_i,0\}$. Since $(u_i)_+v=0$,
\eqref{sharp:form-estimate} yields
\[
 (1-C\var)\|v\|_{\mathcal E}^2
 \le\mathcal B_{J_1}(v,v)=\mathcal B_{J_1}(u_i,v)
 =I_1'(u_i)[v]=0.
\]
Hence $u_i\ge0$ for small $\var$. For
$P_i=(\lam_i,\eta_i)$ and $a_{i,P_i}$ from
\eqref{sharp:spherical-bubble}, \eqref{sharp:correction} and the Sobolev
inequality yield
\be\label{sharp:local-mass}
 \|u_i\|_{L^{p_*+1}(B_{\mu_i}(a_{i,P_i}),\d V_{\theta_0})}
 \ge\|U_{0,\lam_i}\|_{L^{p_*+1}(B_1,\d\xi)}
   -C\var\mu_i^4
 \ge c>0,
\ee
uniformly for $P_i\in\mathcal P_r$. In the Cayley chart, the ball is
viewed as a subset of $\Hn$ and $\d V_{\theta_0}=\d\xi$.

We next prove smoothness. All function spaces below are taken with
respect to $(\S^{2n+1},\d V_{\theta_0})$. We fix $i$ and set
$V_i=4n^2u_i^{p_*-1}\in L^{Q/2}$. For $b\ge1$ and $k>0$, we test the
equation with $u_i\min(u_i,k)^{2b-2}$ and apply the horizontal Sobolev
inequality to
$v=u_i\min(u_i,k)^{b-1}$. For $L>0$,
\[
 \|v\|_{p_*+1}^2
 \le Cb^2\int_{\S^{2n+1}}(1+V_i)v^2\,\d V_{\theta_0}
 \le Cb^2\Big((1+L)\|v\|_2^2
 +\|V_i\mathbf 1_{\{V_i>L\}}\|_{Q/2}\|v\|_{p_*+1}^2\Big).
\]
For fixed $i$ and $b$, we choose $L$ so large that
\[
 Cb^2\|V_i\mathbf 1_{\{V_i>L\}}\|_{Q/2}<\tfrac12.
\]
For $u_i\in L^{2b}$, we absorb the last term and let $k\to\infty$ to obtain
\[
 \|u_i\|_{b(p_*+1)}^{2b}\le 2Cb^2(1+L)\|u_i\|_{2b}^{2b}.
\]
Starting at $b=1$, we multiply $b$ by $(p_*+1)/2>1$ at each step. Thus
$u_i\in L^q$ for any finite $q\ge1$.

We choose $q>Q$ and apply
\eqref{eq:local-bootstrap} with $k=0$ in finitely many small
contact charts. On the fixed sphere,
\[
 \|h\|_{S^{2,q}}
 \le C_q\|L_{J,\theta_0}h\|_{L^q},
 \quad h\in C^\infty(\S^{2n+1}).
\]
Indeed, \eqref{sharp:form-estimate} shows that the kernel is trivial, so
the extra $L^q$ term can be absorbed by compactness of
$S^{2,q}\hookrightarrow L^q$. We approximate
$4n^2u_i^{p_*}$ in $L^q$ by smooth functions. Coercivity and
hypoellipticity yield smooth solutions for the approximating data.
Applying the preceding estimate to differences shows that the
approximating solutions converge in $S^{2,q}$.
By uniqueness in the energy space, the limit is $u_i$.
Therefore
\[
 u_i\in S^{2,q}\subset W^{1,q}\subset C^0.
\]

To prove strict positivity, we fix $x$ in the closure of
$\{u_i>0\}$. In a sufficiently small coordinate ball around $x$, we choose
a nonzero smooth function $g$ with
\[
 0\le g\le4n^2u_i^{p_*},
\]
supported in the positive set and close enough to $x$ for
\eqref{eq:green-diagonal} to apply. Comparison with the
Dirichlet solution for $g$ shows that $u_i(x)>0$. Thus $\{u_i>0\}$
is both open and closed. Since the set is nonempty by
\eqref{sharp:local-mass}, connectedness implies $u_i>0$ everywhere.
Local regularity now yields $u_i\in C^\infty$.

Finally,
\[
 \int_{B_{\mu_i}(a_{i,P_i})}\d V_{\theta_0}
 =\mu_i^Q\int_{B_1}\d\xi,
 \quad
 \frac{Q}{p_*+1}=n.
\]
Therefore \eqref{sharp:local-mass} implies
\[
 \max_{\S^{2n+1}}u_i\ge c\mu_i^{-n}\to \infty.
\]
\end{proof}

\medskip

\noindent\textbf{Acknowledgments.} 
M. Ahmedou is partially supported by the
	Deutsche Forschungsgemeinschaft (DFG) under grant AH 156/2-1.   Z. Tang is partially supported by NSFC grants 12471099 and 12271223.  H. Wang is  partially supported by China Postdoctoral Science Foundation 2026M793418.

\medskip

	\noindent\textbf{Data availability.} No datasets were generated or analysed in this study.
	
	\medskip
	\noindent\textbf{Conflict of interest.} The corresponding author declares no conflict of interest on behalf of all authors.
	
	\medskip
	\noindent\textbf{AI declaration.} The authors used OpenAI models to explore proof strategies,
	check calculations, and revise the exposition. The authors take responsibility for the final manuscript.


\small 

\begin{thebibliography}{99}
\bibitem{A2025}
C.~Afeltra,
\newblock A compactness result for the CR Yamabe problem in three dimensions,
\newblock \emph{Commun. Contemp. Math.} \textbf{27} (2025), no.~8, Art.~2550003.

\bibitem{AHP2026}
C.~Afeltra, P.~T.~Ho, and A.~Pinamonti,
\newblock Compactness in dimension five and equivariant noncompactness for the CR Yamabe problem,
\newblock preprint (2026), \href{https://arxiv.org/abs/2603.12157v1}{arXiv:2603.12157v1}.

\bibitem{AP2025}
C.~Afeltra and A.~Pinamonti,
\newblock A CR structure with blowing up solutions to the CR Yamabe problem,
\newblock preprint (2025), \href{https://arxiv.org/abs/2501.08782}{arXiv:2501.08782}.

\bibitem{AM1999}
A.~Ambrosetti and A.~Malchiodi,
\newblock A multiplicity result for the Yamabe problem on $S^n$,
\newblock \emph{J. Funct. Anal.} \textbf{168} (1999), 529--561.

\bibitem{A1976}
T.~Aubin,
\newblock \'Equations diff\'erentielles non lin\'eaires et probl\`eme de Yamabe concernant la
courbure scalaire,
\newblock \emph{J. Math. Pures Appl.} \textbf{55} (1976), 269--296.

\bibitem{A1998}
T.~Aubin,
\newblock \emph{Some Nonlinear Problems in Riemannian Geometry},
\newblock Springer Monographs in Mathematics, Springer, Berlin, 1998.

\bibitem{B1993}
A.~Bahri,
\newblock Another proof of the Yamabe conjecture for locally conformally flat manifolds,
\newblock \emph{Nonlinear Anal.} \textbf{20} (1993), 1261--1278.

\bibitem{BB1996}
A.~Bahri and H.~Brezis,
\newblock Non-linear elliptic equations on Riemannian manifolds with the Sobolev critical exponent,
\newblock in \emph{Topics in Geometry}, Progr. Nonlinear Differential Equations Appl., vol.~20,
Birkh\"auser, Boston, MA, 1996, pp.~1--100.

\bibitem{BM2001}
M.~Berti and A.~Malchiodi,
\newblock Non-compactness and multiplicity results for the Yamabe problem on $\S^n$,
\newblock \emph{J. Funct. Anal.} \textbf{180} (2001), 210--241.

\bibitem{BBB2021}
S.~Biagi, A.~Bonfiglioli, and M.~Bramanti,
\newblock Global estimates in Sobolev spaces for homogeneous H\"ormander sums of squares,
\newblock \emph{J. Math. Anal. Appl.} \textbf{498} (2021), Art.~124935.

\bibitem{BP1992}
D.~E.~Blair and D.~Perrone,
\newblock A variational characterization of contact metric manifolds with vanishing torsion,
\newblock \emph{Canad. Math. Bull.} \textbf{35} (1992), no.~4, 455--462.

\bibitem{B1969}
J.-M.~Bony,
\newblock Principe du maximum, in\'egalit\'e de Harnack et unicit\'e du probl\`eme de Cauchy pour
les op\'erateurs elliptiques d\'eg\'en\'er\'es,
\newblock \emph{Ann. Inst. Fourier (Grenoble)} \textbf{19} (1969), no.~1, 277--304.

\bibitem{B2008}
S.~Brendle,
\newblock Blow-up phenomena for the Yamabe equation,
\newblock \emph{J. Amer. Math. Soc.} \textbf{21} (2008), 951--979.

\bibitem{BM2009}
S.~Brendle and F.~C.~Marques,
\newblock Blow-up phenomena for the Yamabe equation. II,
\newblock \emph{J. Differential Geom.} \textbf{81} (2009), 225--250.

\bibitem{BM2011}
S.~Brendle and F.~C.~Marques,
\newblock Recent progress on the Yamabe problem,
\newblock in \emph{Surveys in Geometric Analysis and Relativity}, Adv. Lect. Math., vol.~20,
International Press, Somerville, MA, 2011, pp.~29--47.

\bibitem{CGS1989}
L.~A.~Caffarelli, B.~Gidas, and J.~Spruck,
\newblock Asymptotic symmetry and local behavior of semilinear elliptic equations with critical
Sobolev growth,
\newblock \emph{Comm. Pure Appl. Math.} \textbf{42} (1989), 271--297.

\bibitem{CLMR2025}
G.~Catino, Y.~Y.~Li, D.~D.~Monticelli, and A.~Roncoroni,
\newblock A Liouville theorem in the Heisenberg group,
\newblock \emph{J. Eur. Math. Soc.} (2025), \href{https://doi.org/10.4171/JEMS/1705}{published
online first}.

\bibitem{CC2022}
J.-H.~Cheng and H.-L.~Chiu,
\newblock Positive mass theorem and the CR Yamabe equation on 5-dimensional contact spin manifolds,
\newblock \emph{Adv. Math.} \textbf{404} (2022), Art.~108446.

\bibitem{CCY2014}
J.-H.~Cheng, H.-L.~Chiu, and P.~Yang,
\newblock Uniformization of spherical CR manifolds,
\newblock \emph{Adv. Math.} \textbf{255} (2014), 182--216.

\bibitem{CMY2017}
J.-H.~Cheng, A.~Malchiodi, and P.~Yang,
\newblock A positive mass theorem in three-dimensional Cauchy--Riemann geometry,
\newblock \emph{Adv. Math.} \textbf{308} (2017), 276--347.

\bibitem{CMY2023}
J.-H.~Cheng, A.~Malchiodi, and P.~Yang,
\newblock On the Sobolev quotient of three-dimensional CR manifolds,
\newblock \emph{Rev. Mat. Iberoam.} \textbf{39} (2023), no.~6, 2017--2066.

\bibitem{COY2010}
H.~Chtioui, M.~Ould Ahmedou, and R.~Yacoub,
\newblock Topological methods for the prescribed Webster scalar curvature problem on CR manifolds,
\newblock \emph{Differential Geom. Appl.} \textbf{28} (2010), no.~3, 264--281.

\bibitem{COY2013}
H.~Chtioui, M.~Ould Ahmedou, and R.~Yacoub,
\newblock Existence and multiplicity results for the prescribed Webster scalar curvature problem on
three CR manifolds,
\newblock \emph{J. Geom. Anal.} \textbf{23} (2013), no.~2, 878--894.

\bibitem{DRY2022}
Y.~Dong, Y.~Ren, and W.~Yu,
\newblock Prescribed Webster scalar curvatures on compact pseudo-Hermitian manifolds,
\newblock \emph{J. Geom. Anal.} \textbf{32} (2022), no.~5, Art.~151, 22~pp.

%\bibitem{DT2006}
%S.~Dragomir and G.~Tomassini,
%\newblock \emph{Differential Geometry and Analysis on CR Manifolds},
%\newblock Progress in Mathematics, vol.~246, Birkh\"auser, Boston, MA, 2006.

\bibitem{D2004}
O.~Druet,
\newblock Compactness for Yamabe metrics in low dimensions,
\newblock \emph{Int. Math. Res. Not.} (2004), no.~23, 1143--1191.

\bibitem{DH2005}
O.~Druet and E.~Hebey,
\newblock Blow-up examples for second order elliptic PDEs of critical Sobolev growth,
\newblock \emph{Trans. Amer. Math. Soc.} \textbf{357} (2005), no.~5, 1915--1929.

\bibitem{FU2004}
V.~Felli and F.~Uguzzoni,
\newblock Some existence results for the Webster scalar curvature problem in presence of symmetry,
\newblock \emph{Ann. Mat. Pura Appl. (4)} \textbf{183} (2004), 469--493.

\bibitem{FS1974}
G.~B.~Folland and E.~M.~Stein,
\newblock Estimates for the $\bar\pa_b$ complex and analysis on the Heisenberg group,
\newblock \emph{Comm. Pure Appl. Math.} \textbf{27} (1974), 429--522.

\bibitem{FL2012}
R.~L.~Frank and E.~H.~Lieb,
\newblock Sharp constants in several inequalities on the Heisenberg group,
\newblock \emph{Ann. of Math. (2)} \textbf{176} (2012), 349--381.

\bibitem{G2001}
N.~Gamara,
\newblock The CR Yamabe conjecture---the case $n=1$,
\newblock \emph{J. Eur. Math. Soc.} \textbf{3} (2001), 105--137.

\bibitem{GAG2015}
N.~Gamara, A.~Amri, and H.~Guemri,
\newblock Optimal control in prescribing Webster scalar curvatures on 3-dimensional pseudo-Hermitian
manifolds,
\newblock \emph{Nonlinear Anal.} \textbf{127} (2015), 235--262.

\bibitem{GY2001}
N.~Gamara and R.~Yacoub,
\newblock CR Yamabe conjecture---the conformally flat case,
\newblock \emph{Pacific J. Math.} \textbf{201} (2001), 121--175.

\bibitem{GV2001}
N.~Garofalo and D.~Vassilev,
\newblock Symmetry properties of positive entire solutions of Yamabe-type equations on groups of
Heisenberg type,
\newblock \emph{Duke Math. J.} \textbf{106} (2001), no.~3, 411--448.

\bibitem{GL2025}
L.~Gong and Y.~Y.~Li,
\newblock Conformal metrics of constant scalar curvature with unbounded volumes,
\newblock \emph{Proc. Lond. Math. Soc. (3)} \textbf{131} (2025), no.~1,
Art.~\href{https://doi.org/10.1112/plms.70069}{e70069}.

\bibitem{GLM2026}
L.~Gong, Y.~Y.~Li, and A.~Matos,
\newblock On the sharp vanishing order of the Weyl tensor at a blow-up point for the Yamabe equation
in all dimensions,
\newblock preprint (2026), \href{https://arxiv.org/abs/2611.33646}{arXiv:2611.33646}.

\bibitem{GH2014}
A.~Grigor\'yan and J.~Hu,
\newblock Upper bounds of heat kernels on doubling spaces,
\newblock \emph{Mosc. Math. J.} \textbf{14} (2014), 505--563.

\bibitem{GS2011}
P.~Gyrya and L.~Saloff-Coste,
\newblock Neumann and Dirichlet heat kernels in inner uniform domains,
\newblock \emph{\href{https://doi.org/10.24033/ast.899}{Ast\'erisque}} \textbf{336} (2011).

\bibitem{HK2000}
P.~Haj\l asz and P.~Koskela,
\newblock Sobolev met Poincar\'e,
\newblock \emph{Mem. Amer. Math. Soc.} \textbf{145} (2000), no.~688.

\bibitem{H2013}
P.~T.~Ho,
\newblock Results related to prescribing pseudo-Hermitian scalar curvature,
\newblock \emph{Int. J. Math.} \textbf{24} (2013), no.~3, Art.~1350020, 29~pp.

\bibitem{JL1987}
D.~Jerison and J.~M.~Lee,
\newblock The Yamabe problem on CR manifolds,
\newblock \emph{J. Differential Geom.} \textbf{25} (1987), 167--197.

\bibitem{JL1988}
D.~Jerison and J.~M.~Lee,
\newblock Extremals for the Sobolev inequality on the Heisenberg group and the CR Yamabe problem,
\newblock \emph{J. Amer. Math. Soc.} \textbf{1} (1988), 1--13.

\bibitem{JL1989}
D.~Jerison and J.~M.~Lee,
\newblock Intrinsic CR normal coordinates and the CR Yamabe problem,
\newblock \emph{J. Differential Geom.} \textbf{29} (1989), 303--343.

\bibitem{KMS2009}
M.~A.~Khuri, F.~C.~Marques, and R.~M.~Schoen,
\newblock A compactness theorem for the Yamabe problem,
\newblock \emph{J. Differential Geom.} \textbf{81} (2009), 143--196.

\bibitem{LP1987}
J.~M.~Lee and T.~H.~Parker,
\newblock The Yamabe problem,
\newblock \emph{Bull. Amer. Math. Soc. (N.S.)} \textbf{17} (1987), no.~1, 37--91.

\bibitem{L2026}
J.~Li,
\newblock Classification of positive entire solutions of the CR Yamabe equation on the Heisenberg
group,
\newblock preprint (2026), \href{https://arxiv.org/abs/2608.10642v2}{arXiv:2608.10642v2}.

\bibitem{LLM2026}
J.-H.~Li, Y.~Liu, and X.-N.~Ma,
\newblock Classification of positive entire solutions of the critical CR Yamabe equation on the
Heisenberg group, \newblock
  \href{https://doi.org/10.13140/RG.2.2.13416.43527}{DOI:10.13140/RG.2.2.13416.43527,
  2026}.


\bibitem{LTZ2026}
Y.~Li, Z.~Tang, and N.~Zhou,
\newblock Compactness results for prescribed Webster scalar curvature problem on CR sphere,
\newblock \emph{Adv. Nonlinear Anal.} \textbf{15} (2026), no.~1,
Art.~\href{https://doi.org/10.1515/anona-2025-0177}{20250177}.

\bibitem{LZ2005}
Y.~Y.~Li and L.~Zhang,
\newblock Compactness of solutions to the Yamabe problem. II,
\newblock \emph{Calc. Var. Partial Differential Equations} \textbf{24} (2005), 185--237.

\bibitem{LZ2007}
Y.~Y.~Li and L.~Zhang,
\newblock Compactness of solutions to the Yamabe problem. III,
\newblock \emph{J. Funct. Anal.} \textbf{245} (2007), 438--474.

\bibitem{MO2023}
X.-N.~Ma and Q.~Ou,
\newblock A Liouville theorem for a class semilinear elliptic equations on the Heisenberg group,
\newblock \emph{Adv. Math.} \textbf{413} (2023),
Art.~\href{https://doi.org/10.1016/j.aim.2022.108851}{108851}.

\bibitem{MU2002}
A.~Malchiodi and F.~Uguzzoni,
\newblock A perturbation result for the Webster scalar curvature problem on the CR sphere,
\newblock \emph{J. Math. Pures Appl. (9)} \textbf{81} (2002), 983--997.

\bibitem{M2005}
F.~C.~Marques,
\newblock A priori estimates for the Yamabe problem in the non-locally conformally flat case,
\newblock \emph{J. Differential Geom.} \textbf{71} (2005), 315--346.

\bibitem{M2015}
F.~C.~Marques,
\newblock Compactness and non-compactness for Yamabe-type problems,
\newblock in \emph{\href{https://doi.org/10.1007/978-3-319-19902-3_9}{Contributions to Nonlinear
Elliptic Equations and Systems}}, Progr. Nonlinear Differential Equations Appl., vol.~86,
Birkh\"auser, Cham, 2015, pp.~121--131.

\bibitem{NZ2015}
Q.~A.~Ng\^o and H.~Zhang,
\newblock Prescribing Webster scalar curvature on CR manifolds of negative conformal invariants,
\newblock \emph{J. Differential Equations} \textbf{258} (2015), 4443--4490.

\bibitem{QTW2026}
J.~Qiang, Z.~Tang, and H.~Wang,
\newblock The CR Nirenberg problem, Part I: Blow-up analysis and compactness,
\newblock preprint (2026), \href{https://arxiv.org/abs/2610.14797}{arXiv:2610.14797}.

\bibitem{RG2012}
M.~Riahi and N.~Gamara,
\newblock Multiplicity results for the prescribed Webster scalar curvature on the three CR sphere
under flatness condition,
\newblock \emph{Bull. Sci. Math.} \textbf{136} (2012), 72--95.

\bibitem{RS1976}
L.~P.~Rothschild and E.~M.~Stein,
\newblock Hypoelliptic differential operators and nilpotent groups,
\newblock \emph{Acta Math.} \textbf{137} (1976), 247--320.

\bibitem{SG2011}
E.~Salem and N.~Gamara,
\newblock The Webster scalar curvature revisited: the case of the three-dimensional CR sphere,
\newblock \emph{Calc. Var. Partial Differential Equations} \textbf{42} (2011), nos.~1--2, 107--136.

\bibitem{S1992}
L.~Saloff-Coste,
\newblock A note on Poincar\'e, Sobolev, and Harnack inequalities,
\newblock \emph{Int. Math. Res. Not.} (1992), no.~2, 27--38.

\bibitem{S1984a}
A.~S\'anchez-Calle,
\newblock Fundamental solutions and geometry of the sum of squares of vector fields,
\newblock \emph{Invent. Math.} \textbf{78} (1984), 143--160.

\bibitem{S1984b}
R.~M.~Schoen,
\newblock Conformal deformation of a Riemannian metric to constant scalar curvature,
\newblock \emph{J. Differential Geom.} \textbf{20} (1984), 479--495.

\bibitem{S1991a}
R.~M.~Schoen,
\newblock A report on some recent progress on nonlinear problems in geometry,
\newblock \emph{Surveys in Differential Geometry} \textbf{1} (1991), 201--241.

\bibitem{S1991b}
R.~M.~Schoen,
\newblock On the number of constant scalar curvature metrics in a conformal class,
\newblock in \emph{Differential Geometry: A Symposium in Honor of Manfredo do Carmo} (H.~B.~Lawson
and K.~Tenenblat, eds.), Pitman Monogr. Surveys Pure Appl. Math., vol.~52, Longman Sci. Tech.,
Harlow, 1991, pp.~311--320.

\bibitem{SY1979}
R.~M.~Schoen and S.-T.~Yau,
\newblock On the proof of the positive mass conjecture in General Relativity,
\newblock \emph{Commun. Math. Phys.} \textbf{65} (1979), 45--76.

\bibitem{SY2022}
R.~M.~Schoen and S.-T.~Yau,
\newblock \href{https://arxiv.org/abs/1704.05490}{Positive scalar curvature and minimal hypersurface
singularities},
\newblock in \emph{Surveys in Differential Geometry 2019}, vol.~24, International Press, Boston, MA,
2022, pp.~441--480.

\bibitem{SZ1996}
R.~M.~Schoen and D.~Zhang,
\newblock Prescribed scalar curvature on the $n$-sphere,
\newblock \emph{Calc. Var. Partial Differential Equations} \textbf{4} (1996), 1--25.

\bibitem{T2020}
Y.~Takeuchi,
\newblock Nonnegativity of the CR Paneitz operator for embeddable CR manifolds,
\newblock \emph{Duke Math. J.} \textbf{169} (2020), 3417--3438.

\bibitem{T1990}
S.~Tanno,
\newblock The Bochner type curvature tensor of contact Riemannian structure,
\newblock \emph{Hokkaido Math. J.} \textbf{19} (1990), 55--66.

\bibitem{T1968}
N.~Trudinger,
\newblock Remarks concerning the conformal deformation of Riemannian structures on compact
manifolds,
\newblock \emph{Ann. Sc. Norm. Super. Pisa Cl. Sci. (3)} \textbf{22} (1968), 265--274.

\bibitem{W1978}
S.~M.~Webster,
\newblock Pseudo-Hermitian structures on a real hypersurface,
\newblock \emph{J. Differential Geom.} \textbf{13} (1978), 25--41.

\bibitem{W1981}
E.~Witten,
\newblock A new proof of the positive energy theorem,
\newblock \emph{Commun. Math. Phys.} \textbf{80} (1981), 381--402.

\bibitem{Y2011}
R.~Yacoub,
\newblock Prescribing the Webster scalar curvature on CR spheres,
\newblock \emph{C. R. Math. Acad. Sci. Paris} \textbf{349} (2011), nos.~23--24, 1277--1280.

\bibitem{Y2013}
R.~Yacoub,
\newblock Existence results for the prescribed Webster scalar curvature on higher dimensional CR
manifolds,
\newblock \emph{Adv. Nonlinear Stud.} \textbf{13} (2013), no.~3, 625--661.

\bibitem{Y1960}
H.~Yamabe,
\newblock On a deformation of Riemannian structures on compact manifolds,
\newblock \emph{Osaka Math. J.} \textbf{12} (1960), 21--37.
\end{thebibliography}
\end{document}